\documentclass[11pt,a4paper]{article}

\usepackage[a4paper,top=1in,bottom=1in,left=1in,right=1in]{geometry} 
\usepackage{setspace}
\usepackage{natbib}
\usepackage{amsmath,amssymb,amsfonts,amsthm,bm}
\usepackage{graphicx,color,xcolor}
\usepackage{multirow,booktabs,array}
\usepackage{float,subfigure,rotating}
\usepackage{algorithm,algorithmicx,algpseudocode}
\usepackage{url,hyperref}
\usepackage{lipsum}
\usepackage{indentfirst}
\usepackage{authblk}
\usepackage{textcomp}
\usepackage{threeparttable}
\usepackage{pdflscape}
\usepackage{enumerate}
\usepackage{booktabs,tabularx,array}

\hypersetup{
    colorlinks=true,
    linkcolor=blue,
    anchorcolor=blue,
    citecolor=blue,
    urlcolor=blue,
    CJKbookmarks=true
}

\newtheorem{theorem}{Theorem}
\newtheorem{assumption}{Assumption}
\newtheorem{lemma}{Lemma}
\newtheorem{remark}{Remark}
\newtheorem{corollary}{Corollary}
\newtheorem{proposition}{Proposition}
\newtheorem{example}{Example}
\newtheorem{definition}{Definition}

\DeclareMathOperator*{\argmin}{argmin}
\DeclareMathOperator*{\argmax}{argmax}
\renewcommand{\hat}{\widehat}
\renewcommand{\tilde}{\widetilde}
\newcommand{\Lip}{\operatorname{Lip}}

\makeatletter \@addtoreset{equation}{section} \makeatother

\title{Sup-norm convergence rates of nonparametric least squares estimators via local perturbations}

\author{Jingfu Peng}
\affil{Yau Mathematical Sciences Center, Tsinghua University}

\date{\today}  

\begin{document}

\maketitle

\begin{abstract}

The least squares estimator (LSE) and its regularized counterparts have been widely used across statistics and modern machine learning. The $L_2$ convergence theory of LSEs has been well developed. Recently, in several safety-critical application areas of machine learning, there has been a pressing need to assess the performance of estimators beyond the usual $L_2$ loss. In particular, sup-norm convergence has attracted renewed attention, given its close connection to robustness under input perturbations and the uniform estimation guarantee required by downstream tasks. However, much of the existing sup-norm theory relies on explicit representations of LSEs, which are typically unavailable in modern nonparametric settings such as neural network regression. What common mechanism underlies the sup-norm convergence of general nonparametric LSEs remains largely unclear.  

In this paper, we study the convergence of nonparametric LSEs via a local perturbation method. Inspired by a recent work of Schmidt-Hieber and Zamolodtchikov [\emph{Bernoulli} \textbf{30} (2024) 1845--1877], we generalize this perturbation argument substantially to general working model classes and establish a basic inequality for regularized LSEs under potential model misspecification. We show that detection strength, detection bias, and detection cost jointly govern the convergence bounds under different loss functions. By constructing suitable local perturbations, we derive sup-norm convergence bounds for Lipschitz LSEs in all dimensions and show an optimality transition phenomenon. For polynomial sieve LSEs, we reveal the statistical role of regularization in restoring their sup-norm optimality. We further uncover a nuanced interplay between overparameterization and regularization in the sup-norm convergence of ReLU network LSEs. In particular, we identify and explain an interesting phenomenon called the \emph{blessing of overparameterization}, whereby increasing the network size can improve the sup-norm convergence rate in certain case even when the smaller network can represent the true regression function exactly. 

\end{abstract}


\newpage

\tableofcontents

\addtocontents{toc}{\setcounter{tocdepth}{2}}
\section{Introduction}\label{sec:intro}

Least squares estimation and its regularized variants have a long history in statistics and remain widely adopted for training modern machine learning models. The theoretical properties of least squares estimators (LSEs) have been extensively studied, including their asymptotic distributions \citep[see, e.g.,][]{Jennrich1969, Newey1997, Chen2007, belloni2015some}, consistency under the $L_2$ loss \citep[see, e.g.,][]{Geman1982, Van_De_Geer1987, Wegkamp1996}, and rates of convergence under the $L_2$ loss \citep[see, e.g.,][]{Nemirovskii1985, van_de_Geer_1990, BirgeMassart1993, van_der_Vaart1996, Newey1997, vandeGeer2017}. In the existing literature, the $L_2$ loss has become a standard criterion for measuring the estimation accuracy of LSEs. The corresponding $L_2$ convergence theory has been extensively developed for various shape-constrained regression problems \citep[see, e.g.,][]{Zhang2002, Chatterjee2014, Chatterjee2015isotonic, Bellec2018Sharp, Han2019Isotonic, Kur2024} and has also played a central role in the statistical theory of deep neural network regression estimators \citep[see, e.g.,][]{Schmidt-Hieber2020, Farrell2021deep, kohler2021rate}. For comprehensive reviews of the $L_2$ convergence theory for LSEs, see \cite{vanDeGeer2000, Gyorfi2002, Wasserman2006Nonparametric, Tsybakov2009book, Wainwright2019} and the references therein. 

Although the $L_2$ loss provides a meaningful measure of estimation accuracy averaged with respect to the input distribution, it can conceal large estimation errors over certain local regions of the input domain. The sup-norm loss, evaluated over the entire input domain or a subset thereof, addresses this concern by controlling the largest pointwise estimation error within the region of interest. Such a uniform estimation guarantee is particularly relevant to applications requiring reliable decision making, including heterogeneous treatment-effect estimation in personalized medicine \citep[see, e.g.,][]{MinskerZhaoCheng2016, Wager03072018, CattaneoKlusowskiYu2026}, prediction under covariate shift \citep{Schmidt-Hieber2024local}, robustness against adversarial input perturbations \citep[see, e.g.,][]{Szegedy2014, Goodfellow2015, peng2024minimax, Peng2025adversarial}, and the construction of conformal prediction bands \citep{LeiEtAl2018}. Moreover, as pointed out in \cite{Dong2023}, sup-norm loss control can be crucial in downstream analyses that use the estimated function for decision making, including deep reinforcement learning, where uniform recovery of the $Q$-function plays an important role \citep{Huang2021neuralRL}, and neural approaches to solving nonlinear partial differential equations \citep{Wang2022PINN}. 

However, compared with the well-developed $L_2$ convergence theory for LSEs, a unified understanding of their sup-norm convergence remains largely lacking. Much of the classical theory has focused on linear settings, where the LSE admits a closed-form solution that facilitates direct control of the approximation bias and uniform fluctuations. Classical results on sup-norm convergence include local smoothing and nearest-neighbor regression methods \citep[see, e.g.,][]{Stone1982Optimal, Bertin2004regression, GAIFFAS2007782, Tsybakov2009book, Jiang2019, BettingerPortierSaumard2025}, sharp sup-norm estimation and its connection to optimal recovery \citep[see, e.g.,][]{Korostelev1993, Donoho1994supnorm, Tsybakov1998supnorm}, and wavelet/spline-based methods for density estimation \citep[see, e.g.,][]{GineNickl2010supnorm}. For global LSEs, sup-norm convergence has been established for linear sieve estimators \citep[see, e.g.,][]{Newey1997, Saumard2010convergence, CATTANEO2013127, Chen2015optimal, belloni2015some} and for regularized least-squares procedures such as kernel ridge regression \citep[see, e.g.,][]{yang2017frequentist, fischer2020sobolev, Liu2023, Chen2025duality, dommel2025uniform, BAK2025106228, BAK2026110526}. In the above literature, linear forms of the estimators play a critical role in deriving sup-norm upper bounds. Specifically, such linear representations decompose the sup-norm error into a bias term and a stochastic term linear in the noise, with the latter uniformly controlled over the input domain via concentration arguments. This strategy, however, does not extend directly to general nonparametric LSEs in modern machine learning, such as neural network LSEs, which generally do not admit explicit linear representations. 

Sup-norm convergence results for LSEs without explicit representations remain relatively scarce, with several notable exceptions in shape-constrained regression. \cite{Groeneboom2001} establishes the sup-norm consistency for convex regression and density estimators, while \cite{Dumbgen2004consistency} derives a sup-norm convergence rate for the concave regression LSE. More recently, \cite{Schmidt-Hieber2024local} establishes a minimax-optimal weighted sup-norm convergence rate for the univariate Lipschitz regression LSE and extends this guarantee to sufficiently wide shallow ReLU network LSEs under a Lipschitz constraint. An insightful line of reasoning used in these analyses is a proof-by-contradiction: if the shape-constrained estimator has a large estimation error at some point, then a carefully chosen local perturbation in function space decreases its empirical squared loss, contradicting the optimality of the LSE in minimizing the empirical loss. However, these studies focus on correctly specified univariate regression models and rely on perturbations tailored to the respective shape constraints. To the best of our knowledge, it remains unclear how to systematically extend this local perturbation strategy to multivariate nonparametric regression while allowing for model misspecification and regularization. More generally, a unified understanding of the sup-norm convergence of nonparametric LSEs is still lacking. 

Given the growing importance of sup-norm convergence in applications requiring reliable decision-making, the lack of a unified understanding of the sup-norm convergence of nonparametric LSEs raises the following fundamental questions. (i) Can we develop a general local perturbation framework that identifies common sufficient conditions for the sup-norm convergence of nonparametric LSEs, both with explicit linear representations, such as linear sieve and KRR estimators, and without such representations, such as Lipschitz regression estimators and neural network LSEs? (ii) From this perspective, can we reveal the intrinsic factors driving the sup-norm convergence of general nonparametric LSEs? In particular, how do regularization and the richness of the working model class jointly influence the sup-norm convergence of ReLU network LSEs? 

\subsection{Contributions}\label{sec:intro:contri}

In this paper, we address these questions by developing a general framework for analyzing the convergence of LSEs via local perturbations, with particular emphasis on the sup-norm loss. We identify common sufficient conditions for controlling the sup-norm error and use them to establish new convergence guarantees in settings beyond the scope of previous analyses. Our main contributions are summarized as follows. 

First, we extend the local perturbation analysis of \cite{Schmidt-Hieber2024local} to multivariate regression with potentially misspecified working model classes, and establish a basic inequality for regularized LSEs under a general loss. Under the proposed framework, we introduce three critical quantities, \emph{detection strength}, \emph{detection bias}, and \emph{detection cost}, to assess whether a candidate function with a large estimation error admits a feasible perturbation that reduces its empirical training loss. A key point is that controlling the detection cost involves the complexity of the selected perturbations, which can be substantially smaller than that of the working model class. Convergence at a target rate follows when the detection strength uniformly dominates the detection bias and the detection cost. As a first illustration, we show that the classical localized-complexity bound for the squared $L_2$ loss \citep[see, e.g., Chapter 13 of][]{Wainwright2019} is a direct consequence of our local perturbation analysis. 

Second, when specialized to the sup-norm loss, the proposed framework guides us in constructing feasible local perturbations with sufficient detection strength, small detection bias, and low detection cost to detect large pointwise discrepancies. Specifically, we construct a cone perturbation to establish sup-norm upper bounds for Lipschitz LSEs in all dimensions, allowing for model misspecification. Our results substantially extend the analysis of \cite{Schmidt-Hieber2024local} beyond correctly specified univariate Lipschitz regression. More importantly, we reveal a dimension-dependent transition in the optimality of Lipschitz LSEs. That is, the Lipschitz LSE attains the minimax optimal sup-norm rate when $d = 1, 2$, whereas matching upper and lower bounds establish that it is polynomially suboptimal when $d \geq 3$. 

Third, for linear LSEs, we show that kernel section perturbations provide a unified perspective on the sup-norm convergence of linear sieve LSEs and KRR estimators. We further reveal the statistical importance of the choice of regularization for linear sieve LSEs with a global basis. Specifically, for Legendre polynomial sieves, we establish that ordinary ridge regularization fails to achieve the minimax optimal sup-norm rate regardless of the choices of the sieve dimension and the regularization parameter. We then show that minimax optimality can be restored by imposing a suitable Sobolev penalty over the same family of polynomial spaces. 

Fourth, we examine how network architecture, overparameterization, and regularization jointly influence the sup-norm convergence of ReLU network LSEs. An important observation is that the two types of local perturbations developed for classical LSEs also guide the construction of effective perturbations for ReLU network LSEs. (i) For ReLU networks with a Lipschitz-constrained trunk and a local residual branch, the latter explicitly enables the construction of low-cost kernel section perturbations. (ii) For standard ReLU networks, we uncover complementary roles of overparameterization and Lipschitz regularization. Increasing the network size can enhance the ability to approximate effective cone perturbations, while a Lipschitz constraint facilitates the detection of large pointwise discrepancies. (iii) For ReLU network LSEs with local oscillation regularization, the regularization penalty can provide additional detection strength for pointwise discrepancies that would otherwise remain undetectable by the empirical squared loss. Our analysis further reveals a phenomenon we call the \emph{blessing of overparameterization}, whereby increasing the network size can improve the sup-norm convergence rate through a better approximation of effective local perturbations, even when the smaller network can already represent the true regression function exactly. 

\subsection{Other related work}\label{sec:intro:related}

\emph{Local perturbation analysis}. Besides the works discussed above, local perturbation analysis has also been used to establish sup-norm convergence rates for log-concave density estimators \citep{Dumbgen2009maximum} and pointwise convergence rates for univariate convex regression LSEs \citep{Ghosal2017}. Related perturbation arguments have also been explored in the asymptotic theory for various shape-constrained estimators \citep[see, e.g.,][]{Balabdaoui2007monotone, Balabdaoui2009, Han2016Renyi, Doss2019}. Our work extends this line of reasoning by developing a general framework for constructing and analyzing feasible perturbations across different working model classes, allowing for both model misspecification and regularization. 

\emph{Consistency of sieve extremum estimators}. The consistency of sieve extremum estimators has been studied \citep[see, e.g.,][]{Geman1982, Gallant1987Consistency, WhiteWooldridge1991, Chen2007}. In particular, \cite{WhiteWooldridge1991} and Section~3.1 of \cite{Chen2007} provide sufficient conditions for consistency under general losses, which include the sup-norm loss. The proof of Theorem~3.1 in \cite{Chen2007} shares a similar spirit with our proof-by-contradiction analysis. A different feature of our analysis is that the perturbed function $T(f)$ can be constructed differently for each bad candidate $f$. This flexibility allows us to exploit the local geometric structure of the working model class when establishing convergence rates. 

\emph{Empirical process theory}. Convergence rates of empirical risk minimizers (ERMs) have been studied through empirical process theory \citep[see, e.g.,][]{Pollard1989,DevroyeGyorfiLugosi1996, van_der_Vaart1996,vanDeGeer2000}. \cite{BartlettBousquetMendelson2005, BartlettMendelson2006, Koltchinskii2006} construct bounds on excess risk through localized empirical and Rademacher processes. For further developments, see, e.g., \cite{MassartNedelec2006, LecueMendelson2012, Liang2015offset, Mendelson2018GeneralLoss, AlquierCottetLecue2019, Han2021Set}. In our framework, the offset term is determined by the detection strength of the selected perturbation, and the stochastic complexity depends on the collection of selected local perturbations, which can be substantially less complex than the original working model class. This property is particularly important for understanding the overparameterization in neural network estimation. 

\emph{Convergence theory of neural networks}. The $L_2$ convergence neural network LSEs have been studied in various nonparametric regression settings \citep[see, e.g.,][]{Barron1994, Kohler2017, Schmidt-Hieber2020, Farrell2021deep, kohler2021rate, ImaizumiFukumizu2022, JiaoShenLinHuang2023}. However, the sup-norm convergence theory remains less developed. \cite{Imaizumi2023supnorm} establishes sup-norm convergence rates for deep neural network estimators through adversarial training with responses corrected by a sup-norm consistent pilot estimator. For sufficiently wide shallow ReLU networks under a Lipschitz constraint, \cite{Schmidt-Hieber2024local} establish the minimax optimal rate in a correctly specified univariate setting. More recently, \cite{Ding2026uniform} establish sup-norm convergence rates for neural network LSEs with smooth activation functions under uniform smoothness constraints of all orders on the network class. Our work deeply investigates how overparameterization and regularization jointly influence the sup-norm convergence of ReLU network LSEs.  

\subsection{Organization}\label{sec:intro:organi}

Section~\ref{sec:setup} introduces the nonparametric regression model and notation. Section~\ref{sec:general} develops the general local perturbation framework, followed by a warm-up analysis under the empirical squared $L_2$ loss. Section~\ref{sec:classical} studies Lipschitz LSEs and linear LSEs. Section~\ref{sec:nn} studies the sup-norm convergence of ReLU network LSEs. Proofs and additional literature comparisons are presented in the Appendix. 

\section{Problem setup}\label{sec:setup}

\subsection{Model and notation}\label{sec:setup:model}

We consider the problem of estimating an unknown regression function $f^*: \mathcal{X} \to \mathbb{R}$. Specifically, we observe $n$ i.i.d. pairs in $D_n \triangleq \{ (X_i, Y_i): i = 1,\ldots, n \}$ generated from the regression model 
\begin{equation}\label{eq:model}
  Y_i = f^*(X_i) + \xi_i, \quad i = 1, \ldots, n, 
\end{equation}
where $Y_i \in \mathbb{R}$ is the response, $f^*$ is the true regression function, $X_i \in \mathcal{X} \subseteq \mathbb{R}^d$ is an input vector with marginal distribution $\mathbb{P}_X$, and $\xi_i$ is a random error term satisfying $\mathbb{E}(\xi_i | X_i) = 0$ and $\mathrm{Var}(\xi_i | X_i) < \infty$ almost surely. Throughout this paper, we assume that $f^*$ belongs to an \emph{underlying function class} $\mathcal{F}^*$ of bounded measurable functions on $\mathcal{X}$, which encodes prior knowledge about the true regression function. Our objective is to investigate the estimation accuracy of estimators uniformly over $f^* \in \mathcal{F}^*$. 

Let $\mathbb{P}_{\otimes^n}$ denote the joint distribution of the $n$ observations in $D_n$ and let $\mathbb{P}_{XY}$ denote the distribution of a random pair $(X, Y)$ independent of $D_n$. Define $\mathbb{P} \triangleq \mathbb{P}_{\otimes^n} \times \mathbb{P}_{XY}$, and write $\mathbb{E}[\cdot]$, $\mathbb{E}_{\otimes^n}[\cdot]$, and $\mathbb{E}_{XY}[\cdot]$ for expectations with respect to $\mathbb{P}$, $\mathbb{P}_{\otimes^n}$, and $\mathbb{P}_{XY}$, respectively. Furthermore, let $\mathfrak{X}_n \triangleq \sigma(X_1, \ldots, X_n)$ denote the $\sigma$-field generated by the design points $\{X_1, \ldots, X_n\}$ in $D_n$. For any measurable function $g(\cdot, \cdot, \cdot)$ with three arguments, we write  
\begin{equation*}
  P_n g = P_n g(Y, X, \xi) \triangleq n^{-1}\sum_{i=1}^n g(Y_i,X_i,\xi_i)
\end{equation*}
for its empirical average. Analogous notation is used for functions with one or two arguments. In addition, for any $g:\mathcal X \to \mathbb R$, we define its empirical and population squared $L^2$ norms by 
\begin{equation*}
  \left\|g\right\|_{n, 2}^2 \triangleq P_n\{g(X)^2\} =n^{-1}\sum_{i=1}^n g(X_i)^2, \quad \left\|g\right\|_{\mathbb{P}_X,2}^2 \triangleq \int_{\mathcal X}g(x)^2 d \mathbb P_X(x), 
\end{equation*}
respectively. For any $g, h : \mathcal{X} \to \mathbb{R}$, we also define their empirical inner product by $\langle g,h\rangle_n\triangleq P_n\{g(X)h(X)\}$, and $\langle\xi,g\rangle_n\triangleq n^{-1}\sum_{i=1}^n\xi_i g(X_i)$. Let $\|g\|_{2} \triangleq [\int_{\mathcal{X}}g(x)^2 d x]^{1/2}$ denote the usual $L_2$ norm on $\mathcal{X}$, and $\| g \|_{\infty} \triangleq \sup_{x \in \mathcal{X}}|g(x)|$ denote its sup-norm. We write $a_+ \triangleq \max\{a, 0 \}$. 

\subsection{LSE and specific assumptions}\label{sec:setup:LSE}

Least squares estimation is one of the most widely used approaches to estimating $f^*$. Regularization can be implemented either by imposing constraints on model or by incorporating an explicit penalty into the empirical objective, or both. Let $\mathcal{F}_n$ denote a \emph{working model class}, which may depend on the sample size $n$ and need not contain the true regression function $f^*$. Let $J_n:\mathcal{F}_n \to [0,\infty)$ be a nonnegative regularization functional that may depend on the design points. The regularized LSE over $\mathcal F_n$ is defined by
\begin{equation}\label{eq:LSE}
    \hat{f}_{n,\lambda} \in \argmin_{f\in\mathcal F_n} \left\{ P_n[Y-f(X)]^2+\lambda J_n(f) \right\},
\end{equation}
where $\lambda=\lambda_n \geq 0$ is the regularization parameter. When $\lambda=0$, we write $\hat {f}_n \triangleq \hat f_{n,0}$ for simplicity. If the minimizer in (\ref{eq:LSE}) is not unique, the subsequent discussion and analysis apply to any global solution $\hat{f}_{n,\lambda}$, unless otherwise specified. 

To derive explicit convergence rates in subsequent sections, we introduce the following standard assumptions in nonparametric regression \citep[see, e.g.,][]{Stone1982Optimal, Gyorfi2002, Tsybakov2009book}. Two assumptions regarding the joint distribution $\mathbb{P}_{XY}$ of the regression model (\ref{eq:model}) are considered.  

\begin{assumption}[Bounded density]\label{ass:marginal}

The marginal distribution $\mathbb{P}_X$ admits a density $p_X$ supported on $\mathcal{X} = [0, 1]^d$ with respect to the Lebesgue measure. Moreover, there exist constants $0<\underline{p} \leq \overline{p}<\infty$ such that $\underline{p} \leq p_X(x) \leq \overline{p}$ for all $x \in \mathcal{X}$. 

\end{assumption}

\begin{assumption}[Sub-Gaussianity]\label{ass:error}

The random error term $\xi_i$ has mean zero and is sub-Gaussian conditioned on $\mathfrak{X}_n$. Specifically, for some $\sigma>0$, $\mathbb{E}[\exp(t \xi_i)| \mathfrak{X}_n] \leq \exp(\sigma^2t^2/2)$ holds for all $t\in\mathbb{R}$ almost surely. 

\end{assumption}

In several applications, we consider the H\"older class $\mathcal{H}(\beta,L)$ as the underlying function class $\mathcal{F}^*$, where $\beta >0$, $L >0$, and $\lfloor \beta \rfloor$ denotes the largest integer strictly smaller than $\beta$. 

\begin{definition}[Hölder smoothness]\label{def:Holder} 

The class of $(\beta,L)$-H\"{o}lder smooth functions is defined as
\begin{equation}\label{eq:holder}
\begin{split}
    \mathcal{H}(\beta, L) \triangleq & \left\{ f: \mathcal{X} \to \mathbb{R}: \max _{0 \leq|s| 
    \leq\lfloor\beta\rfloor} \sup _{x \in\mathcal{X}}\left|D^s f(x)\right| +\max _{|s|=\lfloor\beta\rfloor} \sup_{x, z \in\mathcal{X}} \frac{\left|D^s f(x)-D^s f(z)\right|}{\|x-z\|^{\beta-\lfloor\beta\rfloor}} \leq L \right\},
\end{split}
\end{equation}
where we used multi-index notation $D^s\triangleq \frac{\partial^{s_1+\cdots + s_d}}{\partial^{s_1} \cdots \partial^{s_d}}$ with $s=(s_1, \ldots, s_d) \in \mathbb{N}^d$ and $|s|\triangleq \sum_{i=1}^{d}|s_i|$, and the norm $\|\cdot \|$ denotes the Euclidean norm.
  
\end{definition}

It is worth mentioning that Assumptions~\ref{ass:marginal}--\ref{ass:error} and the condition $f^* \in \mathcal{H}(\beta, L)$ are not required throughout the paper, but are invoked when we develop the specific convergence rates of $\hat{f}_{n,\lambda}$. Our general convergence theory and upper bounds do not rely on them. 

\subsection{Loss functions}\label{sec:setup:loss}

Let $\mathcal{H}$ be a linear space of measurable real-valued functions on $\mathcal{X}$ containing $\mathcal{F}_n$ and $\mathcal{F}^*$. We consider a general loss function $L_n: \mathcal{H} \times \mathcal{H} \to [0,\infty)$ satisfying the following assumption.

\begin{assumption}\label{ass:general_loss}
  The loss function $L_n$ is allowed to depend on the design $\mathfrak{X}_n$, but not on the random errors conditioned on $\mathfrak{X}_n$. In addition, we assume that the following conditions hold almost surely for any $f, g, h \in \mathcal{H}$: 
  \begin{description}
    \item[(i)] $L_n(f,f)=0$; 
    \item[(ii)] there exists a constant $C_L \geq 1$ not depending on $n$ such that $L_n(f,h)\leq C_L [L_n(f,g)+L_n(g,h)]$. 
  \end{description}
\end{assumption}

Assumption~\ref{ass:general_loss} is quite general and is satisfied by commonly used performance measures in regression. For example, the sup-norm loss  
\begin{equation}\label{eq:def_sup_loss}
  L_{\infty}(f, f^*) \triangleq \| f - f^* \|_{\infty} , 
\end{equation}
and the pointwise loss $| f(x_0) - f^*(x_0) |$ satisfy Assumption~\ref{ass:general_loss} with $C_L = 1$, whereas the squared $L_2$ loss $L_{2}(f,f^*) =\| f - f^* \|_{\mathbb{P}_X,2}^2$ satisfies Assumption~\ref{ass:general_loss} with $C_L = 2$. Moreover, allowing the loss function to depend on the design encompasses the empirical squared $L_2$ loss $L_{n,2}(f,f^*) = \| f - f^* \|_{n,2}^2$ as a special case. 

A fundamental difficulty in establishing the sup-norm convergence of $\hat{f}_{n,\lambda}$ is that the empirical squared loss depends on a candidate function only through its values at the design points, whereas the sup-norm loss measures its largest pointwise error over $\mathcal{X}$. Existing results on the sup-norm convergence of $\hat{f}_{n,\lambda}$ remain scattered across several specific settings, and a unified understanding of what governs the sup-norm convergence rates of general LSEs is still lacking.

\subsubsection{Shape-constrained regression}\label{sec:setup:loss:shape}

In the univariate, correctly specified setting with $d = 1$ and $f^* \in \mathcal{F}^* \subseteq \mathcal{F}_n$, the sup-norm loss of the unregularized $\hat{f}_{n} = \hat{f}_{n,0}$ has been examined by \cite{Groeneboom2001}, \cite{Dumbgen2004consistency}, and \cite{Schmidt-Hieber2024local} when $\mathcal{F}_n$ is a convex, concave, and Lipschitz function class, respectively. In particular, \cite{Schmidt-Hieber2024local} introduce an insightful approach to developing the sup-norm upper bound without relying on the explicit expression of the univariate Lipschitz LSE $\hat{f}_{n}$. Specifically, \cite{Schmidt-Hieber2024local} first assume a target rate $u_n$, and then use a proof-by-contradiction to show that any function $f \in \mathcal{F}_n$ with $\|f- f^*\|_{\infty} > u_n$ cannot be the LSE $\hat{f}_{n}$, since there exists a perturbed function $f' \in \mathcal{F}_n$ with a smaller empirical squared loss $P_n[Y- f'(X)]^2$ than $f$. Related proof-by-contradiction arguments can also be found in \cite{Groeneboom2001, Dumbgen2004consistency}.  

In summarizing the above work in relation to the goal of this paper, we find that this proof-by-contradiction analysis is valuable for handling LSEs without closed-form. However, a limitation of the existing work is that they focus on specific univariate settings, and the perturbed functions constructed therein are tailored to the specific constraints. For example, in the univariate concave regression of \cite{Dumbgen2004consistency}, the perturbation construction requires a careful case-by-case analysis to satisfy their conditions (7)--(9). In univariate Lipschitz regression, \cite{Schmidt-Hieber2024local} construct a locally supported perturbation such that the perturbed function lies between $\hat f_n$ and $f^*$ at the design points (see equation~(13) and Lemma~22 therein). How to formulate and apply such local perturbation arguments systematically in multivariate, misspecified, and regularized settings remains largely unexplored. 

\begin{description}
  \item[Q1.] Can the local perturbation analysis extend beyond the specific settings considered above to multivariate, misspecified, and regularized settings, thereby yielding a general convergence theory for nonparametric LSEs? 
      
  \item[Q2.] If so, based on this general theory, what are the critical conditions that guarantee the sup-norm convergence of LSEs? What is the sup-norm convergence rate of Lipschitz LSEs in misspecified settings with $d \geq 2$?
\end{description}

Addressing Q2 is of theoretical importance, since the optimality of multivariate Lipschitz LSEs has been raised as an important open problem in Section~6.3 of \cite{Schmidt-Hieber2024local} under sup-norm loss and Section~5.6 of \cite{Kur2024} under $L_2$ loss. In addition, given the widespread use of Lipschitz-constrained learning to improve adversarial robustness \citep[see, e.g.,][]{Hein2017, Tsuzuku2018Lipschitz, Li2019Lipschitz}, establishing sup-norm convergence guarantees for Lipschitz LSEs is relevant to understanding their worst-case prediction accuracy under adversarial input perturbations \citep[see, e.g.,][]{Peng2025adversarial}. 

\subsubsection{Linear estimators}\label{sec:setup:loss:linear}

The sup-norm convergence of two important linear estimators of the form (\ref{eq:LSE}) has been studied in the literature. For the unregularized linear sieve LSE \citep[see, e.g.,][]{Saumard2010convergence, CATTANEO2013127, Chen2015optimal, belloni2015some}, $\mathcal{F}_n$ is spanned by $k=k_n$ basis functions and $\lambda=0$. For the KRR estimator \citep[see, e.g.,][]{yang2017frequentist, fischer2020sobolev}, $\mathcal{F}_n$ is a possibly infinite-dimensional reproducing kernel Hilbert space (RKHS) $\mathbb{H}$, with $J_n(f)=\|f\|_{\mathbb H}^2$ and $\lambda>0$. In both examples, the LSEs admit a linear representation $\hat{f}_{n,\lambda}(x)= n^{-1}\sum_{i=1}^n K_{n,\lambda}(x,X_i)Y_i$, where $K_{n,\lambda}$ is a design-dependent kernel. Then, the sup-norm loss of $\hat{f}_{n,\lambda}$ can be decomposed as the uniform bias and the uniform stochastic error: 
\begin{equation}\label{eq:upper_sieve_class}
\|\hat{f}_{n,\lambda}-f^*\|_{\infty} \leq\|\mathbb{E}[\hat{f}_{n,\lambda}|\mathfrak{X}_n]
-f^*\|_{\infty} + \|\hat{f}_{n,\lambda} -\mathbb{E}[\hat{f}_{n,\lambda}|\mathfrak{X}_n]\|_{\infty}.
\end{equation}
In particular, the linear representation of $\hat{f}_{n,\lambda}$ allows the second term to be expressed as $\sup_{x\in\mathcal{X}}|n^{-1}\sum_{i=1}^n K_{n,\lambda}(x,X_i)\xi_i|$, which facilitates its control
through concentration arguments. 

The above analysis relies on the explicit linear representation of the estimator and appears quite different from those in Section~\ref{sec:setup:loss:shape}. Moreover, for linear sieve LSEs, the effects of regularization functionals on sup-norm loss have not yet been well understood. 

\begin{description}
\item[Q3.] From the perspective of local perturbation, what mechanism drives the sup-norm convergence of linear estimators? How does the choice of regularization affect
    their sup-norm convergence rates? 
\end{description}

\subsubsection{Neural networks}\label{sec:setup:loss:neural}

As motivated in Section~\ref{sec:intro}, examining the sup-norm convergence of neural network LSEs is highly relevant to application areas that require reliable decision-making. However, the LSE in (\ref{eq:LSE}) over a neural network class lacks an explicit linear representation, making direct control of the stochastic term in (\ref{eq:upper_sieve_class}) challenging. As reviewed in the last paragraph of Section~\ref{sec:intro:related}, although recent studies of \cite{Imaizumi2023supnorm, Schmidt-Hieber2024local, Ding2026uniform} have made important progress, the different network architectures, training procedures, and regularization schemes considered therein leave open the question of how network size and regularization fundamentally influence the sup-norm convergence of neural network LSEs. 

\begin{description}
  \item[Q4.] How do network architecture, overparameterization, and regularization jointly influence the sup-norm convergence of ReLU network LSEs? In particular, can increasing the network size provide a sup-norm convergence advantage beyond better approximating $f^*$? 
\end{description}

Addressing Q1--Q4 would provide a unified perspective on the sup-norm convergence of nonparametric LSEs across different settings, shed light on the optimality of Lipschitz and linear LSEs, and advance our understanding of the roles of overparameterization and regularization in neural network estimation.

\section{Local perturbation analysis}\label{sec:general}

In this section, we address Q1 by developing a general local perturbation framework for analyzing the convergence of LSEs over general working model classes $\mathcal{F}_n$ under general loss functions $L_n$ in Assumption~\ref{ass:general_loss}. 

\subsection{Basic inequality}\label{sec:general:subsec:perturbation}

Inspired by the technique in \citep{Groeneboom2001, Dumbgen2004consistency, Schmidt-Hieber2024local}, we observe that to rule out a slowly converging function as a global minimizer of (\ref{eq:LSE}), it suffices to construct a feasible perturbation that strictly decreases the regularized empirical objective. 

Let $h_n \in \mathcal{H}$ be a \emph{reference function} that may depend on the design points $X_1, \ldots, X_n$ but, conditioned on $\mathfrak{X}_n$, must not depend on the random errors $\xi_1, \ldots, \xi_n$. For any sequence $u_n > 0$, define the \emph{bad set} 
\begin{equation}\label{eq:bad_set_general}
  \mathcal{B}(u_n, h_n; L_n) \triangleq \left\{f \in \mathcal{F}_n: L_n(f,h_n)>u_n\right\}, 
\end{equation}
which consists of all functions in the working model class $\mathcal{F}_n$ whose convergence to the reference function $h_n$ is slower than $u_n$. Let $T: \mathcal{B}(u_n, h_n; L_n) \to \mathcal{F}_n$ be an operator whose definition may depend on $u_n$, $h_n$, and the design points, but not on the random errors conditional on $\mathfrak{X}_n$. Define the associated \emph{perturbation operator} $\Delta_{T}: \mathcal{B}(u_n, h_n; L_n) \to \mathcal{H}$ by 
\begin{equation}\label{eq:local_perturb_operator}
  \Delta_{T}(f) \triangleq T(f) - f.   
\end{equation}
By construction, $\Delta_{T}(f)$ is a feasible perturbation in the sense that for any bad function $f \in \mathcal{B}(u_n, h_n; L_n)$, $f + \Delta_{T}(f) \in \mathcal{F}_n$. 

Given the operators $T$ and $\Delta_{T}$, for any function $f$ in the bad set $\mathcal{B}(u_n, h_n; L_n)$, define its \emph{detection strength} as 
\begin{equation}\label{eq:detection_strength}
D_{T,\lambda}(f,h_n) \triangleq \langle\Delta_T(f),h_n-f\rangle_n -\frac{1}{2}\|\Delta_T(f)\|_{n,2}^2 -\frac{\lambda}{2} \{J_n(T(f))-J_n(f)-\zeta_n(\Delta_T(f))\}, 
\end{equation}
and define its \emph{detection bias} as 
\begin{equation}\label{eq:detection_bias} 
B_{T,\lambda}(f,h_n) \triangleq \left[-\langle \Delta_T(f), f^*-h_n\rangle_n +\frac{\lambda}{2}\zeta_n(\Delta_T(f))\right]_+,  
\end{equation}
where $\zeta_n$ is a linear functional on the linear span of the perturbation image space $\{\Delta_T(f): f\in\mathcal B(u_n,h_n;L_n)\}$. Here, $D_{T,\lambda}(f,h_n)$ measures the magnitude with which the perturbation $\Delta_{T}(f)$ detects the discrepancy of $f$ from the reference function $h_n$, while the quantity $B_{T,\lambda}(f,h_n)$ measures the detection bias incurred by approximating the true regression function $f^*$ with the reference function $h_n$. Both terms incorporate the penalty change induced by the perturbation $\Delta_T(f)$. 

To control the stochastic fluctuations induced by the perturbations, we reserve a fraction $\alpha\in[0,1)$ of the detection strength of to offset its stochastic fluctuation. Define the \emph{minimum detectability} as 
\begin{equation}\label{eq:detectability}
  d_{T,\lambda,\alpha}(u_n,h_n;L_n) \triangleq \inf_{f\in\mathcal B(u_n,h_n;L_n)} \left\{ (1-\alpha)D_{T,\lambda}(f,h_n)-B_{T,\lambda}(f,h_n) \right\}, 
\end{equation}
which evaluates the ability of the perturbation operator $\Delta_{T}$ to uniformly detect all the bad functions in $\mathcal{B}(u_n, h_n; L_n)$. Define the \emph{detection cost} over $\mathcal{B}(u_n, h_n; L_n)$ as 
\begin{equation}\label{eq:offset_process}  
Z_{T,\lambda,\alpha}(u_n,h_n;L_n)  \triangleq \sup_{f\in\mathcal B(u_n,h_n;L_n)} \left\{ -\langle\xi,\Delta_T(f)\rangle_n -\alpha D_{T,\lambda}(f,h_n)
\right\}, 
\end{equation}
which is an offset multiplier supremum and measures the largest stochastic fluctuation of the perturbations after accounting for a fraction $\alpha$ of their detection strength. If the bad set $\mathcal{B}(u_n, h_n; L_n) = \emptyset$, set $d_{T,\lambda,\alpha}(u_n, h_n; L_n)=+\infty$ and $Z_{T,\lambda,\alpha}(u_n, h_n; L_n) = - \infty$. 

The following theorem establishes that when the minimum detectability $d_{T,\lambda,\alpha}$ dominates the detection cost $Z_{T,\lambda,\alpha}$, an upper bound for any regularized LSE $\hat{f}_{n,\lambda}$ under the loss function $L_n$ is determined. 

\begin{theorem}[Basic inequality]\label{theo:general_loss}
  We assume that the loss function $L_n$ satisfies Assumption~\ref{ass:general_loss}. In addition, suppose that $u_n$, $h_n$, $T$, $\alpha$ are properly selected such that there exists an $\mathfrak{X}_n$-measurable envelope $z_{T,\lambda,\alpha}(u_n,h_n;L_n)$ satisfying
\begin{equation}\label{regu:evelope}
\mathbb P_{\otimes^n}\left\{ Z_{T,\lambda,\alpha}(u_n,h_n;L_n) \leq z_{T,\lambda,\alpha}(u_n,h_n;L_n) \middle|\mathfrak X_n \right\} \geq1-\eta_n \quad a.s.,
\end{equation}
and 
\begin{equation}\label{eq:separation_condition}
\mathbb P_{\otimes^n} \left\{ d_{T,\lambda,\alpha}(u_n,h_n;L_n) > z_{T,\lambda,\alpha}(u_n,h_n;L_n) \right\} \geq 1 - \gamma_n,
\end{equation}
where $0 \leq \eta_n<1/2$ and $0 \leq \gamma_n < 1/2$. Then, with probability at least $1 - \eta_n - \gamma_n$, we have 
\begin{equation}\label{eq:general_truth_bound}
  L_n(\hat{f}_{n,\lambda}, f^*) \leq C_L \left\{ u_n + L_n(h_{n}, f^*) \right\}  
\end{equation}
simultaneously for every $\hat{f}_{n,\lambda}$ in (\ref{eq:LSE}). 
\end{theorem}

Theorem~\ref{theo:general_loss} upper bounds $L_n(\hat{f}_{n,\lambda}, f^*)$ by two terms. The term $L_n(h_{n}, f^*)$ quantifies the misspecification error of the reference function $h_n$ relative to the true regression function $f^*$, while $u_n$ specifies a radius beyond which every function in the bad set $\mathcal{B}(u_n,h_n;L_n)$ is detectable through the local perturbation operator $\Delta_T$. To obtain explicit upper bounds on $L_n(\hat{f}_{n,\lambda}, f^*)$, we need to construct a feasible perturbation operator $\Delta_T$ with sufficient detection strength, small detection bias, and low detection cost. The construction of $\Delta_T$ involves a tradeoff between detection strength and detection cost. If the perturbation class $\{\Delta_T(f):f\in\mathcal{B}(u_n,h_n;L_n)\}$ is too complex, obtaining a sufficiently small uniform envelope $z_{T,\lambda,\alpha}(u_n,h_n;L_n)$ for the detection cost $Z_{T,\lambda,\alpha}(u_n,h_n;L_n)$ in (\ref{eq:offset_process}) may be difficult. In contrast, perturbations that are too simple may provide insufficient detection strength, leading to a weak minimum detectability $d_{T,\lambda,\alpha}(u_n,h_n;L_n)$ in (\ref{eq:detectability}). 

\begin{remark}
Compared with the pioneering work of \cite{Groeneboom2001, Dumbgen2004consistency, Schmidt-Hieber2024local}, Theorem~\ref{theo:general_loss} involves a general loss and a general working model class and allows for misspecification and regularization. We do not require $\Delta_T(f)$ to be locally supported or $T(f)$ to lie between $f$ and $f^*$ at the design points as required in \cite{Schmidt-Hieber2024local}. Moreover, we also introduce the offset term $\alpha D_{T,\lambda}(f, h_n)$ inside $Z_{T,\lambda,\alpha}(u_n, h_n; L_n)$ to control stochastic fluctuations relative to detection strength. This consideration can yield the tight sup-norm bounds in Lipschitz regression. 
\end{remark}

Henceforth, for the unregularized LSE $\hat{f}_n = \hat{f}_{n,0}$, we suppress the dependence on $\lambda = 0$ and write $D_T$, $B_T$, $Z_{T,\alpha}$, $d_{T,\alpha}$, and $z_{T,\alpha}$ for notation simplicity.

\subsection{Warm-up: Convergence under the squared $L_2$ loss}\label{sec:general:subsec:L_2}

As a first illustration, we derive a version of the classical localized-complexity bound under the empirical squared $L_2$ loss \citep[see, e.g., Theorem 13.5 of][]{Wainwright2019} through local perturbation analysis. For simplicity, we focus on the unregularized LSE $\hat{f}_n$ and assume that conditioned on $\mathfrak{X}_n$, the random errors are independent $N(0,\sigma^2)$. We further assume that $f^* \in \mathcal{F}_n$ and $\mathcal{V}_n \triangleq \{f^*-f: f \in \mathcal{F}_n\}$ is star-shaped. 

Define the localized multiplier supremum $\mathcal{M}_n(r;\mathcal{V}_n) \triangleq \sup_{v\in\mathcal V_n, \|v\|_{n,2}\leq r} |\langle\xi,v\rangle_n|$. Let $r_n>0$ be any $\mathfrak{X}_n$-measurable radius satisfying
\begin{equation}\label{eq:L2_critical_radius}
\mathbb E_{\otimes^n}\left\{
\mathcal M_n(r_n;\mathcal V_n)\middle|\mathfrak X_n
\right\}\leq r_n^2.
\end{equation}
To apply Theorem~\ref{theo:general_loss}, we set $L_n=L_{n,2}$, $h_n=f^*$, $u_n=16r_n^2$, and $\alpha=0$. For each bad function $f\in\mathcal B(u_n,f^*;L_{n,2})$, we construct the perturbation
\begin{equation}\label{eq:operators_L_2}
\Delta_T(f) = -r_n(f- f^*)/\|f-f^*\|_{n,2}, 
\end{equation}
which perturbs $f$ towards $f^*$ globally by a magnitude $r_n$ in the empirical $L_2$ norm. 

\begin{proposition}[Empirical squared $L_2$ loss]\label{prop:L2_loss}

Under the assumptions in this subsection, for every $r_n$ satisfying (\ref{eq:L2_critical_radius}), we have
\begin{equation}\label{eq:L_2_upper_bound}
\mathbb P_{\otimes^n}\left\{
\|\hat f_n-f^*\|_{n,2}^2\leq16r_n^2
| \mathfrak X_n
\right\}
\geq1-\exp\left\{-nr_n^2/(2\sigma^2)\right\}.
\end{equation}

\end{proposition}

The effectiveness of the perturbation in (\ref{eq:operators_L_2}) can be understood as follows. Since $\Delta_T(f)$ is aligned with $f^*-f$, for every $f \in \mathcal B(u_n,f^*;L_{n,2})$, we have
\begin{equation*}
D_T(f,f^*)=r_n\|f-f^*\|_{n,2}-r_n^2/2
>7r_n^2/2,
\quad B_T(f,f^*)=0.
\end{equation*}
On the other hand, since $\Delta_T(f) \in \mathcal{V}_n$ and $\|\Delta_T(f)\|_{n,2}=r_n$, the detection cost satisfies $Z_{T,0}(u_n,f^*;L_{n,2})\leq\mathcal M_n(r_n;\mathcal V_n) \leq 2r_n^2 $ with the required probability. Thus, the localized-complexity condition in (\ref{eq:L2_critical_radius}) serves to control the detection cost in our framework. 

\section{Classical LSEs}\label{sec:classical}

In this and the following sections, we apply the local perturbation analysis in Section~\ref{sec:general:subsec:perturbation} to study the sup-norm convergence of various nonparametric LSEs. 

\subsection{Lipschitz regression estimator}\label{sec:app_lipschitz}

In this subsection, we address Q2 by studying the sup-norm convergence of Lipschitz LSEs in all dimensions under potential model misspecification. Consider the working model class with Lipschitz functions: 
\begin{equation*}
  \mathcal{F}_{\mathrm{Lip}}(L) \triangleq \left\{ f: \mathcal{X} \to \mathbb{R}: |f(x)-f(z)|\leq L\|x-z\| \text{ for all } x,z\in\mathcal{X} \right\},
\end{equation*}
where $L>0$, and $\|\cdot\|$ denotes the Euclidean norm. Let $\hat{f}_n$ be any global LSE over $\mathcal{F}_{\mathrm{Lip}}(L)$ without regularization term. For the true regression function $f^*$, we only assume that it is uniformly bounded on $\mathcal{X}=[0, 1]^d$, and it may lie outside the working model class $\mathcal{F}_{\mathrm{Lip}}(L)$. This setting generalizes the setting with $d = 1$ and $f^* \in \mathcal{F}_{\mathrm{Lip}}(L-\delta)$ ($0<\delta <L$) studied by \cite{Schmidt-Hieber2024local}. In this misspecified setting, define the minimum sup-norm approximation error by 
\begin{equation}\label{eq:Lip_app_error}
  a_{\infty,L}(f^*) \triangleq \inf_{g\in\mathcal{F}_{\mathrm{Lip}}(L)} \left\|g-f^*\right\|_\infty. 
\end{equation}

To establish the sup-norm convergence of $\hat{f}_n$ via local perturbation, we choose the reference function to be any $h \in \mathcal{F}_{\mathrm{Lip}}(L)$ satisfying $\|h-f^*\|_\infty = a_{\infty,L}(f^*)$. Let $u_n>0$ be the target radius to be determined. For any bad function $f \in \mathcal{B}(u_n, h; L_{\infty})$, choose a point $x_f\in\argmax_{x\in[0,1]^d}|f(x)-h(x)|$ of maximal pointwise discrepancy, and define the sign of this discrepancy as $s_f=\operatorname{sign}\{f(x_f)-h(x_f)\}$. Then, we construct the following cone perturbation 
\begin{equation}\label{lip:unified_operator_sol} 
  \Delta_T(f)(x) = -s_f \left[ s_f\{f(x)-f(x_f)\} + t_f - L\left\|x-x_f\right\|  \right]_+ \triangleq -s_f \left[v_{n,f}(x)\right]_+,    
\end{equation}
where $v_{n,f}(x) \triangleq s_f\{f(x)-f(x_f)\} + t_f - L\|x-x_f\| $ is a $2L$-Lipschitz function satisfying $v_{n,f} \leq t_f$ and $v_{n,f}(x_f) = t_f$, and $t_f>0$ is the pointwise perturbation magnitude which may vary with $f$ and depend on $\mathfrak{X}_n$. Geometrically, the perturbed function $T(f)=f+\Delta_T(f)$ is obtained by clipping $f$ against an $L$-Lipschitz cone with vertex at $(x_f,f(x_f)-s_ft_f)$. Viewed from another angle, as shown in Section~B.1.2.1 of the Appendix, (\ref{lip:unified_operator}) is an explicit solution to the following minimum-norm optimization problem: 
\begin{equation}\label{lip:unified_operator}
\Delta_T(f)\in\argmin_{\substack{f+\Delta\in\mathcal{F}_{\mathrm{Lip}}(L)\\s_f\Delta(x_f)\leq -t_f}}\|\Delta\|_{n,2}^2. 
\end{equation}
Thus, (\ref{lip:unified_operator}) perturbs each bad function toward $h$ at $x_f$ by at least $t_f$ while keeping its empirical $L_2$ norm as small as possible. This cone perturbation yields the following general upper bounds on the sup-norm convergence rates of the Lipschitz LSEs. 

\begin{theorem}[Misspecified Lipschitz LSEs]\label{theo:Lipschitz}

Suppose that Assumptions~\ref{ass:marginal}--\ref{ass:error} hold, and assume that $f^*$ is uniformly bounded on $\mathcal{X}$. For every $A>0$, there exist constants $C_A,N_A>0$, depending only on $A,d,L,\sigma,\underline{p},\overline{p}$, such that for $n\geq N_A$, with probability at least $1-n^{-A}$, 
\begin{equation}\label{eq:upper_lip}
\big\|\hat{f}_n-f^*\big\|_\infty \leq 2 a_{\infty,L}(f^*) +  C_A \times \begin{cases}
(\log n/n)^{1/3},&d=1,\\[2pt]
n^{-1/4}(\log n)^{3/4},&d=2,\\[2pt]
n^{-1/(2d)}\sqrt{\log n},&d\ge3,
\end{cases}
\end{equation}
simultaneously for every global LSE $\hat{f}_n$ over $\mathcal{F}_{\mathrm{Lip}}(L)$.
  
\end{theorem}

We first explain why the cone perturbation in (\ref{lip:unified_operator}) suffices to establish the key conditions in Theorem~\ref{theo:general_loss}, and hence to establish Theorem~\ref{theo:Lipschitz}. Let $q_n$ denote the second term on the right-hand side of (\ref{eq:upper_lip}). Then, Theorem~\ref{theo:Lipschitz} is proved by setting the target radius $u_n = a_{\infty,L}(f^*) + q_n$, the pointwise perturbation magnitude $t_f \in [q_n/4, q_n/2]$ that may vary with $f$, and $\alpha = \alpha_n = q_n/[8\{a_{\infty,L}(f^*)+q_n/4\}] \in (0, 1/2]$. A key property of the cone perturbation in (\ref{lip:unified_operator_sol}) is its alignment with the pointwise discrepancy between $f$ and $h$. Indeed, by the $L$-Lipschitz property of $h$, for every $x$ satisfying $v_{n,f}(x)>0$, we have $s_f\{f(x)-h(x)\}\geq \|f-h\|_\infty-t_f+v_{n,f}(x)$. Multiplying both sides of this pointwise inequality by $v_{n,f}(x)$ and averaging over the design points yields
\begin{equation}\label{lip:common_DB}
D_T(f,h) \geq \{a_{\infty,L}(f^*)+\frac{q_n}{2}\}P_n [v_{n,f}]_+ +\frac{1}{2}\|[v_{n,f}]_+\|_{n,2}^2, \ B_T(f,h)\leq a_{\infty,L}(f^*)P_n[v_{n,f}]_+. 
\end{equation}
With the choice of $\alpha_n$, we can further show that the minimum detectability is lower bounded by $d_{T,\alpha_n}(u_n,h;L_\infty) \geq (1/4) \inf_{f\in\mathcal{B}(u_n,h;L_\infty)} \| [v_{n,f}]_+ \|_{n, 2}^2$, which is strictly positive with high probability since $[v_{n,f}]_+$ is a nonnegative Lipschitz function with height $t_f \geq q_n/4 $ at some point. The detectability condition in (\ref{eq:separation_condition}) can then be verified by establishing that $z_{T,\alpha_n}(u_n,h;L_\infty)\leq 0$ with high probability, where the offset term $\alpha_n D_T(f,h)$ introduced in (\ref{eq:offset_process}) plays a critical role to achieve this. For $d\geq2$, the design-dependent choice of $t_f$ plays a key role in controlling the detection cost even when the cone perturbation has relatively large support. See Section~B.2 of the Appendix for detailed proof.

Recall that the minimax optimal rate for estimating Lipschitz functions under the sup-norm loss is $(\log n/n)^{\frac{1}{2+d}}$ \citep[see, e.g.,][]{Stone1982Optimal, Tsybakov2009book}. Theorem~\ref{theo:Lipschitz} establishes that, when $f^* \in \mathcal{F}_{\mathrm{Lip}}(L)$, the Lipschitz LSEs are minimax optimal in the univariate case and nearly optimal when $d = 2$ up to a logarithmic term. Note that the optimality in the univariate case in Theorem~\ref{theo:Lipschitz} does not requite $f^* \in \mathcal{F}_{\mathrm{Lip}}(L-\delta)$ for some constant $0<\delta <L$ as required by \cite{Schmidt-Hieber2024local}. The improvement comes from the fact that the magnitude of the cone perturbation is unimodal, which allows us to control the detection cost even when the perturbation has relatively large support. 

However, if $f^*$ can indeed be approximated by a smaller Lipschitz class $\mathcal{F}_{\mathrm{Lip}}(L-\delta)$, then improved upper bounds are available. 

\begin{corollary}[Lipschitz LSEs with a strict margin]\label{coro:Lipschitz_correctly}

Let $0< \delta < L$ be a fixed constant. Under the same assumptions as in Theorem~\ref{theo:Lipschitz}, for every $A>0$, there are $C_{A,\delta},N_{A,\delta}>0$ such that, for $n\ge N_{A,\delta}$, with probability at least $1-n^{-A}$, 
\begin{equation}\label{lip:margin_conclusion}
\big\|\hat{f}_n-f^*\big\|_\infty \leq 2 a_{\infty,L-\delta}(f^*) +  C_{A,\delta} \times \begin{cases}
(\log n/n)^{\frac{1}{2+d}},&d=1,2,\\
n^{-1/(2d)},&d\ge3, 
\end{cases}
\end{equation}
simultaneously for every global LSE $\hat{f}_n$ over $\mathcal{F}_{\mathrm{Lip}}(L)$.

\end{corollary}

Corollary~\ref{coro:Lipschitz_correctly} suggests that if the true regression function $f^*$ is correctly specified in the sense that $f^* \in \mathcal{F}_{\mathrm{Lip}}(L-\delta)$ while the LSE is computed over the larger model class $\mathcal{F}_{\mathrm{Lip}}(L)$, then Lipschitz regression yields a minimax optimal estimator when $d = 1,2$. However, when $d \geq 3$, both Theorem~\ref{theo:Lipschitz} and Corollary~\ref{coro:Lipschitz_correctly} give upper bounds that are slower than the minimax rate by a polynomial factor. The proof of Corollary~\ref{coro:Lipschitz_correctly} follows the same perturbation strategy as that of Theorem~\ref{theo:Lipschitz}. The improvement for $d\geq2$ comes from sharper control of the
detection cost, as the strict Lipschitz margin localizes the cone perturbation. For more details, see Section~B.3 of the Appendix.

In the following, we show that the suboptimality when $d \geq 3$ is not a technical artifact of the our perturbation analysis via (\ref{lip:unified_operator}), but an intrinsic difficulty for LSEs over the Lipschitz class in higher dimensions. Since the following theorem concerns the negative side of LSEs, we assume that the $\xi_i$'s are i.i.d. $N(0, \sigma^2)$. 

\begin{theorem}[Suboptimality in higher dimensions]\label{lb:main}
Suppose that Assumption~\ref{ass:marginal} holds, $\xi_1, \ldots, \xi_n$ are i.i.d. $N(0, \sigma^2)$ and independent of the design points, and $d \geq 3$. For any $\delta \in [0, \delta_0)$ with a constant $\delta_0\in(0,L/2)$, there exists a deterministic true regression function $f^*_{n, \delta} \in \mathcal{F}_{\mathrm{Lip}}(L-\delta) \subseteq \mathcal{F}_{\mathrm{Lip}}(L)$ such that for all $n \geq N_{A}$, with probability at least $1 - n^{-A}$,
\begin{equation}\label{lb:conclusion}
\big\|\hat{f}_n-f^*_{n,\delta}\big\|_\infty\geq c n^{-1/(2d)}
\end{equation}
simultaneously for every global LSE $\hat{f}_n$ over $\mathcal{F}_{\mathrm{Lip}}(L)$. 
\end{theorem}

Combining Theorem~\ref{lb:main} with Corollary~\ref{coro:Lipschitz_correctly}, we reveal a dimension-dependent transition in the minimax optimality of Lipschitz LSEs under the sup-norm loss. Specifically, under a sufficiently small fixed Lipschitz margin, the Lipschitz LSE attains the minimax optimal rate when $d=1,2$, whereas its worst-case convergence rate is $n^{-1/(2d)}$ when $d\geq3$, which is polynomially slower than the minimax rate. 

To implement such a Lipschitz LSE when $f^* \in\mathcal F_{\mathrm{Lip}}(L^*)$ for some known $L^*>0$, we choose a fixed $L>L^*$ and compute the fitted values by solving the quadratic program
\begin{equation}\label{eq:fitted_Lip}
\hat{\mathbf f}_n
=\argmin_{\substack{\mathbf f\in\mathbb R^n\\
|f_i-f_j|\leq L\|X_i-X_j\|,\ \forall i,j}}
\sum_{i=1}^n(Y_i-f_i)^2.
\end{equation}
Any $L$-Lipschitz extension of $\hat{\mathbf f}_n$ is a global LSE satisfying the sup-norm bound in Corollary~\ref{coro:Lipschitz_correctly}. Our analysis in this subsection also reveals certain limitations of Lipschitz LSEs from an optimal sup-norm estimation perspective. Specifically, when $f^* \in \mathcal{F}_{\mathrm{Lip}}(L^*)$ but the Lipschitz constant $L^*$ is unknown, the implementation described in (\ref{eq:fitted_Lip}) may not be adaptive to $L^*$. In addition, when $f^*$ cannot be well approximated by a Lipschitz class, the approximation error $a_{\infty,L}(f^*)$ may dominate the overall rate. Moreover, the lower bound in Theorem~\ref{lb:main} shows that Lipschitz LSEs are indeed suboptimal in higher dimensions. One approach to alleviating these limitations is the \emph{method of sieves} \citep[see, e.g.,][]{Geman1982, Chen2007}. In the next subsection, we investigate the sup-norm convergence of linear sieve LSEs within our local perturbation framework.

\begin{remark}
The suboptimality of the LSE (or maximum likelihood estimator) over large working classes has also been studied in univariate Hölder regression \citep{BirgeMassart1993}, multivairate convex regression \citep{Kur2024}, and Gaussian mean estimation \citep[see, e.g.,][]{BIRGE2006273, Zhang2013, Chatterjee2014, Prasadan2025, aolaritei2025revisiting}. The suboptimality of the LSE caused by heavy-tailed random errors has been examined by \cite{Han2019heavy-tailed}. All these suboptimality results are established for the $L_2$ loss. To the best of our knowledge, the sharp worst-case sup-norm convergence rate $n^{-1/(2d)}$ established by Theorem~\ref{lb:main} and Corollary~\ref{coro:Lipschitz_correctly} when $d\geq3$ was previously unknown. 
\end{remark}

\begin{remark}
Our sup-norm analysis also contributes to resolving the open problem raised in Section~5.6 of \cite{Kur2024} concerning the minimax optimality of Lipschitz LSEs under the squared $L_2$ loss. For $d\geq2$ and sufficiently small fixed $\delta>0$, \cite{Wang2026risk} observes that Corollary~\ref{coro:Lipschitz_correctly} yields sharp upper bounds on the worst-case squared $L_2$ risk over $\mathcal F_{\mathrm{Lip}}(L-\delta)$ and adapts several key arguments in our proof of Theorem~\ref{lb:main} to establish the corresponding lower bounds. Interestingly, these results reveal that, when $d=2$, Lipschitz LSEs are minimax optimal under the sup-norm loss but suboptimal by a factor of order $\sqrt{\log n}$ under the squared $L_2$ loss.
\end{remark}

\subsection{Linear estimators}\label{sec:app_sieve} 

We next study linear estimators under quadratic regularization. Let the working model class $\mathcal{F}_n = \mathbb{H}$ be a linear space of functions on $\mathcal X=[0,1]^d$, and consider the regularized LSE $\hat{f}_{n,\lambda}$ in (\ref{eq:LSE}) with the quadratic regularization functional $J_n(f) \triangleq \mathcal{Q}_n(f,f)$, where $\mathcal{Q}_n$ is a symmetric positive semidefinite bilinear form on $\mathbb{H}$. The linear sieve LSE and the KRR estimator correspond to the following two settings.
\begin{description}
  \item[(i) Linear sieve LSEs.] Let $\Phi_k=(\phi_1,\ldots,\phi_k)^\top$ be a vector of
  bounded measurable basis functions with $k=k_n$. Set
  \begin{equation}\label{eq:finite_space}
    \mathbb{H} = \mathcal{F}_k\triangleq
    \{f_\theta=\Phi_k^\top\theta:\theta\in\mathbb R^k\},
    \quad
    \mathcal Q_n(f_\theta,f_{\theta'})
    =\theta^\top R_k\theta',
  \end{equation}
  where $R_k$ is a symmetric positive semidefinite matrix. In particular, $R_k=I_k$ yields ordinary ridge
  regularization for $\lambda>0$.
      
  \item[(ii) KRR estimators.] For a possibly infinite-dimensional RKHS $\mathbb H$
  with a bounded, continuous, and nonzero reproducing kernel $K$, set $\lambda>0$ and $\mathcal Q_n(f,g)=\langle f,g\rangle_{\mathbb H}$.  
\end{description}

Define the regularized empirical bilinear form and its associated squared seminorm by $\langle g,v\rangle_{n,\lambda} \triangleq \langle g,v\rangle_n+\lambda\mathcal Q_n(g,v)$ and $\|g\|_{n,\lambda}^2 \triangleq \langle g,g\rangle_{n,\lambda}$, respectively. Whenever $\mathbb{H}$ equipped with $\langle \cdot, \cdot \rangle_{n,\lambda}$ is an RKHS, we denote the corresponding reproducing kernel by $K_{n,\lambda}$. By the reproducing property, we have
\begin{equation}\label{eq:linear_reproducing}
g(x)=\langle K_{n,\lambda}(x,\cdot),g\rangle_{n,\lambda},
\quad g\in\mathbb H.
\end{equation}
The RKHS condition holds for linear sieves whenever the regularized empirical Gram matrix is positive definite and for KRR whenever $\lambda>0$. Explicit expressions for $K_{n,\lambda}$ in both settings are provided in Section~C.1.1 of the Appendix.

To apply the local perturbation analysis in Section~\ref{sec:general}, we choose the reference function $h_{n,\lambda}\triangleq \argmin_{g\in\mathbb H} \{\|f^*-g\|_{n,2}^2+\lambda\mathcal Q_n(g,g)\}$ and define the linear functional $\zeta_n(v)\triangleq2\mathcal Q_n(h_{n,\lambda},v)$. Let $u_n$ denote the target radius to be determined. For each bad function $f \in\mathcal{B}(u_n,h_{n,\lambda};L_\infty)$, choose a point $x_f$ satisfying $|f(x_f)-h_{n,\lambda}(x_f)|>u_n$ and define the sign $s_f=\operatorname{sign}\{f(x_f)-h_{n,\lambda}(x_f)\}$. Then, we construct the (regularized) kernel section perturbation 
\begin{equation}\label{eq:kernel_section_sol}
\Delta_T(f)(x) = 
-s_f\frac{t_f}{K_{n,\lambda}(x_f,x_f)}
K_{n,\lambda}(x_f,x), 
\end{equation}
where $t_f>0$ is the pointwise perturbation magnitude. As shown in Section~C.1.2 of the Appendix, (\ref{eq:kernel_section_sol}) is the unique solution to the following minimum-norm optimization problem:  
\begin{equation}\label{eq:minimum_norm_program}
\Delta_T(f) \in \argmin_{\substack{
\Delta:\ f+\Delta\in\mathbb H\\
s_f\Delta(x_f)\leq-t_f
}}
\|\Delta\|_{n,\lambda}^2. 
\end{equation}
Thus, the kernel section perturbation and the cone perturbation in Section~\ref{sec:app_lipschitz} share the same construction principle of minimizing the (regularized) empirical norm of a feasible perturbation subject to a prescribed pointwise correction.

Define the maximal empirical kernel norm 
\begin{equation*}
  \ell_{n,\lambda}\triangleq \sup_{x\in\mathcal X}\{K_{n,\lambda}(x,x)\}^{1/2}=\sup_{g\in\mathbb H\setminus\{0\}}
\frac{\|g\|_\infty}{\|g\|_{n,\lambda}}, 
\end{equation*}
the normalized kernel section class $\mathcal{V}_{n,\lambda} \triangleq \{ a K_{n,\lambda}(x,\cdot)/\ell_{n,\lambda} : x\in\mathcal X, |a|\leq1 \}$, and the corresponding multiplier supremum $M_{n,\lambda}(r;\mathcal{V}_{n,\lambda}) \triangleq \sup_{v\in r\mathcal V_{n,\lambda}} |\langle\xi,v\rangle_n|$. Based on the kernel section perturbation (\ref{eq:kernel_section_sol}), we then obtain the following unified upper bound on $\hat f_{n,\lambda}$. 

\begin{proposition}[Linear LSE]\label{theo:linear}

Let $r_n>0$ be $\mathfrak{X}_n$-measurable. Suppose that there exists a design event $\mathcal{E}_{n,\lambda}\in\mathfrak{X}_n$ on which $\mathbb H$ equipped with $\langle\cdot,\cdot\rangle_{n,\lambda}$ is an RKHS and  
\begin{equation}\label{eq:assumed_envelope}
\mathbb P_{\otimes^n}
\left\{
M_{n,\lambda}(r_n;\mathcal V_{n,\lambda})\le2r_n^2
\middle|
\mathfrak X_n
\right\}
\ge1-\eta_n.
\end{equation}
If $\mathbb{P}_{\otimes^n}(\mathcal{E}_{n,\lambda})\geq 1- \gamma_n$, where $0\leq\eta_n,\gamma_n<1/2$, then with probability at least $1-\eta_n-\gamma_n$, 
\begin{equation}\label{eq:K.8}
\|\hat f_{n,\lambda}-f^*\|_\infty \leq \|h_{n,\lambda}-f^*\|_\infty + 4\ell_{n,\lambda}r_n.
\end{equation}

\end{proposition}

To verify the conditions in Theorem~\ref{theo:general_loss}, we set $u_n = 4\ell_{n,\lambda}r_n$, $\alpha=0$, and $t_f=r_n\frac{K_{n,\lambda}(x_f,x_f)}{\ell_{n,\lambda}}$. By the reproducing property (\ref{eq:linear_reproducing}) and the optimality of $h_{n,\lambda}$, respectively, we have
\begin{equation}\label{eq:value_sup_norm}
\begin{aligned}
D_{T,\lambda}(f,h_{n,\lambda})
= \frac{r_n}{\ell_{n,\lambda}}
|f(x_f)-h_{n,\lambda}(x_f)|
-\frac{1}{2}\|\Delta_T(f)\|_{n,\lambda}^2
> \frac{7}{2}r_n^2,\quad
B_{T,\lambda}(f,h_{n,\lambda})
=0.
\end{aligned}
\end{equation}
Moreover, since $\Delta_T(f)\in r_n\mathcal V_{n,\lambda}$,
(\ref{eq:assumed_envelope}) ensures that the detection cost
is at most $2r_n^2$ with the required conditional probability,
thereby verifying the detectability condition.

\begin{remark}
  The upper bound in (\ref{eq:K.8}) can also be derived by exploiting the explicit linear representation of $\hat f_{n,\lambda}$. The importance of Proposition~\ref{theo:linear} lies in revealing that the sup-norm convergence of linear sieve LSEs, KRR estimators, and Lipschitz LSEs can be understood through a common local perturbation mechanism. Moreover, the choice of regularization affects both the reference bias and the kernel section perturbations, which can lead to substantially different sup-norm convergence rates even over the same family of linear sieve spaces, as demonstrated below.
\end{remark}

\subsubsection{Regularized linear sieve LSE}

When the working space in (\ref{eq:finite_space}) is spanned by  $k=k_n$ locally supported basis functions (e.g., piecewise  polynomials, B-splines, and wavelets), it is  well established that the unregularized LSE $\hat{f}_{n,0}$ can  attain the minimax optimal sup-norm convergence rate  $(n/\log n)^{-\beta/(2\beta+d)}$ with a suitable choice of $k$  \citep[see, e.g.,][]{Saumard2010convergence, CATTANEO2013127,  belloni2015some, Chen2015optimal}. In this subsection, we  investigate whether minimax optimality can also be achieved  with globally supported basis functions and how it depends on the choice of regularization functional.

Let $\mathcal P_m$ denote the tensor-product Legendre polynomial sieve of degree at most $m-1$ in each coordinate, which corresponds to the working space in (\ref{eq:finite_space}) with $k=m^d$; See Section~C.3.1 of the Appendix for detailed definitions. Let $\hat f_{n,\lambda}^{\mathrm{r}}$ denote the regularized LSE in (\ref{eq:LSE}) over $\mathcal{P}_m$ with ordinary ridge regularization $\lambda\|\theta\|_2^2=\lambda\|f_\theta\|_2^2$. We first show that, regardless of the choices of the sieve dimension $k=m^d$ and the regularization parameter $\lambda \geq 0$, $\hat f_{n,\lambda}^{\mathrm{r}}$ is minimax suboptimal under the sup-norm loss. 

\begin{theorem}[Suboptimality of ridge polynomial sieve LSEs] \label{prop:Legendre_lower}

Suppose that Assumption~\ref{ass:marginal} holds and that $\xi_1,\ldots,\xi_n$ are i.i.d.\ $N(0,\sigma^2)$ and independent of the design points. For any $\beta,L>0$, there exist positive constant $c$ such that
\begin{equation}\label{eq:Legendre_suboptimal}
\inf_{m\in\mathbb N,\,\lambda\geq0}
\sup_{f^*\in\mathcal H(\beta,L)}
\mathbb E_{\otimes^n}
\|\hat f_{n,\lambda}^{\mathrm{r}}-f^*\|_\infty
\geq c n^{-\frac{\beta}{2\beta+2d}}.
\end{equation}
\end{theorem}

The suboptimality of ridge sieve LSEs is mainly due to the large stochastic fluctuations near the boundary of $\mathcal{X}$. Indeed, increasing $\lambda$ can alleviate such fluctuations but at the expense of introducing a nonnegligible regularization bias. See \cite{Maran2025} for a related phenomenon at the population level. A natural question is whether minimax optimality can be restored by imposing a regularization functional that penalizes such localized fluctuations more heavily than ridge penalty. To this end, for a positive integer $s>d/2$, we introduce the Sobolev regularization functional $J_s(f)\triangleq \|f\|_2^2+\sum_{j=1}^d\|\partial_j^s f\|_2^2$, where $\partial_j^s f$ denotes the $s$th-order partial derivative of $f$ with respect to its $j$th coordinate. Let $\hat f_{n,\lambda}^{\mathrm{s}}$ denote the LSE in (\ref{eq:LSE}) over the same polynomial sieve $\mathcal P_m$ with the penalty $\lambda J_s$.

\begin{theorem}[Sobolev-regularized polynomial sieve LSEs]\label{coro:Legendre_Sobolev}

Suppose that Assumptions~\ref{ass:marginal}--\ref{ass:error} hold and that $f^*\in\mathcal H(\beta,L)$ for some $\beta,L>0$. Let $s>d/2$ be a positive integer satisfying $s\geq\beta$. Set $\lambda\asymp
(\log n/n)^{\frac{2s}{2\beta+d}}$ and $k\asymp (n/\log n)^{\frac{d}{2\beta+d}(1+\frac{d}{2s})}$. Then, for every $A>0$, there exist positive constants $C_A$ and $N_A$ such that, for $n\geq N_A$, with probability at least $1-n^{-A}$,
\begin{equation*}
\|\hat f_{n,\lambda}^{\mathrm{s}}-f^*\|_\infty
\leq C_A
\left(n/\log n\right)^{-\frac{\beta}{2\beta+d}}.
\end{equation*}
\end{theorem}

Theorem~\ref{coro:Legendre_Sobolev} shows that Sobolev regularization can restore the minimax optimal sup-norm
convergence rate for linear sieve LSEs with globally supported Legendre basis functions. The proof builds upon the kernel section perturbation in (\ref{eq:kernel_section_sol}) and applies Proposition~\ref{theo:linear}. Specifically, by penalizing higher-order derivatives, Sobolev regularization effectively controls the maximal empirical kernel norm $\ell_{n,\lambda}$ while keeping the reference bias $\|h_{n,\lambda}-f^*\|_\infty$ sufficiently small. The results in this subsection demonstrate even over the same family of polynomial sieves, the choice of regularization functional can determine whether minimax optimality is attainable under the sup-norm loss.

\begin{remark}
The upper bound in Theorem~\ref{coro:Legendre_Sobolev} is closely related to the sup-norm convergence theory of smoothing splines and penalized splines \citep[see, e.g.,][]{Eggermont2006uniform, Xiao2020uniform}. While these studies consider univariate regression with spline estimators, Theorem~\ref{coro:Legendre_Sobolev} establishes the minimax optimal sup-norm convergence rate for Sobolev-regularized LSEs over global polynomial sieves for any fixed dimension $d\geq1$ and H\"older smoothness $\beta>0$, provided that the order of the Sobolev penalty is suitably chosen.
\end{remark}

\subsubsection{KRR estimator}\label{sec:regularized}

Building upon Proposition~\ref{theo:linear}, we derive in Section~C.5 of the Appendix a unified sup-norm upper bound for KRR estimators that recovers the convergence rates established by \cite{yang2017frequentist, fischer2020sobolev} under their respective settings.

\section{ReLU neural network LSEs}\label{sec:nn}

In this section, we address Q4 by examining how network architecture, overparameterization, and regularization jointly influence the sup-norm convergence of ReLU network LSEs. Let $\sigma(t) \triangleq t_+$ denote the ReLU activation function, which is applied coordinatewise when $t$ is a vector. A scalar-valued ReLU network $g_{\theta}$ with $\ell$ hidden layers has the form
\begin{equation}\label{eq:regular_relu}
g_\theta(x)=a^\top z_\ell(x)+b, \quad z_j(x)=\sigma(A_jz_{j-1}(x)+b_j),\; j=1,\ldots,\ell, \quad z_0(x)=x.
\end{equation}
The width of the network is the maximum number of neurons in any hidden layer, and its sparsity is the total number of nonzero entries in the weight matrices and bias vectors. Let $\mathcal{G}_n^{\mathrm{ReLU}}$ denote the class of all functions admitting a representation of the form (\ref{eq:regular_relu}) with at most $\ell_n$ hidden layers, width at most $w_n$, and sparsity at most $s_n$. 

\subsection{Inconsistency}\label{sec:nn:subsec:inconsistency}

Sup-norm consistency can be precluded by jump discontinuities of $f^*$ at unknown locations (see Section~D.1.1 of the Appendix) or by interpolating noisy responses \citep[see, e.g.,][]{Belkin2018Overfitting, Peng2026damage}. The following example shows that even when $f^*$ is a constant function and there is no label noise, a global LSE over a fixed-size ReLU network class can still be inconsistent under the sup-norm loss. 

\begin{example}\label{ex:nn_inconsistency}
Suppose that Assumption~\ref{ass:marginal} holds, $f^*=0$, and $\xi_i=0, i = 1, \ldots, n$. Consider the ReLU class $\mathcal G_n^{\mathrm{ReLU}}$ with $\ell_n\geq2$, $w_n\geq2d$, and $s_n\geq6d+2$. Then, there exists an (unregularized) LSE $\hat{f}_n$ over $\mathcal G_n^{\mathrm{ReLU}}$ such that for every $n\geq1$, 
\begin{equation}\label{eq:nn_inconsistent_losses}
\|\hat f_n-f^*\|_{\mathbb P_X,2}^2 \leq \overline p/(n+1),
\qquad
\|\hat f_n-f^*\|_\infty=1, 
\end{equation}
where $\overline{p}$ is the constant in Assumption~\ref{ass:marginal}. 
\end{example} 

Example~\ref{ex:nn_inconsistency} shows that even with a fixed network size, an unregularized ReLU network LSE can be consistent under the $L_2$ loss but inconsistent under the sup-norm loss. From the local perturbation perspective, this inconsistency is due to insufficient detection strength. Indeed, we construct a global minimizer $\hat{f}_n$ by placing a spike of unit height in a region containing no design points. Setting $h_n=f^*\equiv0$, we have $D_T(\hat f_n,0)=-\|T(\hat f_n)\|_{n,2}^2/2\leq0$ and $B_T(\hat f_n,0)=0$ for every feasible perturbation operator. Thus, no feasible perturbation can detect this bad minimizer. See Section~D.1.2 of the Appendix for details. 

Therefore, to control the sup-norm error of every global neural LSE, we seek feasible local perturbations that can effectively detect large pointwise discrepancies under proper regularization scheme while keeping the detection cost low. Inspired by the kernel section and cone perturbations developed in Section~\ref{sec:classical}, we investigate whether such effective perturbations can be explicitly constructed through architectural design or can emerge in standard ReLU networks. 

\subsection{ReLU networks with a local residual branch}\label{sec:nn:subsec:sieve}

Motivated by the kernel section perturbation developed in Section~\ref{sec:app_sieve}, we first introduce a local residual branch into the ReLU network in (\ref{eq:regular_relu}). Specifically, consider the ReLU network
\begin{equation}\label{eq:nn_residual_network}
f_{\theta,\gamma}(x)=g_\theta(x)+\gamma^\top R_m(x),
\end{equation}
where $g_\theta\in\mathcal G_n^{\mathrm{ReLU}}$ is referred to as the trunk and $\gamma^\top R_m(x)$ is the local residual branch with fixed features $R_m(x)$. The linearity of the local branch in $\gamma$ allows us to construct a kernel section perturbation as in (\ref{eq:kernel_section_sol}).

For an integer $m\geq1$, let $\mathcal J_m=\{0,\ldots,m\}^d$ and $k_m=(m+1)^d$. Define $R_m(x)\triangleq(R_{m,\nu}(x))_{\nu\in\mathcal J_m}$ with
\begin{equation}\label{eq:nn_residual_features}
R_{m,\nu}(x)\triangleq
\sigma\left\{1-\max_{1\leq j\leq d}\sigma(mx_j-\nu_j)
-\max_{1\leq j\leq d}\sigma(\nu_j-mx_j)\right\}.
\end{equation}
Each $R_{m,\nu}$ is locally supported in a cube of side length $2/m$ centered at $\nu/m$. We verify in Section~D.2 of the Appendix that $R_m$ can be represented exactly by a sparsely connected ReLU network with fixed weights and biases. For a fixed $L_g>0$, define the working model class and its LSE by
\begin{equation}\label{eq:nn_residual_class_lse}
\mathcal F_{n,m}^{\mathrm{res}}(L_g)\triangleq
\left\{
f_{\theta,\gamma}:
g_\theta\in\mathcal G_n^{\mathrm{ReLU}},
\operatorname{Lip}(g_\theta)\leq L_g,
\gamma\in\mathbb R^{k_m}
\right\}
\end{equation}
and
\begin{equation}\label{eq:nn_residual_lse}
\hat f_{n,m}^{\mathrm{res}}\in
\argmin_{f\in\mathcal F_{n,m}^{\mathrm{res}}(L_g)}
P_n[Y-f(X)]^2,
\end{equation}
respectively. Then, we have the following upper bound on the sup-norm loss of any $\hat f_{n,m}^{\mathrm{res}}$. 

\begin{proposition}[ReLU network LSE with a local branch]\label{prop:nn_residual}

Suppose that Assumptions~\ref{ass:marginal}--\ref{ass:error} hold and that $f^* \in \mathcal{H}(\beta,L)$ with $0<\beta\leq1$. Choosing $ m \asymp (n/\log n)^{1/(2\beta+d)}$, we have for every fixed $A>0$ and all sufficiently large $n$, with probability at least $1-n^{-A}$,
\begin{equation}\label{eq:nn_residual_bound}
\|\hat{f}_{n,m}^{\mathrm{res}}-f^*\|_\infty
\leq C_A\left(\log n/ n\right)^{\beta/(2\beta+d)}
\end{equation}
simultaneously for every global LSE. 

\end{proposition}

Proposition~\ref{prop:nn_residual} shows that jointly fitting the Lipschitz-constrained trunk (without controlling the parameter count) and the local residual branch preserves the desirable sup-norm rate attainable by the local branch alone. Indeed, the local branch enables us to construct low-cost kernel section perturbations by only varying $\gamma$, while the Lipschitz constraint on the trunk ensures that large pointwise discrepancies of the full network remain detectable through these perturbations. See Section~D.2 of the Appendix for the proof. 

This raises the natural question of whether similarly effective local perturbations can emerge in standard ReLU networks without deliberately modifying their architecture. The following two subsections show that overparameterization, together with appropriate regularization, can make such perturbations feasible.

\subsection{Overparameterized ReLU networks with Lipschitz constraint}\label{sec:nn:subsec:lipschitz}

Consider the Lipschitz-constrained ReLU network class and its LSE,
\begin{equation}\label{eq:Lip_nn_lse}
\mathcal{F}_n^{\mathrm{NN}}(L) \triangleq \mathcal G_n^{\mathrm{ReLU}} \cap\mathcal F_{\mathrm{Lip}}(L),
\quad
\hat f_n^{\mathrm{NN}} \in \argmin_{f\in\mathcal F_n^{\mathrm{NN}}(L)} P_n[Y-f(X)]^2.
\end{equation}
Lipschitz constraints can be enforced through suitable norm constraints on the network weights \citep[see, e.g.,][]{Jiao2023approximation}.

We first consider the univariate case $d=1$ with shallow ReLU networks ($\ell_n=1$). This setting has been examined in Lemma~19 of \cite{Schmidt-Hieber2024local} with the width $w_n$ at least $n-1$. In the following, we establish a sup-norm upper bound for arbitrary network widths and sparsity levels, allowing for model misspecification.  

\begin{theorem}[Shallow ReLU network LSEs with Lipschitz constraint]\label{theo:shallow_Lip_NN_lse}
Suppose that $d=1$, $\ell_n=1$, and $w_n,s_n\geq1$. Assume that Assumptions~\ref{ass:marginal}--\ref{ass:error} hold and that $f^*$ is uniformly bounded. Then, for every $A>0$, there exist constants $C_A,N_A>0$ such that, for $n\geq N_A$, with probability at least $1-n^{-A}$, 
\begin{equation}\label{eq:nn_shallow_bound}
\|\hat f_n^{\mathrm{NN}}-f^*\|_\infty \leq C_A\left\{ a_{\infty,L}(f^*) +  \left(\log n/n\right)^{1/3} +b_n \right\}
\end{equation}
simultaneously for every global LSE in \eqref{eq:Lip_nn_lse}, where $a_{\infty,L}(f^*)$ is defined in (\ref{eq:Lip_app_error}), $b_n\triangleq(m_n+1)^{-1}$, and $m_n\triangleq\min\{w_n,\lfloor s_n/3\rfloor\}$. 
\end{theorem}

To prove Theorem~\ref{theo:shallow_Lip_NN_lse}, we adapt the cone perturbation in (\ref{lip:unified_operator_sol}) to ensure feasibility in $\mathcal F_n^{\mathrm{NN}}(L)$. For any bad function $f$, the perturbed function $T_{\mathrm{cone}}(f)$ remains $L$-Lipschitz but may have too many breakpoints to be represented by a network of the prescribed size. To restore feasibility, we remove excess breakpoints by linear interpolation over a suitably chosen short interval while preserving the pointwise correction at $x_f$. This modification accounts for the additional term $b_n$ in (\ref{eq:nn_shallow_bound}). When $f^*\in\mathcal F_{\mathrm{Lip}}(L)$, $\hat f_n^{\mathrm{NN}}$ attains the minimax optimal sup-norm rate $(n/\log n)^{-1/3}$ provided $m_n\gtrsim(n/\log n)^{1/3}$. Thus, the optimal rate can be achieved with substantially smaller networks than those considered in Lemma~19 of \cite{Schmidt-Hieber2024local}. The lower bound in Theorem~D.1 of the Appendix shows that (\ref{eq:nn_shallow_bound}) is sharp in the worst case. 

An interesting observation is that the upper bound in (\ref{eq:nn_shallow_bound}) decreases as the network size $m_n$ increases. As discussed above, this improvement stems from the enhanced ability of larger networks to approximate the cone perturbation. An important question is whether this ability is fundamentally different from that of approximating the true regression function $f^*$. The following example clarifies this distinction. 

\begin{example}\label{ex:nn_overparameterization}

Suppose that $X \sim \mathrm{Unif}[0,1]$ and $\varepsilon \sim N(0,1)$ are independent. Let $b(x) = x - 2(x-s)_+ + 2(x-c)_+$ and $d_h(x) = 2(h-|x-c|)_+$, where $s = 1/5$ and $c = 4/5$. Consider the true regression model $f_h^* = b + d_h$, where $0 < h \leq 1/40$. Let $\hat f_{n,(m)}^{\mathrm{NN}}$ be any measurable global LSE in (\ref{eq:Lip_nn_lse}) with $L=1$, one hidden layer, at most $m$ hidden neurons, and no additional sparsity constraint. Note that every $f_h^*$ can be represented exactly by five hidden neurons. Define the worst-case sup-norm risk 
$
R_{n,m} \triangleq \sup_{0<h\leq 1/40}\mathbb E
\|\hat f_{n,(m)}^{\mathrm{NN}}-f_h^*\|_\infty. 
$
\begin{description}
\item[(i)] \emph{Homoscedastic errors.} If $\xi=\varepsilon$, then $R_{n,5}\asymp (n/\log\log n )^{-1/3}$ and $R_{n,n}\asymp n^{-1/3}$. 

\item[(ii)] \emph{Heteroscedastic errors.} If $\xi=\varepsilon\mathbf 1_{\{1/4\leq X\leq3/4\}}$, then $R_{n,5}\asymp n^{-1/3}$ and $R_{n,n}\asymp n^{-1/2}$. 
\end{description}

\end{example}

In both cases in Example~\ref{ex:nn_overparameterization}, five hidden neurons suffice to represent every $f_h^*$ exactly. Nevertheless, increasing the width from $5$ to $n$ improves the worst-case sup-norm risk by factors of order $(\log\log n)^{1/3}$ in (i) and $n^{1/6}$ in (ii), respectively. We call this phenomenon the \emph{blessing of overparameterization}. Indeed, the advantage of the larger network in this example lies in its greater ability to approximate effective local perturbations for detecting bad functions. 

\begin{figure}[!t]
  \centering
  \includegraphics[width=1\linewidth]{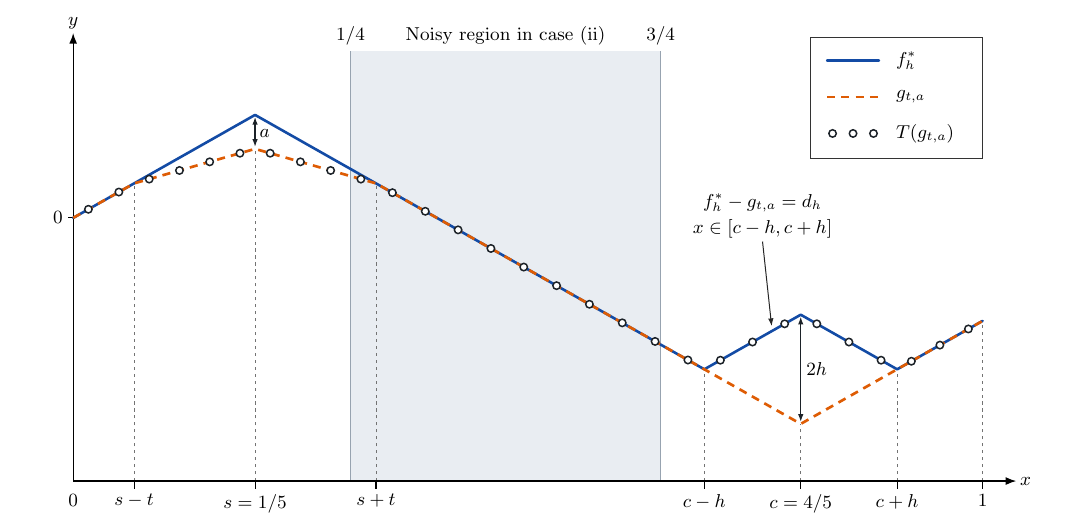}
  \caption{Illustration of Example~\ref{ex:nn_overparameterization}. The perturbed function $T(g_{t,a})$ coincides with the bad candidate $g_{t,a}$ outside $[c-h,c+h]$ and with the true regression function $f_h^*$ on $[c-h,c+h]$. The shaded region indicates the interval where the conditional noise variance is positive in case~(ii).}
  \label{fig:nn_perturbations}
\end{figure}

Specifically, consider the bad function $g_{t,a}(x)=b(x)-a(1-|x-s|/t)_+$ used in the lower-bound proofs, where $0 < t \leq 1/16$ and $0<a<\min\{h,t/2\}$ may depend on $n$. As illustrated in Figure~\ref{fig:nn_perturbations}, both $f_h^*$ and $g_{t,a}$ can be represented exactly by five hidden neurons, and $g_{t,a}$ attains its maximum pointwise error of $2h$ at $c$. To detect this pointwise discrepancy, the larger network admits a cone perturbed function at $c$ of the form
\begin{equation}\label{eq:nn_shared_correction}
 T(g_{t,a})(x)=g_{t,a}(x)+d_h(x)
 =\begin{cases}
   f_h^*(x), & |x-c|\leq h,\\
   g_{t,a}(x), & |x-c|>h.
  \end{cases}
\end{equation}
Since $T(g_{t,a})$ has six interior breakpoints $s-t,s,s+t,c-h,c,c+h$, this cone perturbation is feasible in the larger network but infeasible in the smaller network with five hidden neurons. The smaller network can correct the pointwise discrepancy at $c$ by perturbing $g_{t,a}$ directly to $f_h^*$. Although this choice is feasible and maximizes the detection strength, it also modifies $g_{t,a}$ near $s$, thereby introducing additional detection cost. On the events used in the lower-bound proofs, this additional cost more than offsets the additional detection strength. In particular, in the heteroscedastic case, the cone perturbation is supported entirely within a noise-free region and hence incurs zero detection cost.

For the multivariate case $d \geq 2$ with multi-layer ReLU networks under the Lipschitz constraint, adapting the cone perturbation in (\ref{lip:unified_operator_sol}) to achieve network feasibility also yields the similar upper bounds. 

\begin{corollary}[Multi-layer ReLU network LSEs with Lipschitz constraint]\label{prop:Lip_NN_lse}

Suppose that $d \geq 2$ and $\ell_n, w_n, s_n \geq 1$. Suppose that Assumptions~\ref{ass:marginal}–\ref{ass:error} hold and $f^*$ is uniformly bounded. Define
\begin{equation}\label{eq:cost_replace}
\varepsilon_n^{\mathrm{NN}}(L) \triangleq \sup_{u\in\mathcal F_{\mathrm{Lip}}(L)} \inf_{g\in\mathcal F_n^{\mathrm{NN}}(L)} \|g-u\|_{n,2}.
\end{equation}
For every $A>0$ and fixed $0<\delta<L$, there exist positive constants $C_{A,\delta}$ and $N_{A,\delta}$ such that, for $n \geq N_{A,\delta}$, with probability at least $1-n^{-A}$,
\begin{equation}\label{eq:NN.5}
\|\hat f_n^{\mathrm{NN}}-f^*\|_\infty
\le
2a_{\infty,L-\delta}(f^*)
+
C_{A,\delta}[\varepsilon_n^{\mathrm{NN}}(L)]^{1/(d+2)}
+
C_{A,\delta}
\begin{cases}
(\log n/n)^{1/4},&d=2,\\
n^{-1/(2d)},&d\ge3,
\end{cases}
\end{equation}
simultaneously for every global Lipschitz-constrained neural network LSE $\hat f_n^{\mathrm{NN}}$ in (\ref{eq:Lip_nn_lse}), where $a_{\infty,L-\delta}(f^*) = \inf_{g\in\mathcal{F}_{\mathrm{Lip}}(L-\delta)} \left\|g-f^*\right\|_\infty$. 

\end{corollary}

The quantity $\varepsilon_n^{\mathrm{NN}}(L)$ in (\ref{eq:cost_replace}) measures the worst-case empirical $L_2$ error in approximating an $L$-Lipschitz function $u$ by a Lipschitz-constrained network
$g\in\mathcal F_n^{\mathrm{NN}}(L)$. It controls the additional cost of adapting the cone perturbation to a feasible neural network perturbation. As shown in Section~D.5.3 of the Appendix, when the network is sufficiently overparameterized in the sense that 
\begin{equation}\label{eq:NN.1}
\ell_n\geq4\lceil\log_2(n+1)\rceil+2,\quad
w_n\geq(n+1)^2,\quad s_n\geq C_0d(n+1)^2, 
\end{equation}
we have $\varepsilon_n^{\mathrm{NN}}(L)=0$. Thus, (\ref{eq:NN.5}) recovers the sup-norm convergence rates established for Lipschitz LSEs in Corollary~\ref{coro:Lipschitz_correctly}. Moreover, under (\ref{eq:NN.1}), sufficiently overparameterized ReLU network LSEs also inherit the lower bound in Theorem~\ref{lb:main} and hence are suboptimal in the minimax sense.

\subsection{ReLU networks with local oscillation regularization}\label{sec:nn:subsec:trades}

In this subsection, we study whether an explicit regularization penalty can provide sufficient detection strength for large sup-norm discrepancies without imposing a global Lipschitz constraint on the network class. 

Consider the ReLU networks in (\ref{eq:regular_relu}) and define the working model class $\mathcal{F}_n=\mathcal{G}_n^{\mathrm{ReLU}} \cap \mathcal C_B$, where $\mathcal C_B\triangleq\{g\in C([0,1]^d):\|g\|_\infty\le B\}$. Thus, only continuity and boundedness are imposed on the ReLU class. Define the regularized ReLU network LSE 
\begin{equation}\label{eq:regu_relu_lse}
  \hat{f}_{n,\lambda,r} \in \argmin_{f \in \mathcal{F}_n} \left\{ P_n[Y-f(X)]^2 + \lambda J_{n,r}(f) \right\}, 
\end{equation}
where the penalty $J_{n,r}(f) \triangleq n^{-1}\sum_{i=1}^n \sup_{x\in \mathcal{X}:\|x-X_i\|_\infty \le r}|f(x)-f(X_i)|^2$ measures the average squared local oscillation of $f$ around the design points. The resulting estimator (\ref{eq:regu_relu_lse}) can be regarded as a regression analogue of the TRADES adversarial training method \citep{Zhang2019TRADES}. 

\begin{theorem}[ReLU network LSEs with TRADES penalty]\label{thm:tr:main}

Suppose that Assumptions~\ref{ass:marginal}--\ref{ass:error} hold and $f^* \in \mathcal{H}(\beta, L) \cap \mathcal{C}_B$ with $0 < \beta \leq 1$. Suppose further that for some integer $1 \leq p \leq n$,
\begin{equation}\label{eq:tr:size}
\ell_n\geq C_d\{\lceil n/p\rceil+\log(ep)\},\quad w_n\geq C_dp,\quad s_n\geq C_dn,
\end{equation}
where $C_d$ is a sufficiently large constant depending only on $d$. Fix $A>0$ and define $H_n\triangleq (n/\log n)^{-1/(2\beta+d)}\vee (n/\log n)^{-1/\{d(1+\beta)\}}$. Choose $r$ and $\lambda$ satisfying
\begin{equation}\label{eq:tr:tuning}
 c_A(n/\log n)^{-1/d} \leq r\lesssim H_n^{1+\beta},
 \qquad \lambda\asymp (H_n/r)^2,
\end{equation}
where \(c_A>0\) is sufficiently large. Then, for all sufficiently large $n$, with probability at least $1-n^{-A}$,
\begin{equation}\label{eq:tr:optimized}
 \|\hat f_{n,\lambda,r}-f^*\|_\infty
 \leq C_A \times
 \begin{cases}
  (n/\log n)^{-\beta/(2\beta+d)},&d=1,2,\\
  (n/\log n)^{-\beta/\{d(1+\beta)\}},&d\geq3,
 \end{cases}
\end{equation}
simultaneously for every global minimizer.

\end{theorem}

Theorem~\ref{thm:tr:main} reveals an important role of local oscillation regularization in providing additional detection strength. As illustrated by Example~\ref{ex:nn_inconsistency}, without regularization, a large pointwise discrepancy at some $x\in\mathcal X\setminus\{X_1,\ldots,X_n\}$ can remain entirely undetectable by the empirical squared loss. To see how local oscillation regularization addresses this issue, let
$B_i(r)\triangleq\{x\in\mathcal X:\|x-X_i\|_\infty\leq r\}$. Under (\ref{eq:tr:size}), for any candidate $f\in\mathcal F_n$ exhibiting excessive local oscillation in the sense that
\begin{equation}\label{eq:tr:excess}
 \sup_{x\in B_i(r)}|f(x)-f(X_i)|
 >
 \max_{j:X_j\in B_i(2r)}|f(X_j)-f(X_i)|
\end{equation}
for some $i$, we can construct a feasible perturbation such that $T(f)(X_j)=f(X_j)$ for all $j=1,\ldots,n$ and $J_{n,r}(T(f))<J_{n,r}(f)$. Consequently, taking $h_n=f^*$ and $\zeta_n=0$, we have for any $\lambda>0$,
\begin{equation*}
\begin{aligned}
 D_{T,\lambda}(f,f^*)
 &=\frac{\lambda}{2}
 \{J_{n,r}(f)-J_{n,r}(T(f))\}>0,\;
 B_{T,\lambda}(f,f^*)&=0,\;
 \langle\xi,\Delta_T(f)\rangle_n=0.
\end{aligned}
\end{equation*}
Thus, overparameterization makes such perturbations feasible, while the regularization penalty provides positive detection strength without incurring any detection bias or stochastic cost.

An immediate consequence is that no global minimizer can satisfy (\ref{eq:tr:excess}). Therefore, whenever $\cup_{i=1}^n B_i(r)=\mathcal X$, every global minimizer of (\ref{eq:regu_relu_lse}) satisfies
\begin{equation}\label{eq:tr:transfer}
 \|\hat f_{n,\lambda,r}-f^*\|_\infty
 \leq 3\max_{1\leq i\leq n}
 |\hat f_{n,\lambda,r}(X_i)-f^*(X_i)|+C_dLr^\beta.
\end{equation}
Hence, local oscillation regularization allows us to extend estimation error control at the design points to the entire input domain. An important implication of Theorem~\ref{thm:tr:main} is that the minimax optimal sup-norm convergence rate can be attained by regularized ReLU network LSEs when $d=1,2$, without imposing a global Lipschitz constraint on the network class or requiring a sup-norm consistent pilot estimator \citep{Imaizumi2023supnorm}. Whether the upper bound in (\ref{eq:tr:optimized}) is sharp when $d\geq3$ remains open.

\section{Conclusion and discussion}\label{sec:discussion}

In this paper, we develop a local perturbation perspective on the convergence of nonparametric LSEs, with focus on the sup-norm loss. A central insight of our analysis is that the convergence of LSEs can be understood through the existence of feasible local perturbations with sufficient detection strength, small detection bias, and low detection cost. We summarize our answers to the four questions raised in Section~\ref{sec:setup:loss} as follows.

For Q1, we substantially generalize the local perturbation analysis of \cite{Schmidt-Hieber2024local} to regularized and potentially misspecified nonparametric settings and establish a basic inequality for LSEs under a general loss. An important observation is that controlling the detection cost involves the complexity of the selected perturbations, which can be substantially smaller than that of the original working model class and lead to the so-called blessing of overparameterization. 

For Q2, by constructing a pointwise cone perturbation, we establish the sup-norm convergence of Lipschitz LSEs in all dimensions under potential model misspecification. In particular, we resolve the open problem raised by \cite{Schmidt-Hieber2024local} regarding the optimality of multivariate Lipschitz LSEs and reveal a dimension-dependent optimality transition. For Q3, we show that the linear estimators with quadratic penalty can be understood through a common kernel section perturbation. Our results for polynomial sieve LSEs further demonstrate the importance of choosing regularization functional, as ordinary ridge regularization fails to achieve minimax optimality while Sobolev regularization restores it.

Our answer to Q4 reveals an interesting interplay between overparameterization and regularization in the sup-norm convergence of ReLU network LSEs. In particular, the blessing of overparameterization observed in Section~\ref{sec:nn:subsec:lipschitz} highlights the distinction between the ability to approximate the true regression function and the ability to approximate effective local perturbations. Increasing the network size can improve the latter even when the true regression function can already be represented exactly. Meanwhile, regularization plays different roles in facilitating the detection of pointwise discrepancies. A global Lipschitz constraint prevents large pointwise discrepancies from being confined to arbitrarily small neighborhoods, while an explicit local oscillation penalty can provide additional detection strength for discrepancies that would otherwise remain undetectable by the empirical squared loss. 

Several interesting questions remain open. As shown in (\ref{lip:unified_operator}) and (\ref{eq:minimum_norm_program}), both the cone perturbation and the kernel section perturbation admit a minimum-norm characterization subject to a prescribed pointwise correction. Whether such a minimum-norm construction can yield sharp convergence bounds for more general working model classes and what geometric properties of these classes ensure its effectiveness deserve further investigation. Another interesting direction is to develop a more general statistical understanding of the blessing of overparameterization. In particular, it would be worthwhile to investigate how the ability to approximate effective local perturbations depends on model size, regularization, and the local geometry of the working model class, and how these factors jointly determine the statistical benefits of overparameterization.

\section*{Acknowledgments}

The author would like to thank Professors Xiaohong Chen and Johannes Schmidt-Hieber for insightful discussions on this topic in the summer of 2025. 

\section*{Use of generative AI}

The author developed the proof strategies and used generative AI
to assist in filling in some technical details and maintaining
consistency of notation. The author checked all mathematical
arguments and results and takes full responsibility for the
content of this paper.

\newpage
\appendix

\section*{Appendix}\label{appendix}
\addcontentsline{toc}{section}{Appendix}
\renewcommand{\thesection}{\Alph{section}}
\numberwithin{equation}{section}
\numberwithin{lemma}{section}
\numberwithin{proposition}{section}
\numberwithin{theorem}{section}

The Appendix contains detailed proofs of the theoretical results presented in the main text of ``Sup-norm convergence rates of nonparametric least squares estima-
tors via local perturbations''.

\section{Proof of the results in Section~\ref{sec:general}}

\subsection{Proof of Theorem~\ref{theo:general_loss}}

Consider the event
\begin{equation*}
\mathcal E_n \triangleq
\left\{
Z_{T,\lambda,\alpha}(u_n,h_n;L_n)
\leq z_{T,\lambda,\alpha}(u_n,h_n;L_n)
<d_{T,\lambda,\alpha}(u_n,h_n;L_n)
\right\}.
\end{equation*}
By (\ref{regu:evelope}), (\ref{eq:separation_condition}), and the union bound, we have
\begin{equation*}
\begin{aligned}
\mathbb P_{\otimes^n}(\mathcal E_n^c)
&\leq \mathbb E_{\otimes^n}\left[
\mathbb P_{\otimes^n}\left\{
Z_{T,\lambda,\alpha}(u_n,h_n;L_n)
>z_{T,\lambda,\alpha}(u_n,h_n;L_n)
\middle|\mathfrak X_n
\right\}\right]\\
&\quad+\mathbb P_{\otimes^n}\left\{
d_{T,\lambda,\alpha}(u_n,h_n;L_n)
\leq z_{T,\lambda,\alpha}(u_n,h_n;L_n)
\right\}\\
&\leq \eta_n+\gamma_n.
\end{aligned}
\end{equation*}

We claim that, on the event $\mathcal E_n$, no global minimizer in (\ref{eq:LSE}) belongs to the bad set $\mathcal B(u_n,h_n;L_n)$. The claim is immediate if $\mathcal B(u_n,h_n;L_n)=\emptyset$. Otherwise, let $f$ be an arbitrary function in $\mathcal B(u_n,h_n;L_n)$. By (\ref{eq:model}) and (\ref{eq:local_perturb_operator}), we have
\begin{equation}\label{eq:proof_basic_expansion}
\begin{aligned}
&P_n[Y-T(f)(X)]^2+\lambda J_n(T(f))
-P_n[Y-f(X)]^2-\lambda J_n(f)\\
&\quad=-2\langle\Delta_T(f),f^*-f\rangle_n
+\|\Delta_T(f)\|_{n,2}^2
-2\langle\xi,\Delta_T(f)\rangle_n+\lambda\{J_n(T(f))-J_n(f)\}\\
&\quad=-2D_{T,\lambda}(f,h_n)
-2\langle\xi,\Delta_T(f)\rangle_n+2\left\{
-\langle\Delta_T(f),f^*-h_n\rangle_n
+\frac{\lambda}{2}\zeta_n(\Delta_T(f))
\right\}\\
&\quad\leq-2D_{T,\lambda}(f,h_n)
+2B_{T,\lambda}(f,h_n)
-2\langle\xi,\Delta_T(f)\rangle_n,
\end{aligned}
\end{equation}
where the second equality and the last inequality follow from the definitions of the detection strength in (\ref{eq:detection_strength}) and the detection bias in (\ref{eq:detection_bias}), respectively.

On the other hand, by the definition of the detection cost in (\ref{eq:offset_process}), on the event $\mathcal E_n$, we have
\begin{equation}\label{eq:proof_basic_offset}
\begin{aligned}
-\langle\xi,\Delta_T(f)\rangle_n
-\alpha D_{T,\lambda}(f,h_n)
&\leq Z_{T,\lambda,\alpha}(u_n,h_n;L_n)\\
&\leq z_{T,\lambda,\alpha}(u_n,h_n;L_n)
\end{aligned}
\end{equation}
simultaneously for all $f\in\mathcal B(u_n,h_n;L_n)$. Combining (\ref{eq:proof_basic_expansion}) and (\ref{eq:proof_basic_offset}), we obtain
\begin{equation*}
\begin{aligned}
&P_n[Y-T(f)(X)]^2+\lambda J_n(T(f))
-P_n[Y-f(X)]^2-\lambda J_n(f)\\
&\quad\leq-2\left\{
(1-\alpha)D_{T,\lambda}(f,h_n)
-B_{T,\lambda}(f,h_n)
\right\}
+2z_{T,\lambda,\alpha}(u_n,h_n;L_n)\\
&\quad\leq-2d_{T,\lambda,\alpha}(u_n,h_n;L_n)
+2z_{T,\lambda,\alpha}(u_n,h_n;L_n)\\
&\quad<0,
\end{aligned}
\end{equation*}
where the second inequality follows from (\ref{eq:detectability}) and the last inequality follows from the definition of $\mathcal E_n$. Since $T(f)\in\mathcal F_n$, the function $f$ cannot be a global minimizer in (\ref{eq:LSE}). This proves our claim.

Consequently, on the event $\mathcal E_n$, we have
$L_n(\hat f_{n,\lambda},h_n)\leq u_n$ simultaneously for every $\hat f_{n,\lambda}$ in (\ref{eq:LSE}). It then follows from Assumption~\ref{ass:general_loss}(ii) that
\begin{equation*}
\begin{aligned}
L_n(\hat f_{n,\lambda},f^*)
&\leq C_L\left\{
L_n(\hat f_{n,\lambda},h_n)+L_n(h_n,f^*)
\right\}\leq C_L\left\{u_n+L_n(h_n,f^*)\right\}.
\end{aligned}
\end{equation*}
Since $\mathbb P_{\otimes^n}(\mathcal E_n)\geq1-\eta_n-\gamma_n$,
this proves (\ref{eq:general_truth_bound}) and completes the proof of Theorem~\ref{theo:general_loss}.

\subsection{Proof of Proposition~\ref{prop:L2_loss}}

We work conditionally on $\mathfrak X_n$ throughout the proof.
Let $r_n>0$ be any $\mathfrak X_n$-measurable radius satisfying
(\ref{eq:L2_critical_radius}). Consider the event
\begin{equation*}
\mathcal E_n\triangleq
\left\{\mathcal M_n(r_n;\mathcal V_n)\leq 2r_n^2\right\}.
\end{equation*}
By the Cauchy--Schwarz inequality, $\mathcal M_n(r_n;\mathcal V_n)$,
viewed as a function of the standard Gaussian vector
$(\xi_1/\sigma,\ldots,\xi_n/\sigma)$, is
$\sigma r_n/\sqrt n$-Lipschitz with respect to the Euclidean norm.
Consequently, by (\ref{eq:L2_critical_radius}) and the Gaussian
concentration inequality, we have
\begin{equation}\label{eq:proof_L2_concentration}
\begin{aligned}
\mathbb P_{\otimes^n}(\mathcal E_n^c\mid\mathfrak X_n)&\leq\mathbb P_{\otimes^n}\left\{
\mathcal M_n(r_n;\mathcal V_n)
-\mathbb E_{\otimes^n}\left[
\mathcal M_n(r_n;\mathcal V_n)\mid\mathfrak X_n
\right]>r_n^2
\middle|\mathfrak X_n\right\}\\
&\leq\exp\left(-\frac{nr_n^2}{2\sigma^2}\right).
\end{aligned}
\end{equation}

We next show that, on the event $\mathcal E_n$, no global LSE
belongs to the bad set $\mathcal B(u_n,f^*;L_{n,2})$ with
$u_n=16r_n^2$. The assertion is immediate if
$\mathcal B(u_n,f^*;L_{n,2})=\emptyset$. Otherwise, let $f$ be
an arbitrary function in $\mathcal B(u_n,f^*;L_{n,2})$.
Since $\|f-f^*\|_{n,2}>4r_n$, it follows from the star-shapedness
of $\mathcal V_n$ that the perturbation in (\ref{eq:operators_L_2})
satisfies
\begin{equation*}
\begin{aligned}
\Delta_T(f)
&=\frac{r_n}{\|f-f^*\|_{n,2}}(f^*-f)\in\mathcal V_n,\;
f^*-T(f)=\left(1-\frac{r_n}{\|f-f^*\|_{n,2}}\right)
(f^*-f)\in\mathcal V_n.
\end{aligned}
\end{equation*}
In particular, $T(f)\in\mathcal F_n$, which verifies the feasibility
of the perturbation.

By (\ref{eq:detection_strength}) and (\ref{eq:detection_bias}),
we have
\begin{equation*}
\begin{aligned}
D_T(f,f^*)
&=\langle\Delta_T(f),f^*-f\rangle_n
-\frac{1}{2}\|\Delta_T(f)\|_{n,2}^2=r_n\|f-f^*\|_{n,2}-\frac{r_n^2}{2}
>\frac{7r_n^2}{2},\\
\end{aligned}
\end{equation*}
and 
$$
B_T(f,f^*)=0.
$$
Taking $\alpha=0$ in (\ref{eq:detectability}) yields
\begin{equation}\label{eq:proof_L2_detectability}
d_{T,0}(u_n,f^*;L_{n,2})\geq\frac{7r_n^2}{2}.
\end{equation}
On the other hand, since $\Delta_T(f)\in\mathcal V_n$ and
$\|\Delta_T(f)\|_{n,2}=r_n$ for every
$f\in\mathcal B(u_n,f^*;L_{n,2})$, it follows from
(\ref{eq:offset_process}) that, on the event $\mathcal E_n$,
\begin{equation}\label{eq:proof_L2_cost}
\begin{aligned}
Z_{T,0}(u_n,f^*;L_{n,2})
&=\sup_{f\in\mathcal B(u_n,f^*;L_{n,2})}
\left\{-\langle\xi,\Delta_T(f)\rangle_n\right\}\leq\mathcal M_n(r_n;\mathcal V_n)
\leq 2r_n^2.
\end{aligned}
\end{equation}
Combining (\ref{eq:proof_L2_detectability}) and
(\ref{eq:proof_L2_cost}), we obtain
\begin{equation*}
Z_{T,0}(u_n,f^*;L_{n,2})
<d_{T,0}(u_n,f^*;L_{n,2}).
\end{equation*}
By the same argument as in the proof of
Theorem~\ref{theo:general_loss}, no global LSE belongs to
$\mathcal B(u_n,f^*;L_{n,2})$ on the event $\mathcal E_n$.
Consequently, on this event, we have
\begin{equation*}
\|\hat f_n-f^*\|_{n,2}^2\leq16r_n^2
\end{equation*}
simultaneously for every global LSE $\hat f_n$.
This, together with (\ref{eq:proof_L2_concentration}), proves
(\ref{eq:L_2_upper_bound}) and completes the proof of
Proposition~\ref{prop:L2_loss}.

\section{Proof of the results in Section~\ref{sec:app_lipschitz}}\label{proof:section_lip}

For simplicity of notation, we use 
\begin{equation}\label{lip:rates} 
\rho_{n,d} \triangleq \begin{cases}
(\log n/n)^{1/3},&d=1,\\
n^{-1/4}(\log n)^{3/4},&d=2,\\
n^{-1/(2d)}\sqrt{\log n},&d\ge3, 
\end{cases}
\quad \text{and} \quad
\rho_{n,d}^{\mathrm{mar}}\triangleq\begin{cases}
(\log n/n)^{1/3},&d=1,\\
(\log n/n)^{1/4},&d=2,\\
n^{-1/(2d)},&d\ge3.
\end{cases}
\end{equation}
We use notation $q_n = C_A \rho_{n,d}$ in the proof of Theorem~\ref{theo:Lipschitz}, and $q_n = C_{A,\delta}\rho_{n,d}^{\mathrm{mar}}$ in the proof of Corollary~\ref{coro:Lipschitz_correctly}. We use $\operatorname{Lip}(f)$ to denote the Lipschitz constant of the function $f$. 

\subsection{Preliminaries}\label{proof:theo:Lipschitz:pre}

In this subsection, we first verify the existence of the best approximant $h$ and of the global Lipschitz LSEs $\hat{f}_n$. Next, we provide further details on the local perturbations in (\ref{lip:unified_operator_sol})--(\ref{lip:unified_operator}). Sufficient conditions for establishing detectability in the context of Lipschitz regression are provided. 

\subsubsection{Existence of global Lipschitz LSEs}\label{proof:Existence}

We establish the existence of the global Lipschitz LSEs. The set of feasible fitted values is a nonempty, closed, convex set: 
\begin{equation}\label{eq:fitted_value_lip}
  \left\{ \theta = (\theta_1,\ldots,\theta_n)^{\top}: |\theta_i-\theta_j|\leq L\|X_i-X_j\| \text{ for all }i,j \right\}.
\end{equation}
Specifically, the set (\ref{eq:fitted_value_lip}) is nonempty since it contains all constant vectors. To see that it is closed, we observe that the map $\theta \mapsto |\theta_i-\theta_j|$ is continuous and that the fitted-value set (\ref{eq:fitted_value_lip}) is a finite intersection of closed sublevel sets of these maps over all $i$ and $j$. To verify the convexity, let $\theta, \vartheta$ be any two vectors in (\ref{eq:fitted_value_lip}), and $t \in [0,1]$. For any $i,j$, we have 
\begin{equation*}
\begin{split}
\left|t\theta_i+(1-t)\vartheta_i-t\theta_j-(1-t)\vartheta_j\right| \leq t|\theta_i-\theta_j|+(1-t)|\vartheta_i-\vartheta_j| \leq L\|X_i-X_j\|.
\end{split}
\end{equation*}
Thus, the objective function $n^{-1}\sum_{i=1}^{n}(Y_i - \theta_i)^2$ of the LSE has a unique minimizer over the set (\ref{eq:fitted_value_lip}), denoted by $\hat{\theta} = (\hat{\theta}_1, \ldots, \hat{\theta}_n)^{\top}$. We then define an $L$-Lipschitz extension of $\hat{\theta}$ by $x \mapsto \min_{1 \leq i \leq n}\{\hat{\theta}_i+L\|x-X_i\|\}$, which belongs to $\mathcal{F}_{\mathrm{Lip}}(L)$ and is a global LSE. 

In the proof of Theorem~\ref{theo:Lipschitz}, we choose a reference function $h \in \mathcal{F}_{\mathrm{Lip}}(L)$ satisfying $\|h-f^*\|_\infty = a_{\infty,L}(f^*)$. We now verify that such an $h$ exists. Since constant functions belong to $\mathcal{F}_{\mathrm{Lip}}(L)$ and $f^*$ is bounded, $a_{\infty,L}(f^*)$ is finite. Choose a sequence $h_m \in \mathcal{F}_{\mathrm{Lip}}(L)$ such that $\|h_m-f^*\|_\infty$ decreases monotonically to $a_{\infty,L}(f^*)$, and $\|h_m-f^*\|_\infty \leq a_{\infty,L}(f^*)+1$. Therefore, $\|h_m\|_\infty \leq \|f^*\|_\infty + a_{\infty,L}(f^*)+1$, and $h_m$ is equicontinuous with common Lipschitz constant $L$. The Arzel\`a--Ascoli theorem gives a uniformly convergent subsequence of $\{ h_m \}$, whose limit $h$ is $L$-Lipschitz. Finally, $\|h-f^*\|_\infty \leq \|h-h_m\|_\infty+\|h_m-f^*\|_\infty$, so the limit $h$ attains the infimum $a_{\infty,L}(f^*)$. 

\subsubsection{Further details on the construction of local perturbation}\label{proof_detail_perturb}

We prove that (\ref{lip:unified_operator_sol}) is an explicit solution to (\ref{lip:unified_operator}). In addition, we provide a detailed determination of the perturbation magnitude $t_f>0$. 

\paragraph{Verifying the solution (\ref{lip:unified_operator_sol})}

We first prove that $\Delta_T(f)$ constructed in (\ref{lip:unified_operator_sol}) is feasible, that is, $f+ \Delta_T(f) \in \mathcal{F}_{\mathrm{Lip}}(L)$ and $s_f\Delta_T(f)(x_f)\leq -t_f$. If $s_f=1$ (equivalently, $f(x_f) - h(x_f) >0$), then we have 
\begin{equation}\label{eq:perturb_f}
  (f + \Delta_T(f))(x) = \min\{f(x),f(x_f)-t_f+L\|x-x_f\|\}. 
\end{equation}
Otherwise, we have $(f +\Delta_T(f))(x)=\max\{f(x),f(x_f)+t_f-L\|x-x_f\|\}$. Since the minimum or maximum of two $L$-Lipschitz functions is still $L$-Lipschitz, we see that the perturbed function $f + \Delta_T(f)$ belongs to $\mathcal{F}_{\mathrm{Lip}}(L)$. And the value of $\Delta_T(f)$ at the point $x_f$ is exactly $-s_ft_f$. 

We next prove that $\Delta_T(f)$ in (\ref{lip:unified_operator_sol}) has the minimum empirical $L_2$ norm. To this end, define $g=f+\Delta \in \mathcal{F}_{\mathrm{Lip}}(L)$, where $\Delta$ is any perturbation function satisfying the constraints in (\ref{lip:unified_operator}). If $s_f=1$, then $g(x_f)\leq f(x_f)-t_f$, and 
\begin{equation*}
  g(x)\leq g(x_f) + L\|x-x_f\| \leq  f(x_f)-t_f+L\|x-x_f\|, 
\end{equation*}
where the first inequality follows from $g \in \mathcal{F}_{\mathrm{Lip}}(L)$. If $s_f=-1$, we have the similar lower bound $g(x)\geq f(x_f)+t_f-L\|x-x_f\|$. Thus, every feasible perturbation $\Delta = g - f$ has the absolute value at least that in (\ref{lip:unified_operator_sol}) wherever $\Delta_T(f)$ is nonzero. Summing squares over all the design points proves that (\ref{lip:unified_operator_sol}) has the minimum empirical $L_2$ norm. 

\paragraph{Determining the perturbation magnitude $t_f$}\label{proof:t_f_lip}

Recall that $t_f$ introduced in (\ref{lip:unified_operator}) is the perturbation magnitude at $x_f$. Rather than fixing $t_f$ across all bad functions $f$, we allow $t_f$ to vary across different $f$ adaptively to the design. The perturbation magnitude $t_f$ is determined by the following process. 

The perturbation in (\ref{lip:unified_operator_sol}) can be written as $\Delta_T(f)(x) = -s_f [v_{n,f}( x )]_+ = -s_f [v_{n,f}( x;t_f )]_+$, where $v_{n,f}(x; t) \triangleq s_f\{f(x)-f(x_f)\} + t - L\|x-x_f\|$. For any $t>0$, the Lipschitz constraint of $f$ gives $v_{n,f}(\cdot;t) \leq t$, $v_{n,f}(x_f;t)=t$, and $\operatorname{Lip}(v_{n,f}(\cdot;t))\leq 2L$. Let $q_n$ denote $C_A \rho_{n,d}$ in the proof of Theorem~\ref{theo:Lipschitz} and $C_{A,\delta}\rho_{n,d}^{\mathrm{mar}}$ in the proof of Corollary~\ref{coro:Lipschitz_correctly}, respectively, where $\rho_{n,d}$ and $\rho_{n,d}^{\mathrm{mar}}$ are defined in (\ref{lip:rates}). For $n\geq 3$, define 
\begin{equation}\label{eq:2.7}
  J_n^{\mathrm{grid}}=2\lceil\log_2(n+1)\rceil,\qquad w_n=\frac{q_n}{4J_n^{\mathrm{grid}}},\qquad t_{n,j}=\frac{q_n}{4}+jw_n,\quad 0\leq j\le J_n^{\mathrm{grid}}.
\end{equation}
Since $J_n^{\mathrm{grid}}$ is even, we see that $J_n^{\mathrm{grid}}\leq 8\log n$. We will choose $t_f$ from $\{t_{n,j}, j=0, \ldots, J_n^{\mathrm{grid}}\}$, where $t_{n,j}$ ranges from $q_n/4$ to $q_n/2$.  

Define the nested sets of indices at which the perturbation is nonzero by
\begin{equation}\label{eq:2.8}
\mathcal{A}_{n,j}(f)=\left\{i:v_{n,f}(X_i;t_{n,j})>0\right\}, \quad j = 0, \ldots, J_n^{\mathrm{grid}}. 
\end{equation}
We have $\mathcal{A}_{n,j'}(f) \subseteq \mathcal{A}_{n,j}(f)$ for $0 \leq j' \leq j \leq J_n^{\mathrm{grid}}$. Let $j_n(f)$ be the smallest even index $j\in\{0,2,\ldots,J_n^{\mathrm{grid}}-2\}$ satisfying
\begin{equation}\label{eq:2.9}
|\mathcal{A}_{n,j+2}(f)|\leq 2|\mathcal{A}_{n,j}(f)|.
\end{equation}
If such an index exists, set $t_f=t_{n,j_n(f)+1}$. Otherwise, set $t_f=q_n/2$. It is immediate that $t_f$ depends on the design and satisfies $q_n/4 \leq t_f \leq q_n/2$. As will be seen in Section~\ref{proof:theo:Lipschitz:d2}, the index $j_n(f)$ exists with high probability, and (\ref{eq:2.9}) plays an important role in constructing a tight envelope for Theorem~\ref{theo:Lipschitz} when $d \geq 2$. In all other cases (Theorem~\ref{theo:Lipschitz} with $d = 1$ and Corollary~\ref{coro:Lipschitz_correctly}), the property $q_n/4 \leq t_f \leq q_n/2$ suffices.

\subsubsection{Sufficient conditions for the detectability}\label{proof_lip_suff}

Based on the perturbation magnitude $t_f$ constructed in Section~\ref{proof_detail_perturb}, we write $v_{n,f}(x) = v_{n,f}(x; t_f)$ for simplicity of notation. In this section, we verify the detectability of bad functions using the perturbation $\Delta_T(f) = -s_f [v_{n,f}]_+$ constructed in (\ref{lip:unified_operator_sol}). Recall the quantities in (\ref{eq:detection_strength}), (\ref{eq:detection_bias}), (\ref{eq:detectability}), and (\ref{eq:offset_process}), and the detectability condition in Theorem~\ref{theo:general_loss}. 

By the choice of $x_f$ and $s_f$, we have $s_f\{f(x_f)-h(x_f)\}=\|f-h\|_\infty$. Recalling the definition $v_{n,f}(x) = s_f\{f(x)-f(x_f)\} + t_f - L\|x-x_f\|$, for any $x \in [0, 1]^d$, 
\begin{equation}\label{eq:zhangyaop}
  \begin{split}
     s_f\{f(x)-h(x)\} & =\|f-h\|_\infty+v_{n,f}(x)-t_f +L\|x-x_f\|-s_f\{h(x)-h(x_f)\} \\
       & \geq \|f-h\|_\infty-t_f+v_{n,f}(x),
  \end{split}
\end{equation}
where the inequality follows from the fact that $h$ is $L$-Lipschitz. 

In the proof of Theorem~\ref{theo:Lipschitz}, we set the target radius as $u_n = a_{\infty,L}(f^*) + q_n$, and $\alpha = \alpha_n = q_n/[8\{a_{\infty,L}(f^*)+q_n/4\}] \in (0, 1/2]$. Then, with the perturbation $\Delta_T(f) = -s_f [v_{n,f}]_+$, the detection strength of any bad function $f \in \mathcal{B}(u_n, h; L_{\infty})$ satisfies 
\begin{equation}\label{eq:zissl_1}
\begin{split}
D_T(f,h) &= \left\langle \Delta_{T}(f), h - f \right\rangle_n - \frac{1}{2}\left\| \Delta_{T}(f) \right\|_{n,2}^2\\
&=P_n\left([v_{n,f}]_+s_f(f-h)\right)-\frac{1}{2}\|[v_{n,f}]_+\|_{n,2}^2\\
&\geq \{a_{\infty,L}(f^*)+q_n/2\}P_n\left([v_{n,f}]_+\right) +\frac{1}{2}\|[v_{n,f}]_+\|_{n,2}^2, 
\end{split}
\end{equation}
where the inequality follows from (\ref{eq:zhangyaop}) and the fact that on the set $\{x:v_{n,f}(x; t_f)>0\}$, the last expression of (\ref{eq:zhangyaop}) is at least $a_{\infty,L}(f^*)+q_n/2+[v_{n,f}(x)]_+$. For the detection bias in (\ref{eq:detection_bias}), we have 
\begin{equation}\label{eq:zissl_2}
  \begin{split}
     B_T(f,h) & =[s_f\langle[v_{n,f}]_+,f^*-h\rangle_n]_+\leq\|f^*-h\|_\infty P_n([v_{n,f}]_+) \\
       &  \leq a_{\infty, L}(f^*)P_n([v_{n,f}]_+). 
  \end{split}
\end{equation}
Combining (\ref{eq:zissl_1}) with (\ref{eq:zissl_2}), we see that 
\begin{equation}\label{eq:lower_bux_1}
\begin{aligned}
&(1-\alpha_n)D_T(f,h)-B_T(f,h)\\
&\quad\ge
\left[(1-\alpha_n)\left\{a_{\infty,L}(f^*)+\frac{q_n}{2}\right\}
-a_{\infty,L}(f^*)\right]
P_n\bigl([v_{n,f}]_+\bigr)
+\frac{1-\alpha_n}{2}\|[v_{n,f}]_+\|_{n,2}^2\\
&\quad\ge
\left[\frac{q_n}{4}-\alpha_n\left\{a_{\infty,L}(f^*)+\frac{q_n}{4}\right\}\right]
P_n\bigl([v_{n,f}]_+\bigr)
+\frac{1-\alpha_n}{2}\|[v_{n,f}]_+\|_{n,2}^2\\
&\quad=
\frac{q_n}{8}P_n\bigl([v_{n,f}]_+\bigr)
+\frac{1-\alpha_n}{2}\|[v_{n,f}]_+\|_{n,2}^2\\
&\quad\geq
\frac{q_n}{8}P_n\bigl([v_{n,f}]_+\bigr)
+\frac14\|[v_{n,f}]_+\|_{n,2}^2, 
\end{aligned}
\end{equation}
where the first inequality follows from (\ref{eq:zissl_1}) and (\ref{eq:zissl_2}), the second follows by replacing $q_n/2$ with $q_n/4$, the equality uses $\alpha_n\{a_{\infty,L}(f^*)+q_n/4\}=q_n/8$, and the last inequality follows from $1-\alpha_n\geq 1/2$. Based on (\ref{eq:lower_bux_1}), we have  
\begin{equation}\label{eq:detectability_suff_lip} 
\begin{split}
   d_{T,\alpha_n}(u_n, h; L_{\infty}) & = \inf_{f\in\mathcal{B}(u_n,h;L_{\infty})} \left\{ (1-\alpha_n)D_T(f,h)-B_T(f,h) \right\} \\
     & \geq \frac14\inf_{f\in\mathcal{B}(u_n,h;L_{\infty})} \left\{ \|[v_{n,f}]_+\|_{n,2}^2 \right\}.  
\end{split} 
\end{equation}

Moreover, we have 
\begin{equation}\label{eq:biesh_1}
\begin{split}
   \alpha_n D_T(f,h) & \geq \frac{q_n}{8\{a_{\infty,L}(f^*)+q_n/4\}} \left\{ a_{\infty,L}(f^*)+q_n/4  \right\} P_n\left([v_{n,f}]_+\right)  \\
     & \geq \frac{q_n}{8} P_n\left([v_{n,f}]_+\right). 
\end{split}
\end{equation}
Then, the offset multiplier supremum in (\ref{eq:offset_process}) is upper bounded by
\begin{equation}\label{eq:eve_suff_lip} 
  \begin{split}
     Z_{T,\alpha_n}(u_n, h; L_{\infty}) & = \sup_{f \in \mathcal{B}(u_n, h; L_{\infty})} \left\{ -\langle \xi,\Delta_T(f)\rangle_n-\alpha_n D_T(f,h) \right\}\\
       & \leq \sup_{f \in \mathcal{B}(u_n, h; L_{\infty})} \left\{ \left|\langle \xi,[v_{n,f}]_+\rangle_n\right| -\frac{q_n}{8} P_n\left([v_{n,f}]_+\right) \right\}, 
  \end{split}
\end{equation}
where the inequality follows from (\ref{eq:biesh_1}). 

Combining (\ref{eq:detectability_suff_lip}) with (\ref{eq:eve_suff_lip}), we establish the sufficient conditions for the detectability condition in Theorem~\ref{theo:general_loss}. Specifically, it remain to establish 
\begin{equation}\label{eq:remain_1}
  \inf_{f\in\mathcal B(u_n,h;L_\infty)} \|[v_{n,f}]_+\|_{n,2}^2 \geq c_2q_n^{d+2}>0, 
\end{equation}
and 
\begin{equation}\label{eq:remain_2}
  \left|\langle \xi,[v_{n,f}]_+\rangle_n\right|\leq(q_n/8)P_n([v_{n,f}]_+),
\end{equation}
simultaneously over all the bad functions $f \in \mathcal{B}(u_n, h; L_{\infty})$ with high probability. Indeed, if (\ref{eq:remain_1})--(\ref{eq:remain_2}) hold, then for every bad function, $d_{T,\alpha_n}(u_n, h; L_{\infty})>0$ and $Z_{T,\alpha_n}(u_n,h;L_\infty) \leq 0 $. Hence, the detectability condition (\ref{eq:separation_condition}) is satisfied. Finally, we obtain the upper bound 
\begin{equation*}
\|\hat{f}_{n} - f^*\|_{\infty} \leq  u_n +  a_{\infty,L}(f^*) = 2a_{\infty,L}(f^*) + q_n
\end{equation*}
with the same high probability. 

To prove Corollary~\ref{coro:Lipschitz_correctly}, we verify the same sufficient conditions (\ref{eq:remain_1})--(\ref{eq:remain_2}) for the detectability with the reference function $h=h_\delta$, where $h_\delta\in\mathcal{F}_{\mathrm{Lip}}(L-\delta)$ is a best uniform approximant to $f^*$ so that $\|h_\delta-f^*\|_\infty=a_{\infty,L-\delta}(f^*)$. Set $q_n=C_{A,\delta}\rho_{n,d}^{\mathrm{mar}}$ and $u_n=a_{\infty,L-\delta}(f^*)+q_n$.

\subsection{Proof of Theorem~\ref{theo:Lipschitz}}\label{proof_theo:Lipschitz}

\subsubsection{The case $d = 1$}\label{proof:theo:Lipschitz:d1}

We are now in a position to show (\ref{eq:upper_lip}) for $d = 1$. In this case, $q_n=C_A(\log n/n)^{1/3}$ and $u_n=a_{\infty,L}(f^*)+q_n$. Based on the perturbation construction in Section~\ref{proof_detail_perturb}, we have $t_f\in[q_n/4,q_n/2]$, 
\begin{equation*}
v_{n,f}(x)=s_f\{f(x)-f(x_f)\}+t_f-L|x-x_f|, \qquad \Delta_T(f)(x)=-s_f[v_{n,f}(x)]_+ .
\end{equation*}
It remains to verify the sufficient conditions (\ref{eq:remain_1})--(\ref{eq:remain_2}) for the function $v_{n,f}$. 

\paragraph{Verifying (\ref{eq:remain_1})}

Note that for any bad function $f$, $[v_{n,f}]_+$ is a nonnegative $2L$-Lipschitz function with $[v_{n,f}(x_f)]_+\geq q_n/4$. On the visibility event $\mathcal{E}_n^{\mathrm{vis}}(q_n) \in \mathfrak{X}_n$ defined in Lemma~\ref{lip:visibility_lemma}, we see that $\|[v_{n,f}]_+\|_{n,2}^2\geq c_2q_n^3>0$ uniformly over all $f\in\mathcal B(u_n,h;L_\infty)$. Lemma~\ref{lip:visibility_lemma} also gives
\begin{equation*}
\mathbb P_{\otimes^n}\left(\mathcal E_n^{\mathrm{vis}}(q_n)\right) \ge 1-Cq_n^{-1}\exp(-cnq_n) \ge 1-n^{-A-14}
\end{equation*}
for all sufficiently large $n$, where the last inequality follows from $q_n=C_A(\log n/n)^{1/3}$ and $q_n^{-1}=O(n^{1/3})$.

\paragraph{Verifying (\ref{eq:remain_2})} 

Since $f$ is $L$-Lipschitz and $s_f\in\{-1,1\}$, for any $x<y\leq x_f$, we have $v_{n,f}(y)-v_{n,f}(x)=s_f\{f(y)-f(x)\}+L(y-x)\geq 0$. For $x_f\leq x<y$, the corresponding increment is $v_{n,f}(y)-v_{n,f}(x)= s_f\{f(y)-f(x)\}-L(y-x)\leq 0$. Taking the positive part of $v_{n,f}(x)$ preserves both inequalities. Thus, $[v_{n,f}]_+$ is nondecreasing on $[0,x_f]$ and nonincreasing on $[x_f,1]$ for any bad function $f$. Let $X_{(1)}\le\cdots\le X_{(n)}$ denote the ordered design points. The vector $([v_{n,f}(X_{(i)})]_+)_{i=1}^n$ is nonnegative and unimodal for any $f \in \mathcal{B}(u_n, h; L_{\infty})$. 

Therefore, applying Lemma~\ref{lem:unimodal} with $t_n=(A+14)\log n$, we see that with conditional probability at least $1-n^{-A-14}$ given $\mathfrak X_n$, simultaneously for all bad functions $f$,
\begin{equation}\label{eq:pushu_1}
\bigl|\langle\xi,[v_{n,f}]_+\rangle_n\bigr| \le C\sigma\sqrt{\frac{\log(en)+t_n}{n}}\,\|[v_{n,f}]_+\|_{n,2}.
\end{equation}
Since $q_n^3=C_A^3\log n/n$, we may choose $C_A$ sufficiently large that the coefficient on the right of (\ref{eq:pushu_1}) is at most $\sqrt{c_2}\,q_n^{3/2}/4$, and hence at most $\|[v_{n,f}]_+\|_{n,2}/4$ on the visibility event $\mathcal{E}_n^{\mathrm{vis}}(q_n)$ in Lemma~\ref{lip:visibility_lemma}. In addition, the cone $[v_{n,f}]_+$ attains its maximum $t_f\leq q_n/2$ at $x_f$, so $[v_{n,f}(x)]_+^2\leq(q_n/2)[v_{n,f}(x)]_+$ pointwise for $x$. Combining these inequalities gives
\[
\bigl|\langle\xi,[v_{n,f}]_+\rangle_n\bigr| \le \frac{1}{4}\|[v_{n,f}]_+\|_{n,2}^2 \le \frac{q_n}{8}P_n\bigl([v_{n,f}]_+\bigr)
\]
with probability at least $1-2n^{-A-14}$. Thus, (\ref{eq:remain_2}) is verified. 

\subsubsection{The case $d\geq 2$}\label{proof:theo:Lipschitz:d2}

The proof of Lipschitz LSEs for the multivariate case is our main advance over the previous results in \cite{Schmidt-Hieber2024local}. The main technical difficulty is to verify (\ref{eq:remain_2}). Below, we first introduce several basic events. 

\paragraph{Basic events}

Define the quantities 
\begin{equation}\label{lip:coarse_partition}
B_A\ge1+\frac{1024\sigma^2(A+14)}{\underline p},\quad
M_n=\left\lfloor\left(\frac{nq_n^2}{B_A\log n}\right)^{1/d}\right\rfloor,
\quad R_n=M_n^{-1},\quad t_n=(A+14)\log n.
\end{equation}
Based on the definition of $q_n = C_A \rho_{n,d}$, we see that the quantity inside the floor of $M_n$ tends to infinity. Thus, when $n$ is large enough, $M_n$ is at least two. The elementary inequality $x/2\le\lfloor x\rfloor\le x$ for $x\ge2$ gives 
\begin{equation}\label{lip:coarse_scales}
\left(\frac{B_A\log n}{nq_n^2}\right)^{1/d}\le R_n
\le2\left(\frac{B_A\log n}{nq_n^2}\right)^{1/d},\qquad
\frac{B_A\log n}{q_n^2}\le nR_n^d
\le\frac{2^dB_A\log n}{q_n^2}.
\end{equation}
We also see that $M_n^d\le n$ when $n$ is large enough. We partition $[0, 1]^d$ into $M_n^d$ cells, each of side length $R_n$. Let $\mathcal{Q}_{M_n}$ denote this partition, and define $\mathcal{I}_Q=\{i:X_i\in Q\}$ and $N_Q=|\mathcal{I}_Q|$ for any $Q \in \mathcal{Q}_{M_n}$. 

Define the event $\mathcal E_n=\mathcal E_{M_n,n}\cap\mathcal E_n^{\mathrm{vis}}(q_n)$, where the event $\mathcal E_{M_n,n} = \cap_{Q\in\mathcal{Q}_{M_n}}\{1/2\underline{p}nR_n^d\leq N_Q\leq 2\overline{p}nR_n^d\}$ is introduced in Lemma~\ref{lip:counts_lemma}. And on the event $\mathcal E_n^{\mathrm{vis}}(q_n)$ defined in
Lemma~\ref{lip:visibility_lemma}, we have $\|v\|_{n,2}^2 \geq c_2q_n^{d+2}$ for every nonnegative $2L$-Lipschitz
function $v$ on $[0,1]^d$ such that $v(x_0)\geq q_n/4$ for some $x_0\in[0,1]^d$. Based on Lemma~\ref{lip:counts_lemma} and Lemma~\ref{lip:visibility_lemma}, we have 
\begin{equation}\label{lip:design_fail_multi}
\mathbb{P}_{\otimes^n}(\mathcal E_n^c) \le2M_n^d e^{-\underline p nR_n^d/8} +Cq_n^{-d}e^{-c n q_n^d}\le4n^{-A-13}
\end{equation}
for sufficiently large $n$. To verify the last inequality in (\ref{lip:design_fail_multi}), it suffices to verify that $\underline p nR_n^d/8$ and $n q_n^d$ are larger than $\log n$ when $n$ is large enough. Note that $\underline p nR_n^d/8$ divided by $\log n$ is at least $\underline pB_A/(8q_n^2)\to\infty$. For the second exponent $n q_n^d$, we also have $nq_n^d/\log n\to\infty$, since it has order $n^{1/2}(\log n)^{1/2}$ for $d=2$ and order $n^{1/2}(\log n)^{d/2-1}$ for $d\ge3$. 

Consider the event $\mathcal{C}_{M_n,n}(q_n) =\cap_{Q\in\mathcal{Q}_{M_n}}\{|N_Q^{-1}\sum_{i\in\mathcal{I}_Q}\xi_i|\leq q_n/16\}$ defined in (\ref{lip:means_event}). On $\mathcal{E}_n$, Lemma~\ref{lip:means_lemma} and \eqref{lip:coarse_scales} imply
\begin{equation}\label{lip:averages_multi}
\mathbb{P}_{\otimes^n}\{\mathcal C_{M_n,n}(q_n)^c\mid\mathfrak X_n\}
\le2M_n^d\exp\left\{-\frac{\underline pB_A\log n}{1024\sigma^2}\right\}
\le2n^{-A-13}, 
\end{equation} 
where the last inequality follows from the choice of $B_A$ in (\ref{lip:coarse_partition}). Thus, (\ref{lip:design_fail_multi}) and (\ref{lip:averages_multi}) establish that with the quantity choices in (\ref{lip:coarse_scales}), the uniform bounds on the number of observation in each cell, the upper bound on the average random error in each cell, and the visibility of each Lipschitz function hold with high probability. 

We now turn to the uniform bound for the local sub-Gaussian process in Lemma~\ref{lem:local_process_lip}. Define the event 
\begin{equation}\label{eq:event_H_n}
  \mathcal H_n =
\bigcap_{\substack{Q\in\mathcal Q_{M_n}\\N_Q\geq1}}
\left\{
M_Q(\xi)
\leq C_d\sigma LR_n
\{A_d(N_Q)+\sqrt{N_Qt_n}\}
\right\}, 
\end{equation}
where $M_Q(\xi)=\sup_{w\in\mathcal W(Q)} |\sum_{i\in\mathcal I_Q}\xi_i w(X_i)|$ and $\mathcal W(Q)$ is the class of $2L$-Lipschitz functions on $\overline Q$ with minimum zero, as defined in (\ref{eq:W}). We take $t_n=(A+14)\log n$ as in (\ref{lip:coarse_partition}), and $A_d(N_Q)$ is given in (\ref{eq:Ad}). Applying Lemma~\ref{lem:local_process_lip} with $t=t_n$, we obtain 
\begin{equation*}
  \mathbb{P}_{\otimes^n}(\mathcal H_n^c \mid \mathfrak{X}_n) \leq M_n^de^{-t_n}\le n^{-A-13}, 
\end{equation*}
where the last inequality follows from $M_n^d\le n$ when $n$ is large enough. 

We further upper bound the uniform upper bound in (\ref{eq:event_H_n}) when the event $\mathcal E_n$ holds. When $d=2$, we have $N_Q\ge\underline p nR_n^2/2$ and $N_Q\le n$. Thus, for any $Q \in \mathcal{Q}_{M_n}$, we have 
\begin{equation}\label{lip:local_mass_two}
\begin{aligned} 
\frac{M_Q(\xi)}{n} &\le C_d\sigma L \frac{N_Q}{n}
\frac{R_n}{\sqrt{N_Q}} \{\sqrt{\log(eN_Q)}+\sqrt{t_n}\}\le H_A\sqrt{\frac{\log n}{n}}\frac{N_Q}n
=H_A\frac{\rho_{n,2}^2}{\log n}\frac{N_Q}n, 
\end{aligned}
\end{equation}
where $H_A$ is a constant may depend on $A$, the second inequality follows from $R_n/\sqrt{N_Q}\le\sqrt{2/(\underline p n)}$, and the last equality follows from the definition of $\rho_{n,2}$ in (\ref{lip:rates}). When $d\ge3$, the event $\mathcal E_n$ gives $N_Q\ge cB_A\log n/q_n^2=cB_AC_A^{-2}n^{1/d}$ for some constant $c>0$. Therefore, $N_Q^{1/2-1/d}/\sqrt{t_n}\to\infty$, which implies that $\sqrt{N_Qt_n}\le N_Q^{1-1/d}$ uniformly over the cells when $n$ is large enough. It follows that for any $Q \in \mathcal{Q}_{M_n}$, 
\begin{equation}\label{lip:local_mass_high}
\begin{aligned} 
\frac{M_Q(\xi)}n
&\le C_d\sigma L R_n\frac{N_Q^{1-1/d}}n
=C_d\sigma L\frac{R_n}{N_Q^{1/d}}\frac{N_Q}n\le H_A n^{-1/d}\frac{N_Q}n
=H_A\frac{\rho_{n,d}^2}{\log n}\frac{N_Q}n.
\end{aligned}
\end{equation}

In conclusion, combining (\ref{lip:averages_multi}), (\ref{lip:local_mass_two}), and (\ref{lip:local_mass_high}), we establish that on the event $\mathcal E_n\cap\mathcal C_{M_n,n}(q_n)\cap\mathcal H_n$, we have 
\begin{equation}\label{lip:simultaneous_cell_bounds}
\left|\frac1{N_Q}\sum_{i\in\mathcal I_Q}\xi_i\right|\le\frac{q_n}{16},
\qquad
\frac{M_Q(\xi)}n
\le H_A\frac{\rho_{n,d}^2}{\log n}\frac{N_Q}n, 
\end{equation}
for any cell $Q \in \mathcal{Q}_{M_n}$. 

\paragraph{Verifying (\ref{eq:remain_1})} 

By construction in Section~\ref{proof_detail_perturb}, we see that $[v_{n,f}]_+$ is $2L$-Lipschitz and has height at least $q_n/4$ at $x_f$. By Lemma~\ref{lip:visibility_lemma}, we see that when the event $\mathcal{E}_n^{\mathrm{vis}}(q_n)$ holds, $\|[v_{n,f}]_+\|_{n,2}^2\geq c_2q_n^{d+2}>0$, which verifies (\ref{eq:remain_1}). 

\paragraph{Verifying (\ref{eq:remain_2})}

We first establish a useful consequence of choosing the perturbation magnitude $t_f$ as in Section~\ref{proof_detail_perturb}. Recall that $t_f=t_{n,j_n(f)+1}$, where $j_n(f)$ is the smallest even index satisfying (\ref{eq:2.9}), provided that such an index exists. We prove that on the visibility event $\mathcal{E}_n^{\mathrm{vis}}(q_n)$ defined in Lemma~\ref{lip:visibility_lemma}, the index $j_n(f)$ exists for every bad function $f$. Indeed, note that the function $[v_{n,f}(\cdot;t_{n,0})]_+$ is nonnegative and $2L$-Lipschitz, and it attains its maximum $t_{n,0}=q_n/4$ at $x_f$. On $\mathcal{E}_n^{\mathrm{vis}}(q_n)$, Lemma~\ref{lip:visibility_lemma} ensures that this function is positive at some design point, so $|\mathcal{A}_{n,0}(f)|\geq 1$. Thus, if (\ref{eq:2.9}) failed for every even index $j\in\{0,2,\ldots,J_n^{\mathrm{grid}}-2\}$, we would have $|\mathcal{A}_{n,J_n^{\mathrm{grid}}}(f)|>2^{J_n^{\mathrm{grid}}/2}|\mathcal{A}_{n,0}(f)|
\geq 2^{J_n^{\mathrm{grid}}/2}\geq n+1$, which is a contradiction.

Let $Q$ denote any cube in the partition $\mathcal{Q}_{M_n}$. One can verify that when $C_A$ is chosen large enough and $d \geq 2$, we have $2L\operatorname{diam}(Q)\leq w_n$ for any $Q$, where $w_n=\frac{q_n}{4J_n^{\mathrm{grid}}} = \frac{C_A \rho_{n,d}}{4J_n^{\mathrm{grid}}}$ is defined in (\ref{eq:2.7}). We call $Q$ active if $v_{n,f}(X_i)>0$ for some observation $X_i\in Q$. Recall that $N_Q$ denotes the number of observations in $Q$. We next prove that simultaneously for all bad functions, 
\begin{equation}\label{eq:2.12}
\sum_{Q \text{ is active}}\frac{N_Q}{n} \leq \frac{|\mathcal{A}_{n,j_n(f)+2}(f)|}{n} \leq 2\frac{|\mathcal{ A}_{n,j_n(f)}(f)|}{n} \leq \frac{2}{w_n}P_n\left([v_{n,f}]_+\right).
\end{equation}
Indeed, in an active cell $Q$, we can choose $X_i\in Q$ with $v_{n,f}(X_i)>0$. Then, for every other observation $X_l\in Q$, the Lipschitz bound gives $v_{n,f}(X_l)>-w_n$. Since $t_f=t_{n,j_n(f)+1}$, we have $v_{n,f}(X_l;t_{n,j_n(f)+2})>0$ for any $X_l\in Q$. Thus, every observation in an active cell belongs to $\mathcal A_{n,j_n(f)+2}(f)$, proving the first inequality in (\ref{eq:2.12}). The second follows from (\ref{eq:2.9}). Finally, for any $i \in \mathcal{A}_{n,j_n(f)}(f)$, we have 
$$
v_{n,f}(X_i) = v_{n,f}(X_i;t_f)=v_{n,f}(X_i;t_{n,j_n(f)+1})=v_{n,f}(X_i;t_{n,j_n(f)})+w_n>w_n. 
$$ 
Averaging the positive part of $v_{n,f}$ over the design proves the last inequality in (\ref{eq:2.12}). 

We are now in a position to show (\ref{eq:remain_2}) for any $f \in \mathcal{B}(u_n, h; L_{\infty})$, where $u_n = a_{\infty,L}(f^*) + q_n$. Recall that $Q$ is active if $v_{n,f}(X_i)>0$ for some observation $X_i\in Q$. For each active cell $Q$, let $m_Q(f)\triangleq\min_{x\in\overline{Q}}[v_{n,f}(x)]_+$. By the construction of $v_{n,f}$, the function $[v_{n,f}]_+-m_Q(f)$ is $2L$-Lipschitz on $\overline Q$ and has minimum zero, so it belongs to the local Lipschitz function class $\mathcal{W}(Q)$ defined in (\ref{eq:W}). 

Therefore, on the event $\mathcal E_n\cap\mathcal C_{M_n,n}(q_n)\cap\mathcal H_n$ such that (\ref{lip:simultaneous_cell_bounds}) holds, we have 
\begin{equation}\label{eq:5.11}
\begin{aligned}
\left|\frac1n\sum_{i\in\mathcal I_Q}\xi_i[v_{n,f}(X_i)]_+\right|
& \leq \left|\frac1n\sum_{i\in\mathcal I_Q}\xi_i m_Q(f)\right| +  \left|\frac1n\sum_{i\in\mathcal I_Q}\xi_i \left\{[v_{n,f}(X_i)]_+-m_Q(f)\right\}\right|\\
& \le \frac{q_n}{16}\frac{N_Q}{n}m_Q(f)
    +\frac{M_Q(\xi)}{n}\\
&\le \frac{q_n}{16}P_n\!\left([v_{n,f}(\cdot;t_f)]_+\mathbf 1_Q\right)
    +H_A\frac{\rho_{n,d}^2}{\log n}\frac{N_Q}{n}, 
\end{aligned}
\end{equation}
where the second inequality follows from (\ref{lip:simultaneous_cell_bounds}) and the definition of $M_Q(\xi)$ in (\ref{eq:process}), and the third inequality follows from $N_Qm_Q(f)\leq\sum_{i\in\mathcal I_Q}[v_{n,f}(X_i)]_+$ and (\ref{lip:simultaneous_cell_bounds}). 

Note that an inactive cell contributes zero to $|\langle \xi,[v_{n,f}]_+\rangle_n|$. Summing (\ref{eq:5.11}) over the active cells gives 
\begin{equation}\label{eq:5.12}
\begin{aligned}
\left|\langle \xi,[v_{n,f}]_+\rangle_n\right|
&\le \frac{q_n}{16}P_n\!\left([v_{n,f}]_+\right)
    +H_A\frac{\rho_{n,d}^2}{\log n}
      \sum_{Q \text{ is active}}\frac{N_Q}{n}\\
&\le \left\{\frac{q_n}{16}
    +\frac{2H_A\rho_{n,d}^2}{w_n\log n}\right\}
      P_n\!\left([v_{n,f}]_+\right)\\
&\le \frac{q_n}{8}P_n\!\left([v_{n,f}]_+\right), 
\end{aligned}
\end{equation}
where the second inequality follows from (\ref{eq:2.12}). For the last inequality in (\ref{eq:5.12}), $w_n=q_n/(4J_n^{\mathrm{grid}})$, $J_n^{\mathrm{grid}}\le C_J\log n$ with $C_J=8$, and $q_n=C_A\rho_{n,d}$ imply that
$$
\frac{2H_A\rho_{n,d}^2}{w_n\log n}
\le \frac{8H_AC_J}{C_A^2}\,q_n
\le \frac{q_n}{16}
$$
when $C_A^2\ge128H_AC_J$. On the event in (\ref{lip:simultaneous_cell_bounds}), the multiplier bounds hold for every cell $Q$ and uniformly over $w\in\mathcal W(Q)$. Consequently, (\ref{eq:5.12}) holds on the same event simultaneously for all $f\in\mathcal B(u_n,h;L_\infty)$.

\subsection{Proof of Corollary~\ref{coro:Lipschitz_correctly}}\label{proof:coro:Lipschitz_correctly}

Let the reference function $h = h_\delta\in \mathcal F_{\mathrm{Lip}}(L-\delta)$ be a best uniform approximant to $f^*$, so that $\|h_\delta-f^*\|_\infty=a_{\infty,L-\delta}(f^*)$. Set $q_n=C_{A,\delta}\rho_{n,d}^{\mathrm{mar}}$, $u_n=a_{\infty,L-\delta}(f^*)+q_n$, and $\alpha_n=q_n/[8\{a_{\infty,L-\delta}(f^*)+q_n/4\}]$. Since $h_\delta$ is also $L$-Lipschitz, the sufficient conditions \eqref{eq:remain_1}--\eqref{eq:remain_2} apply with $h=h_\delta$.

\subsubsection{The case $d = 1$}

Since $\rho_{n,1}^{\mathrm{mar}}=\rho_{n,1}$, the proof in Section~\ref{proof:theo:Lipschitz:d1} applies with $h_\delta$ and $a_{\infty,L-\delta}(f^*)$ in place of $h$ and $a_{\infty,L}(f^*)$. In particular, with probability at least $1-2n^{-A-14}$, the squared empirical norm in \eqref{eq:remain_1} is at least $c_2q_n^3$ and \eqref{eq:remain_2} holds, simultaneously over the bad set. This yields \eqref{lip:margin_conclusion} for $d=1$.

\subsubsection{The case $d \geq 2$}

\paragraph{The cone perturbation} 

For $f\in\mathcal B(u_n,h_\delta;L_\infty)$, choose $x_f$ and $s_f$ relative to $h_\delta$ and use the perturbation \eqref{lip:unified_operator_sol}. The argument below uses only the range $q_n/4\leq t_f\leq q_n/2$. By the choice of $x_f$ and $s_f$, $s_f\{f(x)-h_\delta(x)\}\leq s_f\{f(x_f)-h_\delta(x_f)\}$ for every $x$. Hence
\begin{equation}\label{eq:thisbound}
  s_f\{f(x)-f(x_f)\}
  \leq s_f\{h_\delta(x)-h_\delta(x_f)\}
  \leq (L-\delta)\|x-x_f\|.
\end{equation}
Substituting (\ref{eq:thisbound}) into $v_{n,f}$ gives
\[
  [v_{n,f}(x)]_+
  \leq [t_f-\delta\|x-x_f\|]_+
  \leq [q_n/2-\delta\|x-x_f\|]_+.
\]
Thus, the perturbation vanishes whenever $\|x-x_f\|\geq q_n/(2\delta)$.

\paragraph{Basic events} 

Let $\mathcal Q_{M_n^{\mathrm{vis}}}$ denote the regular partition of $[0,1]^d$ into $(M_n^{\mathrm{vis}})^d$ cubes of side length $R=(M_n^{\mathrm{vis}})^{-1}$, with $M_n^{\mathrm{vis}}=\lceil 32L\sqrt d/q_n\rceil$ as in
\eqref{lip:visibility_grid}. For each $Q\in\mathcal Q_{M_n^{\mathrm{vis}}}$, write $\mathcal I_Q=\{i:X_i\in Q\}$ and $N_Q=|\mathcal I_Q|$. 

By \eqref{lip:visibility_grid},
\[
  \mathcal E_n^{\mathrm{vis}}(q_n)
  =\mathcal E_{M_n^{\mathrm{vis}},n}
  =\bigcap_{Q\in\mathcal Q_{M_n^{\mathrm{vis}}}}
    \left\{\tfrac12\underline p\,nR^d\leq N_Q
    \leq 2\overline p\,nR^d\right\}.
\]
For sufficiently large $n$, $q_n\leq\min\{1,L\}$ and
$q_n/(64L\sqrt d)\leq R\leq q_n/(32L\sqrt d)$. Thus, on
$\mathcal E_n^{\mathrm{vis}}(q_n)$, the counts $N_Q$ are bounded above
and below by fixed positive multiples of $nq_n^d$. For both multivariate
rates in \eqref{lip:rates}, $nq_n^d/\log n\to\infty$, so
$(M_n^{\mathrm{vis}})^d\leq n$ eventually. Lemma~\ref{lip:counts_lemma}
then gives
\[
  \mathbb P_{\otimes^n}\{\mathcal E_n^{\mathrm{vis}}(q_n)^c\}
  \leq 2(M_n^{\mathrm{vis}})^d
       \exp(-\underline p\,nR^d/8)
  \leq n^{-A-14}
\]
for sufficiently large $n$. 

On $\mathcal E_n^{\mathrm{vis}}(q_n)$, Lemma~\ref{lip:means_lemma}
bounds the conditional probability of
$\mathcal C_{M_n^{\mathrm{vis}},n}^c(q_n)$ in \eqref{lip:means_event} by
\[
  2(M_n^{\mathrm{vis}})^d
  \exp\left(-\frac{\underline p\,nR^dq_n^2}{1024\sigma^2}\right)
  \leq 2n\exp\left(-\frac{c\,nq_n^{d+2}}{\sigma^2}\right).
\]
For $d=2$, $nq_n^{d+2}=C_{A,\delta}^4\log n$, so the last bound is at
most $n^{-A-14}$ when $C_{A,\delta}$ is sufficiently large. For $d\geq3$,
$nq_n^{d+2}=C_{A,\delta}^{d+2}n^{(d-2)/(2d)}$, and the same bound holds
for sufficiently large $n$. 

Let $\mathcal H_n$ denote the event on which \eqref{eq:mainbound} holds
for every nonempty cell in $\mathcal Q_{M_n^{\mathrm{vis}}}$ with
$t_n=(A+14)\log n$. Applying Lemma~\ref{lem:local_process_lip} on each
$\overline Q$ and taking a union bound gives
$\mathbb P_{\otimes^n}(\mathcal H_n^c\mid\mathfrak X_n)
\leq (M_n^{\mathrm{vis}})^de^{-t_n}\leq n^{-A-13}$.
On $\mathcal E_n^{\mathrm{vis}}(q_n)\cap\mathcal H_n$, substituting the
bounds on $R$ and $N_Q$ into \eqref{eq:mainbound} yields
\begin{equation}\label{eq:cell_wise_bound}
  \frac{M_Q(\xi)}{n}
  \leq
  \begin{cases}
    H_A q_n^2\sqrt{\log n/n}, & d=2,\\[2pt]
    H_A q_n^d n^{-1/d}, & d\geq3,
  \end{cases}
  \qquad Q\in\mathcal Q_{M_n^{\mathrm{vis}}}.
\end{equation}
Indeed, for $d=2$, the two terms in braces in \eqref{eq:mainbound} are
bounded by a constant times $\sqrt{N_Q\log n}$. For $d\geq3$,
the lower count bound $N_Q\geq cC_{A,\delta}^d\sqrt n$ implies
$\sqrt{N_Qt_n}\leq N_Q^{1-1/d}$ uniformly over the cells for sufficiently
large $n$. The constant $H_A$ can be chosen independently of $C_{A,\delta}$.

\paragraph{Verifying (\ref{eq:remain_1})} 

The function $[v_{n,f}]_+$ is nonnegative and $2L$-Lipschitz, with value
$t_f\geq q_n/4$ at $x_f$. On $\mathcal E_n^{\mathrm{vis}}(q_n)$,
Lemma~\ref{lip:visibility_lemma} therefore gives (\ref{eq:remain_1}). 

\paragraph{Verifying (\ref{eq:remain_2})}

Recall that a cell $Q$ is active if $[v_{n,f}(X_i)]_+>0$ for some $i\in\mathcal I_Q$. By the support bound following \eqref{eq:thisbound}, every active cell must meet the Euclidean ball centered at $x_f$ with radius $q_n/(2\delta)$. The projection of this ball onto each coordinate axis has length $q_n/\delta$ and meets at most $q_n/(\delta R)+3$ grid intervals. Thus, the number of active cells is at most $(64L\sqrt d/\delta+3)^d$, which is a constant. 

For each active cell, set $m_Q(f)=\min_{x\in\overline Q}[v_{n,f}(x)]_+$.
The restriction of $[v_{n,f}]_+-m_Q(f)$ to $\overline Q$ belongs to
$\mathcal W(Q)$ in \eqref{eq:W}. Thus, on
$\mathcal E_n^{\mathrm{vis}}(q_n)\cap
 \mathcal C_{M_n^{\mathrm{vis}},n}(q_n)\cap\mathcal H_n$,
\[
  \left|\frac1n\sum_{i\in\mathcal I_Q}\xi_i[v_{n,f}(X_i)]_+\right|
  \leq \frac{q_n}{16}\frac{N_Q}{n}m_Q(f)+\frac{M_Q(\xi)}{n}
  \leq \frac{q_n}{16}P_n\bigl([v_{n,f}]_+\mathbf 1_Q\bigr)
       +\frac{M_Q(\xi)}{n}.
\]
where the last inequality uses $m_Q(f)\leq[v_{n,f}(X_i)]_+$ for every
$i\in\mathcal I_Q$. Summing over the bounded number of active cells
and using (\ref{eq:cell_wise_bound}) gives
\[
  \bigl|\langle\xi,[v_{n,f}]_+\rangle_n\bigr|
  \leq \frac{q_n}{16}P_n([v_{n,f}]_+)
       +H_{A,\delta}'q_n^d(\rho_{n,d}^{\mathrm{mar}})^2.
\]
By the lower bound on $P_n([v_{n,f}]_+)$, the last term is at most
$(q_n/16)P_n([v_{n,f}]_+)$ whenever
$C_{A,\delta}^2\geq16H_{A,\delta}'/c_1$. This verifies
\eqref{eq:remain_2} on the same event for every bad function.

The joint event has probability at least
$1-2n^{-A-14}-n^{-A-13}\geq1-n^{-A}$ by the design bound and the two
conditional failure bounds. On this event,
\eqref{eq:detectability_suff_lip} and \eqref{eq:eve_suff_lip} give
$d_{T,\alpha_n}(u_n,h_\delta;L_\infty)\geq c_2q_n^{d+2}/4>0$ and
$Z_{T,\alpha_n}(u_n,h_\delta;L_\infty)\leq0$. The deterministic argument
in the proof of Theorem~\ref{theo:general_loss} therefore excludes every
global LSE from $\mathcal B(u_n,h_\delta;L_\infty)$. By the triangle inequality,
\[
  \|\hat f_n-f^*\|_\infty
  \leq u_n+\|h_\delta-f^*\|_\infty
  =2a_{\infty,L-\delta}(f^*)+C_{A,\delta}\rho_{n,d}^{\mathrm{mar}},
\]
as claimed.

\subsection{Proof of Theorem~\ref{lb:main}}\label{proof:lb:main}

We prove the lower bound for $0\leq\delta\leq\delta_0$, with $\delta_0$ specified below. Existence of a global LSE follows from Section~\ref{proof:Existence}.

\subsubsection{Construction of the true regression function}\label{proof_lower_setting}

Let $M_n=\lceil n^{1/d}\rceil$, $b_n=M_n^{-1}$, and $m_n=\lceil Kb_n^{-1/2}\rceil$, where $K\geq 1$ will be chosen later. Define
\begin{equation}\label{lb:truth}
  f^*_{n,\delta}(x)=(L-\delta)\operatorname{dist}(x_1,m_n^{-1}\mathbb Z),
  \qquad
  a_{n,\delta}\triangleq\|f^*_{n,\delta}\|_\infty =\frac{L-\delta}{2m_n}, 
\end{equation}
where $\operatorname{dist}(x_1,m_n^{-1}\mathbb Z)$ denotes the distance from the first coordinate $x_1$ of $x$ to the nearest grid point in $m_n^{-1}\mathbb Z$. Since $x_1\in[0,1]$, we have $\operatorname{dist}(x_1,m_n^{-1}\mathbb Z) = \min_{j=0,\ldots,m_n}|x_1-j/m_n|$. Since $\operatorname{dist}(x_1,m_n^{-1}\mathbb Z)$ is a $1$-Lipschitz function of $x$, $f^*_{n,\delta}\in\mathcal{F}_{\mathrm{Lip}}(L-\delta)$. The ceiling
bounds give $\tfrac12 n^{-1/d}\leq b_n\leq n^{-1/d}$ and
$Kb_n^{-1/2}\leq m_n\leq 2Kb_n^{-1/2}$. In particular, for
$0\leq\delta\leq L/2$,
\begin{equation}\label{lb:scale_bounds}
  \frac{L}{8K}\sqrt{b_n}\leq a_{n,\delta}\leq\frac{L}{2K}\sqrt{b_n}.
\end{equation}

For $0<\eta\leq 1$, let $\mathcal F_{n,\delta} =\{f\in\mathcal F_{\mathrm{Lip}}(L): \|f-f^*_{n,\delta}\|_\infty\leq\eta a_{n,\delta}\}$. For any $f\in\mathcal F_{n,\delta}$, set $v=f-f^*_{n,\delta}$. Then, $\operatorname{Lip}(v)\leq2L$, and $\|v\|_\infty\leq \eta a_{n,\delta}$. We next bound the gradient energy of $v$. For each $j\in \{0,\ldots,m_n-1 \}$, the derivative in the first
coordinate is
\begin{equation}\label{eq:partial_1}
\partial_1 f^*_{n,\delta}(x)=
\begin{cases}
L-\delta, & \frac{j}{m_n}<x_1<\frac{j+1/2}{m_n},\\
-(L-\delta), & \frac{j+1/2}{m_n}<x_1<\frac{j+1}{m_n}.
\end{cases}
\end{equation}
The partial derivatives of $f^*_{n,\delta}$ in other coordinates vanish. Since $v$ is absolutely continuous along each coordinate line, integration over $x_1$ and then over $x'=(x_2,\ldots,x_d)$ gives
\begin{equation*}
\begin{split}
     & \int_{[0,1]^d}\langle\nabla f^*_{n,\delta},\nabla v\rangle\,dx\\
     & \quad =(L-\delta)\int_{[0,1]^{d-1}}\sum_{j=0}^{m_n-1}
      \left\{2v\left(\frac{j+1/2}{m_n},x'\right)
      -v\left(\frac{j}{m_n},x'\right)
      -v\left(\frac{j+1}{m_n},x'\right)\right\}dx'\\
      & \quad \geq -4(L-\delta)m_n\|v\|_\infty  \geq -2\eta(L-\delta)^2, 
\end{split}
\end{equation*}
where the equality follows from (\ref{eq:partial_1}), the last inequality follows from $\|v\|_\infty\leq \eta a_{n,\delta}$, and $a_{n,\delta}$ is defined in (\ref{lb:truth}). Using $\|\nabla f(x)\|\leq L$ almost everywhere and $\|\nabla f^*_{n,\delta}(x)\|=L-\delta$ almost everywhere, we obtain
\begin{equation}\label{lb:energy_bound}
\begin{aligned}
  \int_{[0,1]^d}\|\nabla v\|^2\,dx
  &=\int_{[0,1]^d}\|\nabla f\|^2\,dx-(L-\delta)^2
    -2\int_{[0,1]^d}\langle\nabla f^*_{n,\delta},\nabla v\rangle\,dx\\
  &\leq L^2-(L-\delta)^2+4\eta(L-\delta)^2
  \leq 2L\delta+4L^2\eta, 
\end{aligned}
\end{equation}
where $v=f-f^*_{n,\delta}$ and $f\in\mathcal F_{n,\delta}$. 

\subsubsection{An upper bound on the empirical improvement near the truth}

For $z\in\mathbb R^n$, write $\langle z,f\rangle_n=n^{-1}\sum_{i=1}^n z_i f(X_i)$. Define $\mathcal M_n(z)=\sup_{f\in\mathcal F_{n,\delta}}\langle z,f\rangle_n$. Let $g=(g_1,\ldots,g_n)^\top$ consist of independent standard Gaussian variables independent of the design. Assume for now that $2\delta/L+4\eta\leq\varepsilon_0$ for some $0<\varepsilon_0\leq1$.

For $v=f-f^*_{n,\delta}$ with $f\in\mathcal F_{n,\delta}$, let $a_k$ be its coefficients in the cosine basis \eqref{eq:cosine_basis} and $v_\tau$ its Gaussian smoothing \eqref{eq:smooth} with smoothing parameter $0<\tau\leq1$. The identity in \eqref{eq:Lip_repre} and the smoothing formulas \eqref{eq:smootherror}--\eqref{eq:smoothexpansion} apply here by taking $Q=[0,1]^d$ and, if necessary, subtracting $\min_{[0,1]^d}v$. Subtracting a constant changes only $a_0$ and leaves the smoothing error in (\ref{eq:smootherror}) unchanged. Thus $\sum_{k\neq0}\pi^2\|k\|^2a_k^2\leq L^2\varepsilon_0$ by \eqref{lb:energy_bound}, and $\|v-v_\tau\|_\infty\leq2L\sqrt d\,\tau$. Write $B_k=n^{-1}\sum_{i=1}^n g_i\varphi_k(X_i)$, where $\varphi_k$ is the cosine basis defined in \eqref{eq:cosine_basis}.
The decomposition \eqref{eq:decomp} and the Cauchy--Schwarz bound \eqref{eq:weightedCS} give
\begin{equation}\label{eq:this_bound}
  |\langle g,v\rangle_n|
  \leq \eta a_{n,\delta}|B_0|
       +L\sqrt{\varepsilon_0}
         \left(\sum_{k\neq0}
         \frac{e^{-\pi^2\tau^2\|k\|^2}}{\pi^2\|k\|^2}B_k^2\right)^{1/2}
       +\frac{2L\sqrt d\,\tau}{n}\sum_{i=1}^n|g_i|.
\end{equation}
Note that the upper bound (\ref{eq:this_bound}) is independent of $f$. Conditional on $\mathfrak X_n$, we have
$\mathbb E_g B_k^2=n^{-2}\sum_i\varphi_k(X_i)^2\leq2^d/n$ and
$\mathbb E_g|B_0|\leq n^{-1/2}$. Also, $\mathcal M_n(g)=\langle g,f^*_{n,\delta}\rangle_n+
\sup_{f\in\mathcal F_{n,\delta}}\langle g,f-f^*_{n,\delta}\rangle_n$, where the first term has conditional mean zero. Hence, using
$S_d(\tau)\leq C_d\tau^{2-d}$ from \eqref{eq:Sdbound} for $d\geq3$,
\begin{equation}\label{eq:last_two}
  \mathbb E_g\{\mathcal M_n(g)\mid\mathfrak X_n\}
  \leq C_d\left\{\frac{\eta a_{n,\delta}}{\sqrt n}
    +L\sqrt{\frac{\varepsilon_0}{n}}\,\tau^{1-d/2}
    +L\tau\right\}.
\end{equation}
Taking $\tau=(\varepsilon_0/n)^{1/d}$ makes the last two terms in (\ref{eq:last_two}) equal to $L(\varepsilon_0/n)^{1/d}$. Moreover, by Cauchy--Schwarz inequality and $\sup_{f\in\mathcal F_{n,\delta}}\|f\|_\infty\leq(1+\eta)a_{n,\delta}$, the map $\mathcal M_n$ is $(1+\eta)a_{n,\delta}/\sqrt n$-Lipschitz in Euclidean norm. Gaussian concentration, as in the proof of Step~3 of Lemma~\ref{lem:local_process_lip}, thus gives, for $t\geq1$,
\begin{equation}\label{lb:near_multiplier}
  \mathcal M_n(\xi)
  \leq C_d\sigma L\varepsilon_0^{1/d}n^{-1/d}
       +C_d'\sigma a_{n,\delta}\sqrt{t/n}
\end{equation}
with conditional probability at least $1-e^{-t}$ given $\mathfrak X_n$, where $C_d,C_d'$ depend only on $d$, and $\xi$ has conditional distribution $\sigma g$.

Define the improvement in empirical squared loss relative to zero by
$\mathcal J_n(f)\triangleq P_nY^2-P_n[Y-f(X)]^2$. Since
$Y_i=f^*_{n,\delta}(X_i)+\xi_i$, expanding the squared loss gives
$\mathcal J_n(f)=\|f^*_{n,\delta}\|_{n,2}^2
-\|f-f^*_{n,\delta}\|_{n,2}^2+2\langle\xi,f\rangle_n$.
Consequently, on the event in \eqref{lb:near_multiplier},
\begin{equation}\label{lb:near_objective_bound}
  \sup_{f\in\mathcal F_{n,\delta}}\mathcal J_n(f)
  \leq a_{n,\delta}^2+2C_d\sigma L\varepsilon_0^{1/d}n^{-1/d}
       +2C_d'\sigma a_{n,\delta}\sqrt{t/n}, 
\end{equation}
where the order of $a_{n,\delta}$ is given in (\ref{lb:scale_bounds}). 

\subsubsection{A feasible competitor with larger empirical improvement}

Let $\mathcal Q_{M_n}$ denote the regular partition of $[0,1]^d$ into $M_n^d$ cells of side length $b_n$, where $M_n=\lceil n^{1/d}\rceil$ and $b_n=M_n^{-1}$ as defined in Section~\ref{proof_lower_setting}. For each cell $Q$ with center $x_Q$, define $Q^{\mathrm{cen}}=\{x:\|x-x_Q\|_\infty\leq b_n/4\}$. We call $Q$ good if it contains exactly one design point and that point lies in $Q^{\mathrm{cen}}$. Write $\mathcal Q_n^{\mathrm{good}}$ for the good cells, $N_n^{\mathrm{good}}$ for the number of good cells, and $i_Q$ for the index of the observation in a good cell $Q$.

The probability that $Q$ is good equals $n\mathbb P_X(Q^{\mathrm{cen}})\{1-\mathbb P_X(Q)\}^{n-1}$.
The density bounds give $\mathbb P_X(Q^{\mathrm{cen}})\geq\underline p\,2^{-d}b_n^d$ and $\mathbb P_X(Q)\leq\overline p b_n^d\leq\overline p/n$. Thus, for $n\geq2\overline p$, $\{1-\mathbb P_X(Q)\}^{n-1}\geq e^{-2\overline p}$, by $\log(1-u)\geq-2u$ for $0\leq u\leq1/2$. Summing over the cells gives $\mathbb E_{\otimes^n}N_n^{\mathrm{good}}\geq\gamma n$ with $\gamma=\underline p\,2^{-d}e^{-2\overline p}>0$.
The number of good cells $N_n^{\mathrm{good}}$ is a function of the $n$ independent design
vectors $X_1,\ldots,X_n$. Specifically, write $N_n^{\mathrm{good}}=H(X_1,\ldots,X_n)$, where, for
$(x_1,\ldots,x_n)\in([0,1]^d)^n$,
\[
  H(x_1,\ldots,x_n)
  =\sum_{Q\in\mathcal Q_{M_n}}
  \mathbf 1\left\{
    \sum_{j=1}^n\mathbf 1\{x_j\in Q\}=1,\quad
    \sum_{j=1}^n\mathbf 1\{x_j\in Q^{\mathrm{cen}}\}=1
  \right\}.
\]
Replacing $x_i$ by $x_i'$ can change only the indicators for the cell containing $x_i$ and the cell containing $x_i'$. Each indicator changes by at most one, so the absolute change in $H$ is at most two. Thus, McDiarmid's bounded differences inequality gives 
\begin{equation}\label{lb:good_cell_probability}
  \mathbb P_{\otimes^n}\{N_n^{\mathrm{good}}<\gamma n/2\}
  \leq \exp(-\gamma^2 n/8).
\end{equation}

For each cell, set $\psi_Q(x)=L[b_n/2-\|x-x_Q\|_\infty]_+$, and define the competitor 
\begin{equation}\label{lb:tent}
  f_n^\dagger(x)=\sum_{Q\in\mathcal Q_n^{\mathrm{good}}}
    \operatorname{sign}(\xi_{i_Q})\psi_Q(x).
\end{equation}
Each $\psi_Q$ is $L$-Lipschitz in Euclidean norm and vanishes on the boundary of $Q$ and outside $Q$. Hence, $f_n^\dagger$ is $L$-Lipschitz on the closure of each cell, and it is globally $L$-Lipschitz with $\|f_n^\dagger\|_\infty\leq Lb_n/2$. In addition, $\psi_Q(X_{i_Q})\geq Lb_n/4$ for every good cell.

Given the design $\mathfrak{X}_n$, the errors $\xi_{i_Q}$ selected by the good cells are distinct and independent. Each has absolute value at least $\sigma/2$ with probability at least $1/2$, since for $G\sim N(0,1)$, $\mathbb P(|G|<1/2)\leq1/\sqrt{2\pi}$. The binomial lower tail bound (\ref{eq:binomial_tails}) used in the proof of Lemma~\ref{lip:counts_lemma} shows that at least $N_n^{\mathrm{good}}/4$ of the selected errors have absolute value at least $\sigma/2$ except with conditional probability at most $e^{-N_n^{\mathrm{good}}/16}$. Combining this event with
$N_n^{\mathrm{good}}\geq\gamma n/2$, we have
\begin{equation*}
  \langle\xi,f_n^\dagger\rangle_n
  =\frac1n\sum_{Q\in\mathcal Q_n^{\mathrm{good}}}
    |\xi_{i_Q}|\psi_Q(X_{i_Q})
  \geq\frac{Lb_n}{4n}\frac{\sigma N_n^{\mathrm{good}}}{8}
  \geq \kappa\sigma Lb_n,\qquad \kappa=\gamma/64.
\end{equation*}
By \eqref{lb:good_cell_probability} and the conditional binomial bound, this joint event has failure probability at most $e^{-\gamma^2n/8}+e^{-\gamma n/32}$. On the same event, expanding
$\mathcal J_n(f_n^\dagger)$ and using the sup-norm bounds on
$f^*_{n,\delta}$ and $f_n^\dagger$ gives
\begin{equation}\label{lb:competitor_objective}
  \mathcal J_n(f_n^\dagger)
  \geq 2\kappa\sigma Lb_n-a_{n,\delta}Lb_n-\frac{L^2b_n^2}{4}
  \geq\kappa\sigma Lb_n
\end{equation}
for all sufficiently large $n$, since
$a_{n,\delta}+Lb_n/4\to0$ uniformly in $\delta\in[0,L/2]$. 

\subsubsection{Comparison of empirical squared losses}

Fix the constants
\begin{equation*}
  \varepsilon_0=\min\{1/8,(\kappa/(64C_d))^d\},\qquad
  \eta=\varepsilon_0/8,\qquad
  \delta_0=L\varepsilon_0/4,\qquad
  K=\max\{1,\sqrt{4L/(\kappa\sigma)}\}.
\end{equation*}
For $0\leq\delta\leq\delta_0$, we have $2\delta/L+4\eta\leq\varepsilon_0$.
The choices of $K$ and $\varepsilon_0$ ensure that the first two terms
in \eqref{lb:near_objective_bound} are each at most
$\kappa\sigma Lb_n/16$, by \eqref{lb:scale_bounds} and
$n^{-1/d}\leq2b_n$. Take $t=(A+3)\log n$. By \eqref{lb:scale_bounds},
the last term in \eqref{lb:near_objective_bound}, divided by
$\sigma Lb_n$, is at most $(C_d'/K)\sqrt{t/(nb_n)}$, which tends to
zero. Hence this last term is at most $\kappa\sigma Lb_n/8$ for
sufficiently large $n$.

The joint event in \eqref{lb:near_objective_bound} and
\eqref{lb:competitor_objective} has probability at least
$1-n^{-A-3}-e^{-\gamma^2n/8}-e^{-\gamma n/32}\geq1-n^{-A}$
for sufficiently large $n$. On that event,
\[
  \sup_{f\in\mathcal F_{n,\delta}}\mathcal J_n(f)
  \leq \frac{\kappa\sigma Lb_n}{4}
  <\mathcal J_n(f_n^\dagger).
\]
Since every global LSE maximizes $\mathcal J_n$ over
$\mathcal F_{\mathrm{Lip}}(L)$, this strict inequality excludes all
global LSEs from $\mathcal F_{n,\delta}$. Therefore, by
\eqref{lb:scale_bounds},
\[
  \|\hat f_n-f^*_{n,\delta}\|_\infty
  >\eta a_{n,\delta}
  \geq\frac{\eta L}{8K\sqrt{2}}\,n^{-1/(2d)}.
\]
The constants and the starting sample size can be chosen uniformly
over $\delta\in[0,\delta_0]$, and $f^*_{n,\delta}$ does not depend on $A$.

\subsection{Technical lemmas}\label{proof:theo:Lipschitz:lemmas}

\subsubsection{Multiplier supremum bounds}

\paragraph{Unimodal vectors}

Let $\mathcal U_n$ be the set of vectors $b\in\mathbb R^n$ for which $b_1\le\cdots\le b_m\ge\cdots\ge b_n$ for some $m\in\{1,\ldots,n\}$. Write $\mathcal U_n^+=\mathcal U_n\cap[0,\infty)^n$. 

\begin{lemma}[Multiplier bound for unimodal vectors]\label{lem:unimodal}
Let $\xi_1,\ldots,\xi_n$ be independent, mean-zero, $\sigma$-sub-Gaussian random variables. There is a universal constant $C>0$ such that, for every $t\ge1$,
\begin{equation*}
\mathbb P\left\{\sup_{b\in\mathcal U_n^+\setminus\{0\}} \frac{|\langle \xi,b\rangle|}{\|b\|_2} \le C\sigma\sqrt{\log(en)+t} \right\}\ge1-e^{-t}, 
\end{equation*}
where $\xi = (\xi_1, \ldots, \xi_n)^{\top}$, $b = (b_1 ,\ldots, b_n)^{\top}$, $\| \cdot \|_2$ and $\langle \cdot, \cdot\rangle$ denote the Euclidean norm and inner product in $\mathbb{R}^n$. The same bound holds conditionally on $\mathfrak X_n$ for the errors ordered by the design points $X_{(1)}\le\cdots\le X_{(n)}$, provided the sub-Gaussian assumptions hold conditionally on $\mathfrak X_n$. 
\end{lemma}

\begin{proof}[Proof of Lemma~\ref{lem:unimodal}]
This lemma is a direct consequence of Corollary 5.1 of \cite{Flammarion2019}. It can also be derived by combining bounds from isotonic regression \citep[see, e.g.,][]{Zhang2002, Chatterjee2015isotonic, Bellec2018Sharp, Chatterjee2019} with a comparison argument for sub-Gaussian processes. 

We first recall Corollary 5.1 of \cite{Flammarion2019}. Let $y=\mu+z\in\mathbb R^n$, where $\mu$ is fixed, and $z$ is a centered sub-Gaussian vector with the sub-Gaussian parameter $\sigma^2$, meaning that $\mathbb E\exp(\langle u,z\rangle)\le\exp(\sigma^2\|u\|_2^2/2)$ for every $u\in\mathbb R^n$. Let $\hat b(y)$ be a least-squares fit of $y$ over $\mathcal U_n$, and let $k(b)$ denote the number of different elements of $b$. After multiplying (5.1) of \cite{Flammarion2019} by $n$, we have 
\begin{equation*}
\|\hat b(y)-\mu\|_2^2 \le C\left\{ \inf_{b\in\mathcal U_n} \left[\|b-\mu\|_2^2+\sigma^2 k(b)\log\!\left(\frac{en}{k(b)}\right)\right] +\alpha\sigma^2\log n
\right\}
\end{equation*}
with probability at least $1-n^{-\alpha}$, where \(n\ge2\) and \(\alpha\ge1\). Taking $\mu=0$ and $b=0$, for which $k(0)=1$, we have 
\begin{equation}\label{eq:neih_1}
\|\hat b(z)\|_2^2\le C\sigma^2\{\log(en)+\alpha\log n\}
\end{equation}
with the same probability. 

To connect the risk bound (\ref{eq:neih_1}) to the multiplier supremum in Lemma~\ref{lem:unimodal}, let $\hat{b}(z)$ be any least-squares fit of $z$ over $\mathcal{U}_n$. Since $\mathcal{U}_n$ is closed under nonnegative scaling, it is the union of the rays $\{rb:r\geq0\}$ indexed by $b\in\mathcal{U}_n$ with $\|b\|_2=1$. On each such ray,
\begin{equation}\label{eq:ls_objective}
  \|z-rb\|_2^2=\|z\|_2^2-2r\langle z,b\rangle+r^2.
\end{equation}
The minimizing radius of (\ref{eq:ls_objective}) is $[\langle z,b\rangle]_+$, and the corresponding loss is $\|z\|_2^2-[\langle z,b\rangle]_+^2$. Hence, minimizing over $\mathcal{U}_n$ selects a ray with the largest minimizing radius. On the same ray, the maximum of $\langle z,rb\rangle$ over $0\leq r\leq1$ is also $[\langle z,b\rangle]_+$. It follows that
\begin{equation*}
  \|\hat b(z)\|_2
  =\max_{\substack{b\in\mathcal U_n\\\|b\|_2=1}}[\langle z,b\rangle]_+
  =\sup_{\substack{b\in\mathcal U_n\\\|b\|_2\leq1}}\langle z,b\rangle.
\end{equation*}
Since $\mathcal U_n^+\subseteq\mathcal U_n$, normalizing each nonzero $b\in\mathcal U_n^+$ and applying this identity to $\xi$ and $-\xi$ yields
\begin{equation*}
  \sup_{b\in\mathcal U_n^+\setminus\{0\}}
  \frac{|\langle\xi,b\rangle|}{\|b\|_2}
  \leq \max\{\|\hat b(\xi)\|_2,\|\hat b(-\xi)\|_2\}.
\end{equation*}
Applying (\ref{eq:neih_1}) to $\xi$ and $-\xi$ with $\alpha=\max\{1,(t+\log 2)/\log n\}$, we obtain, with conditional probability at least $1-2n^{-\alpha}\ge 1-e^{-t}$ given the design,
\begin{equation}\label{eq:what_event}
\max\{\|\hat b(\xi)\|_2^2,\|\hat b(-\xi)\|_2^2\}
\le C\sigma^2\{\log(en)+\alpha\log n\}.
\end{equation}
On this event (\ref{eq:what_event}), since $\log(en)+\alpha\log n\le 2\{\log(en)+t\}$, we have
\begin{equation*}
\sup_{b\in\mathcal U_n^+\setminus\{0\}} \frac{|\langle\xi,b\rangle|}{\|b\|_2} \le \max\{\|\hat b(\xi)\|_2,\|\hat b(-\xi)\|_2\} \le C\sigma\sqrt{\log(en)+t}.
\end{equation*}

\end{proof}

\paragraph{Lipschitz functions on a cell}

Let $Q=\prod_{j=1}^d[b_j,b_j+R]\subset\mathbb{R}^d$ be a closed cube of side length $R>0$ in $\mathbb{R}^d$. Recall the definition $\mathfrak{X}_n=\sigma(X_1,\ldots,X_n)$. Define $\mathcal{I}_Q\triangleq\{i:X_i\in Q\}$ and $N_Q\triangleq|\mathcal{I}_Q|$. Define the Lipschitz function class on $Q$: 
\begin{equation}\label{eq:W} 
\mathcal{W}(Q)\triangleq\left\{w:Q\to\mathbb{R}:\ |w(x)-w(z)|\leq 2L\|x-z\|\ \text{for all }x,z\in  Q,\quad \min_{ Q}w=0\right\}, 
\end{equation}
where $\|\cdot \|$ is Euclidean norm, and the function in $\mathcal{W}(Q)$ is continuous, nonnegative, and satisfies $\|w\|_\infty\leq 2L\sqrt d R$. For a real vector $z=(z_i)_{i\in\mathcal{I}_Q}$, define 
\begin{equation}\label{eq:process}
 M_Q(z)=\sup_{w\in\mathcal W(Q)}\left|\sum_{i\in\mathcal{I}_Q}z_iw(X_i)\right|.
\end{equation}
Then, we have the following upper bound on the supremum of the sub-Gaussian process. 

\begin{lemma}[Local multiplier bound]\label{lem:local_process_lip}
  Suppose that conditionally on $\mathfrak{X}_n$, the errors in $\xi = (\xi_1, \ldots, \xi_n)$ are independent and sub-Gaussian: $\mathbb{E}\{e^{\lambda\xi_i}|\mathfrak{X}_n\}\leq e^{\sigma^2\lambda^2/2}$ for any $\lambda\in\mathbb{R}$ and $i\in\mathcal{I}_Q$. Then, there exists a constant $C_d >0 $ depending only on $d$ such that with the conditional probability at least $1 - e^{-t}$ on $\mathfrak{X}_n$, 
  \begin{equation}\label{eq:mainbound}
    M_Q(\xi)\leq C_d\sigma LR\left\{A_d(N_Q)+\sqrt{N_Qt}\right\}, 
  \end{equation}
  where
\begin{equation}\label{eq:Ad}
A_d(N)\triangleq\begin{cases}
\sqrt N,&d=1,\\
\sqrt{N\log(eN)},&d=2,\\
N^{1-1/d},&d\ge3.
\end{cases}
\end{equation}
\end{lemma}

\begin{proof}[Proof of Lemma~\ref{lem:local_process_lip}]

The proof of this lemma is divided into several steps. 

\noindent\textsc{\underline{Step 1: Cosine expansion and approximation.}} Define the orthonormal cosine basis on $[0, 1]^d$ as 
\begin{equation}\label{eq:cosine_basis}
  \varphi_k(x) = \prod_{j=1}^d c_{k_j}\cos(\pi k_j x_j), \quad k = (k_1, \ldots, k_d) \in \mathbb{N}_0^d, \quad x = (x_1, \ldots, x_d)^{\top} \in [0, 1]^d,
\end{equation}
where $c_0=1$, and $c_m=\sqrt{2}$ for $m \geq 1$. It is immediate to verify that the system in (\ref{eq:cosine_basis}) is complete in $L_2([0, 1]^d)$ and that $\sup_{x \in [0, 1]^d}|\varphi_k(x)| \leq 2^{d/2}$. 

We study the representation of Lipschitz functions in terms of the system (\ref{eq:cosine_basis}). Let $b=(b_1,\ldots,b_d)^{\top}$. For any function $w \in \mathcal{W}(Q)$, define the rescaled function $v(u) = w(b + Ru)$, $u \in [0, 1]^d$, which satisfies $\Lip(v) \leq 2LR$ and $\| v \|_{\infty} \leq 2L\sqrt{d}R$. Let $\nabla v = (\partial_1 v, \ldots, \partial_d v )^{\top}$ denote the weak derivative of $v$, and $a_k = \int_{[0, 1]^d} v(x)\varphi_k(x) dx$. Then, we have 
\begin{equation}\label{eq:Lip_repre}
\sum_{k \neq 0}\pi^2\|k\|^2 a_k^2 =\int_{[0,1]^d}\|\nabla v(x)\|^2 dx \leq 4L^2R^2, 
\end{equation}
where the equality follows from an integration by parts and Parseval's identity, and the inequality follows from the $2LR$-Lipschitz continuity of $v$, which implies $\|\nabla v(x)\|\leq 2LR$ almost everywhere on $[0,1]^d$. 

Note that the rescaled function $v$ is defined on $[0, 1]^d$. We define its periodic extension to $\mathbb{R}^d$ by  
\begin{equation}\label{eq:reflect}
Ev(x)=v(r(x_1),\ldots,r(x_d)),\qquad x\in \mathbb{R}^d, 
\end{equation}
where $r(t)=\operatorname{dist}(t,2\mathbb Z)$. Therefore, $Ev$ is still a $2LR$-Lipschitz function. 

Let $Z\sim N(0,I_d)$ and $0<\varepsilon\le1$. Define the Gaussian smoothing of $v$ as 
\begin{equation}\label{eq:smooth}
v_\varepsilon(u)=\mathbb{E}_Z[Ev(u+\varepsilon Z)] =\int_{\mathbb{R}^d}Ev(u+z)\frac{e^{-\|z\|^2/(2\varepsilon^2)}}{(2\pi\varepsilon^2)^{d/2}}dz, \qquad u\in [0, 1]^d.
\end{equation}
For each $u\in[0,1]^d$, we have
\begin{equation*}
\begin{aligned}
|v_\varepsilon(u)-v(u)| &=\left|\mathbb{E}_Z\{Ev(u+\varepsilon Z)-Ev(u)\}\right|\leq \mathbb{E}_Z|Ev(u+\varepsilon Z)-Ev(u)|\\
&\leq 2LR \varepsilon \mathbb{E}_Z\|Z\| \leq 2LR \varepsilon\{\mathbb{E}_Z\|Z\|^2\}^{1/2}
=2LR\sqrt{d}\varepsilon, 
\end{aligned}
\end{equation*}
where the second inequality follows from the Lipschitz continuity of $Ev$, and the last equality follows from $\mathbb{E}_Z\|Z\|^2=\sum_{j=1}^d\mathbb{E} Z_j^2=d$. Thus, we obtain the following uniform approximation error bound for $v_\varepsilon$: 
\begin{equation}\label{eq:smootherror}
  \| v_\varepsilon-v \|_{\infty} \leq  2L\sqrt{d}R\varepsilon. 
\end{equation}
It can also be verified that 
\begin{equation}\label{eq:smoothexpansion}
v_\varepsilon(u)=\sum_{k\in\mathbb{N}_0^d}a_ke^{-\pi^2\varepsilon^2\|k\|^2/2}\varphi_k(u), \qquad u \in [0, 1]^d.
\end{equation}

\noindent\textsc{\underline{Step 2: The expected Gaussian supremum.}} Let $g=(g_1,\ldots,g_n)^{\top}$ consist of independent standard Gaussian variables independent of the design. For any $i \in \mathcal{I}_Q$, define $U_i=(X_i-b)/R\in [0, 1]^d$. Then, we have 
\begin{equation}\label{eq:decomp}
  \sum_{i\in \mathcal{I}_Q}g_iw(X_i) = \sum_{i\in \mathcal{I}_Q}g_iv(U_i) = a_0 B_0 +\sum_{k\neq 0}a_ke^{-\pi^2\varepsilon^2\|k\|^2/2}B_k +\sum_{i\in\mathcal{I}_Q}g_i\{v(U_i)-v_\varepsilon(U_i)\}, 
\end{equation}
where $B_k=\sum_{i\in\mathcal{I}_Q}g_i\varphi_k(U_i)$ denotes the unnormalized sum for $k\in\mathbb{N}_0^d$. 

The first term in (\ref{eq:decomp}) can be upper bounded by 
\begin{equation}\label{eq:decomp_term_1}
  \left| a_0 B_0 \right| \leq \| v \|_{\infty} \left|  \sum_{i\in\mathcal{I}_Q}g_i \right| \leq 2L\sqrt{d}R  \left|  \sum_{i\in\mathcal{I}_Q}g_i \right|. 
\end{equation}
Based on the Cauchy-Schwarz inequality, the second term in (\ref{eq:decomp}) is upper bounded by 
\begin{equation}\label{eq:weightedCS}
  \begin{split}
     \left|  \sum_{k\neq 0}a_ke^{-\pi^2\varepsilon^2\|k\|^2/2}B_k \right| & \leq \left(\sum_{k\neq 0}\pi^2\|k\|^2a_k^2\right)^{1/2} \times \left(\sum_{k\neq 0}\frac{e^{-\pi^2\varepsilon^2\|k\|^2}}{\pi^2\|k\|^2}B_k^2\right)^{1/2}\\
       & \leq 2LR\left(\sum_{k\neq 0}\frac{e^{-\pi^2\varepsilon^2\|k\|^2}}{\pi^2\|k\|^2}B_k^2\right)^{1/2}, 
  \end{split}
\end{equation}
where the second inequality follows from (\ref{eq:Lip_repre}). Using (\ref{eq:smootherror}), the third term in (\ref{eq:decomp}) can be upper bounded by 
\begin{equation}\label{eq:decomp_term_3}
  \left| \sum_{i\in\mathcal{I}_Q}g_i\{v(U_i)-v_\varepsilon(U_i)\} \right| \leq 2L\sqrt{d}R\varepsilon \sum_{i\in\mathcal{I}_Q} \left| g_i \right|. 
\end{equation}
Note that the upper bounds in (\ref{eq:decomp_term_1}), (\ref{eq:weightedCS}), and (\ref{eq:decomp_term_3}) are independent of $w$. Thus, substituting (\ref{eq:decomp_term_1}), (\ref{eq:weightedCS}), and (\ref{eq:decomp_term_3}) into (\ref{eq:decomp}), we obtain 
\begin{equation}\label{eq:pathwise}
\begin{split}
M_Q(g) \leq 2L\sqrt{d}R\left|  \sum_{i\in\mathcal{I}_Q}g_i \right| +2L\sqrt{d}R\varepsilon \sum_{i\in\mathcal{I}_Q} \left| g_i \right|+2LR\left(\sum_{k\neq 0}\frac{e^{-\pi^2\varepsilon^2\|k\|^2}}{\pi^2\|k\|^2}B_k^2\right)^{1/2}.
\end{split}
\end{equation}

Define the deterministic spectral sum
\begin{equation}\label{eq:Sd}
S_d(\varepsilon)=\sum_{k\in\mathbb{N}_0^d\setminus\{0\}} \frac{e^{-\pi^2\varepsilon^2\|k\|^2}}{\pi^2\|k\|^2}.
\end{equation}
Combining (\ref{eq:pathwise}) with the conditional expectations $\mathbb{E}_g\{|\sum_{i\in \mathcal{I}_Q} g_i|\mid\mathfrak{X}_n\}=\sqrt{2N_Q/\pi}$, $\mathbb{E}_g\{\sum_{i\in \mathcal{I}_Q}|g_i|\mid\mathfrak{X}_n\}=N_Q\sqrt{2/\pi}$, $\mathbb{E}_g\{B_k^2\mid\mathfrak{X}_n\}=\sum_{i\in\mathcal{I}_Q}\varphi_k(U_i)^2\leq 2^dN_Q$, we see that 
\begin{equation}\label{eq:expected14}
\mathbb{E}_g\{M_Q(g)\mid\mathfrak{X}_n\} \leq C_dLR\left\{\sqrt{N_Q}+\sqrt{N_QS_d(\varepsilon)}+\varepsilon N_Q\right\}, 
\end{equation}
where $C_d$ is a positive constant depending only on $d$. 

It remains to construct upper bounds on the spectral sum in (\ref{eq:Sd}). We group the index $k$ according to $m = \|k \|_{\infty} \geq 1$. The number of index at the group $m$ is $(m+1)^d-m^d\leq C_dm^{d-1}$, and $\|k\|\geq m$. Thus, we have 
\begin{equation}\label{eq:upper_spectral}
S_d(\varepsilon)\leq C_d\sum_{m=1}^\infty m^{d-3}e^{-\pi^2\varepsilon^2m^2}.
\end{equation}
For $d=1$, (\ref{eq:upper_spectral}) is upper bounded by a constant times $\sum_{m\geq1}m^{-2}$. For $d=2$, by splitting the sum (\ref{eq:upper_spectral}) at $\varepsilon^{-1}$, we observe that the first part of sum is at most $C\log(e/\varepsilon)$, and the remainder is upper bounded by the integral of $x^{-1}e^{-c\varepsilon^2x^2}$, which becomes a constant after substituting $y=\varepsilon x$. For $d\ge3$, the similar sum--integral argument applies. In conclusion, we have 
\begin{equation}\label{eq:Sdbound}
S_d(\varepsilon)\leq C_d\begin{cases}
1,&d=1,\\
\log(e/\varepsilon),&d=2,\\
\varepsilon^{2-d},&d\geq3.
\end{cases}
\end{equation}

We can further upper bound (\ref{eq:expected14}) by using (\ref{eq:Sdbound}). For $d=1$, take $\varepsilon=N_Q^{-1/2}$. Every term in braces in \eqref{eq:expected14} is then at most $C\sqrt{N_Q}$. For $d=2$, the same choice makes them at most $C\sqrt{N_Q\log(eN_Q)}$. For $d\geq3$, take $\varepsilon=N_Q^{-1/d}$. The second term in braces of \eqref{eq:expected14} is at most $C_d\sqrt{N_Q}\varepsilon^{1-d/2}=C_dN_Q^{1-1/d}$, and the third term has the same order. This proves 
\begin{equation}\label{eq:gaussmean}
\mathbb{E}_g\{M_Q(g)\mid\mathfrak{X}_n\}\leq C_dLRA_d(N_{Q}) = C_dLR \begin{cases}
\sqrt{N_Q},&d=1,\\
\sqrt{N_Q\log(eN_Q)},&d=2,\\
N_Q^{1-1/d},&d\ge3.
\end{cases}
\end{equation}

\noindent\textsc{\underline{Step 3: Gaussian concentration and sub-Gaussian extension.}} In Step 2, we derived an upper bound on the expectation of the Gaussian supremum in (\ref{eq:gaussmean}). In the following, we proceed to derive an exponential probability upper bound on $M_Q(g)$. We first recall the concentration inequality for Lipschitz function of Gaussian variables \citep[see, e.g., Theorem 2.26 of][]{Wainwright2019}. If $G\sim N(0,I_N)$, and $F:\mathbb{R}^N\to\mathbb{R}$ is $r$-Lipschitz, then $\mathbb{P}\{F(G)>\mathbb{E} F(G)+r\sqrt{2t}\}\leq e^{-t}$. 

For any vectors $z,z' \in \mathbb{R}^{N_{Q}}$, we have 
\begin{equation*}
\begin{split}
   |M_Q(z)-M_Q(z')| & \leq\sup_{w\in\mathcal W(Q)}\left|\sum_{i \in \mathcal{I}_Q}(z_i-z_i')w(X_i)\right|
\leq \|z-z'\|_2 \times \sup_{w\in\mathcal W(Q)}\left(\sum_{i\in\mathcal I_Q}w(X_i)^2\right)^{1/2} \\
     & \leq 2L\sqrt{d}R\sqrt{N_Q} \|z-z'\|_2, 
\end{split}
\end{equation*}
where the first inequality follows from the triangle inequality, the second inequality follows from the Cauchy-Schwarz inequality, and the third inequality follows from $\| w \|_{\infty} \leq 2L\sqrt{d}R$ for any $w\in\mathcal W(Q)$. Therefore, $M_Q(\cdot)$ is a Lipschitz function with the Lipschitz constant upper bounded by $2L\sqrt{d}R\sqrt{N_Q}$. Thus, combining (\ref{eq:gaussmean}) with the Lipschitz concentration inequality, we have 
\begin{equation}\label{eq:gaussquant}
  \mathbb{P}\left\{ M_Q(g) \leq C_dLRA_d(N_{Q})  + 2L\sqrt{d} R\sqrt{2N_Qt} \mid \mathfrak{X}_n \right\} \geq 1 - e^{-t}. 
\end{equation}
The upper bound in \eqref{eq:gaussquant} can also be applied to the supremum of the sub-Gaussian process $M_Q(\xi)$ after adjusting $C_d$ and multiplying by $\sigma$; see Theorem~1.1 of \cite{vanHandel2026}. This completes the proof of Lemma~\ref{lem:local_process_lip}. 

\end{proof}

\subsubsection{Additional auxiliary lemmas}

For an integer $M\geq1$, partition $\mathcal{X} = [0,1]^d$ into $M^d$ cubes of side length $R=M^{-1}$. Let $\mathcal{Q}_M$ denote this partition, and recall the notations $\mathcal{I}_Q=\{i:X_i\in Q\}$ and $N_Q=|\mathcal{I}_Q|$. 

\begin{lemma}[Uniform cell counts]\label{lip:counts_lemma}

Suppose that Assumption~\ref{ass:marginal} holds. For any deterministic integer $M>0$, the event
\begin{equation}\label{lip:counts_event}
\mathcal{E}_{M,n} \triangleq\bigcap_{Q\in\mathcal{Q}_M}\left\{\frac{1}{2}\underline{p}nR^d\leq N_Q\leq 2\overline{p}nR^d\right\}
\end{equation}
satisfies $\mathbb{P}_{\otimes^n}(\mathcal{E}_{M,n}^c)\leq 2M^d\exp\{-\underline{p}nR^d/8\}$, where $\underline{p}$ and $\overline{p}$ are two positive constants in Assumption~\ref{ass:marginal}.

\end{lemma}

\begin{proof}[Proof of Lemma~\ref{lip:counts_lemma}]

Define $p_Q=\mathbb{P}_X(Q)$. Based on Assumption~\ref{ass:marginal}, we have $\underline{p}R^d\leq p_Q\leq\overline{p}R^d$. We see that $N_Q$ follows the binomial distribution $b(n,p_Q)$. For any $\lambda \in \mathbb{R}$, 
\begin{equation*}
  \mathbb{E} e^{\lambda N_Q}=(1-p_Q+p_Qe^\lambda)^n \leq \exp\{np_Q(e^\lambda-1)\}, 
\end{equation*}
where the equality follows from the independence, and the inequality follows from $\log(1+x)\le x$ for any $x>-1$. Combining Markov's inequality with $\lambda=\log(1+\varepsilon_1)>0$ yields $\mathbb{P}\{N_Q\geq(1+\varepsilon_1)np_Q\}\leq\exp[-np_Q\{(1+\varepsilon_1)\log(1+\varepsilon_1)-\varepsilon_1\}]$, where $\varepsilon_1>0$. By setting $\lambda=\log(1-\varepsilon_2)<0$ and applying Markov's inequality again, we see that $\mathbb{P}\{N_Q\leq(1-\varepsilon_2)np_Q\} \leq \exp[-np_Q\{\varepsilon_2+(1-\varepsilon_2)\log(1-\varepsilon_2)\}]$, where $0<\varepsilon_2<1$. Setting $\varepsilon_1=1$ and $\varepsilon_2=1/2$, we have 
\begin{equation}\label{eq:binomial_tails}
  \mathbb{P}\{N_Q<np_Q/2\}\le e^{-np_Q/8},\qquad \mathbb{P}\{N_Q>2np_Q\}\le e^{-np_Q/3}.
\end{equation}
Finally, combining the bounds $\underline{p}R^d\leq p_Q\leq\overline{p}R^d$ with a union bound over $M^d$ cells proves the lemma. 

\end{proof}

\begin{lemma}[Average of random errors in cell]\label{lip:means_lemma}

Suppose that Assumption~\ref{ass:error} holds. For $a>0$ and any cell with $N_Q\geq1$, we have 
\begin{equation}\label{lip:mean_single}
\mathbb{P}_{\otimes^n}\left\{\left|\frac{1}{N_Q}\sum_{i\in\mathcal{I}_Q}\xi_i\right|>a\,\middle|\,\mathfrak{X}_n\right\} \leq2\exp\{-N_Qa^2/(2\sigma^2)\}.
\end{equation}
In addition, on the event $\mathcal{E}_{M,n}$ defined in (\ref{lip:counts_event}), the event
\begin{equation}\label{lip:means_event}
\mathcal{C}_{M,n}(q)\triangleq\bigcap_{Q\in\mathcal{Q}_M}\left\{\left|\frac{1}{N_Q}\sum_{i\in\mathcal{I}_Q}\xi_i\right|\leq\frac{ q}{16}\right\}
\end{equation}
holds with the conditional probability at least $1 - 2M^d\exp\{-\underline{p}nR^dq^2/(1024\sigma^2)\}$ for any $q>0$.  

\end{lemma}

\begin{proof}[Proof of Lemma~\ref{lip:means_lemma}]

Note that conditional on $\mathfrak{X}_n$, the indices in $\mathcal{I}_Q$ are fixed. Combining Assumption~\ref{ass:error} with the independence assumption, we have 
$$
\mathbb{E}\{\exp(\lambda\sum_{i\in\mathcal{I}_Q}\xi_i)|\mathfrak{X}_n\}\leq\exp(\sigma^2\lambda^2N_Q/2).
$$ 
For the upper tail bound in (\ref{lip:mean_single}), Markov's inequality gives $\mathbb{P}_{\otimes^n}\{N_Q^{-1}\sum_{i\in\mathcal{I}_Q}\xi_i>a|\mathfrak{X}_n\} \leq\exp\{-\lambda N_Qa+\sigma^2\lambda^2N_Q/2\}$. Setting $\lambda=a/\sigma^2$ yields the upper bound $\exp\{-N_Qa^2/(2\sigma^2)\}$ in (\ref{lip:mean_single}). Similar arguments apply to the lower tail in (\ref{lip:mean_single}). To establish the high probability of (\ref{lip:means_event}), we set $a=q/16$ in (\ref{lip:mean_single}) and use the consequence $N_Q\geq\underline{p}nR^d/2$ on $\mathcal{E}_{M,n}$. Then, a union bound of (\ref{lip:mean_single}) yields the desired result. 

\end{proof}

\begin{lemma}[Empirical visibility of Lipschitz function]\label{lip:visibility_lemma}

Suppose $0<q\leq\min\{1,L\}$, and define 
\begin{equation}\label{lip:visibility_grid}
M_n^{\mathrm{vis}}=\left\lceil\frac{32L\sqrt d}{q}\right\rceil, \qquad \mathcal{E}_n^{\mathrm{vis}}(q)=\mathcal{E}_{M_n^{\mathrm{vis}},n}, 
\end{equation}
where the event $\mathcal{E}_{M,n}$ is introduced in (\ref{lip:counts_event}). On the event $\mathcal{E}_n^{\mathrm{vis}}(q)$, every nonnegative $2L$-Lipschitz function $v$ with $v(x_0)\ge q/4$ at some $x_0\in[0,1]^d$ satisfies
\begin{equation}\label{lip:visibility_bounds}
P_nv\geq c_1q^{d+1},\qquad \|v\|_{n,2}^2\geq c_2q^{d+2},
\end{equation}
where $c_1,c_2>0$ depend only on $d,L,\underline{p}$. Moreover, the event $\mathcal{E}_n^{\mathrm{vis}}(q)$ occurs with probability at least $1 - Cq^{-d}\exp\{-c n q^d\}$. 

\end{lemma}

\begin{proof}[Proof of Lemma~\ref{lip:visibility_lemma}]

Let $\mathcal{Q}_{M_n^{\mathrm{vis}}}$ denote the partition of $[0, 1]^d$ into $(M_n^{\mathrm{vis}})^d$ cubes of side length $R=(M_n^{\mathrm{vis}})^{-1}$. Let $Q \in \mathcal{Q}_{M_n^{\mathrm{vis}}}$ be the cell containing $x_0$. Since the diameter of $Q$ is at most $\sqrt{d}/M_n^{\mathrm{vis}}$, we have 
\begin{equation}\label{eq:lower_v_si}
v(x)\geq q/4-2L\sqrt d/M_n^{\mathrm{vis}}\geq 3q/16 \geq q/8
\end{equation}
throughout the closure of $Q$. Since $32L\sqrt{d}/q\ge1$, the ceiling of $32L\sqrt{d}/q$ is at most $64L\sqrt d/q$. Thus, the count event $\mathcal{E}_n^{\mathrm{vis}}(q)=\mathcal{E}_{M_n^{\mathrm{vis}},n}$ gives
\begin{equation}\label{eq:event_N_Q}
\frac{N_Q}{n}\geq\frac{\underline{p}}{2(M_n^{\mathrm{vis}})^d}\geq\frac{\underline{p}q^d}{2(64L\sqrt d)^d}.
\end{equation}
Combining (\ref{eq:lower_v_si}) with (\ref{eq:event_N_Q}) proves \eqref{lip:visibility_bounds}. The probability bound of the event $\mathcal{E}_n^{\mathrm{vis}}(q)=\mathcal{E}_{M_n^{\mathrm{vis}},n}$ follows from Lemma~\ref{lip:counts_lemma}. 

\end{proof}

\section{Proof of the results in Section~\ref{sec:app_sieve}}\label{proof_section_sieve}

Throughout this section, we write $Pg=\int_{\mathcal X}g(x)\,d\mathbb P_X(x)$.
The same notation applies to vector- and operator-valued functions.

\subsection{Preliminaries}\label{proof:theo:sieve:pre}

\subsubsection{The reproducing property and the reference function}
\label{proof:linear:kernel}

We first derive explicit expressions for the reproducing kernel
$K_{n,\lambda}$ in (\ref{eq:linear_reproducing}) for the two
settings considered in Section~\ref{sec:app_sieve}.

\paragraph{Linear sieve LSEs}
Let $\hat G_{k,n}\triangleq P_n\{\Phi_k(X)\Phi_k(X)^\top\}$.
For $f_\theta,f_{\theta'}\in\mathcal F_k$ in (\ref{eq:finite_space}),
we have
\[
\langle f_\theta,f_{\theta'}\rangle_{n,\lambda}
=\theta^\top(\hat G_{k,n}+\lambda R_k)\theta'.
\]
Thus, if $\hat G_{k,n}+\lambda R_k$ is positive definite, then
$\mathcal F_k$ equipped with $\langle\cdot,\cdot\rangle_{n,\lambda}$
is a finite-dimensional Hilbert space. Taking
$\theta'=(\hat G_{k,n}+\lambda R_k)^{-1}\Phi_k(x)$ in the above
identity, we obtain (\ref{eq:linear_reproducing}) with
\begin{equation}\label{eq:C:sieve_kernel}
K_{n,\lambda}(x,z)
=\Phi_k(x)^\top(\hat G_{k,n}+\lambda R_k)^{-1}\Phi_k(z).
\end{equation}

\paragraph{KRR estimators}
We write $K_x\triangleq K(x,\cdot)$ and define the empirical covariance
operator $\hat{\mathcal S}_n$ on $\mathbb H$ by
$\hat{\mathcal S}_n g\triangleq P_n\{K_Xg(X)\}$.
By the reproducing property of $K$, we have
\[
\langle g,v\rangle_{n,\lambda}
=\langle(\hat{\mathcal S}_n+\lambda I)g,v\rangle_{\mathbb H},
\qquad g,v\in\mathbb H.
\]
Since $\lambda>0$ and $K$ is bounded, we also have
\[
\lambda\|g\|_{\mathbb H}^2\leq\|g\|_{n,\lambda}^2
\leq\{\lambda+\sup_{x\in\mathcal X}K(x,x)\}\|g\|_{\mathbb H}^2.
\]
Consequently, $\mathbb H$ is complete under $\|\cdot\|_{n,\lambda}$
and each point evaluation is continuous. Taking
$v=(\hat{\mathcal S}_n+\lambda I)^{-1}K_x$ in the first identity
above, we obtain
\begin{equation}\label{eq:C:krr_kernel}
K_{n,\lambda}(x,z)
=\langle(\hat{\mathcal S}_n+\lambda I)^{-1}K_x,K_z\rangle_{\mathbb H}.
\end{equation}

\paragraph{The reference function}
On the design event in Proposition~\ref{theo:linear},
the linear functionals $v\mapsto P_n\{Yv(X)\}$ and
$v\mapsto\langle f^*,v\rangle_n$ are continuous under
$\|\cdot\|_{n,\lambda}$ in both settings. By the Riesz representation
theorem, there exist unique $\hat f_{n,\lambda},h_{n,\lambda}\in\mathbb H$
satisfying
\begin{equation}\label{eq:C:normal}
\begin{aligned}
\langle\hat f_{n,\lambda},v\rangle_{n,\lambda}
&=P_n\{Yv(X)\},\\
\langle h_{n,\lambda},v\rangle_{n,\lambda}
&=\langle f^*,v\rangle_n,\qquad v\in\mathbb H.
\end{aligned}
\end{equation}
Completing the square, we see that these functions minimize
the respective objective functions in Section~\ref{sec:app_sieve}.
In particular, it follows from the second identity that
\begin{equation}\label{eq:C:reference}
\langle f^*-h_{n,\lambda},v\rangle_n
=\lambda\mathcal Q_n(h_{n,\lambda},v),\qquad v\in\mathbb H.
\end{equation}

\subsubsection{The minimum-norm perturbation}\label{proof:construction_sieve}

By (\ref{eq:linear_reproducing}) and the Cauchy--Schwarz inequality, we have
\[
\sup_{g\in\mathbb H\setminus\{0\}}
\frac{|g(x)|}{\|g\|_{n,\lambda}}
=\|K_{n,\lambda}(x,\cdot)\|_{n,\lambda}
=\{K_{n,\lambda}(x,x)\}^{1/2}.
\]
Indeed, if $K_{n,\lambda}(x,x)>0$, the supremum is attained at
$g=K_{n,\lambda}(x,\cdot)$. Otherwise, $g(x)=0$ for every $g\in\mathbb H$.
Taking the supremum over $x\in\mathcal X$, we obtain the two expressions
for $\ell_{n,\lambda}$ in the main text. Since the basis functions
in (\ref{eq:C:sieve_kernel}) and the kernel $K$ in
(\ref{eq:C:krr_kernel}) are bounded, we have $0<\ell_{n,\lambda}<\infty$
in both settings.

Consider an arbitrary $f\in\mathcal B(u_n,h_{n,\lambda};L_\infty)$
and choose $x_f$ and $s_f$ as in Section~\ref{sec:app_sieve}.
For a linear sieve, we may take the first such $x_f$ in a fixed
enumeration of a countable set whose image under $\Phi_k$ is dense in $\Phi_k(\mathcal X)$.
For KRR, it suffices by continuity to consider a countable
dense subset of $\mathcal X$. Since $(f-h_{n,\lambda})(x_f)\ne0$,
we have $K_{n,\lambda}(x_f,x_f)>0$. By the linearity of $\mathbb H$,
any feasible $\Delta$ in (\ref{eq:minimum_norm_program}) belongs to
$\mathbb H$. By the Cauchy--Schwarz inequality, we have
\[
t_f\leq-s_f\Delta(x_f)
\leq\{K_{n,\lambda}(x_f,x_f)\}^{1/2}\|\Delta\|_{n,\lambda}.
\]
Equality holds throughout if and only if
\[
\Delta=-s_f\frac{t_f}{K_{n,\lambda}(x_f,x_f)}
K_{n,\lambda}(x_f,\cdot).
\]
Thus, (\ref{eq:kernel_section_sol}) is the unique
solution to (\ref{eq:minimum_norm_program}).

\subsection{Proof of Proposition~\ref{theo:linear}}\label{proof:sieve_1}

Fix a realization of the design points in $\mathcal E_{n,\lambda}$.
As in the main text, we take $u_n=4\ell_{n,\lambda}r_n$, $\alpha=0$, and
$\zeta_n(v)=2\mathcal Q_n(h_{n,\lambda},v)$. For each
$f\in\mathcal B(u_n,h_{n,\lambda};L_\infty)$, we choose
$t_f=r_nK_{n,\lambda}(x_f,x_f)/\ell_{n,\lambda}$. It follows that
\begin{equation}\label{eq:C:direction}
\Delta_T(f)=-s_f\frac{r_n}{\ell_{n,\lambda}}K_{n,\lambda}(x_f,\cdot),
\qquad
\|\Delta_T(f)\|_{n,\lambda}^2
=\frac{r_n^2K_{n,\lambda}(x_f,x_f)}{\ell_{n,\lambda}^2}\leq r_n^2.
\end{equation}

\noindent\textsc{\underline{Step 1: Detection strength and bias.}}
For simplicity, write $\Delta=\Delta_T(f)$. Since $J_n$ is quadratic, we have
\[
J_n(f+\Delta)-J_n(f)-\zeta_n(\Delta)
=2\mathcal Q_n(f-h_{n,\lambda},\Delta)+\mathcal Q_n(\Delta,\Delta).
\]
Substituting this identity into (\ref{eq:detection_strength}) and using
(\ref{eq:linear_reproducing}) and (\ref{eq:C:direction}), we obtain
\[
\begin{aligned}
D_{T,\lambda}(f,h_{n,\lambda})
&=\langle\Delta,h_{n,\lambda}-f\rangle_{n,\lambda}
-\tfrac12\|\Delta\|_{n,\lambda}^2\\
&=\frac{r_n}{\ell_{n,\lambda}}
|f(x_f)-h_{n,\lambda}(x_f)|-\tfrac12\|\Delta\|_{n,\lambda}^2
>\tfrac72r_n^2.
\end{aligned}
\]
On the other hand, by (\ref{eq:C:reference}) with $v=\Delta$,
we see that $B_{T,\lambda}(f,h_{n,\lambda})=0$ in
(\ref{eq:detection_bias}). This verifies (\ref{eq:value_sup_norm}).

\noindent\textsc{\underline{Step 2: Detection cost.}}
By (\ref{eq:C:direction}), we see that
$\Delta_T(f)\in r_n\mathcal V_{n,\lambda}$ for every bad function $f$.
Thus, on the event in (\ref{eq:assumed_envelope}), we obtain
\[
\begin{aligned}
Z_{T,\lambda,0}(u_n,h_{n,\lambda};L_\infty)
&\leq M_{n,\lambda}(r_n;\mathcal V_{n,\lambda})
\leq 2r_n^2\\
&<\tfrac72r_n^2
\leq d_{T,\lambda,0}(u_n,h_{n,\lambda};L_\infty).
\end{aligned}
\]
By (\ref{eq:proof_basic_expansion}) in the proof of
Theorem~\ref{theo:general_loss}, the perturbation strictly
decreases the regularized empirical objective for every bad function.
Thus, no bad function can be a global minimizer, and hence
$\|\hat f_{n,\lambda}-h_{n,\lambda}\|_\infty\leq u_n$.
By the triangle inequality, we obtain (\ref{eq:K.8}). Finally,
integrating the conditional probability in (\ref{eq:assumed_envelope})
over $\mathcal E_{n,\lambda}$, we see that the preceding bound holds
with probability at least $(1-\eta_n)(1-\gamma_n)\geq1-\eta_n-\gamma_n$.

\subsection{Proof of Theorem~\ref{prop:Legendre_lower}}\label{proof:Legendre_lower}

\subsubsection{The Legendre polynomial sieve}\label{proof:Legendre_space}

Let $\mathsf L_j$ be the Legendre polynomial of degree $j$ on $[-1,1]$,
normalized by $\mathsf L_j(1)=1$. For $\nu\in\{0,\ldots,m-1\}^d$, we define
\[
\phi_\nu(x)\triangleq\prod_{i=1}^d
\sqrt{2\nu_i+1}\,\mathsf L_{\nu_i}(2x_i-1),\qquad x\in[0,1]^d.
\]
By the orthogonality of the Legendre polynomials, these
$k=m^d$ functions form an orthonormal basis with respect to Lebesgue
measure for the space $\mathcal P_m$ of all
polynomials of degree at most $m-1$ in each coordinate. Thus, for
$f_\theta=\sum_\nu\theta_\nu\phi_\nu$, we have
$\|\theta\|_2^2=\|f_\theta\|_2^2$.

For simplicity, we write $\hat f=\hat f_{n,\lambda}^{\mathrm r}$.
Differentiating the objective function in (\ref{eq:LSE}) at the
minimizer in the direction $v\in\mathcal P_m$, we obtain
\begin{equation}\label{eq:C:ridge_normal}
\langle \hat f-f^*,v\rangle_n
+\lambda\int_{\mathcal X}\hat f(x)v(x)\,dx
=\langle\xi,v\rangle_n,\qquad v\in\mathcal P_m.
\end{equation}
Note that this identity holds for every global minimizer, even when
$\lambda=0$ and the empirical Gram matrix is singular.

\subsubsection{A lower bound uniform in the sieve dimension and the regularization parameter}

Let $q=\lceil n^{1/(2\beta+2d)}\rceil$. We divide the proof into
three cases according to the sieve dimension and the regularization
parameter. For small $m$, it suffices to bound the approximation
error from below. For large $m$, we use (\ref{eq:C:ridge_normal})
with a polynomial concentrated near a vertex of $\mathcal X$ to study
the stochastic error and with a constant function to study the
regularization bias. In what follows, $c$ and $C$ denote positive
constants that may depend on $d$, $\beta$, $L$, $\sigma>0$,
$\underline p$, and $\overline p$. Their values may change from line
to line.

\paragraph{The case $m<2q-1$}
We take $f^*(x)=c_0m^{-\beta}\cos(m\pi x_1)$, where $c_0>0$ is
sufficiently small. To verify that $f^*\in\mathcal H(\beta,L)$, let
$r=\lceil\beta\rceil-1$. The derivatives of orders $j\leq r$ are bounded
in absolute value by $C c_0m^{j-\beta}$. Moreover, we have
\[
|\partial_1^r f^*(x)-\partial_1^r f^*(z)|
\leq C c_0m^{r-\beta}\min\{1,m\|x-z\|\}
\leq C c_0\|x-z\|^{\beta-r}.
\]
Suppose that there exists $g\in\mathcal P_m$ such that
$\|g-f^*\|_\infty<c_0m^{-\beta}$. Then $g(\cdot,0,\ldots,0)$ must
take alternating signs at the $m+1$ points $j/m$, $j=0,\ldots,m$.
A nonzero polynomial of degree at most $m-1$
cannot have a zero in each of the intervening intervals. Hence, for any
$\lambda\geq0$, we have
\[
\|\hat f-f^*\|_\infty\geq c_0m^{-\beta}
\geq c n^{-\beta/(2\beta+2d)}.
\]

\paragraph{The case $m\geq2q-1$ and $0\leq\lambda\leq1$}
We take $f^*=0$ and bound the stochastic error from below in two steps.

\noindent\textsc{\underline{Step 1: Construction of a polynomial.}}
For $0\leq t\leq1$, we write $2t-1=\cos\theta$ with $0\leq\theta\leq\pi$,
and define
\[
w_q(t)\triangleq
\left\{\frac{\sin(q\theta/2)}{q\sin(\theta/2)}\right\}^{4},
\qquad
v_q(x)\triangleq\prod_{j=1}^d w_q(x_j),
\]
with $w_q(1)=1$. Since
\[
\left\{\frac{\sin(q\theta/2)}{q\sin(\theta/2)}\right\}^{2}
=\frac{1}{q^2}\left\{q+2\sum_{j=1}^{q-1}(q-j)\cos(j\theta)\right\},
\]
we see that $w_q$ is a polynomial in $t$ of degree at most $2q-2$.
Consequently, $v_q\in\mathcal P_m$. Since $\sin^2(\theta/2)=1-t$,
we have
\[
0\leq w_q(t)\leq\min\{1,q^{-4}(1-t)^{-2}\},\qquad 0\leq t<1.
\]
For $1-t\leq1/(4q^2)$, we have $q\theta/2\leq\pi/2$ and hence
$w_q(t)\geq(2/\pi)^4$. We integrate the upper bound over $[0,1]$
and the lower bound over $[1-1/(4q^2),1]$. By
Assumption~\ref{ass:marginal}, we then obtain
\begin{equation}\label{eq:C:corner_mass}
0\leq v_q\leq1,\qquad
\int_{\mathcal X}v_q(x)\,dx\leq Cq^{-2d},\qquad
cq^{-2d}\leq P v_q^2\leq P v_q\leq Cq^{-2d}.
\end{equation}

\noindent\textsc{\underline{Step 2: The stochastic error.}}
Let $U_n=P_n v_q^2$. Since $nq^{-2d}\geq2^{-2d}$, it follows from
(\ref{eq:C:corner_mass}) that
\[
\mathbb E_{\otimes^n}U_n^2
\leq (P v_q^2)^2+n^{-1}P v_q^4\leq C(P v_q^2)^2.
\]
By the Paley--Zygmund inequality, we have
$\mathbb P_{\otimes^n}\{U_n\geq P v_q^2/2\}\geq c_1>0$.
On the other hand, by Markov's inequality,
$\mathbb P_{\otimes^n}\{P_n v_q>C_1q^{-2d}\}\leq c_1/2$
for sufficiently large $C_1$. Combining these two bounds, we see
that with probability at least $c_1/2$,
\begin{equation}\label{eq:C:corner_event}
P_n v_q^2\geq cq^{-2d},\qquad P_n v_q\leq C_1q^{-2d}.
\end{equation}

We now take $v=v_q$ in (\ref{eq:C:ridge_normal}). Since $v_q$ is
nonnegative and $\lambda\leq1$, we have
\[
|\langle\xi,v_q\rangle_n|
\leq\|\hat f\|_\infty
\left\{P_n v_q+\lambda\int_{\mathcal X}v_q(x)\,dx\right\}
\leq Cq^{-2d}\|\hat f\|_\infty
\]
on the event in (\ref{eq:C:corner_event}). Note that, given
$\mathfrak X_n$, $\langle\xi,v_q\rangle_n$ is normally distributed
with mean zero and variance $\sigma^2 P_n v_q^2/n$. Thus, on the same
event, we obtain
\[
\mathbb E_{\otimes^n}(\|\hat f\|_\infty\mid\mathfrak X_n)
\geq c\sigma q^{2d}\sqrt{P_n v_q^2/n}
\geq c\sigma q^d/\sqrt n.
\]
Since the probability of this event is bounded away from zero,
we conclude upon taking expectations over the design points that
$\mathbb E_{\otimes^n}\|\hat f\|_\infty
\geq c n^{-\beta/(2\beta+2d)}$.

\paragraph{The case $m\geq2q-1$ and $\lambda>1$}
We take $f^*\equiv L/2$ and $v\equiv1$ in (\ref{eq:C:ridge_normal}). Then
\[
(1+\lambda)\|\hat f-f^*\|_\infty
\geq\left|n^{-1}\sum_{i=1}^n\xi_i-\lambda L/2\right|.
\]
Taking expectations and applying Jensen's inequality, we obtain
$\mathbb E_{\otimes^n}\|\hat f-f^*\|_\infty
\geq\lambda L/\{2(1+\lambda)\}\geq L/4$.
We have thus proved (\ref{eq:Legendre_suboptimal}).

\subsection{Proof of Theorem~\ref{coro:Legendre_Sobolev}}\label{proof:Legendre_Sobolev}

Let $h=\lambda^{1/(2s)}$. By the choices of $\lambda$ and $k=m^d$
in Theorem~\ref{coro:Legendre_Sobolev}, we have
\begin{equation}\label{eq:C:scales}
h\asymp(\log n/n)^{1/(2\beta+d)},\qquad
m\asymp h^{-1-d/(2s)},\qquad
(mh)^{-s}\asymp h^{d/2}.
\end{equation}
In view of Proposition~\ref{theo:linear}, it suffices to show that
with the required probability,
\begin{equation}\label{eq:C:three_bounds}
\|h_{n,\lambda}-f^*\|_\infty\leq C_A h^\beta,\qquad
\ell_{n,\lambda}\leq C h^{-d/2},\qquad
M_{n,\lambda}(r_n;\mathcal V_{n,\lambda})\leq2r_n^2
\end{equation}
for $r_n=C_A\sigma\sqrt{\log n/n}$. The main difficulty is to
establish the first inequality. To this end, we first bound the
approximation error of the population counterpart of $h_{n,\lambda}$
and then study the effect of replacing $P$ by $P_n$. Throughout the
proof, $C$ denotes a positive constant not depending on $n$, $h$, $m$,
or $f^*\in\mathcal H(\beta,L)$. Its value may change from line to line.

\subsubsection{The population regularization bias}\label{proof:C:population}

For a positive integer $j$, let $W^{j,2}(\mathcal X)$ be the usual
Sobolev space and put $|v|_{j,2}^2=\sum_{i=1}^d\|\partial_i^j v\|_2^2$.
On $W^{s,2}(\mathcal X)$, we define
\begin{equation}\label{eq:C:form}
\begin{aligned}
a_h(u,v)&\triangleq P(uv)+h^{2s}
\left\{\int_{\mathcal X}uv\,dx+
\sum_{i=1}^d\int_{\mathcal X}\partial_i^s u\,\partial_i^s v\,dx\right\},\\
\|v\|_h^2&\triangleq a_h(v,v)
\asymp\|v\|_2^2+h^{2s}|v|_{s,2}^2,\qquad 0<h\leq1.
\end{aligned}
\end{equation}
Here the norm equivalence in (\ref{eq:C:form}) follows from
Assumption~\ref{ass:marginal}. For any bounded measurable function
$g$, let $u(g)$ and $u_m(g)$ denote the respective solutions of
\begin{equation}\label{eq:C:pop_normal}
\begin{aligned}
a_h(u(g),v)&=P(gv),\qquad v\in W^{s,2}(\mathcal X),\\
a_h(u_m(g),v)&=P(gv),\qquad v\in\mathcal P_m.
\end{aligned}
\end{equation}
Thus, $u_m(f^*)$ is the population counterpart of $h_{n,\lambda}$.

\paragraph{Two useful inequalities}
We first recall that, on the unit cube,
\begin{equation}\label{eq:C:pure}
\|v\|_{W^{j,2}(\mathcal X)}
\asymp\|v\|_2+|v|_{j,2},\qquad j=s,2s.
\end{equation}
For completeness, we give a proof. Suppose that $v$ and its pure
derivatives of order $j$ are square integrable. On an interval,
the $W^{j,2}$ norm is bounded by a constant times the sum of the
$L_2$ norms of the function and its $j$th derivative. To see this,
we integrate the latter $j$ times and bound the remaining polynomial.
We may choose an extension operator bounded on both $L_2$ and
$W^{j,2}$. Near the left endpoint, we extend the function by
$\sum_{\ell=1}^j c_\ell v(-\ell x)$ for $x<0$, where the coefficients
satisfy $\sum_{\ell=1}^j c_\ell(-\ell)^r=1$, $0\leq r<j$.
The construction at the right endpoint is similar. Finally, we
multiply the extension by a smooth cutoff.

On the unit cube, we apply this extension successively in each
coordinate. Since extension in one coordinate commutes with
differentiation in the others, the $L_2$ norms of the extension
and its pure derivatives are bounded by $C(\|v\|_2+|v|_{j,2})$.
By Plancherel's identity and the inequality
$\|\omega\|^{2j}\leq C\sum_{i=1}^d|\omega_i|^{2j}$, we obtain
(\ref{eq:C:pure}). In particular, by the Riesz representation theorem,
the two equations in (\ref{eq:C:pop_normal}) have unique solutions.

We now partition $\mathcal X$ into cubes of side length $1/\lceil h^{-1}\rceil$.
For any such cube $Q$, let $\|\cdot\|_{2,Q}$ denote the $L_2$ norm
over $Q$ and put $|v|_{s,2,Q}^2=\sum_i\|\partial_i^s v\|_{2,Q}^2$.
Since $s>d/2$, we may apply the Sobolev embedding theorem on the
unit cube. Rescaling to each cube and using (\ref{eq:C:pure}), we obtain
\begin{equation}\label{eq:C:local_embedding}
\sup_{x\in Q}|v(x)|
\leq C h^{-d/2}\{\|v\|_{2,Q}+h^s|v|_{s,2,Q}\}.
\end{equation}
Here we use the continuous representative of each Sobolev function.
In particular, $\|v\|_\infty\leq C h^{-d/2}\|v\|_h$.

\paragraph{Approximation over the Sobolev space}
We claim that, for $u=u(g)$,
\begin{equation}\label{eq:C:full_estimates}
\|u-g\|_\infty\leq C h^\tau,\qquad
\|u\|_{W^{2s,2}(\mathcal X)}\leq C h^{\tau-2s}
\end{equation}
in both cases specified below.
\[
\text{(i) }g=f^*,\quad \tau=\beta,\qquad
\text{(ii) }\|g\|_\infty\leq1,\quad \tau=0.
\]
We shall use the second case to control the population kernel sections.

\noindent\textsc{\underline{Step 1: A local bound on the bias.}}
Fix an arbitrary $x_0\in\mathcal X$. In case (i), we take $p_0$ to
be the Taylor polynomial of $g$ at $x_0$ of order $\lceil\beta\rceil-1$.
In case (ii), let $p_0=0$. Since $\beta\leq s$,
$\partial_i^s p_0=0$ for every $i$. In case (i), by Taylor's formula,
we have $\|p_0\|_\infty\leq C$ and
$|g(x)-p_0(x)|\leq C\|x-x_0\|^\beta$.
Writing $w=u-p_0$, we obtain
\begin{equation}\label{eq:C:local_normal}
a_h(w,v)=P\{(g-p_0)v\}-h^{2s}\int_{\mathcal X}p_0v\,dx,
\qquad v\in W^{s,2}(\mathcal X).
\end{equation}

To localize (\ref{eq:C:local_normal}) near $x_0$, we take
$0<\epsilon\leq1$ and put
\[
\begin{aligned}
\chi(x)&=\exp\{-\epsilon(1+\|x-x_0\|^2/h^2)^{1/2}\},\\
E_\chi(w)^2&=\|\chi w\|_2^2+
h^{2s}\sum_{i=1}^d\|\chi\partial_i^s w\|_2^2.
\end{aligned}
\]
We first show that, for a sufficiently small fixed $\epsilon>0$,
\begin{equation}\label{eq:C:weighted_coercivity}
a_h(w,\chi^2w)\geq c E_\chi(w)^2.
\end{equation}
Indeed, for $1\leq j\leq s$, by direct differentiation we have
$|\partial_i^j(\chi^2)|\leq C\epsilon h^{-j}\chi^2$.
Note also that the ratio of the maximum to the minimum of $\chi$ on
each cube $Q$ in (\ref{eq:C:local_embedding}) is bounded uniformly in
$\epsilon$. We rescale (\ref{eq:C:pure}) on each $Q$ and multiply
both sides by $\sup_Q\chi$. Squaring and summing over the cubes,
we obtain
\[
h^j\|\chi\partial_i^j w\|_2\leq C E_\chi(w),
\qquad 0\leq j\leq s.
\]
By Leibniz's rule and the preceding bounds, we have
\[
h^{2s}\left|\int_{\mathcal X}\partial_i^s w
\{\partial_i^s(\chi^2w)-\chi^2\partial_i^s w\}\,dx\right|
\leq C\epsilon E_\chi(w)^2.
\]
Using $p_X\geq\underline p$ and summing over $i$, we obtain
\[
a_h(w,\chi^2w)\geq\{\min(\underline p,1)-C\epsilon\}E_\chi(w)^2.
\]
We can thus choose $\epsilon$ sufficiently small that
(\ref{eq:C:weighted_coercivity}) holds.

On the other hand, by a change of variables, we have in both cases
\[
\|\chi(g-p_0)\|_2+h^{2s}\|\chi p_0\|_2\leq C h^{\tau+d/2}.
\]
Taking $v=\chi^2w$ in (\ref{eq:C:local_normal}) and applying
(\ref{eq:C:weighted_coercivity}), we obtain
\[
c E_\chi(w)^2\leq
\{\overline p\|\chi(g-p_0)\|_2+h^{2s}\|\chi p_0\|_2\}\|\chi w\|_2
\leq C h^{\tau+d/2} E_\chi(w).
\]
On any cube $Q$ containing $x_0$, $\inf_Q\chi\geq c>0$.
Applying (\ref{eq:C:local_embedding}) on this cube, we obtain
\[
|u(x_0)-g(x_0)|
\leq C h^{-d/2}E_\chi(w)+|p_0(x_0)-g(x_0)|
\leq C h^\tau.
\]
Since $x_0$ is arbitrary, we have proved the first inequality in
(\ref{eq:C:full_estimates}), including at the boundary of $\mathcal X$.

\noindent\textsc{\underline{Step 2: A bound on the derivatives of $u$.}}
By (\ref{eq:C:pop_normal}), we can write
\begin{equation}\label{eq:C:weak_pure}
\sum_{i=1}^d\int_{\mathcal X}\partial_i^s u\,\partial_i^s v\,dx
=\int_{\mathcal X}Fv\,dx,\qquad
F=h^{-2s}p_X(g-u)-u.
\end{equation}
By Step 1, $\|F\|_2\leq C h^{\tau-2s}$. We next show that
$\|\partial_i^{2s}u\|_2\leq\|F\|_2$ for every $i$.

Let $\{e_j\}_{j\geq1}$ be an orthonormal basis of $L_2[0,1]$ satisfying
\[
\int_0^1 e_j^{(s)}v^{(s)}\,dx
=\nu_j\int_0^1 e_jv\,dx,\qquad v\in W^{s,2}[0,1],\quad \nu_j\geq0.
\]
The existence of such a basis follows from the spectral theorem
applied to the compact solution operator associated with the form
$\int_0^1(uv+u^{(s)}v^{(s)})\,dx$ on $W^{s,2}[0,1]$.
Restricting the test functions in the above identity to smooth
functions of compact support, we obtain
$e_j^{(2s)}=(-1)^s\nu_j e_j$ in the weak sense. For
$\mathbf j=(j_1,\ldots,j_d)$, let
$e_{\mathbf j}(x)=\prod_i e_{j_i}(x_i)$ and denote the corresponding
Fourier coefficients of $u$ and $F$ by $u_{\mathbf j}$ and
$F_{\mathbf j}$, respectively. Taking $v=e_{\mathbf j}$ in
(\ref{eq:C:weak_pure}) and applying the univariate identity in
each coordinate, we obtain
\[
\left(\sum_{i=1}^d\nu_{j_i}\right)u_{\mathbf j}=F_{\mathbf j},
\qquad
\sum_{\mathbf j}\nu_{j_i}^2|u_{\mathbf j}|^2\leq\|F\|_2^2.
\]
It follows that the pure derivatives of order $2s$ of the finite
partial sums converge in $L_2$ to the corresponding weak derivatives
of $u$. By Parseval's identity, we obtain the desired bound on each
pure derivative. Combining this bound with (\ref{eq:C:pure}), we
establish the second inequality in (\ref{eq:C:full_estimates}).

\paragraph{Approximation over the polynomial sieve}
We next show that, for $u\in W^{2s,2}(\mathcal X)$, there exists
$p_m\in\mathcal P_m$ such that
\begin{equation}\label{eq:C:simultaneous}
\|u-p_m\|_2+m^{-s}|u-p_m|_{s,2}
\leq C m^{-2s}\|u\|_{W^{2s,2}(\mathcal X)}.
\end{equation}
We need to control both errors in the above inequality with the same
approximating polynomial.

We extend $u$ as in the proof of (\ref{eq:C:pure}) to a function $U$
supported in the interior of a fixed cube containing $\mathcal X$.
Regard $U$ as a periodic function on this larger cube and let
$U_m=\sum_{\|\mathbf j\|_\infty\leq c_0m}
a_{\mathbf j}\exp(\mathrm i\omega_{\mathbf j}^\top x)$
be the corresponding partial Fourier sum, with
$\omega_{\mathbf j}$ a fixed multiple of $\mathbf j$ and $c_0>0$
a sufficiently small constant. By Parseval's identity, we have
\[
\|u-U_m\|_2+m^{-s}|u-U_m|_{s,2}
\leq C m^{-2s}\|u\|_{W^{2s,2}(\mathcal X)}.
\]
For each frequency in $U_m$, we replace the exponential by its Taylor
polynomial of order $m-1$ at the origin. More precisely, we take
\[
p_m(x)=\operatorname{Re}\left\{
\sum_{\|\mathbf j\|_\infty\leq c_0m}a_{\mathbf j}
\sum_{\ell=0}^{m-1}\frac{(\mathrm i\omega_{\mathbf j}^\top x)^\ell}{\ell!}
\right\}.
\]
The total degree is at most $m-1$, so $p_m\in\mathcal P_m$.
For $r=0,s$ and $m\geq2s+1$, we bound the uniform error in the
$r$th derivative of each exponential with respect to any coordinate by
\[
(Cc_0m)^r\frac{(Cc_0m)^{m-r}}{(m-r)!}\leq C m^r e^{-cm},
\]
where we have used Taylor's formula and the choice of $c_0$. Since
$\sum_{\|\mathbf j\|_\infty\leq c_0m}|a_{\mathbf j}|
\leq C m^{d/2}\|U\|_2$, the additional error is negligible in (\ref{eq:C:simultaneous}). For the finitely many smaller values
of $m$, we take $p_m=0$ and enlarge $C$. Thus, we have proved
(\ref{eq:C:simultaneous}).

By (\ref{eq:C:pop_normal}), $u_m(g)$ is the orthogonal
projection of $u=u(g)$ onto $\mathcal P_m$ under $a_h$. Thus, by
(\ref{eq:C:full_estimates}) and (\ref{eq:C:simultaneous}), we have
\begin{equation}\label{eq:C:galerkin}
\begin{aligned}
\|u-u_m(g)\|_h
&\leq\|u-p_m\|_h
\leq C(m^{-2s}+h^sm^{-s})h^{\tau-2s}\\
&\leq C h^\tau(mh)^{-s}\leq C h^{\tau+d/2},
\end{aligned}
\end{equation}
where the last two inequalities follow from (\ref{eq:C:scales}).
Applying (\ref{eq:C:local_embedding}) to $u-u_m(g)$ and recalling
(\ref{eq:C:full_estimates}), we obtain
\begin{equation}\label{eq:C:pop_stability}
\|u_m(f^*)-f^*\|_\infty\leq C h^\beta,\qquad
\sup_{\|g\|_\infty\leq1}\|u_m(g)\|_\infty\leq C.
\end{equation}

Let $R_{m,h}$ denote the reproducing kernel of $\mathcal P_m$
equipped with $a_h$ and write $R_x=R_{m,h}(x,\cdot)$.
By (\ref{eq:C:local_embedding}) and (\ref{eq:C:pop_normal}), we have
\[
R_{m,h}(x,x)^{1/2}
=\sup_{v\in\mathcal P_m\setminus\{0\}}\frac{|v(x)|}{\|v\|_h}
\leq C h^{-d/2},\qquad u_m(g)(x)=P(gR_x).
\]
Taking $g=\operatorname{sign}(R_x)$ in (\ref{eq:C:pop_stability})
and using the Cauchy--Schwarz inequality, we obtain
\begin{equation}\label{eq:C:pop_rows}
\begin{aligned}
\sup_x P|R_x|&\leq C,\qquad \sup_{x,z}|R_x(z)|\leq C h^{-d},\\
\sup_x P R_x^2&\leq\sup_x\|R_x\|_h^2\leq C h^{-d}.
\end{aligned}
\end{equation}

\subsubsection{The empirical reference function and the maximal kernel norm}
\label{proof:C:empirical}

\paragraph{Two preliminary bounds}
We first state a version of the matrix Bernstein inequality for
use here and in Section~\ref{proof:KRR}. Let $Z_1,\ldots,Z_n$ be independent
copies of a mean-zero random operator $Z$ between separable Hilbert
spaces with $\|Z\|_{\mathrm{op}}\leq B$. Suppose that
$\mathbb E(ZZ^*)\preceq V_1$ and $\mathbb E(Z^*Z)\preceq V_2$,
where $V_1,V_2$ are positive semidefinite trace class operators. Put
$v=\max_{i=1,2}\|V_i\|_{\mathrm{op}}>0$ and
$D=\{\operatorname{tr}(V_1)+\operatorname{tr}(V_2)\}/v$.
For $t\geq1$, with probability at least $1-e^{-t}$, we have
\begin{equation}\label{eq:C:bernstein}
\left\|\frac1n\sum_{i=1}^nZ_i\right\|_{\mathrm{op}}
\leq C\left\{\sqrt{\frac{v\{t+\log(2+D)\}}{n}}
+\frac{B\{t+\log(2+D)\}}{n}\right\}.
\end{equation}\cite{}
In finite dimensions, we apply Theorem~7.3.1 \cite{tropp2015introduction}, with variance bounds $nV_1$ and $nV_2$.
For the general case, we project the domain and range onto increasing
finite-dimensional subspaces spanned by eigenvectors of $V_2$ and
$V_1$, respectively. By including a leading eigenvector of the operator
with the larger norm, we keep the maximum of the two norms unchanged. The traces of the two variance bounds can only decrease
under these projections. Since the norms of the projected sums increase
to that of the original sum, we obtain (\ref{eq:C:bernstein}) by
passing to the limit. If both variance bounds vanish, $Z=0$
almost surely.

We shall also use a finite grid $\mathcal D_m\subset\mathcal X$ with
$|\mathcal D_m|\leq C m^{2d}$ such that
\begin{equation}\label{eq:C:grid}
\|v\|_\infty\leq2\max_{x\in\mathcal D_m}|v(x)|,
\qquad v\in\mathcal P_m.
\end{equation}
Indeed, by Markov's inequality for polynomials on $[0,1]$, we have
$\|\partial_i v\|_\infty\leq2(m-1)^2\|v\|_\infty$ for every $i$.
Hence, it suffices to take a regular grid of mesh $(4dm^2)^{-1}$.

\paragraph{Construction of the design event}
For any bounded measurable function $g$, we define
\[
(\mathcal U_n g)(x)\triangleq (P_n-P)(gR_x).
\]
By the reproducing property, we have $\mathcal U_n g\in\mathcal P_m$ and
$a_h(\mathcal U_n g,v)=(P_n-P)(gv)$ for $v\in\mathcal P_m$.
We shall show that, with probability at least $1-n^{-A}/2$,
\begin{equation}\label{eq:C:two_norms}
\begin{aligned}
\|\mathcal U_n v\|_h&\leq C_A h^\beta\|v\|_h,
&&v\in\mathcal P_m,\\
\|\mathcal U_n g\|_\infty&\leq C\|g\|_\infty,
&&g\ \text{bounded and measurable}.
\end{aligned}
\end{equation}

\noindent\textsc{\underline{Step 1: Control under the regularized norm.}}
For $a,b\in\mathcal P_m$, let $(a\otimes b)v=a_h(b,v)a$.
By the definition of $\mathcal U_n$, we can write its restriction to
$\mathcal P_m$ as $P_n(R_X\otimes R_X)-\mathcal S_{m,h}$, where
$\mathcal S_{m,h}=P(R_X\otimes R_X)$. Since
$a_h(\mathcal S_{m,h}v,v)=Pv^2\leq\|v\|_h^2$, we have
$0\preceq\mathcal S_{m,h}\preceq I$. By (\ref{eq:C:pop_rows}),
the centered operator $Z=R_X\otimes R_X-\mathcal S_{m,h}$ satisfies
\[
\|Z\|_{\mathrm{op}}\leq C h^{-d},\qquad
\mathbb E Z^2\preceq P\{\|R_X\|_h^2(R_X\otimes R_X)\}
\preceq C h^{-d}I.
\]
We now apply (\ref{eq:C:bernstein}) with $V_1=V_2=C h^{-d}I$ on
$\mathcal P_m$ and $t=(A+2)\log n$. Since $D=2m^d$ and
$\log m\lesssim\log n$, we see that with probability at least $1-n^{-A-2}$,
\[
\sup_{v\in\mathcal P_m\setminus\{0\}}
\frac{\|\mathcal U_n v\|_h}{\|v\|_h}
\leq C_A\left\{\sqrt{\frac{\log n}{nh^d}}+
\frac{\log n}{nh^d}\right\}\leq C_A h^\beta.
\]

\noindent\textsc{\underline{Step 2: Control under the sup-norm.}}
For each $x\in\mathcal D_m$, by (\ref{eq:C:pop_rows}) and
Bernstein's inequality, we have
\[
\mathbb P_{\otimes^n}\{P_n|R_x|>P|R_x|+1\}
\leq 2\exp(-cnh^d).
\]
Since $|\mathcal D_m|\leq C m^{2d}$ and $nh^d/\log n\to\infty$,
we conclude by the union bound that with probability at least
$1-n^{-A-2}$ for sufficiently large $n$,
$\max_{x\in\mathcal D_m}(P_n+P)|R_x|\leq C$.
On this event, we apply (\ref{eq:C:grid}) to the polynomial
$\mathcal U_n g$ to obtain
\[
\|\mathcal U_n g\|_\infty
\leq2\max_{x\in\mathcal D_m}|(P_n-P)(gR_x)|
\leq C\|g\|_\infty
\]
simultaneously for all bounded measurable $g$. This completes the proof
of (\ref{eq:C:two_norms}). We denote the intersection of
the two design events by $\mathcal E_{n,\lambda}$.

\paragraph{Bounding $\ell_{n,\lambda}$ and $\|h_{n,\lambda}-f^*\|_\infty$}
On $\mathcal E_{n,\lambda}$, it follows from the first inequality
in (\ref{eq:C:two_norms}) that, for all sufficiently large $n$,
\begin{equation}\label{eq:C:equiv}
\tfrac12\|v\|_h^2\leq\|v\|_{n,\lambda}^2
=\|v\|_h^2+a_h(\mathcal U_n v,v)
\leq\tfrac32\|v\|_h^2,\qquad v\in\mathcal P_m.
\end{equation}
Consequently, by (\ref{eq:C:local_embedding}), we have
$\ell_{n,\lambda}\leq C h^{-d/2}$.

To bound the reference error, we write
$e=h_{n,\lambda}-u_m(f^*)$ and $b=f^*-u_m(f^*)$.
Subtracting the second equation in (\ref{eq:C:pop_normal}) from the
reference equation in (\ref{eq:C:normal}), we have
\begin{equation}\label{eq:C:residual}
\langle e,v\rangle_{n,\lambda}=(P_n-P)(bv),\quad v\in\mathcal P_m,
\qquad\text{or equivalently}\qquad
e=\mathcal U_n b-\mathcal U_n e.
\end{equation}
Taking $v=e$ and using (\ref{eq:C:equiv}), we obtain
\[
\tfrac12\|e\|_h^2\leq\|b\|_\infty(P_n+P)|e|
\leq C\|b\|_\infty\|e\|_h.
\]
If we apply (\ref{eq:C:local_embedding}) directly to the preceding
bound, we lose a factor of $h^{-d/2}$. To avoid this loss, let
$J\geq1$ be a fixed integer such that $J\beta\geq d/2$. Iterating
(\ref{eq:C:residual}) $J$ times, we obtain
\[
e=\sum_{j=1}^J(-1)^{j-1}\mathcal U_n^j b
+(-1)^J\mathcal U_n^J e.
\]
By the second inequality in (\ref{eq:C:two_norms}), the sup-norm of
the sum is bounded by $C_J\|b\|_\infty$. For the last term, we
apply (\ref{eq:C:local_embedding}) and the first inequality in
(\ref{eq:C:two_norms}) to obtain
\[
\|\mathcal U_n^J e\|_\infty
\leq C h^{-d/2}(C_A h^\beta)^J\|e\|_h
\leq C_A\|b\|_\infty.
\]
Since $\|b\|_\infty\leq C h^\beta$ by (\ref{eq:C:pop_stability}),
we conclude that $\|h_{n,\lambda}-f^*\|_\infty\leq C_A h^\beta$.

\subsubsection{The conditional multiplier bound and conclusion}

It remains to verify the conditional multiplier bound.
Since $J_s(v)\geq\|v\|_2^2$ and $\lambda>0$, the regularized empirical
Gram matrix is positive definite for every realization of the design.
By (\ref{eq:C:sieve_kernel}), the function
\[
W_n(x)=\ell_{n,\lambda}^{-1}
\langle\xi,K_{n,\lambda}(x,\cdot)\rangle_n
\]
belongs to $\mathcal P_m$ as a function of $x$. Moreover, we have
\[
\|K_{n,\lambda}(x,\cdot)\|_{n,2}^2
\leq\|K_{n,\lambda}(x,\cdot)\|_{n,\lambda}^2
=K_{n,\lambda}(x,x)\leq\ell_{n,\lambda}^2.
\]
By Assumption~\ref{ass:error} and conditional independence,
$W_n(x)$ is conditionally sub-Gaussian with variance proxy
$\sigma^2/n$. Applying (\ref{eq:C:grid}) and taking a union bound, we
obtain, for $r_n=C_A\sigma\sqrt{\log n/n}$ with $C_A$ sufficiently large,
\[
\begin{aligned}
&\mathbb P_{\otimes^n}\{M_{n,\lambda}(r_n;\mathcal V_{n,\lambda})
>2r_n^2\mid\mathfrak X_n\}\\
&\qquad=\mathbb P_{\otimes^n}\{\|W_n\|_\infty>2r_n\mid\mathfrak X_n\}
\leq 2|\mathcal D_m|\exp\{-nr_n^2/(2\sigma^2)\}\leq n^{-A}/2.
\end{aligned}
\]
This verifies (\ref{eq:assumed_envelope}). Applying
Proposition~\ref{theo:linear} on $\mathcal E_{n,\lambda}$ and recalling
(\ref{eq:C:scales}), we conclude that with probability at least $1-n^{-A}$,
\[
\|\hat f_{n,\lambda}^{\mathrm s}-f^*\|_\infty
\leq C_A\left\{h^\beta+h^{-d/2}\sqrt{\log n/n}\right\}
\leq C_A(\log n/n)^{\beta/(2\beta+d)}.
\]
This completes the proof of Theorem~\ref{coro:Legendre_Sobolev}.

\subsection{A unified sup-norm upper bound for KRR estimators}\label{proof:KRR}

\subsubsection{Population quantities and the upper bound}

We now apply Proposition~\ref{theo:linear} to the KRR estimator in
Section~\ref{sec:regularized}. We express the upper bound in terms of
population quantities to facilitate comparison with
\cite{yang2017frequentist, fischer2020sobolev}.

Recall that $K_x=K(x,\cdot)$. We define the population covariance
operator $\mathcal S$ on $\mathbb H$, the population regularized
approximation $f_\lambda$, and the corresponding reproducing kernel
$\tilde K_\lambda$ by
\begin{equation}\label{eq:C:krr_pop}
\begin{aligned}
\mathcal S g&\triangleq P\{K_Xg(X)\},\qquad
f_\lambda\triangleq(\mathcal S+\lambda I)^{-1}P\{K_X f^*(X)\},\\
\tilde K_\lambda(x,z)&\triangleq
\langle(\mathcal S+\lambda I)^{-1}K_x,K_z\rangle_{\mathbb H}.
\end{aligned}
\end{equation}
In particular, $\tilde K_\lambda$ is the reproducing kernel under
the inner product $P(gv)+\lambda\langle g,v\rangle_{\mathbb H}$.
Its empirical counterpart is $K_{n,\lambda}$ in (\ref{eq:C:krr_kernel}).
For simplicity, we write
\[
\begin{aligned}
b_{\lambda,\infty}&\triangleq\|f_\lambda-f^*\|_\infty,&
b_{\lambda,2}&\triangleq\|f_\lambda-f^*\|_{\mathbb P_X,2},\\
\ell_\lambda^2&\triangleq\sup_{x\in\mathcal X}\tilde K_\lambda(x,x),&
\mathcal N_\lambda&\triangleq
\operatorname{tr}\{\mathcal S(\mathcal S+\lambda I)^{-1}\}.
\end{aligned}
\]
To measure the complexity of the kernel sections, we introduce the
pseudometric
\[
\rho_\lambda(x,z)
\triangleq\{\tilde K_\lambda(x,x)+\tilde K_\lambda(z,z)
-2\tilde K_\lambda(x,z)\}^{1/2}.
\]
Let $N(\delta,\mathcal X,\rho_\lambda)$ denote the covering number
of $\mathcal X$ under $\rho_\lambda$. If, for some $\mathcal A_\lambda
\geq1$ and a fixed $\nu_0>0$,
\begin{equation}\label{eq:C:entropy}
\log N(\epsilon\ell_\lambda,\mathcal X,\rho_\lambda)
\leq\mathcal A_\lambda+\nu_0\log(1/\epsilon),
\qquad 0<\epsilon\leq1,
\end{equation}
we set $\mathcal A_\lambda^\circ=\min\{\mathcal A_\lambda,\mathcal N_\lambda\}$.
Otherwise, we set $\mathcal A_\lambda^\circ=\mathcal N_\lambda$.

\begin{proposition}[KRR estimators]\label{theo:krr_sufficient}
Suppose that Assumption~\ref{ass:error} holds, $f^*$ is bounded,
and $K$ is bounded and continuous. Let
$0<\lambda\leq\min\{1,\|\mathcal S\|_{\mathrm{op}}\}$ and $t\geq3$.
If $n\geq C\ell_\lambda^2\{t+\log(2+\mathcal N_\lambda)\}$,
then, with probability at least $1-4e^{-t}$,
\begin{equation}\label{eq:C:krr_bound}
\begin{aligned}
\|\hat f_{n,\lambda}-f^*\|_\infty
\leq{}& b_{\lambda,\infty}
+C\ell_\lambda^2\left\{
b_{\lambda,2}\sqrt{\frac{t}{n}}+b_{\lambda,\infty}\frac{t}{n}\right\}+C\sigma\ell_\lambda\sqrt{\frac{\mathcal A_\lambda^\circ+t}{n}}.
\end{aligned}
\end{equation}
Here $C$ is a positive constant not depending on $n$, $t$, or
$\lambda$, and may depend on $\nu_0$ when (\ref{eq:C:entropy}) is used.
\end{proposition}

\subsubsection{Proof of Proposition~\ref{theo:krr_sufficient}}

\paragraph{Comparison of the two kernels}
For simplicity, we write $A_\lambda=\mathcal S+\lambda I$,
$\hat A_\lambda=\hat{\mathcal S}_n+\lambda I$, and
$u_x=A_\lambda^{-1/2}K_x$. For $a,b\in\mathbb H$, let
$(a\otimes b)v=\langle b,v\rangle_{\mathbb H}a$. We define
\[
S_\lambda=P(u_X\otimes u_X)=\mathcal S A_\lambda^{-1},\qquad
\mathcal R_{n,\lambda}=A_\lambda^{-1/2}(\hat{\mathcal S}_n-\mathcal S)A_\lambda^{-1/2}.
\]
Since $K$ is bounded, $\mathcal S$ is of trace class. Moreover, we have
\begin{equation}\label{eq:C:krr_size}
\begin{aligned}
&\|u_x\|_{\mathbb H}^2=\tilde K_\lambda(x,x)\leq\ell_\lambda^2,
\qquad \|u_x-u_z\|_{\mathbb H}=\rho_\lambda(x,z),\\
&\tfrac12\leq\|S_\lambda\|_{\mathrm{op}}\leq1,\qquad
\mathcal N_\lambda=P\|u_X\|_{\mathbb H}^2\leq\ell_\lambda^2.
\end{aligned}
\end{equation}
The lower bound follows from $\lambda\leq\|\mathcal S\|_{\mathrm{op}}$.

We first show that $\|\mathcal R_{n,\lambda}\|_{\mathrm{op}}\leq1/2$
with probability at least $1-e^{-t}$. Our argument is similar to that in \cite[Lemma~17]{fischer2020sobolev}. Note that
$\mathcal R_{n,\lambda}=(P_n-P)(u_X\otimes u_X)$. For
$Z=u_X\otimes u_X-S_\lambda$, we have
\[
\|Z\|_{\mathrm{op}}\leq 3\ell_\lambda^2,\qquad
\mathbb E Z^2\preceq P\{\|u_X\|_{\mathbb H}^2(u_X\otimes u_X)\}
\preceq\ell_\lambda^2 S_\lambda.
\]
We now apply (\ref{eq:C:bernstein}) with
$V_1=V_2=\ell_\lambda^2 S_\lambda$ and $D\leq4\mathcal N_\lambda$.
The desired probability bound follows from the condition on $n$.
On this event, we have
\begin{equation}\label{eq:C:inverse}
\tfrac23 I\preceq A_\lambda^{1/2}\hat A_\lambda^{-1}A_\lambda^{1/2}
=(I+\mathcal R_{n,\lambda})^{-1}\preceq2I.
\end{equation}
By (\ref{eq:C:krr_kernel}), we then obtain
\begin{equation}\label{eq:C:metric_comparison}
\begin{aligned}
\tfrac23\ell_\lambda^2&\leq\ell_{n,\lambda}^2\leq2\ell_\lambda^2,\\
\|\hat A_\lambda^{-1/2}(K_x-K_z)\|_{\mathbb H}^2
&\leq2\rho_\lambda(x,z)^2,\qquad x,z\in\mathcal X.
\end{aligned}
\end{equation}

\paragraph{Bounding the reference error}
By (\ref{eq:C:normal}) and (\ref{eq:C:krr_pop}), we have
\[
A_\lambda^{-1/2}\hat A_\lambda(h_{n,\lambda}-f_\lambda)
=(P_n-P)\{u_X(f^*(X)-f_\lambda(X))\}.
\]
Note that the norm of $U=u_X(f^*(X)-f_\lambda(X))$ is bounded by
$\ell_\lambda b_{\lambda,\infty}$ and its second moment is bounded by
$\ell_\lambda^2 b_{\lambda,2}^2$. Regarding $U-PU$ as an operator
from $\mathbb R$ to $\mathbb H$, we apply (\ref{eq:C:bernstein}) with
$V_1=P(U\otimes U)$ and $V_2=P\|U\|_{\mathbb H}^2$.
Here $D=2$ unless $U=0$ almost surely, in which case the
bound holds trivially. Thus, except on an event of probability at most $e^{-t}$,
we have
\[
\|(P_n-P)U\|_{\mathbb H}\leq C\ell_\lambda
\left\{b_{\lambda,2}\sqrt{t/n}+b_{\lambda,\infty}t/n\right\}.
\]
Recall that $\|g\|_\infty\leq\ell_\lambda\|A_\lambda^{1/2}g\|_{\mathbb H}$
for every $g\in\mathbb H$. Combining this inequality with the preceding
bound and (\ref{eq:C:inverse}), we obtain
\begin{equation}\label{eq:C:krr_ref}
\|h_{n,\lambda}-f^*\|_\infty
\leq b_{\lambda,\infty}
+C\ell_\lambda^2\left\{b_{\lambda,2}\sqrt{t/n}
+b_{\lambda,\infty}t/n\right\}.
\end{equation}

\paragraph{Bounding the detection cost}
Let $q_x=\hat A_\lambda^{-1/2}K_x$ and define
\[
B_n=P_n(q_X\otimes q_X),\qquad
G_n=\frac1n\sum_{i=1}^n\xi_i q_{X_i}.
\]
We have $B_n=\hat A_\lambda^{-1/2}\hat{\mathcal S}_n
\hat A_\lambda^{-1/2}\preceq I$. Moreover, on the event in
(\ref{eq:C:inverse}), we have
\[
\operatorname{tr}(B_n)=P_n\|q_X\|_{\mathbb H}^2
\leq2P_n\|u_X\|_{\mathbb H}^2.
\]
It follows from (\ref{eq:C:krr_size}) that $P\|u_X\|_{\mathbb H}^4
\leq\ell_\lambda^2\mathcal N_\lambda$.
Applying Bernstein's inequality and using the sample size condition,
we see that with probability at least $1-e^{-t}$,
\[
P_n\|u_X\|_{\mathbb H}^2
\leq\mathcal N_\lambda+
C\{\sqrt{\ell_\lambda^2\mathcal N_\lambda t/n}
+\ell_\lambda^2t/n\}\leq C\mathcal N_\lambda,
\]
where we have used $\mathcal N_\lambda\geq1/2$ in the last inequality.
Let $\mathcal E_{n,\lambda}$ denote the intersection of this event
with the two design events on which we established
(\ref{eq:C:inverse}) and (\ref{eq:C:krr_ref}). By the union bound,
we have $\mathbb P_{\otimes^n}(\mathcal E_{n,\lambda})\geq1-3e^{-t}$.

In the rest of the proof, we condition on a realization of the
design points in $\mathcal E_{n,\lambda}$. By (\ref{eq:C:krr_kernel}),
we can write the multiplier supremum as
\begin{equation}\label{eq:C:krr_process}
M_{n,\lambda}(r;\mathcal V_{n,\lambda})
=r\sup_{x\in\mathcal X}|W(x)|,\qquad
W(x)=\frac{\langle G_n,q_x\rangle_{\mathbb H}}{\ell_{n,\lambda}}.
\end{equation}
For any $v\in\mathbb H$, it follows from Assumption~\ref{ass:error} that
\begin{equation}\label{eq:C:mgf}
\mathbb E_{\otimes^n}
\{\exp(\langle G_n,v\rangle_{\mathbb H})\mid\mathfrak X_n\}
\leq\exp\{\sigma^2\langle B_nv,v\rangle_{\mathbb H}/(2n)\}.
\end{equation}

\noindent\textsc{\underline{Step 1: The effective dimension.}}
Since $\|q_x\|_{\mathbb H}\leq\ell_{n,\lambda}$, we have
$\sup_x|W(x)|\leq\|G_n\|_{\mathbb H}$. To bound the right-hand side,
we introduce an auxiliary standard Gaussian vector $Z$ on the span
of $q_{X_1},\ldots,q_{X_n}$, conditionally independent of the errors.
In (\ref{eq:C:mgf}), we take
$v=\sqrt{n/(2\sigma^2)}Z$ and integrate with respect to the Gaussian
vector to obtain
\[
\begin{aligned}
\mathbb E_{\otimes^n}\{\exp(n\|G_n\|_{\mathbb H}^2/(4\sigma^2))
\mid\mathfrak X_n\}
&\leq\mathbb E_Z\exp\{\langle B_n Z,Z\rangle_{\mathbb H}/4\}\\
&=\prod_j(1-\omega_j/2)^{-1/2}
\leq\exp\{C\mathcal N_\lambda\},
\end{aligned}
\]
where $\omega_j$ are the nonzero eigenvalues of $B_n$.
The last inequality follows from $0\leq\omega_j\leq1$ and
$\sum_j\omega_j\leq C\mathcal N_\lambda$. By Markov's inequality,
with conditional probability at least $1-e^{-t}$, we have
\begin{equation}\label{eq:C:krr_dim}
\sup_{x\in\mathcal X}|W(x)|
\leq C\sigma\sqrt{(\mathcal N_\lambda+t)/n}.
\end{equation}

\noindent\textsc{\underline{Step 2: The covering numbers.}}
Suppose that (\ref{eq:C:entropy}) holds. By (\ref{eq:C:mgf}),  $W(x)$ is conditionally sub-Gaussian with variance proxy
$\sigma^2/n$. Moreover, by (\ref{eq:C:metric_comparison}), we can
bound the variance proxy for $W(x)-W(z)$ by
\[
\frac{\sigma^2\|q_x-q_z\|_{\mathbb H}^2}{n\ell_{n,\lambda}^2}
\leq\frac{3\sigma^2\rho_\lambda(x,z)^2}{n\ell_\lambda^2}.
\]
For each $j\geq0$, we take a $2^{-j}\ell_\lambda$-net $\mathcal D_j$
under $\rho_\lambda$ such that
$\log|\mathcal D_j|\leq\mathcal A_\lambda+\nu_0 j\log 2$
and let $\pi_j x$ be a nearest point to $x$ in $\mathcal D_j$.
By (\ref{eq:C:metric_comparison}), $W(\pi_j x)\to W(x)$.
For $j\geq1$, the distance between $\pi_j x$ and $\pi_{j-1}x$ is at most
$3\cdot2^{-j}\ell_\lambda$. We apply the union bound over
$\mathcal D_0$ and all such pairs in $\mathcal D_j\times\mathcal D_{j-1}$.
Choosing the failure probability at each level to be
$2^{-j-1}e^{-t}$ for $j\geq0$, we obtain
\[
\begin{aligned}
\sup_x|W(x)|
&\leq\max_{z\in\mathcal D_0}|W(z)|
+\sum_{j\geq1}\sup_x|W(\pi_jx)-W(\pi_{j-1}x)|\\
&\leq\frac{C\sigma}{\sqrt n}
\sum_{j\geq0}2^{-j}\sqrt{\mathcal A_\lambda+t+j}
\leq C\sigma\sqrt{(\mathcal A_\lambda+t)/n}
\end{aligned}
\]
with conditional probability at least $1-e^{-t}$.

\noindent\textsc{\underline{Step 3: Verification of (\ref{eq:assumed_envelope}).}}
We choose the bound in Step 1 or Step 2 according to the definition
of $\mathcal A_\lambda^\circ$. Note that this choice depends only on
population quantities. Thus, by (\ref{eq:C:krr_process}), we have
(\ref{eq:assumed_envelope}) with
\[
r_n=C_{\mathrm{env}}\sigma\sqrt{(\mathcal A_\lambda^\circ+t)/n},
\qquad \eta_n=e^{-t}
\]
for a sufficiently large $C_{\mathrm{env}}$. Applying
Proposition~\ref{theo:linear} with $\gamma_n=3e^{-t}$ and using
(\ref{eq:C:metric_comparison}) and (\ref{eq:C:krr_ref}), we obtain
(\ref{eq:C:krr_bound}).

\subsubsection{Two applications of (\ref{eq:C:krr_bound})}
\label{proof:C:krr_rates}

We now use the two bounds on the detection cost to recover the sup-norm rates in the settings of
\cite{yang2017frequentist, fischer2020sobolev}. Suppose that
$\mathbb P_X$ has full support on $\mathcal X$. Let $(\mu_j,\psi_j)$
be the positive eigenpairs of the integral operator
$g\mapsto P\{K(\cdot,X)g(X)\}$ on $L_2(\mathbb P_X)$, with the
$\psi_j$ orthonormal. We use their continuous versions. For
$f^*=\sum_j\theta_j\psi_j$, we have the spectral representations
\begin{equation}\label{eq:C:krr_spectral}
\begin{aligned}
\tilde K_\lambda(x,z)
&=\sum_j\frac{\mu_j}{\mu_j+\lambda}\psi_j(x)\psi_j(z),
&\mathcal N_\lambda&=\sum_j\frac{\mu_j}{\mu_j+\lambda},\\
f^*-f_\lambda&=\sum_j\frac{\lambda\theta_j}{\mu_j+\lambda}\psi_j.
\end{aligned}
\end{equation}
In both applications, we take $f^*$ to be the continuous representative
of its expansion. Let $t=(A+2)\log n$ for any fixed $A>0$.
The following bounds then hold with probability at least
$1-n^{-A}$ for all sufficiently large $n$.

\paragraph{Polynomial eigenvalue decay}
Consider the univariate setting of
\cite[Corollary~2.1]{yang2017frequentist}. Suppose that
$\mu_j\asymp j^{-2\nu}$ for some $\nu>1/2$,
$\sup_j\|\psi_j\|_\infty\leq C$, and
$|\psi_j(x)-\psi_j(z)|\leq Cj|x-z|$. Let
$a=\lambda^{1/(2\nu)}$. Splitting the series in
(\ref{eq:C:krr_spectral}) at $j=\lceil a^{-1}\rceil$, we obtain
$\mathcal N_\lambda\asymp\ell_\lambda^2\asymp a^{-1}$.
Moreover, for any $0<\gamma<\min\{\nu-1/2,1\}$, we have
\[
\rho_\lambda(x,z)^2
\leq C\lambda^{-1}|x-z|^{2\gamma}
\sum_{j\geq1}j^{-2\nu+2\gamma}
\leq C\lambda^{-1}|x-z|^{2\gamma}.
\]
We verify (\ref{eq:C:entropy}) with
$\mathcal A_\lambda=C\log(e/\lambda)$ by taking an equally spaced
grid on $[0,1]$.

Suppose first that $\sum_j j^{2\nu}\theta_j^2\leq R^2$.
By the Cauchy--Schwarz inequality and (\ref{eq:C:krr_spectral}), we have
\[
b_{\lambda,\infty}\leq C R\sqrt{\lambda}\ell_\lambda
\leq C R a^{\nu-1/2},\qquad b_{\lambda,2}\leq C R a^\nu.
\]
Taking $a\asymp(\log n/n)^{1/(2\nu)}$ in (\ref{eq:C:krr_bound}), we obtain
\[
\|\hat f_{n,\lambda}-f^*\|_\infty
\leq C_A(\log n/n)^{(\nu-1/2)/(2\nu)}.
\]
Suppose next that $\sum_j j^\nu|\theta_j|\leq R$. We have
$b_{\lambda,2}\leq b_{\lambda,\infty}\leq C R a^\nu$, since
$\lambda/(\mu_j+\lambda)\leq C(aj)^\nu$.
Taking $a\asymp(\log n/n)^{1/(2\nu+1)}$, we obtain
\[
\|\hat f_{n,\lambda}-f^*\|_\infty
\leq C_A(\log n/n)^{\nu/(2\nu+1)}.
\]
For both choices, $na/\log n\to\infty$, so the sample size
condition holds. To check the contribution of the two terms in braces in
(\ref{eq:C:krr_bound}), we multiply their sum by $\ell_\lambda^2$.
The resulting term is bounded by
\[
\begin{cases}
C_A(a^{2\nu-1}+a^{3\nu-3/2})=o(a^{\nu-1/2}),
&\text{in the first case},\\
C_A(a^{2\nu-1/2}+a^{3\nu})=o(a^\nu),
&\text{in the second case},
\end{cases}
\]
since $\nu>1/2$. Thus, we recover the two rates in
\cite[Corollary~2.1]{yang2017frequentist}.

\paragraph{Source and embedding conditions}
Following \cite[Remark~4]{fischer2020sobolev}, for $r>0$ we define
$\mathbb H^r$ by the norm
$\|\sum_j c_j\psi_j\|_{\mathbb H^r}^2=\sum_j c_j^2/\mu_j^r$
on the subspace of expansions for which the sum is finite.
Suppose that, for $0<p\leq\alpha\leq1$ and $\alpha<r\leq2$,
\[
\mathcal N_\lambda\leq C\lambda^{-p},\qquad
\|g\|_\infty\leq C\|g\|_{\mathbb H^\alpha},\quad
g\in\mathbb H^\alpha,\qquad
\|f^*\|_{\mathbb H^r}\leq R.
\]
By duality, we have
$\sup_x\sum_j\mu_j^\alpha\psi_j(x)^2\leq C$.
Indeed, we apply the embedding inequality to a finite sum with
$c_j=\mu_j^\alpha\psi_j(x)$ on an arbitrary initial segment and then
let the number of terms tend to infinity. It also follows from the
embedding that the expansions in $\mathbb H^\alpha$ converge
uniformly. Consequently, by (\ref{eq:C:krr_spectral}), we have
\[
\begin{aligned}
\ell_\lambda^2
&\leq C\sup_{u>0}\frac{u^{1-\alpha}}{u+\lambda}
\leq C\lambda^{-\alpha},\\
b_{\lambda,\infty}^2
&\leq C\|f^*-f_\lambda\|_{\mathbb H^\alpha}^2
\leq C R^2\sup_{u>0}\frac{\lambda^2 u^{r-\alpha}}{(u+\lambda)^2}
\leq C R^2\lambda^{r-\alpha}.
\end{aligned}
\]
Similarly, $b_{\lambda,2}^2\leq C R^2\lambda^r$.
We take $\lambda\asymp n^{-1/(r+p)}$. Since
$n\lambda^\alpha/\log n\to\infty$, the sample size condition holds.
Moreover, both terms in braces in (\ref{eq:C:krr_bound}),
after multiplication by $\ell_\lambda^2$, are $o(\lambda^{(r-\alpha)/2})$.
Finally, since $p>0$ and $\mathcal A_\lambda^\circ\leq\mathcal N_\lambda$,
we have
\[
\ell_\lambda\sqrt{(\mathcal A_\lambda^\circ+t)/n}
\leq C_A n^{-1/2}\lambda^{-(\alpha+p)/2}
\leq C_A\lambda^{(r-\alpha)/2}.
\]
Substituting these bounds into (\ref{eq:C:krr_bound}), we obtain
\[
\|\hat f_{n,\lambda}-f^*\|_\infty
\leq C_A n^{-(r-\alpha)/\{2(r+p)\}},
\]
which recovers the polynomial exponent in
\cite[Remark~4]{fischer2020sobolev}.

\section{Proof of the results in Section~\ref{sec:nn}}\label{proof_section_nn}

\subsection{Proof of the results in Section~\ref{sec:nn:subsec:inconsistency}}
\label{proof:nn_inconsistency}

\subsubsection{Jump discontinuities at unknown locations}\label{proof:nn_jump}

We first give an example in which no estimator is uniformly consistent
under the sup-norm loss. Suppose that $X$ is uniformly distributed on
$[0,1]^d$ and $\xi=0$. Consider the class
\begin{equation}\label{eq:nn_jump_class}
\mathcal F_{\mathrm{jump}}^*
\triangleq\{f_\tau(x)=\mathbf 1_{\{x_1\geq\tau\}}:
                  1/4\leq\tau\leq3/4\}.
\end{equation}
We use $\mathbb P_f$ to denote the joint distribution of the $n$
observations under the regression function $f$. We show that, for every
$n\geq1$,
\begin{equation}\label{eq:nn_jump_lower}
\inf_{\hat f_n}\sup_{f^*\in\mathcal F_{\mathrm{jump}}^*}
\mathbb P_{f^*}\left\{\|\hat f_n-f^*\|_\infty\geq1/2\right\}
\geq3/8,
\end{equation}
where we take the infimum over all measurable estimators.

Let $\tau_0=1/2$ and $\tau_1=1/2+1/(4n)$. We generate the two samples
under $f_{\tau_0}$ and $f_{\tau_1}$ using the same design points.
On the event $\mathcal A_n=\{X_{i,1}\notin[\tau_0,\tau_1)
\text{ for all }1\leq i\leq n\}$, we observe the same responses
under the two regression functions. Since
$\|f_{\tau_0}-f_{\tau_1}\|_\infty=1$, any given estimator incurs
a sup-norm error of at least $1/2$ for at least one of the two
regression functions on $\mathcal A_n$. Thus, we have
\[
\sum_{j=0}^1\mathbb P_{f_{\tau_j}}
 \{\|\hat f_n-f_{\tau_j}\|_\infty\geq1/2\}
\geq\mathbb P_X^{\otimes n}(\mathcal A_n)
=\left(1-\frac{1}{4n}\right)^n\geq\frac34.
\]
We obtain (\ref{eq:nn_jump_lower}) by considering the larger of the
two probabilities.

\subsubsection{Proof of Example~\ref{ex:nn_inconsistency}}\label{proof:nn_spike}

\paragraph{Construction of a global LSE}
Let $m=\lceil(n+1)^{1/d}\rceil$. We partition $[0,1]^d$ into $m^d$
cubes of side length $1/m$, assigning each common face to just one
cube. Since $m^d\geq n+1$, we can choose the first cube $Q_n$ in
lexicographic order that contains no design point. Let $x_{Q_n}$
denote its center. We define
\begin{equation}\label{eq:nn_inconsistent_spike}
\hat f_n(x)\triangleq
\sigma\left\{1-2m\sum_{j=1}^d|x_j-x_{Q_n,j}|\right\}.
\end{equation}
To represent (\ref{eq:nn_inconsistent_spike}) in the form
(\ref{eq:regular_relu}), we use the first hidden layer to compute
$\sigma(x_j-x_{Q_n,j})$ and $\sigma(x_{Q_n,j}-x_j)$ for
$j=1,\ldots,d$. In the second hidden layer, we assign weight $-2m$
to each of these $2d$ outputs and set the bias equal to one.
Since $\sigma(t)+\sigma(-t)=|t|$, we obtain $\hat f_n$ by setting
the output weight equal to one and the output bias equal to zero.
The two hidden layers have widths $2d$ and one, respectively.
Including the output weight, we use $4d+(2d+1)+1=6d+2$ nonzero
parameters. Thus, $\hat f_n\in\mathcal G_n^{\mathrm{ReLU}}$.

\paragraph{Estimation error and detection strength}
The positive set of $\hat f_n$ lies in the interior of $Q_n$.
Consequently, $\hat f_n(X_i)=Y_i=0$ for every $i$, so $\hat f_n$
is a global LSE. Since $0\leq\hat f_n\leq1$ and
$\hat f_n(x_{Q_n})=1$, under Assumption~\ref{ass:marginal} we have
\[
\|\hat f_n-f^*\|_{\mathbb P_X,2}^2
\leq\mathbb P_X(Q_n)\leq\overline p\,m^{-d}
\leq\frac{\overline p}{n+1},
\qquad \|\hat f_n-f^*\|_\infty=1.
\]
This proves (\ref{eq:nn_inconsistent_losses}). Furthermore, with
$h_n=f^*=0$, for every feasible perturbation we have
\[
D_T(\hat f_n,0)=-\tfrac12\|T(\hat f_n)\|_{n,2}^2\leq0,
\qquad B_T(\hat f_n,0)=\langle\xi,\Delta_T(\hat f_n)\rangle_n=0.
\]
Thus, we cannot detect this global minimizer by any feasible perturbation.

\subsection{Proof of Proposition~\ref{prop:nn_residual}}\label{proof:nn_residual}

We first establish two properties of the local residual branch.
We show that the empirical projection onto its span approximates
every admissible trunk uniformly and that we can control the
detection cost by considering only the grid vertices. We then verify
(\ref{eq:separation_condition}) by perturbing the branch coefficients
while keeping the trunk fixed.

\subsubsection{Properties of the fixed features}\label{proof:nn_residual_features}

\paragraph{ReLU representation}
For each $\nu\in\mathcal J_m$, we first compute the $2d$ quantities
$\sigma(mx_j-\nu_j)$ and $\sigma(\nu_j-mx_j)$, $1\leq j\leq d$.
For $a,b\geq0$, we can compute $\max(a,b)$ in two hidden layers
by computing $\sigma(a-b)$ and $\sigma(b)$ in the first layer and
applying $\sigma$ to their sum in the second. By pairing the entries
successively and retaining an unpaired entry, if any, we compute
the two maxima in (\ref{eq:nn_residual_features}) in parallel.
One more hidden layer suffices to compute $R_{m,\nu}$. Repeating
this construction in parallel over $\nu\in\mathcal J_m$, we obtain
$R_m$ with at most $2\lceil\log_2 d\rceil+2$ hidden layers, width
at most $2dk_m$ and at most $Cdk_m$ nonzero parameters. All these
parameters are fixed.

\paragraph{Piecewise linear interpolation}
We write $h=1/m$ and $k=k_m$. For $b\in\{0,\ldots,m-1\}^d$ and a
permutation $\pi$ of $\{1,\ldots,d\}$, consider the simplex
\begin{equation}\label{eq:nn_residual_cells}
A_{b,\pi}=\{h(b+y):1\geq y_{\pi(1)}\geq\cdots\geq y_{\pi(d)}\geq0\}.
\end{equation}
Its vertices are $h\nu_0,\ldots,h\nu_d$, with $\nu_0=b$ and
$\nu_j=b+\sum_{l=1}^j e_{\pi(l)}$, where $e_l$ denotes the $l$th
coordinate vector. We set $y_{\pi(0)}=1$ and $y_{\pi(d+1)}=0$.
For $x=h(b+y)\in A_{b,\pi}$, by (\ref{eq:nn_residual_features})
we have
\[
R_{m,\nu_j}(x)=y_{\pi(j)}-y_{\pi(j+1)},\qquad 0\leq j\leq d.
\]
Indeed, for $\nu_j$ the two maxima are $y_{\pi(j+1)}$ and
$1-y_{\pi(j)}$, respectively. If $\nu$ is a vertex of the cube
other than the above $d+1$ vertices, then some coordinate with a
smaller $y$ is increased by one while a coordinate with a larger
or equal $y$ is unchanged. The two maxima then sum to at least
one. For any vertex outside the cube, at least one maximum is at
least one. Thus, all the remaining features vanish on $A_{b,\pi}$.
In particular,
\begin{equation}\label{eq:nn_residual_partition_properties}
R_{m,\nu}\geq0,\qquad \sum_{\nu\in\mathcal J_m}R_{m,\nu}=1,\qquad
R_{m,\nu}(h\mu)=\mathbf1_{\{\mu=\nu\}}.
\end{equation}

Let $\mathcal V_m$ be the span of the features. For a bounded
function $u$, we define its interpolant in $\mathcal V_m$ by
\[
(I_m u)(x)=\sum_{\nu\in\mathcal J_m}u(h\nu)R_{m,\nu}(x).
\]
Since every vertex of a simplex is at most $\sqrt d\,h$ away from
any point in the simplex, we have
\begin{equation}\label{eq:D:interp}
\|I_m f^*-f^*\|_\infty\leq L(\sqrt d\,h)^\beta,\qquad
\sup_{\operatorname{Lip}(g)\leq L_g}\|I_m g-g\|_\infty
       \leq\sqrt d\,L_gh.
\end{equation}

\subsubsection{The empirical projection onto the local branch}

\paragraph{The empirical Gram matrix}
We use the following notation for the population and empirical
Gram matrices,
\[
G=\mathbb E[R_m(X)R_m(X)^\top],\qquad
\hat G=P_n\{R_m(X)R_m(X)^\top\}.
\]
We first show that, with
probability at least $1-n^{-A-1}$,
\begin{equation}\label{eq:D:gram}
cI_k\preceq k\hat G\preceq CI_k,\qquad
\max_{\nu}\sum_\mu|(\hat G^{-1})_{\nu\mu}|\leq Ck .
\end{equation}

\noindent\textsc{\underline{Step 1. Eigenvalue bounds.}}
For any vector $a=(a_\nu)_{\nu\in\mathcal J_m}$, by integrating the
products of the barycentric coordinates over $S=A_{b,\pi}$, we obtain
\[
\int_S\{a^\top R_m(x)\}^2\,dx
=\frac{|S|}{(d+1)(d+2)}
\left\{\sum_{j=0}^d a_{\nu_j}^2+
       \left(\sum_{j=0}^d a_{\nu_j}\right)^2\right\}.
\]
Here $|S|=h^d/d!$, and each vertex belongs to at least one and at
most $2^dd!$ simplices. Summing over the simplices and applying
Assumption~\ref{ass:marginal}, we obtain
$cI_k\preceq kG\preceq CI_k$. The product $R_{m,\nu}R_{m,\mu}$
vanishes if $\|\nu-\mu\|_\infty>1$. Each product is bounded by
one and has second moment at most $C/k$. By Bernstein's inequality
and a union bound over at most $3^dk$ entries, with probability
at least $1-n^{-A-1}$ we have
\[
k\max_\nu\sum_\mu|\hat G_{\nu\mu}-G_{\nu\mu}|
\leq C_A\left\{\sqrt{k\log n/n}+k\log n/n\right\}=o(1).
\]
In the last step, we used $k\asymp(n/\log n)^{d/(2\beta+d)}$.
This proves the first assertion in (\ref{eq:D:gram}).

\medskip
\noindent\textsc{\underline{Step 2. A bound on the row sums.}}
On the above event, choose a fixed $C_0$ such that
$W=I_k-k\hat G/C_0$ has operator norm at most $\rho<1$.
Since $(W^j)_{\nu\mu}=0$ for $\|\nu-\mu\|_\infty>j$, the $\nu$th
row of $W^j$ has at most $(2j+1)^d$ nonzero entries. By the
Cauchy--Schwarz inequality and the series expansion of $(I_k-W)^{-1}$,
we obtain
\[
\max_\nu\sum_\mu|(\hat G^{-1})_{\nu\mu}|
\leq\frac{k}{C_0}\sum_{j=0}^\infty(2j+1)^{d/2}\rho^j\leq Ck .
\]

\paragraph{Approximation of the reference function and the trunk}
On the event in (\ref{eq:D:gram}), let $\hat\Pi_m$ denote the
empirical orthogonal projection onto $\mathcal V_m$. We have
\[
(\hat\Pi_m u)(x)=R_m(x)^\top\hat G^{-1}P_n\{R_m(X)u(X)\}.
\]
By (\ref{eq:nn_residual_partition_properties}),
$P_n R_{m,\nu}=\sum_\mu\hat G_{\nu\mu}\leq C/k$, since each row has
at most $3^d$ nonzero entries and $\|\hat G\|_{\mathrm{op}}\leq C/k$.
Hence, by (\ref{eq:D:gram}), $\|\hat\Pi_m u\|_\infty\leq C\|u\|_\infty$.
Since $\hat\Pi_m I_m u=I_m u$, we can apply this bound to $u-I_m u$.
With $h_n=\hat\Pi_m f^*$, by (\ref{eq:D:interp}) we conclude that
\begin{equation}\label{eq:D:branchApprox}
\|h_n-f^*\|_\infty\leq Ch^\beta,\qquad
\sup_{\operatorname{Lip}(g)\leq L_g}\|g-\hat\Pi_m g\|_\infty
\leq C_{\mathrm{tr}}L_gh .
\end{equation}
In particular, for any $f=g_\theta+\gamma^\top R_m$ in
(\ref{eq:nn_residual_class_lse}), we have
$f-\hat\Pi_m f=g_\theta-\hat\Pi_m g_\theta$.

\subsubsection{Construction of the perturbation and verification of detectability}

Let $K_{n,0}(x,z)=R_m(x)^\top\hat G^{-1}R_m(z)$ and
$\ell_{n,0}=\sup_x\sqrt{K_{n,0}(x,x)}$. By
(\ref{eq:nn_residual_partition_properties}) and (\ref{eq:D:gram}),
$\ell_{n,0}\leq C\sqrt{k}$. Set
\[
r_n=C_A\sqrt{\log n/n},\qquad
u_n=C_{\mathrm{tr}}L_gh+4r_n\ell_{n,0}.
\]
For $f\in\mathcal B(u_n,h_n;L_\infty)$, we choose $x_f$ such that
$|f(x_f)-h_n(x_f)|>u_n$ and let $s_f$ denote the sign of this
difference. By (\ref{eq:D:branchApprox}), we have
\[
s_f\{(\hat\Pi_m f)(x_f)-h_n(x_f)\}>4r_n\ell_{n,0}.
\]
In (\ref{eq:kernel_section_sol}), we choose the magnitude
$t_f=r_n K_{n,0}(x_f,x_f)/\ell_{n,0}$. Since $R_m(x_f)\ne0$,
we have $t_f>0$. Thus, our perturbation is
\begin{equation}\label{eq:nn_residual_operator}
\Delta_T(f)(x)=-s_f\frac{r_n}{\ell_{n,0}}K_{n,0}(x_f,x).
\end{equation}
Since $\Delta_T(f)\in\mathcal V_m$, we can implement this perturbation
by changing $\gamma$ alone. Also,
$\langle K_{n,0}(x,\cdot),u\rangle_n=(\hat\Pi_m u)(x)$ for every
$u$. Consequently,
\[
\begin{aligned}
D_T(f,h_n)
&=\frac{r_n}{\ell_{n,0}}s_f\{(\hat\Pi_m f)(x_f)-h_n(x_f)\}
 -\frac{r_n^2K_{n,0}(x_f,x_f)}{2\ell_{n,0}^2}
 >\frac72r_n^2,\\
B_T(f,h_n)&=0,
\end{aligned}
\]
since $f^*-h_n$ is empirically orthogonal to $\mathcal V_m$.

To bound the detection cost, we note that
$x\mapsto\langle\xi,K_{n,0}(x,\cdot)\rangle_n$ belongs to
$\mathcal V_m$. By (\ref{eq:nn_residual_partition_properties}), its
absolute maximum is attained at a grid vertex. At each vertex
$h\nu$, conditional on $\mathfrak X_n$, the multiplier is sub-Gaussian
with variance proxy $\sigma^2K_{n,0}(h\nu,h\nu)/n$. By a union bound
over the $k$ vertices, for sufficiently large $C_A$ we have
\[
\sup_x|\langle\xi,K_{n,0}(x,\cdot)\rangle_n|
\leq r_n\ell_{n,0}
\]
with conditional probability at least $1-n^{-A-1}$. Thus, on
this event, by (\ref{eq:nn_residual_operator}) we have
\[
Z_{T,0}(u_n,h_n;L_\infty)
\leq \frac{r_n}{\ell_{n,0}}\sup_x
   |\langle\xi,K_{n,0}(x,\cdot)\rangle_n|
\leq r_n^2.
\]
Outside the design event in
(\ref{eq:D:gram}), we set $h_n=0$, $u_n=1$ and $T(f)=f$.
Thus we may use the envelope $r_n^2$ in (\ref{regu:evelope}).
By Theorem~\ref{theo:general_loss} and (\ref{eq:D:branchApprox}),
with probability at least $1-2n^{-A-1}$ we have
\[
\|\hat f_{n,m}^{\mathrm{res}}-f^*\|_\infty
\leq C_A\{h^\beta+L_gh+\sqrt{k\log n/n}\}
\leq C_A(\log n/n)^{\beta/(2\beta+d)}
\]
simultaneously for every global LSE. This proves (\ref{eq:nn_residual_bound}).

\subsection{Proof of Theorem~\ref{theo:shallow_Lip_NN_lse}}\label{proof:nn_shallow}

We first show how to modify the cone perturbation in
(\ref{lip:unified_operator_sol}) so that the perturbed function
belongs to $\mathcal F_n^{\mathrm{NN}}(L)$. We then quantify the
effect of this modification on the detection strength, bias and cost.

\subsubsection{Preliminaries}\label{proof:nn_shallow_existence}

\paragraph{Representation of a shallow ReLU network}
We call a point in $(0,1)$ an interior breakpoint of a continuous
piecewise linear function if its left and right slopes differ at
this point. For $d=1$ and $\ell_n=1$, we can write
(\ref{eq:regular_relu}) as
\[
g_\theta(x)=b+\sum_{j=1}^{w_n}a_j\sigma\{(A_1)_{j1}x+(b_1)_j\}.
\]
For a summand to contribute an interior breakpoint, all three
parameters $a_j,(A_1)_{j1}$ and $(b_1)_j$ must be nonzero.
Since each summand contributes at most one breakpoint, any
$f\in\mathcal F_n^{\mathrm{NN}}(L)$ has at most
$m_n=\min\{w_n,\lfloor s_n/3\rfloor\}$ interior breakpoints.
Here we count all nonzero parameters, including those in the output
layer, and use the usual integer part for the network size.

Conversely, let $g$ be continuous and piecewise linear with interior
breakpoints $0<\tau_1<\cdots<\tau_k<1$. We have
\begin{equation}\label{eq:nn_shallow_spline_representation}
g(x)=g(0)+g'_+(0)\sigma(x)
 +\sum_{j=1}^k\{g'_+(\tau_j)-g'_-(\tau_j)\}\sigma(x-\tau_j),
\end{equation}
where $g'_+$ and $g'_-$ denote the right and left slopes, respectively.
In (\ref{eq:nn_shallow_spline_representation}), we use at most $k+1$
hidden neurons and $3k+3$ nonzero parameters. Thus, if
$\operatorname{Lip}(g)\leq L$ and $k\leq m_n-1$, we have
$g\in\mathcal F_n^{\mathrm{NN}}(L)$.

\paragraph{Existence of a global LSE}
We give the details since the weights and biases in
(\ref{eq:regular_relu}) need not be bounded. For any fixed sample,
we can restrict a minimizing sequence to functions satisfying
$P_n[Y-f(X)]^2\leq P_nY^2+1$. Hence, both $\|f\|_{n,2}$ and
$\|f\|_\infty\leq\|f\|_{n,2}+L$ are bounded along this sequence.
If $m_n=0$, every admissible function is affine. With at most two
nonzero parameters and one hidden layer, we can represent only a
constant or a multiple of $x$ on $[0,1]$. These possibilities form
a closed set under the given sparsity bound. The same conclusion
holds if we also allow an affine output with no hidden layer, since
we then impose the sparsity bound directly on its two coefficients.
The bounded minimizing sequence therefore has a feasible limit
along a subsequence.

Suppose that $m_n\geq1$. We pass to a subsequence with a fixed
number $k$ of interior breakpoints. If $k<m_n$, we use
(\ref{eq:nn_shallow_spline_representation}). The initial slope and
the slope changes are bounded in absolute value by $L$ and $2L$,
respectively. If $k=m_n$, each breakpoint requires a distinct
neuron with three nonzero parameters. Either all neurons are used,
or at most two nonzero parameters remain. In the latter case the
remaining neurons can contribute only a constant or a multiple of
$x$ (or zero). We absorb a constant into the output bias. The
coefficient of any additional multiple of $x$ is bounded by
$L+2kL$, since the other $k$ slope changes have absolute values at
most $2L$. More precisely, after rescaling the $k$ neurons we use
terms of the form $a_j\sigma(\pm(x-\tau_j))$ with $|a_j|\leq2L$.
The output bias is then bounded by $|f(0)|+2kL$. This representation
uses no more neurons or nonzero parameters than the original one.

In each case, we can pass to a further subsequence along which all
the parameters converge. The limit satisfies the same width,
sparsity and Lipschitz constraints, even if some breakpoints
coincide or tend to an endpoint. By uniform convergence, the limiting
function attains the minimum in (\ref{eq:Lip_nn_lse}).

\paragraph{A common probability event}
We write $\tau_n=\log n/n$ and fix $A>0$. We work on an event
$\mathcal E_n$ on which, simultaneously for every interval
$I\subseteq[0,1]$,
\begin{equation}\label{eq:nn_shallow_interval_event}
\begin{aligned}
P_n\mathbf1_I&\leq C_A(|I|+\tau_n),\\
P_n\mathbf1_I&\geq c|I|\quad\text{if }|I|\geq C_A\tau_n,\\
|P_n(\xi\mathbf1_I)|&\leq C_A\sigma\sqrt{\tau_n P_n\mathbf1_I},
\qquad P_n\xi^2\leq C\sigma^2 .
\end{aligned}
\end{equation}
To verify the first two inequalities, we partition $[0,1]$ into
equal intervals of length between $C_A'\tau_n$ and $2C_A'\tau_n$.
By Assumption~\ref{ass:marginal} and a binomial tail bound, for
sufficiently large $C_A'$ the count in each interval is between
two positive constant multiples of $n$ times its length, except on
an event of probability at most $n^{-A-1}$. We obtain the two
inequalities by counting the intervals intersecting $I$ and those
contained in $I$, respectively. Conditional on $\mathfrak X_n$,
there are at most $(n+1)^2$ distinct sets of observations in an
interval. We apply Assumption~\ref{ass:error} and a union bound
to these sets. For the last inequality, we use conditional
independence and
$\mathbb E[\exp\{\xi_i^2/(8\sigma^2)\}\mid\mathfrak X_n]\leq5/3$,
which follows by integration of the sub-Gaussian tail probability.
Since the design distribution has a density, the design points
are distinct almost surely. We include this requirement in
$\mathcal E_n$. Thus, $\mathbb P_{\otimes^n}(\mathcal E_n)\geq1-n^{-A}$
for all sufficiently large $n$.

Let $B$ be an upper bound for $\|f^*\|_\infty$. Since the zero
function is feasible, on $\mathcal E_n$ every global LSE satisfies
\begin{equation}\label{eq:nn_shallow_fit_bounded}
\|\hat f_n^{\mathrm{NN}}\|_\infty
\leq\|\hat f_n^{\mathrm{NN}}\|_{n,2}+L
\leq2\|Y\|_{n,2}+L\leq C .
\end{equation}
If $m_n<12$, we have $b_n\geq1/12$, so (\ref{eq:nn_shallow_bound})
follows from (\ref{eq:nn_shallow_fit_bounded}). In the following,
we assume $m_n\geq12$.

\subsubsection{Construction of a feasible perturbation}

\paragraph{The cone perturbation}
Let $a=a_{\infty,L}(f^*)$ and choose $h\in\mathcal F_{\mathrm{Lip}}(L)$
such that $\|h-f^*\|_\infty=a$. We can choose such an $h$ by first
clipping the approximating functions to $[-B,B]$ and then applying
the Arzel\`a--Ascoli theorem. For $f\in\mathcal F_n^{\mathrm{NN}}(L)$,
write $q_f=\|f-h\|_\infty-a$. We need only consider $q_f>0$.
We choose $x_f\in\argmax_x|f(x)-h(x)|$ and let
$s_f=\operatorname{sign}\{f(x_f)-h(x_f)\}$. In
(\ref{lip:unified_operator_sol}), we set $t_f=q_f/2$ and write
\begin{equation}\label{eq:nn_shallow_cone}
v_{n,f}(x)=s_f\{f(x)-f(x_f)\}+t_f-L|x-x_f|,
\quad V_f=[v_{n,f}]_+,\quad \tilde f=f-s_fV_f .
\end{equation}
By the Lipschitz constraint, $V_f$ is nondecreasing to the left
of $x_f$ and nonincreasing to its right. On the interval
$\{V_f>0\}$, we replace $f$ by $f(x_f)-s_ft_f+s_fL|x-x_f|$.
Thus, $\tilde f$ is $L$-Lipschitz, and the only possible new
breakpoints are $x_f$ and the two endpoints of this interval.
In particular, $\tilde f$ has at most $m_n+3$ interior breakpoints.
Whenever $V_f(x)>0$, by the Lipschitz property of $h$ we have
\begin{equation}\label{eq:nn_shallow_alignment}
s_f\{f(x)-h(x)\}\geq\|f-h\|_\infty-t_f+V_f(x)
=a+q_f/2+V_f(x).
\end{equation}
Consequently, $\|\tilde f-h\|_\infty\leq a+q_f$.

\paragraph{Restoring feasibility by linear interpolation}
If $\tilde f$ has at most $m_n-1$ interior breakpoints, we set
$T(f)=\tilde f$ and $I_f=\varnothing$. Otherwise, let
$\tau_1<\cdots<\tau_k$ denote the interior breakpoints of $\tilde f$,
with $m_n\leq k\leq m_n+3$. Among the intervals
$[\tau_j,\tau_{j+5}]$, $1\leq j\leq k-5$, at most five contain
$x_f$ in their interiors. Also,
\[
\sum_{j=1}^{k-5}(\tau_{j+5}-\tau_j)\leq5(\tau_k-\tau_1)\leq5.
\]
Thus, we can choose a shortest interval $I_f=[\tau_j,\tau_{j+5}]$
among those whose interiors do not contain $x_f$, with
\begin{equation}\label{eq:nn_shallow_repair_interval}
|I_f|\leq 5/(k-10)\leq Cb_n.
\end{equation}
We retain $\tilde f$ outside $I_f$ and define, for $x\in I_f$,
\begin{equation}\label{eq:nn_shallow_repaired_operator}
T(f)(x)=\frac{\tau_{j+5}-x}{\tau_{j+5}-\tau_j}\tilde f(\tau_j)
       +\frac{x-\tau_j}{\tau_{j+5}-\tau_j}\tilde f(\tau_{j+5}).
\end{equation}
In this way, we remove at least four breakpoints and introduce
no new ones. Since the slope on $I_f$ belongs to $[-L,L]$, by
(\ref{eq:nn_shallow_spline_representation}) we have
$T(f)\in\mathcal F_n^{\mathrm{NN}}(L)$.

Let $w_{n,f}=T(f)-\tilde f$. Since $w_{n,f}$ vanishes outside
$I_f$ and at its endpoints, and $|w'_{n,f}|\leq2L$ almost everywhere,
we have
\begin{equation}\label{eq:nn_shallow_repair_properties}
\begin{aligned}
\Delta_T(f)&=-s_f V_f+w_{n,f},\qquad s_f\Delta_T(f)(x_f)=-t_f,\\
\|w_{n,f}\|_\infty+\int_0^1|w'_{n,f}(x)|\,dx&\leq CLb_n .
\end{aligned}
\end{equation}

\subsubsection{Verification of the upper bound}

\noindent\textsc{\underline{Step 1. Detection strength and bias.}}
For simplicity, write $w=w_{n,f}$. We first expand $D_T(f,h)$
according to the two successive changes from $f$ to $\tilde f$
and from $\tilde f$ to $T(f)$. We have
\[
\begin{aligned}
D_T(f,h)
&=s_f\langle V_f,f-h\rangle_n-\tfrac12\|V_f\|_{n,2}^2
 +\langle w,h-\tilde f\rangle_n-\tfrac12\|w\|_{n,2}^2,\\
B_T(f,h)&\leq a(P_n V_f+P_n|w|).
\end{aligned}
\]
By (\ref{eq:nn_shallow_alignment}) and $\|\tilde f-h\|_\infty\leq a+q_f$,
we obtain
\begin{equation}\label{eq:nn_shallow_joint_detection}
\begin{aligned}
D_T(f,h)-B_T(f,h)
\geq{}&\tfrac{q_f}{2}P_n V_f+\tfrac12\|V_f\|_{n,2}^2\\
 &-(2a+q_f)P_n|w|-\tfrac12\|w\|_{n,2}^2.
\end{aligned}
\end{equation}

\medskip
\noindent\textsc{\underline{Step 2. Stochastic terms.}}
On $\mathcal E_n$, we consider all $f$ satisfying the bound in
(\ref{eq:nn_shallow_fit_bounded}) and $q_f\geq C_A\tau_n^{1/3}$.
Since $q_f$ is bounded and $V_f$ is $2L$-Lipschitz with
$V_f(x_f)=q_f/2$, we have $V_f\geq q_f/4$ within distance $q_f/(8L)$
of $x_f$. By (\ref{eq:nn_shallow_interval_event}),
$P_n V_f\geq c q_f^2$. Each upper level set of $V_f$ is an interval.
Integrating over these intervals and applying the Cauchy--Schwarz
inequality, we obtain
\begin{equation}\label{eq:nn_shallow_cone_multiplier}
\begin{aligned}
|\langle\xi,V_f\rangle_n|
&\leq C_A\sigma\sqrt{\tau_n}
 \int_0^{t_f}\sqrt{P_n\mathbf1_{\{V_f>y\}}}\,dy\\
&\leq C_A\sigma\sqrt{\tau_n t_f P_n V_f}
 \leq(q_f/4)P_n V_f ,
\end{aligned}
\end{equation}
where we choose the constant in $q_f\geq C_A\tau_n^{1/3}$
sufficiently large.

We next order the observations by $X_i$. If the observations in
$I_f$ have ordered indices $r,\ldots,s$, put
$S_j=n^{-1}\sum_{i=r}^j\xi_{(i)}$. By summation by parts,
\[
\langle\xi,w\rangle_n
=S_s w(X_{(s)})+\sum_{j=r}^{s-1}S_j\{w(X_{(j)})-w(X_{(j+1)})\}.
\]
We apply (\ref{eq:nn_shallow_interval_event}) to each interval
$[X_{(r)},X_{(j)}]$ and use (\ref{eq:nn_shallow_repair_properties})
to obtain
\begin{equation}\label{eq:nn_shallow_repair_multiplier}
|\langle\xi,w\rangle_n|
\leq C_A b_n\sqrt{\tau_n P_n\mathbf1_{I_f}}
\leq C_A b_n\sqrt{\tau_n(b_n+\tau_n)}.
\end{equation}
If $I_f$ contains no observation, the multiplier is zero.
On the same event, we have
\[
P_n|w|\leq C_A b_n(b_n+\tau_n),\qquad
\|w\|_{n,2}^2\leq C_A b_n^2(b_n+\tau_n).
\]

\medskip
\noindent\textsc{\underline{Step 3. Application of the basic inequality.}}
By the preceding bounds and $b_n\sqrt{\tau_n(b_n+\tau_n)}
\leq C(b_n^3+\tau_n)$, we obtain
\begin{equation}\label{eq:nn_shallow_detection_comparison}
\begin{aligned}
&D_T(f,h)-B_T(f,h)-|\langle\xi,\Delta_T(f)\rangle_n|\\
&\hspace{12mm}\geq c q_f^3-C_A\{(a+q_f)b_n^2+b_n^3+\tau_n\}.
\end{aligned}
\end{equation}
For any global LSE $f=\hat f_n^{\mathrm{NN}}$, the left-hand side
of (\ref{eq:nn_shallow_detection_comparison}) is nonpositive by
the feasibility of $T(f)$. If $q_f\geq C_A\tau_n^{1/3}$, by
Young's inequality we have
\[
q_f^3\leq C_A\{(a+q_f)b_n^2+b_n^3+\tau_n\}
\leq\tfrac12q_f^3+C_A'\{a^3+b_n^3+\tau_n\}.
\]
Since $\|f-f^*\|_\infty\leq2a+q_f$, we obtain
(\ref{eq:nn_shallow_bound}). The same conclusion holds directly
when $q_f<C_A\tau_n^{1/3}$. All the above bounds hold on the same
event for every global LSE.

\subsubsection{A worst-case lower bound}\label{proof:nn_shallow_lower}

We next show that each of the three terms in
(\ref{eq:nn_shallow_bound}) is needed in the worst case.

\numberwithin{theorem}{section}
\begin{theorem}[Worst-case lower bound]
\label{prop:nn_shallow_lower_bound}
Suppose that $d=1$, $\ell_n=1$, $X$ is uniformly distributed on $[0,1]$ and
$\xi\sim N(0,\sigma^2)$ is independent of $X$ with $\sigma>0$. Fix $L,B>0$.
Write $m_n=\min\{w_n,\lfloor s_n/3\rfloor\}$ and
$b_n=(m_n+1)^{-1}$, with all nonzero weights and biases, including
those in the output layer, counted in $s_n$.
There exist constants $c,N>0$, depending only on $L,B,\sigma$, such
that, for every $n\geq N$, $w_n,s_n\geq1$, $0\leq a_0\leq B/2$,
and every measurable estimator $\widetilde f_n$ taking values in
$\mathcal F_n^{\mathrm{NN}}(L)$,
\begin{equation}\label{eq:nn_shallow_lower_bound}
\sup_{\substack{\|f^*\|_\infty\leq B\\
                 a_{\infty,L}(f^*)\leq a_0}}
\mathbb P_{f^*}\!\left(
\|\widetilde f_n-f^*\|_\infty
\geq c\left\{a_0+b_n+
\left(\frac{\log n}{n}\right)^{1/3}\right\}
\right)
\geq\frac12,
\end{equation}
where $\mathbb P_{f^*}$ denotes the joint law of the observations
under the regression function $f^*$. In particular, the lower bound
applies to every measurable selection of global LSEs in
(\ref{eq:Lip_nn_lse}).
\end{theorem}

\begin{proof}[Proof of Theorem~\ref{prop:nn_shallow_lower_bound}]
We establish the lower bounds for the three terms separately.

\noindent\textsc{\underline{Step 1. Model misspecification.}}
Suppose that $a_0>0$. We set
\[
\delta=\min\left\{\frac12,\frac{a_0}{L}\right\},
\qquad
f_{\mathrm{mis}}^*(x)=2a_0\left(1-\frac{x}{\delta}\right)_+.
\]
Then $\|f_{\mathrm{mis}}^*\|_\infty=2a_0\leq B$. Since the
constant function $a_0$ belongs to $\mathcal F_{\mathrm{Lip}}(L)$,
\[
a_{\infty,L}(f_{\mathrm{mis}}^*)
\leq\|f_{\mathrm{mis}}^*-a_0\|_\infty=a_0.
\]
For every $g\in\mathcal F_{\mathrm{Lip}}(L)$, the values at $0$
and $\delta$ satisfy
\[
\begin{aligned}
2a_0
&=f_{\mathrm{mis}}^*(0)-f_{\mathrm{mis}}^*(\delta)\\
&\leq
|f_{\mathrm{mis}}^*(0)-g(0)|
+|g(0)-g(\delta)|
+|g(\delta)-f_{\mathrm{mis}}^*(\delta)|\\
&\leq2\|g-f_{\mathrm{mis}}^*\|_\infty+L\delta
\leq2\|g-f_{\mathrm{mis}}^*\|_\infty+a_0.
\end{aligned}
\]
Consequently, every realization of $\widetilde f_n$ satisfies
\begin{equation}\label{eq:nn_shallow_lower_misspecification}
\|\widetilde f_n-f_{\mathrm{mis}}^*\|_\infty\geq a_0/2.
\end{equation}
When $a_0=0$, the corresponding lower bound is immediate.

\medskip
\noindent\textsc{\underline{Step 2. Network size.}}
Let $c_{\mathrm{osc}}=\min\{L/2,B\}$. We define
$f_{\mathrm{osc}}^*$ by linear interpolation between the grid
points $j/(m_n+2)$, $j=0,\ldots,m_n+2$, with values
\[
f_{\mathrm{osc}}^*\!\left(\frac{j}{m_n+2}\right)
=
\begin{cases}
0,&j\text{ even},\\[2pt]
c_{\mathrm{osc}}/(m_n+2),&j\text{ odd}.
\end{cases}
\]
Its slopes have absolute value $c_{\mathrm{osc}}\leq L/2$ and
its supremum is at most $B$. Thus
$a_{\infty,L}(f_{\mathrm{osc}}^*)=0$.

Suppose that a continuous piecewise linear function $g$ satisfies
\[
\|g-f_{\mathrm{osc}}^*\|_\infty
<\frac{c_{\mathrm{osc}}}{2(m_n+2)}.
\]
The $m_n+2$ successive increments of $g$ on the grid then have
strictly alternating signs. On each open grid interval, we choose
a point in an affine segment of $g$ whose slope has the sign
of the corresponding increment. Such a segment exists because
the increment is the integral of the piecewise-constant
derivative over that interval. The chosen points are ordered,
and the slopes at successive chosen points have opposite signs.
There is therefore at least one breakpoint between each pair
of successive chosen points. The $m_n+1$ intervening open
intervals are disjoint, so $g$ has at least $m_n+1$ interior
breakpoints. Since each $g\in\mathcal F_n^{\mathrm{NN}}(L)$
has at most $m_n$ interior breakpoints, we conclude that
\begin{equation}\label{eq:nn_shallow_lower_budget}
\|\widetilde f_n-f_{\mathrm{osc}}^*\|_\infty
\geq\frac{c_{\mathrm{osc}}}{2(m_n+2)}
\geq\frac{c_{\mathrm{osc}}}{4}b_n.
\end{equation}

\medskip
\noindent\textsc{\underline{Step 3. The stochastic term.}}
We now establish a lower bound for any measurable estimator.
We choose a sufficiently small
constant $c_*>0$, depending only on $L,\sigma$, and put
\[
\varepsilon_n=c_*\left(\frac{\log n}{n}\right)^{1/3},
\qquad
M_n=\left\lfloor\frac{L}{4\varepsilon_n}\right\rfloor.
\]
For $j=1,\ldots,M_n$, we define
\[
f_{n,j}^*(x)=
\left[
\varepsilon_n-\frac L2
\left|x-\frac{(4j-2)\varepsilon_n}{L}\right|
\right]_+.
\]
The $j$th function is positive only on the interval
$(4(j-1)\varepsilon_n/L,4j\varepsilon_n/L)$. These intervals
are disjoint subsets of $[0,1]$. Each function has
Lipschitz constant $L/2$ and supremum $\varepsilon_n\leq B$
for sufficiently large $n$. Therefore
$a_{\infty,L}(f_{n,j}^*)=0$, and
\[
\|f_{n,j}^*-f_{n,k}^*\|_\infty=\varepsilon_n,
\qquad j\ne k.
\]

Let $\mathbb P_0$ denote the joint law of the sample under the zero
regression function. Since the design distribution is the same under
all the regression functions, we first compute the conditional
Kullback--Leibler divergence given $\mathfrak X_n$ and then take
expectation with respect to the design. We obtain
\[
\begin{aligned}
D_{\mathrm{KL}}(\mathbb P_{f_{n,j}^*}\|\mathbb P_0)
&=\frac{n}{2\sigma^2}\int_0^1f_{n,j}^*(x)^2\,dx\\
&=\frac{n}{2\sigma^2}\,
2\int_0^{2\varepsilon_n/L}
\left(\varepsilon_n-\frac L2x\right)^2\,dx\\
&=\frac{2n\varepsilon_n^3}{3L\sigma^2}
=\frac{2c_*^3}{3L\sigma^2}\log n.
\end{aligned}
\]
For sufficiently large $n$, $\log M_n\geq(\log n)/4$.
Thus, for $c_*^3\leq3L\sigma^2/64$, we have
\[
\max_{1\leq j\leq M_n}
D_{\mathrm{KL}}(\mathbb P_{f_{n,j}^*}\|\mathbb P_0)
\leq\frac18\log M_n.
\]

For any estimator $\widetilde f_n$, let $\hat J$ be the smallest
index minimizing $\|\widetilde f_n-f_{n,j}^*\|_\infty$ over
$j=1,\ldots,M_n$. If $\|\widetilde f_n-f_{n,j}^*\|_\infty
<\varepsilon_n/2$, then $\hat J=j$. Thus, by Fano's inequality
\citep[see, e.g.,][]{Tsybakov2009book}, we have
\[
\begin{aligned}
&\max_{1\leq j\leq M_n}
\mathbb P_{f_{n,j}^*}\{\|\widetilde f_n-f_{n,j}^*\|_\infty
                         \geq\varepsilon_n/2\}\\
&\quad\geq\frac1{M_n}\sum_{j=1}^{M_n}
\mathbb P_{f_{n,j}^*}(\hat J\ne j)\\
&\quad\geq1-
\frac{M_n^{-1}\sum_{j=1}^{M_n}
D_{\mathrm{KL}}(\mathbb P_{f_{n,j}^*}\|\mathbb P_0)+\log2}
     {\log M_n}\geq\frac12
\end{aligned}
\]
for all sufficiently large $n$.

All the regression functions constructed in Steps 1--3 belong to
the class in (\ref{eq:nn_shallow_lower_bound}). Since the largest of
$a_0$, $b_n$ and $(\log n/n)^{1/3}$ is at least one third of their
sum, we obtain (\ref{eq:nn_shallow_lower_bound}) with
$c=\min\{1/2,c_{\mathrm{osc}}/4,c_*/2\}/3$.
\end{proof}

\subsection{Proof of Example~\ref{ex:nn_overparameterization}}
\label{proof:nn_width_examples}

For simplicity, we write $\hat f_{(m)}=\hat f_{n,(m)}^{\mathrm{NN}}$
and use $\mathcal H_m$ to denote the class of $1$-Lipschitz ReLU
networks in (\ref{eq:regular_relu}) with one hidden layer, at most
$m$ hidden neurons and no additional sparsity constraint.
Equivalently, we can take $w_n=m$ and $s_n\geq3m+1$. We write
$\mathbb P_h$ and $\mathbb E_h$ for probability and expectation
under $f_h^*$ in the respective error models. Throughout this proof,
$C$ denotes a positive constant that may vary from line to line and
does not depend on $n$ or $h$.

Let $I=[1/4,3/4]$ and $J=[1/10,9/10]$. For $A\subseteq[0,1]$,
write $\|u\|_{\infty,A}=\sup_{x\in A}|u(x)|$. We establish the
upper bounds for the sup-norm loss on $[0,1]$. For the lower bounds,
we show that the same orders hold even if we evaluate the loss only
on the interior interval $J$.

\subsubsection{The cone perturbation in (\ref{eq:nn_shared_correction})}
\label{proof:nn_int_geometry}

\paragraph{Feasibility of the perturbation}
For $0<t\leq1/16$ and $0<a<\min\{h,t/2\}$, let
$\phi_t(x)=(1-|x-s|/t)_+$ and $g=g_{t,a}=b-a\phi_t$.
The slopes of $f_h^*$ on its five affine pieces are $1,-1,1,-1,1$.
Those of $g$ are $1,1-a/t,-1+a/t,-1,1$. Both functions are
$1$-Lipschitz. Since each has four interior breakpoints, by
(\ref{eq:nn_shallow_spline_representation}) we have
$f_h^*,g\in\mathcal H_5$.

Since $\phi_t d_h=0$ and $a<h$, the largest absolute discrepancy
of $g$ from $f_h^*$ is $2h$ at $c$. In (\ref{lip:unified_operator_sol}), we
choose $x_f=c$, $s_f=-1$ and $t_f=2h$. We then have
\[
 T(g)(x)=\max\{g(x),f_h^*(c)-|x-c|\}
         =g(x)+d_h(x)=f_h^*(x)-a\phi_t(x).
\]
Indeed, $g(x)=b(c)+|x-c|$ on $[c-h,c+h]$. The cone meets $g$
at both endpoints of this interval and lies below $g$ elsewhere
by the Lipschitz constraint. Thus $\|T(g)-f_h^*\|_{\infty,J}=a$.
The six breakpoints of $T(g)$ are $s-t,s,s+t,c-h,c,c+h$,
so $T(g)\in\mathcal H_7\setminus\mathcal H_5$. In particular, when
$n\geq7$ we can implement (\ref{eq:nn_shared_correction}) in
$\mathcal H_n$.

\paragraph{Approximation of the perturbation}
We quantify the error in approximating this perturbation in the
smaller class. For a continuous piecewise affine function $v$ with a slope jump
$\delta$ at $z$ and no other breakpoint in $(z-r,z+r)$, we have
\[
 \left|v(z)-\tfrac12\{v(z-r)+v(z+r)\}\right|=|\delta|r/2.
\]
Consequently, if $u$ is affine on this interval, then
\begin{equation}\label{eq:int_midpoint}
 \|u-v\|_{\infty,[z-r,z+r]}\geq|\delta|r/4 .
\end{equation}
We take disjoint open intervals of radius $t/2$ about the first
three breakpoints of $T(g)$ and of radius $h/2$ about the last
three. All six lie in $J$ since $s-3t/2\geq 17/160>1/10$ and
$c+3h/2\leq67/80<9/10$. The first three absolute slope
jumps are $a/t,2(1-a/t),a/t$, each at least $a/t$. The last three
are all $2$. Every $u\in\mathcal H_5$ is affine on at least one
of the six intervals. By (\ref{eq:int_midpoint}),
we obtain
\[
\frac{a}{8}\leq\inf_{u\in\mathcal H_5}
      \|(u-g)-d_h\|_{\infty,J}
\leq\inf_{u\in\mathcal H_5}\|(u-g)-d_h\|_\infty\leq a,
\]
where we use $u=f_h^*$ for the last inequality.

\paragraph{Detection strength, bias and cost}
With $f_h^*$ as the reference function, we have
$B_T(g,f_h^*)=0$. Since the supports of $\phi_t$ and $d_h$ are
disjoint, by (\ref{eq:nn_shared_correction}) we obtain
\begin{equation}\label{eq:D:width_strength}
\begin{aligned}
D_T(g,f_h^*)&=\tfrac12\|d_h\|_{n,2}^2,\\
\tfrac12 P_n\{[Y-g(X)]^2-[Y-T(g)(X)]^2\}
&=\tfrac12\|d_h\|_{n,2}^2+\langle\xi,d_h\rangle_n .
\end{aligned}
\end{equation}
For fixed $h$ and $\alpha=0$, the detection cost over this collection
of candidates equals $-\langle\xi,d_h\rangle_n$, since we use the
same perturbation $d_h$ for every $t$ and $a$. Its conditional
variance given $\mathfrak X_n$ is $\|d_h\|_{n,2}^2/n$ in case~(i).
In case~(ii), the detection cost is zero since $d_h$ vanishes on
$I$. For later use, by direct integration we have
\begin{equation}\label{eq:int_moments}
 \mathbb E_h d_h^2(X)=8h^3/3,\qquad
 \mathbb E_h d_h^4(X)=32h^5/5 .
\end{equation}

\subsubsection{Preliminaries for the risk bounds}

\paragraph{Comparison of the empirical squared losses}
By Section~\ref{proof:nn_shallow_existence}, a global LSE exists
in $\mathcal H_m$. At width $n$ we can reproduce the values of any
$1$-Lipschitz function at all the design points. Indeed, we interpolate
linearly between consecutive distinct design points and extend the
two extreme segments affinely to the endpoints of $[0,1]$. The
interpolant has at most $n-2$ interior breakpoints if there are at
least two distinct design points. For a single design point, we
use a constant function.

For any candidate $u$, let $e_u=u-f_h^*$ and
\begin{equation}\label{eq:int_gain}
 U(e)^2=\sum_{i=1}^n e^2(X_i),\qquad
 G(u)=2\sum_{i=1}^n \xi_i e_u(X_i)-U(e_u)^2.
\end{equation}
Here $G(u)$ is the reduction in the residual sum of squares relative
to $f_h^*$. All global LSEs maximize $G$. In particular,
$G(\hat f_{(m)})\geq0$ for $m\geq5$. Since we can add any constant to $u$ without changing the
width or the Lipschitz constant, we can minimize the empirical
squared loss over the intercept. By the $2$-Lipschitz property
of the estimation error, we then have
\begin{equation}\label{eq:int_mean}
 P_ne_{\hat f_{(m)}}=P_n\xi,\qquad
 \|e_{\hat f_{(m)}}\|_\infty\leq 2+|P_n\xi|.
\end{equation}

\paragraph{The design event}
We partition $[0,1]$ into $K=\lceil\sqrt n\rceil$ equal cells.
Let $\mathcal E_n$ be the event that each cell contains between
$n/(2K)$ and $2n/K$ design points. By a binomial tail bound,
$\mathbb P_h(\mathcal E_n^c)\leq 2K\exp\{-n/(8K)\}$.
On $\mathcal E_n$ the number $N(B)$ of observations in any
interval $B$ of length $|B|\geq4/K$ satisfies $N(B)\asymp n|B|$,
as we see by counting the cells contained in or intersecting $B$.
For every $2$-Lipschitz function $e$, we average over a length-$r$
interval containing a maximizer of $|e|$ and obtain
\begin{equation}\label{eq:int_transfer}
 \|e\|_\infty\leq 2r+C U(e)/\sqrt{nr}
 \quad\text{on }\mathcal E_n,\qquad 4/K\leq r\leq1.
\end{equation}
By (\ref{eq:int_mean}) and Cauchy--Schwarz, the contribution of
$\mathcal E_n^c$ to the expected loss is at most
$C\mathbb P_h(\mathcal E_n^c)^{1/2}$.

\paragraph{A restriction on all accurate five-neuron functions}
Let $\eta=1/128$ and $\mathcal K_h=\{s,c-h,c,c+h\}$. We claim that
\begin{equation}\label{eq:int_affine}
 u\in\mathcal H_5,\quad \|e_u\|_{\infty,J}<\eta h
 \quad\Longrightarrow\quad u\text{ is affine on }I .
\end{equation}
Moreover, for fixed $M\geq1$, if also $\|e_u\|_\infty\leq Mh$,
then for all sufficiently small $h$ every breakpoint of $u$ lies
within $A_Mh$ of $\{0,s,c,1\}$, with $A_M=128(M+1)$.

\noindent\textsc{\underline{Step 1. Four required breakpoints.}}
Every $z\in\mathcal K_h$ has a slope jump of absolute size $2$
for $f_h^*$. By (\ref{eq:int_midpoint}) with $r=h/8$, we must
have a breakpoint of $u$ in $(z-h/8,z+h/8)$, since otherwise
the error on $J$ would be at least $h/16$. These four intervals
are disjoint and lie in $J$.

\medskip
\noindent\textsc{\underline{Step 2. The fifth breakpoint.}}
If $u$ has only four interior breakpoints, the two assertions
follow immediately from Step 1. Suppose that $u$ has five distinct
interior breakpoints. We write
$p_0,\ldots,p_5$ for its successive slopes, and let $\mathcal L$ index
the hinges that are active to the left of their knots.
Each of the five neurons accounts for one breakpoint. A hinge
active to the left of its knot contributes the negative of its
slope change to the initial slope. Since (\ref{eq:regular_relu})
has no separate linear term in the input, we have
\begin{equation}\label{eq:int_parity}
 p_0+\sum_{j\in\mathcal L}(p_j-p_{j-1})=0 .
\end{equation}
The six slopes cannot all be within $1/32$ of $\{-1,1\}$.
Otherwise, replacing each slope by the nearest sign in
(\ref{eq:int_parity}) would change the left-hand side by at most
$11/32$ and produce an odd integer.

If the fifth knot were in $I$, each affine piece of $u$ would
contain a length-$h/2$ interval in $J$ on which $f_h^*$ is affine.
Indeed, adjacent breakpoints of $f_h^*$ are at least $h$ apart.
Each of the four breakpoints identified in Step 1 is within $h/8$
of the corresponding breakpoint of $f_h^*$, and $I$ is at distance
at least $h$ from $\mathcal K_h$. Comparing values at the two endpoints
of these intervals, we find that all slopes are within
$4\eta=1/32$ of $1$ or $-1$, a contradiction. This proves
(\ref{eq:int_affine}).

For the second assertion, suppose the fifth knot lies at distance
greater than $A_Mh$ from $\{0,s,c,1\}$. The two pieces between
the three required knots near $c$ still contain length-$h/2$
intervals as above. Each remaining piece contains a length-$64Mh$
interval on which $f_h^*$ is affine, for sufficiently small $h$.
To see this, we remove the four radius-$h/8$ neighborhoods in Step~1
from these pieces. A piece adjacent to the fifth knot retains
length at least $(A_M-2)h$, and the remaining lengths are bounded
away from zero. By using $\|e_u\|_\infty\leq Mh$ on these longer
intervals, we can bound the slope errors by $2Mh/(64Mh)=1/32$.
We again contradict (\ref{eq:int_parity}).

\subsubsection{Homoscedastic errors}
\label{proof:nn_int_homo}

\paragraph{The risk at width $n$}
The slopes of $f_h^*$ alternate between $1$ and $-1$. Hence for
every $1$-Lipschitz function $u$, $e_u$ is monotone on each affine
piece of $f_h^*$. On either $[0,1]$ or $J$, $|e_u|$ attains its
maximum at a point of
$\mathcal S_h=\mathcal K_h\cup\{0,1/10,9/10,1\}$.
Thus, for each fixed $h$, we need only consider eight possible
centers for the cone perturbation. The probability bounds below
do not depend on $h$.

\noindent\textsc{\underline{Step 1. The cone perturbation.}}
Fix $0<r\leq1$. For any $y\in\mathcal S_h$ with $|e_u(y)|>r$,
we set $\varsigma=\operatorname{sign}(e_u(y))$ and
\[
 v(x)=\big[\varsigma\{u(x)-u(y)\}+r/2-|x-y|\big]_+,\qquad
 \tilde u=u-\varsigma v .
\]
Since $\tilde u$ is the minimum or maximum of two $1$-Lipschitz
functions, it is $1$-Lipschitz. Wherever $v>0$, we have
$\varsigma e_u(x)\geq |e_u(y)|-r/2+v(x)\geq r/2+v(x)$.
Consequently,
\begin{equation}\label{eq:int_strength}
 D=\tfrac12P_n\{e_u^2-e_{\tilde u}^2\}
 \geq (r/2)P_nv+\tfrac12P_nv^2 .
\end{equation}
Since $v(y)=r/2$ and $v$ is $2$-Lipschitz, we have $v\geq r/4$
within distance $r/8$ of $y$. With probability at least
$1-8\exp(-nr/64)$, each of the eight intervals contains at least
$nr/16$ observations by the binomial lower-tail bound. On this event
we have $P_nv\geq r^2/64$ and $D/2\geq r^3/256$ simultaneously.

Conditional on $\mathfrak X_n$, we order the errors on each side of each $y\in\mathcal S_h$ by
increasing distance from $y$. We assign an observation at $y$ to
only one side. For each of these sixteen orderings, let $S_k$
denote the sum of the first $k$ errors. By the maximal inequality
for the martingales $\exp(\pm rS_k/2-kr^2/8)$, for $z>0$ we have
\[
 \mathbb P_h\!\left\{\max_k(|S_k|-kr/4)>2z/r
     \,\middle|\,\mathfrak X_n\right\}\leq2e^{-z}.
\]
Thus, with conditional probability at least $1-32e^{-z}$, we have
\[
\left|\sum_{X_i\in B}\xi_i\right|\leq(r/4)N(B)+4z/r
\]
for every interval $B$ containing one of the eight centers. By the Lipschitz constraint,
$v$ is nondecreasing to the left of $y$ and nonincreasing to its
right. We integrate the last bound over the intervals $\{v>w\}$
for $0<w<r/2$ and use (\ref{eq:int_strength}) to obtain
\[
 |P_n(\xi v)|\leq (r/4)P_nv+2z/n\leq D/2+2z/n.
\]
With $z=nr^3/1024$, we conclude that, with probability at least
$1-8e^{-nr/64}-32e^{-nr^3/1024}$, all the above perturbations satisfy
\begin{equation}\label{eq:int_conegain}
 \tfrac12P_n\{[Y-u(X)]^2-[Y-\tilde u(X)]^2\}
 =D-\varsigma P_n(\xi v)\geq r^3/512 .
\end{equation}

\medskip
\noindent\textsc{\underline{Step 2. Upper and lower bounds.}}
At width $n$ we can interpolate $\tilde u$ at the design points.
Hence (\ref{eq:int_conegain}) rules out every candidate with
$\|e_u\|_\infty>r$ as a global minimizer on the stated event.
Integrating the failure probability over $0<r\leq1$ and using
(\ref{eq:int_mean}) and Cauchy--Schwarz for errors exceeding one,
we obtain $R_{n,n}\leq C n^{-1/3}$.

For the lower bound, by direct integration we have
\[
 \|f_h^*-f_{h/2}^*\|_{\infty,J}=h,\qquad
 \int_0^1(f_h^*(x)-f_{h/2}^*(x))^2\,dx=4h^3/3.
\]
The Kullback--Leibler divergence between the corresponding data laws
is $2nh^3/3$. We use any given estimator to select the closer of the two
regression functions in $\|\cdot\|_{\infty,J}$. If we select the
wrong function, the estimation error on $J$ is at least $h/2$.
By Pinsker's inequality the larger expected loss is at least
$(h/4)(1-\sqrt{nh^3/3})$. We take $h=n^{-1/3}$ for sufficiently
large $n$ and obtain $R_{n,n}\geq C^{-1}n^{-1/3}$.

\paragraph{The upper bound at width five}
Let $q_n=\log\log n$ and $\rho_n=(q_n/n)^{1/3}$ for sufficiently
large $n$. On each of the five affine pieces of $f_h^*$, we order the
observations from each endpoint. Let $M_n$ be the largest value of
$|S_k|/\sqrt k$ over the ten orderings and all nonempty initial
segments. For each ordering and $j\geq0$, by the Gaussian maximal
inequality we have
\[
 \mathbb P_h\!\left\{\max_{2^j\leq k<2^{j+1}}
 \frac{|S_k|}{\sqrt k}>z\,\middle|\,\mathfrak X_n\right\}
 \leq2e^{-z^2/4},
\]
where we include only available indices. We sum over the dyadic
blocks to obtain $\mathbb P_h(M_n>z)\leq C\log(2n)e^{-z^2/4}$.
By integration, we obtain $\mathbb E_h M_n^2\leq Cq_n$.

We split $[0,1]$ at all breakpoints of $u\in\mathcal H_5$ and $f_h^*$.
The resulting partition $\mathcal P_u$ has at most ten pieces.
We assign shared endpoints to only one piece. By monotonicity, each
set $\{\pm e_u>w\}$ on an affine piece of $f_h^*$ selects an initial
segment from one of its endpoints. Bounding the square root of
its count by the sum of the square roots of the counts on its
subintervals and integrating over $w>0$, we find
\[
 \left|\sum_i\xi_i e_u(X_i)\right|
 \leq2M_n\sum_{B\in\mathcal P_u}\sqrt{N(B)}\,\|e_u\|_{\infty,B}.
\]
On $\mathcal E_n$, every summand is at most
$C\{1+(\sum_{X_i\in B}e_u^2(X_i))^{1/2}\}$. Indeed, if $|B|\geq16/K$,
the affine function $e_u$ has absolute value at least half its
maximum on the quarter of $B$ adjacent to a maximizing endpoint.
This quarter contains a fixed fraction of the observations in $B$.
If $|B|<16/K$ and $N(B)>0$, we compare the maximum with the smallest
observed absolute value and use $2|B|\sqrt{N(B)}\leq32$.

Thus for every $u\in\mathcal H_5$ with $G(u)\geq0$ we have
$U(e_u)^2\leq C M_n\{1+U(e_u)\}$ on $\mathcal E_n$.
Applying (\ref{eq:int_transfer}) with $r=\rho_n$, we obtain
\begin{equation}\label{eq:int_screen}
 \mathbb E_h\!\left[\mathbf1_{\mathcal E_n}
   \sup_{u\in\mathcal H_5:G(u)\geq0}\|e_u\|_\infty\right]
 \leq C\{\rho_n+\sqrt{q_n/(n\rho_n)}\}\leq C\rho_n.
\end{equation}
Together with (\ref{eq:int_mean}), this proves
$R_{n,5}\leq C\rho_n$.

\paragraph{The lower bound at width five}
We set $h=\rho_n/2$ and
$\mathcal A_h=\{u\in\mathcal H_5:\|e_u\|_{\infty,J}<\eta h\}$.

\noindent\textsc{\underline{Step 1. The gain of accurate candidates.}}
We show that
\begin{equation}\label{eq:int_good}
 \sup_{u\in\mathcal A_h}G(u)=o_{\mathbb P_h}(q_n).
\end{equation}
Since $G(f_h^*)=0$, we need only consider $G(u)\geq0$. By
(\ref{eq:int_screen}), for each fixed $M\geq1$ we may restrict
attention to $\|e_u\|_\infty\leq Mh$ at the expense of an event
of probability at most $C/M+o(1)$. This step controls the two
parts of the domain outside $J$.

For such $u$, all breakpoints lie in the four deterministic
neighborhoods of radius $A_Mh$ about $0,s,c,1$, truncated to
$[0,1]$. On each complementary interval the error is affine.
Completing the square, we bound its contribution to $G(u)$ by
the squared length of the projection of the noise vector onto
the span of the constant and linear design vectors. Conditionally
on the design this is stochastically bounded by a $\chi^2_2$
variable. On each neighborhood $B$, we denote the partial sums of the
errors in increasing design order by $S_{B,k}$. By summation by
parts, we have
\[
 \left|\sum_{X_i\in B}\xi_i e_u(X_i)\right|
 \leq (Mh+2|B|)\max_{k\leq N(B)}|S_{B,k}|,
\]
since the total variation of $e_u$ on $B$ is at most $2|B|$.
For fixed $M$ the maximal partial sum is
$O_{\mathbb P_h}(\sqrt{nh})$ by the martingale maximal inequality.
Since only a bounded number of intervals are involved,
we can bound the total gain by
$O_{\mathbb P_h}(1+\sqrt{nh^3})=o_{\mathbb P_h}(q_n)$ on the
restricted class. We first let $n$ tend to infinity and then let $M$ tend to
infinity to obtain (\ref{eq:int_good}).

\medskip
\noindent\textsc{\underline{Step 2. A competing candidate.}}
We choose $t_j=(\log n)^{-2(j-1)}/16$ for $1\leq j\leq J_n$, where
$J_n$ is the largest index with $t_j\geq n^{-1/4}$, and set
$t_{J_n+1}=0$. Then $J_n\asymp\log n/\log\log n$ and
$\log J_n\sim q_n$. We define
\[
 V_j=\sum_i\phi_{t_j}^2(X_i),\qquad
 Z_j=-V_j^{-1/2}\sum_i\xi_i\phi_{t_j}(X_i)
\]
when $V_j>0$, with $Z_j=0$ otherwise. On $\mathcal E_n$,
$V_j\asymp nt_j$ uniformly in $j$, since $\phi_{t_j}\geq1/2$
on $[s-t_j/2,s+t_j/2]$ and vanishes outside $[s-t_j,s+t_j]$.

We claim that $\max_j(Z_j)_+^2=(2+o_{\mathbb P_h}(1))q_n$.
We write $Z_j=A_j+B_j$, retaining only observations with
$t_{j+1}<|X_i-s|\leq t_j$ in $A_j$, with the same normalization.
Conditionally on the design, the $A_j$ are independent centered
Gaussians. On $\mathcal E_n$,
$\operatorname{Var}(B_j\mid\mathfrak X_n)\leq C/(\log n)^2$
for $j<J_n$, and $B_{J_n}=0$ almost surely. By summing the conditional second moments, we obtain $\max_j|B_j|=o_{\mathbb P_h}(1)$.
The conditional variances of $A_j$ converge uniformly to one.
For independent standard normals $Z'_j$, the identity
$\mathbb P(\max_{j\leq k}Z'_j\leq z)=\Phi(z)^k$ and the Gaussian
tail bounds imply $\max_{j\leq k}Z'_j/\sqrt{2\log k}\to1$ in
probability. We apply this result conditionally on the design to prove the claim.

Since $e_{g_{t_j,a}}=-a\phi_{t_j}-d_h$ and the two supports are
disjoint, we have
\begin{equation}\label{eq:int_candidate}
 G(g_{t_j,a})=2a\sqrt{V_j}Z_j-a^2V_j
              -2\sum_i\xi_i d_h(X_i)-\sum_i d_h^2(X_i).
\end{equation}
We maximize the first two terms over $a\geq0$ by choosing
$a_j=(Z_j)_+/\sqrt{V_j}$, taking zero if $V_j=0$.
Then $\max_j a_j=O_{\mathbb P_h}(\sqrt{q_n/(nt_{J_n})})
=o_{\mathbb P_h}(h)$. Since $t_{J_n}/h\to\infty$, we can choose an
index maximizing $(Z_j)_+^2$ with $0<a_j<\eta h$
with probability tending to one. By (\ref{eq:int_moments}),
\[
 \sum_i\xi_i d_h(X_i)=O_{\mathbb P_h}(\sqrt{nh^3}),\qquad
 \sum_i d_h^2(X_i)=8nh^3/3+O_{\mathbb P_h}(\sqrt{nh^5}).
\]
As $nh^3=q_n/8$, the selected candidate has gain
$\{2-1/3+o_{\mathbb P_h}(1)\}q_n$. By (\ref{eq:int_good}),
with probability tending to one it has strictly smaller empirical
loss than every member of $\mathcal A_h$. Consequently, on this
event we have $\|\hat f_{(5)}-f_h^*\|_{\infty,J}\geq\eta h$ for
every global LSE in $\mathcal H_5$. Since $h=\rho_n/2$, we obtain
$R_{n,5}\geq C^{-1}\rho_n$.

\subsubsection{Heteroscedastic errors}
\label{proof:nn_int_hetero}

\paragraph{A bound on the noisy interval}
Now $\xi_i=\varepsilon_i\mathbf 1_{\{X_i\in I\}}$. For any
$1$-Lipschitz function $u$, $e_u$ is nondecreasing on $[s,c-h]$
because $f_h^*$ has slope $-1$ there. Write $M(u)=\|e_u\|_{\infty,I}$.
If $e_u(3/4)=M(u)$, then $e_u\geq M(u)$ on $[3/4,c-h]$.
If $e_u(1/4)=-M(u)$, then $e_u\leq-M(u)$ on $[s,1/4]$.
Both exterior intervals have length at least $1/40$. Thus on
$\mathcal E_n$, for sufficiently large $n$, we have
$M(u)\leq C U(e_u)/\sqrt n$.

Let $W$ denote the maximum absolute partial sum of the errors in $I$
in increasing design order, taking zero if $N(I)=0$. By the martingale
maximal inequality, $\mathbb E_h(W^2\mid\mathfrak X_n)\leq4N(I)$.
Summation by parts and the bound $2M(u)$ on the total variation of
$e_u$ on $I$ imply
\[
 \left|\sum_i\xi_i e_u(X_i)\right|\leq3M(u)W .
\]
For all candidates with $G(u)\geq0$, we therefore have
\begin{equation}\label{eq:int_noisy}
 U(e_u)\leq C W/\sqrt n,\qquad M(u)\leq C W/n
 \quad\text{on }\mathcal E_n .
\end{equation}
Using (\ref{eq:int_mean}) on $\mathcal E_n^c$, we obtain
$\mathbb E_h M(\hat f_{(m)})\leq Cn^{-1/2}$ for $m=5,n$.
By (\ref{eq:int_transfer}) with $r=n^{-1/3}$, we obtain
$R_{n,5}\leq Cn^{-1/3}$.

\paragraph{The risk at width $n$}
For $u\in\mathcal H_n$ consider
\[
 \tilde u=\max\{f_h^*-M(u),\min\{u,f_h^*+M(u)\}\}.
\]
This function is $1$-Lipschitz and agrees with $u$ on $I$. We can
reproduce its design values with $n$ neurons. Outside $I$ the
responses are noiseless, so the correction can only decrease the
empirical squared loss and strictly decreases it if any design
error exceeds $M(u)$ in absolute value. Every global LSE of width
$n$ consequently satisfies
\begin{equation}\label{eq:int_clip}
 \max_i|e_{\hat f_{(n)}}(X_i)|\leq M(\hat f_{(n)}).
\end{equation}
On $\mathcal E_n$, every point is within $1/K$ of a design point.
By the Lipschitz constraint, the full sup-norm error is at most
$M(\hat f_{(n)})+2/K$ there. This proves
$R_{n,n}\leq Cn^{-1/2}$. Conversely, since $I\subseteq J$,
(\ref{eq:int_mean}) and (\ref{eq:int_clip}) imply
\[
\begin{aligned}
 \mathbb E_h\|e_{\hat f_{(n)}}\|_{\infty,J}
 &\geq \mathbb E_h M(\hat f_{(n)})\geq\mathbb E_h|P_n\xi|\\
 &=\sqrt{2/\pi}\,\mathbb E_h\sqrt{N(I)}/n\geq C^{-1}n^{-1/2}.
\end{aligned}
\]
In the last step, we used $N(I)\sim\mathrm{Bin}(n,1/2)$.

\paragraph{The lower bound at width five}
Fix $0<\gamma\leq1/40$, put $h=\gamma n^{-1/3}$, and again write
$\mathcal A_h=\{u\in\mathcal H_5:\|e_u\|_{\infty,J}<\eta h\}$.

\noindent\textsc{\underline{Step 1. The gain of accurate candidates.}}
By (\ref{eq:int_affine}), $e_u$ is affine on $I$ for every
$u\in\mathcal A_h$. Let $\boldsymbol\xi_I=(\xi_i)_{X_i\in I}$ and
let $\Pi_I$ project onto the span of the constant and linear
design vectors on $I$. Dropping the nonpositive contribution to
$G(u)$ outside $I$ and completing the square on $I$, we obtain
\begin{equation}\label{eq:int_heterogood}
 \sup_{u\in\mathcal A_h}G(u)\leq\|\Pi_I\boldsymbol\xi_I\|_2^2.
\end{equation}

\medskip
\noindent\textsc{\underline{Step 2. A competing candidate.}}
We set $t=1/16$ and $a=\gamma/\sqrt n$. Then $a<\eta h$ for sufficiently
large $n$. Let $\mathbf v=(\phi_t(X_i))_{X_i\in I}$ and
$Z=-n^{-1/2}\langle\boldsymbol\xi_I,\mathbf v-\Pi_I\mathbf v\rangle$,
using the Euclidean inner product. Conditionally on the design,
$Z$ is a centered Gaussian variable independent of $\Pi_I\boldsymbol\xi_I$.
On $I$, $\phi_t(x)=(21/5-16x)_+$. By the law of large numbers applied to the entries of the empirical
Gram matrix and the cross products, we have
\begin{align*}
 \operatorname{Var}(Z\mid\mathfrak X_n)
 &=n^{-1}\|\mathbf v-\Pi_I\mathbf v\|_2^2\\
 &\ \longrightarrow\
 \inf_{\beta_0,\beta_1\in\mathbb R}
 \int_{1/4}^{3/4}\{(21/5-16x)_+-\beta_0-\beta_1x\}^2\,dx
 >0
\end{align*}
in probability. The strict inequality holds because $\phi_t$ has a
breakpoint at $21/80$ in the interior of $I$ and hence is not affine
on $I$. Also, by (\ref{eq:int_moments}), we have
$\sum_i d_h^2(X_i)\to8\gamma^3/3$ in probability. It follows that
the event
\[
 \|\Pi_I\boldsymbol\xi_I\|_2\leq\gamma,\qquad
 Z>3\gamma,\qquad \sum_i d_h^2(X_i)\leq3\gamma^3
\]
has probability bounded away from zero. Indeed, on design events
of probability tending to one, the conditional variance of $Z$
is bounded below, and the projection has rank two.

Since $\xi_i d_h(X_i)=0$ and $\phi_t d_h=0$, on this event we obtain
\begin{align*}
 G(g_{t,a})
 &=2\gamma Z-\frac{2\gamma}{\sqrt n}
    \langle\Pi_I\boldsymbol\xi_I,\mathbf v\rangle
   -\frac{\gamma^2}{n}\sum_i\phi_t^2(X_i)-\sum_i d_h^2(X_i)\\
 &>6\gamma^2-2\gamma^2-\gamma^2-3\gamma^3
 >\gamma^2\geq\sup_{u\in\mathcal A_h}G(u),
\end{align*}
where we used $\|\mathbf v\|_2\leq\sqrt n$ and
(\ref{eq:int_heterogood}). Hence, on this event we have
$\|\hat f_{(5)}-f_h^*\|_{\infty,J}\geq\eta h$ for every global LSE
in $\mathcal H_5$. Since the probability of this event is bounded
away from zero, we obtain
$R_{n,5}\geq C^{-1}n^{-1/3}$, completing the proof of both
rate comparisons.

\subsubsection{Detection of the competing candidates and the global LSEs}
\label{proof:nn_int_actual}

We now justify the comparison following (\ref{eq:nn_shared_correction}).
In both lower bounds, we used $g_{t,a}$ to exclude every sufficiently
accurate function from the set of global LSEs in $\mathcal H_5$.
We did not require $g_{t,a}$ itself to be a global LSE.

\noindent\textsc{\underline{Step 1. Detection of $g_{t,a}$.}}
Let $L(u)=P_n[Y-u(X)]^2$. For the respective sequences of $h$
used in the lower bounds, the selected $t,a$ satisfy
\begin{equation}\label{eq:int_strict}
 L(T(g_{t,a}))<L(g_{t,a})<\inf_{u\in\mathcal A_h}L(u),\qquad
 \|T(g_{t,a})-f_h^*\|_{\infty,J}=a<\eta h
\end{equation}
with probability tending to one in (i) and bounded away from zero
in (ii). We have already established the second inequality and the
error bound. To verify the first inequality, note that
\[
 n\{L(g_{t,a})-L(T(g_{t,a}))\}
 =\sum_i d_h^2(X_i)+2\sum_i \xi_i d_h(X_i)
\]
simultaneously for all admissible $t,a$. In (i) the first term is
$(8/3+o_{\mathbb P_h}(1))nh^3$, the second is
$O_{\mathbb P_h}(\sqrt{nh^3})$, and $nh^3\to\infty$. In (ii) the
second term vanishes, and the first is positive with probability
$1-(1-2h)^n\to1$. This proves (\ref{eq:int_strict}).

To express this comparison in terms of the detection quantities, let
$T_*(g)=f_h^*$. For any feasible $T'$ we have
\[
D_{T'}(g,f_h^*)=\tfrac12\|g-f_h^*\|_{n,2}^2
              -\tfrac12\|T'(g)-f_h^*\|_{n,2}^2.
\]
Thus $T_*$ maximizes the detection strength. Both $T$ and $T_*$
have zero detection bias. Since $f_h^*\in\mathcal A_h$, by
(\ref{eq:D:width_strength}) and (\ref{eq:int_strict}), on the
events specified above we have
\begin{equation}\label{eq:D:width_detection}
\begin{aligned}
-\langle\xi,d_h\rangle_n
&< D_T(g,f_h^*)=\tfrac12\|d_h\|_{n,2}^2\\
&\leq D_{T_*}(g,f_h^*)
 =\tfrac12\|d_h\|_{n,2}^2+\tfrac12a^2\|\phi_t\|_{n,2}^2\\
&<-\langle\xi,d_h+a\phi_t\rangle_n .
\end{aligned}
\end{equation}
Hence, the additional stochastic term incurred by also correcting
$g$ near $s$ exceeds the additional detection strength. This
comparison holds on the lower-bound events. Although we use the
observed errors to select the competing candidate in case~(i),
the cone perturbation $d_h$ is the same for every candidate in
this family. We next consider the global LSEs themselves.

\medskip
\noindent\textsc{\underline{Step 2. Detection of the global LSEs in $\mathcal H_5$.}}
On the events in (\ref{eq:int_strict}), let $u$ be any global
LSE in $\mathcal H_5$. We set $r=\eta h/2$. Since
$\|e_u\|_{\infty,J}\geq\eta h$, we can choose
$y\in\mathcal S_h\cap J$ with $|e_u(y)|>r$. We use the cone
$\tilde u=u-\varsigma v$ from Section~\ref{proof:nn_int_homo}.
Its positive correction magnitude is supported on a single interval.
Replacing $u$ by the cone on that interval introduces at most three
new breakpoints, at its endpoints and at $y$. Thus $\tilde u$
has at most eight interior breakpoints and belongs to $\mathcal H_n$
for $n\geq9$.

In (i), (\ref{eq:int_conegain}) holds simultaneously for all these
choices with probability tending to one, since $nr^3\to\infty$.
In (ii), by (\ref{eq:int_noisy}), with probability tending to one
we have $M(u)\leq r/2$ for every global LSE in $\mathcal H_5$. Wherever
$v>0$, the alignment inequality before (\ref{eq:int_strength})
implies $|e_u|>r/2$. Consequently $v$ vanishes on $I$ and
$P_n(\xi v)=0$. Since $nr\to\infty$, the design bound following
(\ref{eq:int_strength}) ensures $D>0$ with probability tending to
one. Intersecting with the lower-bound events, we conclude that
every global LSE in $\mathcal H_5$ admits a strictly improving perturbation
in $\mathcal H_n$ with the stated probability guarantees. Global
optimality in $\mathcal H_5$ rules out this improvement at width
five. In this argument, the center $y$ may depend on the fitted
function.

\subsection{Proof of Corollary~\ref{prop:Lip_NN_lse}}
\label{proof:ml_corollary}

We first establish (\ref{eq:NN.5}) for arbitrary network sizes. We
then show that, under (\ref{eq:NN.1}), we can reproduce the cone
perturbation exactly at the design points and at the point of
maximal discrepancy.

\subsubsection{A lower bound on the decrease in the empirical squared loss}

For simplicity, write $\mathcal F=\mathcal F_{\mathrm{Lip}}(L)$,
$\mathcal G=\mathcal F_n^{\mathrm{NN}}(L)$,
$\varepsilon=\varepsilon_n^{\mathrm{NN}}(L)$,
$\rho=\rho_{n,d}^{\mathrm{mar}}$ as in (\ref{lip:rates}) and
$Q_n(g)=P_n[Y-g(X)]^2$. Let $B$ be an upper bound for $\|f^*\|_\infty$.
Since the constant function $u(0)$ belongs to the network class,
$\varepsilon\leq L\sqrt d$.
We note that $\varepsilon$ is measurable. Indeed, changing the design
from $(X_i)$ to $(X'_i)$ changes each empirical norm in
(\ref{eq:cost_replace}) by at most
$2L\max_i\|X_i-X_i'\|$, a bound preserved by the infimum and supremum.

\paragraph{The cone perturbation}
We choose $h_\delta\in\mathcal F_{\mathrm{Lip}}(L-\delta)$ satisfying
$\|h_\delta-f^*\|_\infty=a$, with $a\triangleq a_{\infty,L-\delta}(f^*)$.
Such a minimizer exists by compactness after clipping to $[-B,B]$.
In particular, $\|h_\delta\|_\infty\leq B$. With probability at least
$1-e^{-cn}$, we have $\|Y\|_{n,2}\leq B+4\sigma$. To see this, we apply Markov's inequality conditionally on
$\mathfrak X_n$ and use
$\mathbb E[\exp\{\xi_i^2/(8\sigma^2)\}\mid\mathfrak X_n]\leq5/3$
as in Section~\ref{proof:nn_shallow}. On this event every $f\in\mathcal F$ with
$Q_n(f)\leq Q_n(0)$ satisfies
\[
 \|f\|_\infty\leq\|f\|_{n,2}+L\sqrt d
 \leq 2\|Y\|_{n,2}+L\sqrt d\leq C.
\]
For such an $f$, we put $q=\|f-h_\delta\|_\infty-a$. Its positive part
is bounded by a fixed constant $Q_0$.

We show that, on an event of probability at least $1-n^{-A}$,
every such $f$ with $q\geq K\rho$ admits an ideal cone perturbation
$T_{\mathrm{cone}}(f)\in\mathcal F$ satisfying
\begin{equation}\label{eq:ml_cone_gain}
 Q_n(f)-Q_n(T_{\mathrm{cone}}(f))\geq c q^{d+2},
\end{equation}
where $K$ is a sufficiently large constant. We give the details
uniformly in $q$ because the approximation error in
(\ref{eq:cost_replace}) depends on the observed design.

We choose $x_f$ maximizing $|f-h_\delta|$ and set
$s_f=\mathrm{sign}\{f(x_f)-h_\delta(x_f)\}$. For $t=q/2$, write
\[
 v_t(x)=\left[s_f\{f(x)-f(x_f)\}+t-L\|x-x_f\|\right]_+,
 \qquad T_t(f)=f-s_fv_t .
\]
Here $v_t$ is the positive part of the cone expression in
(\ref{lip:unified_operator_sol}). The function $T_t(f)$ is
$L$-Lipschitz, and $v_t$ is $2L$-Lipschitz with $v_t(x_f)=t$.
Since $\operatorname{Lip}(h_\delta)\leq L-\delta$ and
$|f(x)-h_\delta(x)|\leq |f(x_f)-h_\delta(x_f)|$, we have
\begin{equation}\label{eq:ml_cone_support}
 0\leq v_t(x)\leq[t-\delta\|x-x_f\|]_+.
\end{equation}
On $\{v_t>0\}$ we have
$s_f(f-f^*)\geq\|f-h_\delta\|_\infty-t+v_t-a
\geq q/2+v_t$. By expanding the two empirical squared losses, we obtain
\begin{equation}\label{eq:ml_gain_basic}
 Q_n(f)-Q_n(T_t(f))
 \geq qP_nv_t+\|v_t\|_{n,2}^2
       -2|\langle\xi,v_t\rangle_n|.
\end{equation}

\paragraph{Uniform control of the stochastic term}
We use the same partition for all the candidate functions.

\noindent\textsc{\underline{Step 1. A common event.}}
As in Section~\ref{proof:coro:Lipschitz_correctly}, we partition
$[0,1]^d$ into cubes $D$ of side length
$R=1/\lceil1/\rho\rceil$. Let $N_D$ be the number of observations
in $D$ and let $M_D=M_D(\xi)$ be as in (\ref{eq:process}), using
the closure of $D$ in (\ref{eq:W}). Since $nR^d/\log n\to\infty$,
we can apply Lemmas~\ref{lip:counts_lemma} and
\ref{lem:local_process_lip} and Assumption~\ref{ass:error} to obtain
\begin{equation}\label{eq:ml_cell_event}
\begin{aligned}
 N_D&\asymp nR^d,\qquad
 \left|\sum_{X_i\in D}\xi_i\right|\leq C_A\rho N_D,\\
 \frac{M_D}{N_D}
 &\leq C_A R
 \begin{cases}
  \sqrt{\log n/N_D},&d=2,\\
  N_D^{-1/d}+\sqrt{\log n/N_D},&d\geq3
 \end{cases}
 \ \leq C_A\rho^2
\end{aligned}
\end{equation}
simultaneously over all the cubes, with probability at least
$1-n^{-A}/2$. Indeed, we use $t=(A+5)\log n$ in (\ref{eq:mainbound})
and take a union bound over at most $n$ cubes. For the cell means,
we use $n\rho^{d+2}\gtrsim\log n$. When $d=2$,
$R\sqrt{\log n/N_D}\lesssim\sqrt{\log n/n}=\rho^2$. When $d\geq3$,
$N_D\asymp\sqrt n$, so $\sqrt{\log n/N_D}\leq N_D^{-1/d}$ for
sufficiently large $n$ and $RN_D^{-1/d}\lesssim n^{-1/d}=\rho^2$.

\medskip
\noindent\textsc{\underline{Step 2. Control of the multiplier.}}
Whenever $K\rho\leq q\leq Q_0$, the count bounds imply
\begin{equation}\label{eq:ml_mass}
 P_n v_t\geq c q^{d+1}.
\end{equation}
Indeed, $v_t\geq q/8$ within distance $q/(16L)$ of $x_f$.
The intersection of this ball with $\mathcal X$ contains an
axis-aligned cube of side $c_0q$ for some $c_0>0$ depending only
on $d,L,Q_0$. For $K$ sufficiently large, $c_0q\geq4R$, so the
grid cells contained in this cube have total volume at least $cq^d$.

We call $D$ active if $v_t$ is positive at some design point in
$D$. In each active cube, we subtract $\min_{\overline D}v_t$
from $v_t$. The resulting function belongs to
$\mathcal W(\overline D)$. Hence, by (\ref{eq:ml_cell_event}),
we have
\begin{equation}\label{eq:ml_split}
 |\langle\xi,v_t\rangle_n|
 \leq C\rho P_nv_t+\frac1n\sum_{D\ {\rm active}}M_D.
\end{equation}

By (\ref{eq:ml_cone_support}), all
active cells meet the ball of radius $q/(2\delta)$ centered at $x_f$.
Their number is at most $C_\delta(q/R)^d$. Hence the second term
in (\ref{eq:ml_split}) is bounded by
$C_\delta\rho^2q^d\leq C_\delta(\rho^2/q)P_nv_t$ by
(\ref{eq:ml_mass}).

Since $q\geq K\rho$, by choosing $K$ sufficiently large we obtain
$|\langle\xi,v_t\rangle_n|\leq(q/4)P_n v_t$. Consequently, by
(\ref{eq:ml_gain_basic}) and (\ref{eq:ml_mass}), we have
\[
Q_n(f)-Q_n(T_t(f))\geq(q/2)P_n v_t\geq c q^{d+2}.
\]
This proves (\ref{eq:ml_cone_gain}) with $T_{\mathrm{cone}}(f)=T_t(f)$.
Since we used a common partition for all $q$, the comparison holds
simultaneously over the indicated functions on an event of probability
at least $1-n^{-A}$ for all sufficiently large $n$.

\subsubsection{Approximation by a feasible network}

Let $f=\hat f_n^{\mathrm{NN}}$ be any global LSE in
(\ref{eq:Lip_nn_lse}). If $q<K\rho$, the assertion in
(\ref{eq:NN.5}) follows from $\|f-f^*\|_\infty\leq2a+q$.
Otherwise, let $u=T_{\mathrm{cone}}(f)$.
For every $0<\gamma\leq1$ there exists
$g_\gamma\in\mathcal G$ with
$\|g_\gamma-u\|_{n,2}\leq\varepsilon+\gamma$.
By (\ref{eq:ml_cone_gain}), $Q_n(u)\leq Q_n(f)\leq Q_n(0)$.
Using Cauchy--Schwarz and $\varepsilon\leq L\sqrt d$, we obtain
\begin{equation}\label{eq:ml_empirical_cost}
\begin{aligned}
 Q_n(g_\gamma)-Q_n(u)
 &\leq 2\sqrt{Q_n(u)}\,\|g_\gamma-u\|_{n,2}
       +\|g_\gamma-u\|_{n,2}^2\\
 &\leq C(\varepsilon+\gamma).
\end{aligned}
\end{equation}
By the optimality of $f$ in $\mathcal G$, we have
\[
 cq^{d+2}\leq Q_n(f)-Q_n(u)
 \leq Q_n(g_\gamma)-Q_n(u)\leq C(\varepsilon+\gamma).
\]
We let $\gamma\downarrow0$ to obtain $q\leq C\varepsilon^{1/(d+2)}$.
Combining the two cases, we obtain
\[
\|f-f^*\|_\infty
 \leq2a+C_{A,\delta}\{\rho+\varepsilon^{1/(d+2)}\},
\]
which proves (\ref{eq:NN.5}). In particular, we do not require
the infimum in (\ref{eq:cost_replace}) to be attained.

\subsubsection{Exact realization under (\ref{eq:NN.1})}\label{proof:nn_exact}

\paragraph{A Lipschitz extension}
Let $x_1,\ldots,x_N$ be distinct points of $\mathcal X$, $N\leq n+1$,
and put $\vartheta_i=u(x_i)$ for $u\in\mathcal F_{\mathrm{Lip}}(L)$.
We set $u_{ij}=(x_j-x_i)/\|x_j-x_i\|$ for $i\ne j$ and $u_{ii}=0$.
We then define
\begin{equation}\label{eq:NN.8}
 G(x)=\min_{1\leq i\leq N}
 \left\{\vartheta_i+L\max_{1\leq j\leq N}
             \langle u_{ij},x-x_i\rangle\right\}.
\end{equation}
Every affine piece is $L$-Lipschitz, and minima and maxima preserve
this bound. At $x_k$ the inner maximum equals $\|x_k-x_i\|$ by
Cauchy--Schwarz and the choice $j=k$. It follows that
$G(x_k)=\min_i\{\vartheta_i+L\|x_k-x_i\|\}=\vartheta_k$.

\paragraph{Network size}
For $N=1$, we use a constant function. For $N\geq2$, we use the
first hidden layer to compute the $N(N-1)$ positive parts of the
affine forms $L\langle u_{ij},x-x_i\rangle$ with $i\ne j$.
Since $u_{ii}=0$, the maximum
of these positive parts for a fixed $i$ equals the corresponding
inner maximum in (\ref{eq:NN.8}) multiplied by $L$.

We compute the $N$ maxima in parallel by the pairwise construction
in Section~\ref{proof:nn_residual_features}. In the next layer we
add $\vartheta_i-\min_j\vartheta_j$ to the $i$th maximum. Since all
these sums are nonnegative, we can use the same construction for
the outer minimum, with $\min(a,b)=a-(a-b)_+$ for $a,b\geq0$.
Finally, we add $\min_j\vartheta_j$ in the output layer.
At each stage, we pass an unpaired entry unchanged to the next
stage. The two layers for each round of comparisons use at most
as many neurons per layer as there are inputs to that round.
Thus, for $N\geq2$ the number of hidden layers is at most
\[
2+2\lceil\log_2(N-1)\rceil+2\lceil\log_2 N\rceil
\leq4\lceil\log_2(n+1)\rceil+2 .
\]
The width is at most $N^2$. We use at most $(d+1)N(N-1)$ nonzero
parameters in the first layer. Since the successive numbers of
entries in each comparison decrease geometrically up to rounding,
all the remaining layers together use at most $CN^2$ nonzero
parameters. Therefore (\ref{eq:NN.1}) suffices for this construction.

\paragraph{Consequences for the perturbation and the LSE}
We first apply the construction to the distinct design points with
the prescribed values $u(X_i)$ for any $u\in\mathcal F$.
We obtain $\varepsilon_n^{\mathrm{NN}}(L)=0$. In particular, for
$u=T_{\mathrm{cone}}(f)$, we may include $x_f$ as one more site.
The resulting network $T(f)$ then satisfies
\[
T(f)(X_i)=T_{\mathrm{cone}}(f)(X_i),\quad 1\leq i\leq n,\qquad
T(f)(x_f)=T_{\mathrm{cone}}(f)(x_f).
\]
Thus, we preserve the pointwise correction at $x_f$ as well as the
detection strength, detection bias and multiplier for each $f$.
It follows that the detection cost over the same set of candidates
is unchanged.

Moreover, $\mathcal F$ and $\mathcal G$ have identical sets of
fitted values at the design points. We may therefore realize the
minimizing vector in (\ref{eq:fitted_Lip}) by a network in
$\mathcal G$. Conversely, since $\mathcal G\subseteq\mathcal F$,
every global network LSE is a global LSE over $\mathcal F$.
Consequently, the upper bound in Corollary~\ref{coro:Lipschitz_correctly}
and the lower bound in Theorem~\ref{lb:main} apply to every such
network LSE under their respective assumptions.

\subsection{Proof of Theorem~\ref{thm:tr:main}}\label{app:tr:proof}

We first show how to realize the values of a continuously
perturbed function at the design points by a feasible network
without increasing any of its local oscillations. We then construct two types
of perturbations according to whether a large pointwise discrepancy
is already present at a design point.

We write $B_i=B_i(r)$, $S_i(f)=\sup_{x\in B_i}|f(x)-f(X_i)|$ and
$Q(f)=P_n[Y-f(X)]^2+\lambda J_{n,r}(f)$. To avoid confusion,
we use $\sigma(\cdot)$ for the activation function and $\sigma$
for the sub-Gaussian parameter. By the definition of
$\mathcal H(\beta,L)$, for $0<\beta\leq1$ we have
\begin{equation}\label{eq:tr:modulus}
 |f^*(x)-f^*(y)|\leq L_0\|x-y\|_\infty^\beta,
 \qquad L_0=d^{\beta/2}L .
\end{equation}
By the i.i.d.\ sampling assumption and Assumption~\ref{ass:error},
the errors are independent, centered and sub-Gaussian conditional on
$\mathfrak X_n$.

\subsubsection{An auxiliary bound}
Fix $A,\epsilon>0$. For deterministic $r,\lambda>0$, we set $H=r\sqrt\lambda$. We first assume
\begin{equation}\label{eq:tr:scales}
 nr^d\geq c_A^d\log n,\qquad H\leq1,\qquad H/r\geq n^\epsilon
\end{equation}
with $c_A$ sufficiently large. Under (\ref{eq:tr:size}), we will show that for all sufficiently large $n$, with probability at least $1-n^{-A}$, every global minimizer satisfies
\begin{equation}\label{eq:tr:rate}
 \begin{aligned}
 \|\hat f_{n,\lambda,r}-f^*\|_\infty \leq C\mathcal R_n(H,r),\quad \text{where }
 \mathcal R_n(H,r) \triangleq L_0 H^\beta+
 \sigma\sqrt{\frac{\log n}{nH^d}}+\sigma\frac rH, 
 \end{aligned}
\end{equation}
where $C$ may depend on $A,\epsilon,d,\beta$ and the density bounds. At the end of the proof we apply (\ref{eq:tr:rate}) with the choices of $r$ and $\lambda$ in (\ref{eq:tr:tuning}).

Let $Q_0(f)=\|f-f^*\|_{n,2}^2+\lambda J_{n,r}(f)$.
For $f,g\in\mathcal C_B$, we define
\[
 \mathcal D(f,g)=\tfrac12\{Q_0(f)-Q_0(g)\}.
\]
With $h_n=f^*$ and $\zeta_n=0$, we have
$D_{T,\lambda}(f,f^*)=\mathcal D(f,T(f))$ and
$B_{T,\lambda}(f,f^*)=0$. For any $g\in\mathcal C_B$, we have
\begin{equation}\label{eq:tr:gain}
 \tfrac12\{Q(f)-Q(g)\}=\mathcal D(f,g)+\langle\xi,g-f\rangle_n .
\end{equation}

\subsubsection{Realization of a continuous perturbation by a ReLU network}
\label{proof:tr:realization}

\paragraph{Prescribed values and local oscillations}
Let $d_{ij}=\|X_i-X_j\|_\infty$. For $g\in\mathcal C_B$, let
$u_i=g(X_i)$ and $s_i=S_i(g)$. Then
\begin{equation}\label{eq:tr:feasible}
 \begin{aligned}
 |u_i|&\le B,\quad s_i\ge0,\\
 |u_i-u_j|&\le s_i &&\text{if }d_{ij}\le r,\\
 |u_i-u_j|&\le s_i+s_j &&\text{if }d_{ij}\le2r .
 \end{aligned}
\end{equation}
In the second line we consider all ordered pairs. To verify the
last line, we evaluate $g$ at the midpoint of $X_i$ and $X_j$,
which belongs to $B_i\cap B_j$ when $d_{ij}\leq2r$.

Conversely, suppose that $(u,s)$ satisfies (\ref{eq:tr:feasible}).
Write $d_i(x)=\|x-X_i\|_\infty$. We choose $K>0$ sufficiently large
that $Kt\geq2B$ for every positive $t$ among the finitely many
numbers $d_{ij},d_{ij}-r,d_{ij}-2r$. We define
\begin{equation}\label{eq:tr:realize}
 G(x)=\max\left\{-B,\max_i\{u_i-Kd_i(x)\},
            \max_i\{u_i-s_i-K(d_i(x)-r)_+\}\right\}.
\end{equation}
We have $\|G\|_\infty\le B$ and $G(X_j)=u_j$. Indeed, the first maximum
attains $u_j$ at $X_j$ and the terms in the second are at most $u_j$
by (\ref{eq:tr:feasible}) or the choice of $K$. For $x\in B_j$ the
term indexed by $j$ in the second maximum is $u_j-s_j$. To verify the upper bound, we use $d_i(x)\geq d_{ij}-r$.
If $d_{ij}\leq r$, we have $u_i\leq u_j+s_j$ by
(\ref{eq:tr:feasible}). Otherwise, $u_i-Kd_i(x)\leq-B$.
Similarly, if $d_{ij}\leq2r$, we have $u_i-s_i\leq u_j+s_j$,
and otherwise $u_i-s_i-K(d_i(x)-r)_+\leq-B$. Thus,
$u_j-s_j\leq G(x)\leq u_j+s_j$ for every $x\in B_j$, so that
$S_j(G)\leq s_j$. We can also include one additional point
$x_f$ by prescribing the values and oscillations of $g$ at the
$n+1$ points.

\paragraph{Network size and existence of a global minimizer}
To realize (\ref{eq:tr:realize}), we partition the indices into
$p$ groups of sizes at most $\lceil(n+1)/p\rceil$. In each group,
we start with $-B$ and update the maximum by including the two
terms in (\ref{eq:tr:realize}) for one index at a time. We use
$|t|=\sigma(t)+\sigma(-t)$ and $\max(a,b)=\sigma(a-b)+b$.
At each update, we retain the input coordinates and represent
a signed quantity $v$ by $\sigma(v)$ and $\sigma(-v)$.
For fixed $d$, each update requires at most $C_d$ layers, neurons
and nonzero parameters per group. We perform these updates in
parallel, using identity maps for the shorter groups. We then
compute the maximum of the $p$ outputs by successive pairwise
comparisons in at most $C\log(ep)$ layers with at most $Cp$
nonzero parameters. Since $p\lceil(n+1)/p\rceil\leq 3n$, the
network size in (\ref{eq:tr:size}) suffices. The weights in this
construction are finite and may depend on the design.

In particular, the minimum of $Q$ over $\mathcal C_B$ equals
\begin{equation}\label{eq:tr:qp}
 \min_{(u,s)\ \mathrm{satisfying}\ (\ref{eq:tr:feasible})}
       \frac1n\sum_{i=1}^n\{(Y_i-u_i)^2+\lambda s_i^2\}.
\end{equation}
Since the feasible set is nonempty, closed and convex and the
criterion is coercive and strictly convex for $\lambda>0$, the
quadratic program has a unique solution. Applying
(\ref{eq:tr:realize}) to this solution, we obtain a global network
minimizer under (\ref{eq:tr:size}).
More generally, for any $g\in\mathcal C_B$ the resulting network
$T(f)$ with $T(f)(X_i)=g(X_i)$ and $S_i(T(f))\leq S_i(g)$ satisfies
\begin{equation}\label{eq:tr:preservation}
 \begin{aligned}
 \langle\xi,\Delta_T(f)\rangle_n&=\langle\xi,g-f\rangle_n,\\
 D_{T,\lambda}(f,f^*)&=\mathcal D(f,g)
 +\frac{\lambda}{2}\{J_{n,r}(g)-J_{n,r}(T(f))\}
 \geq\mathcal D(f,g).
 \end{aligned}
\end{equation}

\paragraph{Control of local oscillations at a global minimizer}
For any $f\in\mathcal F_n$, put $u_i=f(X_i)$, $s_i=S_i(f)$, and set
\begin{equation}\label{eq:tr:trim}
 A_i(u)=\max_{j:\,d_{ij}\leq2r}|u_j-u_i|,
 \qquad s_i'=\min\{s_i,A_i(u)\}.
\end{equation}
The pair $(u,s')$ still satisfies (\ref{eq:tr:feasible}). Indeed, if
$s_i$ is reduced, then $s_i'$ alone covers every difference involving
$i$ in those constraints. The network in (\ref{eq:tr:realize}) for
$(u,s')$ agrees with $f$ on the design and has oscillations at most
$s_i'$ at all centers. We denote this network by $T(f)$. If (\ref{eq:tr:excess}) holds
for some $i$, then $s_i'<s_i$ for at least one $i$. For any
$\lambda>0$ we have
\begin{equation}\label{eq:D:tr:excess}
\begin{aligned}
D_{T,\lambda}(f,f^*)&\geq\frac{\lambda}{2n}
       \sum_{i=1}^n\{s_i^2-(s_i')^2\}>0,\\
B_{T,\lambda}(f,f^*)&=0,\qquad
\langle\xi,\Delta_T(f)\rangle_n=0 .
\end{aligned}
\end{equation}
Hence, $Q(T(f))<Q(f)$.
In particular, each global minimizer $\hat f$ satisfies
$S_i(\hat f)\leq A_i((\hat f(X_j))_{j=1}^n)$ for all $i$.
Writing $M=\max_j|\hat f(X_j)-f^*(X_j)|$, for $x\in B_i$ we obtain
\[
 \begin{aligned}
 |\hat f(x)-f^*(x)|
 &\leq S_i(\hat f)+M+L_0r^\beta\\
 &\leq 3M+L_0\{(2r)^\beta+r^\beta\}.
 \end{aligned}
\]
This proves (\ref{eq:tr:transfer}) whenever the balls cover $\mathcal X$.

\subsubsection{Two uniform inequalities}\label{proof:tr:uniform}

\paragraph{A common design event}
We choose dyadic lengths $h\in[r/8,r/4]$ and $H_0\in[H/2,H]$.
We partition $[0,1]^d$ into fine cubes $C$ of side $h$ grouped into blocks
$P$ of side $H_0$, assigning common faces consistently. Put
\[
 m=H_0/h\asymp\sqrt\lambda,\qquad
 N_0=nh^d,\qquad N=nH_0^d=N_0m^d .
\]
The design event $\mathcal A$ that all cell counts $N_C$ satisfy
$cN_0\le N_C\le C'N_0$ has probability at least $1-n^{-A-2}$ by
binomial concentration and a union bound, for sufficiently large $c_A$.
Throughout this subsection we work on $\mathcal A$.
Each ball $B_i$ contains the cell of $X_i$ and
all its face neighbors. Each $x$ belongs to at least $cnr^d$ balls.
For $v\in\mathbb R^n$, define
\[
 D_i^+v=\max_{j:d_{ij}\le r}(v_i-v_j)_+ .
\]
For $v\ge0$ this difference vanishes whenever $v_i=0$.
We choose a fixed integer $D>\max\{d,2,1/\epsilon\}$ and let
$\chi=D/(D-2)$. We may take $D$ to be the smallest such integer.

\paragraph{A discrete Sobolev inequality}
We first relate a higher empirical moment of $v$ to its second
moment and the one-sided differences $D_i^+v$. We use this
inequality below to control the number of design points at which a
candidate exceeds a prescribed level.

\begin{lemma}[Discrete Sobolev inequality]\label{lem:tr:sob}
On $\mathcal A$, simultaneously for all $v\in\mathbb R^n$, we have
\begin{equation}\label{eq:tr:sob}
 \left(\frac1N\sum_i |v_i|^{2\chi}\right)^{1/\chi}
 \le \frac{C}{N}\sum_i \{v_i^2+\lambda(D_i^+v)^2\}.
\end{equation}
\end{lemma}
\begin{proof}[Proof of Lemma~\ref{lem:tr:sob}]
We first consider a single block $P$. To simplify notation, we
write $i\in C$ and $i\in P$ for $X_i\in C$ and $X_i\in P$,
respectively. Let $b_C=N_C^{-1}\sum_{i\in C}v_i$, $\bar D_C=N_C^{-1}\sum_{i\in C}D_i^+v$. For $i\in C$,
$|v_i-b_C|\le D_i^+v+\bar D_C$, and for face neighbors,
$|b_C-b_{C'}|\le\bar D_C+\bar D_{C'}$. Indeed, we can bound each absolute difference between two values
by $D_i^+v$ at the larger value and then average over the two
cells. Since $\chi>1$, we use $\|\cdot\|_{2\chi}\leq\|\cdot\|_2$
for the unnormalized vector norms and then apply Jensen's
inequality to the cell averages. We obtain
\[
\begin{aligned}
\left(\frac1N\sum_{i\in P}|v_i-b_{C(i)}|^{2\chi}\right)^{1/\chi}
&\leq N^{-1/\chi}\sum_{i\in P}|v_i-b_{C(i)}|^2\\
&\leq\frac{CN^{2/D}}N\sum_{i\in P}(D_i^+v)^2 ,
\end{aligned}
\]
where $C(i)$ denotes the cell containing $X_i$. Thus, we can bound
the last expression by $C\lambda N^{-1}\sum_{i\in P}(D_i^+v)^2$,
since $N\leq n$, $D>1/\epsilon$ and $m\gtrsim n^\epsilon$.

For the array of cell averages, we use the bound
\[
 \left(m^{-d}\sum_C |b_C|^{2\chi}\right)^{1/\chi}
 \le C m^{-d}\left(\sum_C b_C^2+
 m^2\sum_{C\sim C'}(b_C-b_{C'})^2\right).
\]
Here we sum over face neighbors in $P$. To verify the inequality,
we interpolate the $m^d$ cell averages by a multilinear function
on a regular grid of spacing $1/(m-1)$ in $[0,1]^d$ and extend the
function constantly in $D-d$ additional coordinates. We apply the
Sobolev embedding of $H^1([0,1]^D)$ into $L^{2D/(D-2)}([0,1]^D)$.
On a reference cube, the $L^{2\chi}$ norm of a multilinear
polynomial is equivalent to the $\ell_{2\chi}$ norm of its vertex
values. Its squared $L_2$ gradient norm is bounded by a constant
times the sum of squared differences along the edges. By rescaling
and summing over the elementary cubes, we obtain the displayed
inequality. Since $N_C\asymp N_0$, we can now use the preceding
bounds on $b_C-b_{C'}$ and Jensen's inequality to obtain
\[
\left(\frac1N\sum_{i\in P}|b_{C(i)}|^{2\chi}\right)^{1/\chi}
\leq\frac{C}{N}\sum_{i\in P}\{v_i^2+\lambda(D_i^+v)^2\}.
\]
Combining the two bounds and using the subadditivity of
$t^{1/\chi}$ when summing over the blocks, we obtain
(\ref{eq:tr:sob}).
\end{proof}

\paragraph{A uniform bound on the multiplier}
We next bound the multiplier by a weighted sum of $|v_i|$ and
$D_i^+v$. In dimension two we need to control the weights on
average over each block to retain the rate in (\ref{eq:tr:optimized}).

\begin{lemma}[A uniform noise inequality]\label{lem:tr:noise}
Fix $q>D$. On $\mathcal A$, with conditional probability at least
$1-n^{-A-2}$ given $\mathfrak X_n$, there exist $b_i\geq0$ such that,
simultaneously for every $v\in\mathbb R^n$ and every block $P$,
\begin{align}
 \left|\sum_i\xi_i v_i\right|&\le a\sum_i|v_i|+\sum_i b_iD_i^+v,\label{eq:tr:noise}\\
 \left(N^{-1}\sum_{i\in P}b_i^q\right)^{1/q}&\le b.\label{eq:tr:noiseb}
\end{align}
Here the deterministic bounds are
\[
 a=C\sigma\sqrt{\log n/N},\qquad
 b=C\sigma\begin{cases}1+\sqrt{m\log n/N_0},&d=1,\\1,&d\ge2.\end{cases}
\]
\end{lemma}
\begin{proof}[Proof of Lemma~\ref{lem:tr:noise}]
We condition on the design throughout the proof.

\noindent\textsc{\underline{Step 1. Decomposition on a block.}}
For a fixed block $P$, let $\zeta=(\zeta_C)_{C\subset P}$, where
$\zeta_C=\sum_{i\in C}\xi_i$, and write
$\bar\zeta=m^{-d}\sum_{C\subset P}\zeta_C$.
We orient each edge between two face neighbors and let $\nabla$
denote the corresponding matrix of first differences. Set
$\mathcal L=\nabla^\top\nabla$ and $F=\nabla\mathcal L^+\zeta$,
where $\mathcal L^+$ is the Moore--Penrose inverse. Since the
grid is connected, the null space of $\mathcal L$ consists of the
constant vectors. Thus, $\nabla^\top F=\zeta-\bar\zeta\mathbf 1$.
Let $v_{\rm cell}=(v_C)_{C\subset P}$ denote the vector of cell
averages of $v$. By the above identity, we have
\[
 \sum_{i\in P}\xi_i v_i
 =\sum_C\sum_{i\in C}\xi_i(v_i-v_C)+
 \bar\zeta\sum_C v_C+\sum_e F_e(\nabla v_{\rm cell})_e.
\]
By the pairwise bounds in the proof of Lemma~\ref{lem:tr:sob}, we
obtain (\ref{eq:tr:noise}) after summing over the blocks, with
\[
 b_i=|\xi_i|+\frac1{N_C}\sum_{j\in C}|\xi_j|
          +\frac1{N_C}\sum_{e\ni C}|F_e|,\quad i\in C.
\]
Indeed, for the middle term we use
$\operatorname{Var}(\bar\zeta\mid\mathfrak X_n)\leq C\sigma^2N/m^{2d}$
with the same bound on its sub-Gaussian variance proxy. Since
$N_C\asymp N/m^d$, by a union bound we have
$\max_{P,C\subset P}|\bar\zeta|/N_C\leq a$ with conditional
probability at least $1-n^{-A-3}$ for a sufficiently large constant
in $a$.

\medskip
\noindent\textsc{\underline{Step 2. A moment bound.}}
Let $Z$ be a vector of independent centered sub-Gaussian variables
with variance proxies at most one, and let $G$ be a standard Gaussian
vector of the same dimension. For every linear map $T$, every norm
$\|\cdot\|_*$ on its range and every $t\geq2$, we have
\begin{equation}\label{eq:tr:gausscomp}
 (\mathbb E\|TZ\|_*^t)^{1/t}\le
 C\left(\mathbb E\|TG\|_*+\sqrt{t}\,\|T\|_{2\to *}\right).
\end{equation}
To see this, let $Z'$ be an independent copy of $Z$. By Jensen's
inequality, it suffices to bound the moment with $Z-Z'$ in place of
$Z$. We write each symmetric coordinate as the product of its
magnitude and an independent Rademacher variable. By the sub-Gaussian
upper tail bound and the Gaussian lower tail bound, we can couple
the magnitudes with independent $|G_j|$ so that
$|Z_j-Z'_j|\leq C(1+|G_j|)$ for all $j$. Conditional on the other
coordinates, the average of the $t$th power of the norm over a
Rademacher sign is convex and even in the corresponding magnitude.
Hence, we may replace each magnitude by its upper bound.
By Minkowski's inequality we obtain a Gaussian term and a
Rademacher term. By conditioning on the Rademacher signs and
applying Jensen's inequality to $|G_j|$, we can bound the latter
in $L_t$ by $(\mathbb E|G_1|)^{-1}$ times the former. We now use
Gaussian concentration for $z\mapsto\|Tz\|_*$, whose Lipschitz
constant is $\|T\|_{2\to *}$, to obtain (\ref{eq:tr:gausscomp}).

On each block, we first apply (\ref{eq:tr:gausscomp}) to the
identity map with the norm $(N^{-1}\sum_{i\in P}|z_i|^q)^{1/q}$
and $Z_i=\xi_i/\sigma$. The operator norm from Euclidean space is
at most $N^{-1/q}$, and the Gaussian expectation is bounded by $C_q$.
Since $N=N_0m^d\gtrsim n^{d\epsilon}\log n$, we have
$N^{-1/q}\sqrt t\leq C$ for $t=(A+6)\log n$ and all sufficiently
large $n$. By Markov's inequality and a union bound over the blocks,
we obtain
\[
\max_P\left(N^{-1}\sum_{i\in P}|\xi_i|^q\right)^{1/q}\leq C\sigma
\]
except on an event of conditional probability at most $n^{-A-3}$.
By Jensen's inequality within each cell, we obtain the same bound
for the second term of $b_i$.

\medskip
\noindent\textsc{\underline{Step 3. Control of the edge terms.}}
Since the cell sums $\zeta_C$ are conditionally independent with
variance proxies at most $C\sigma^2N_0$, we study the rows of
$T=\nabla\mathcal L^+$. We show that the squared Euclidean norm of
each row is bounded by
\begin{equation}\label{eq:tr:row}
 C m^{2-d}\sum_{0<\|k\|_\infty<m}\|k\|_\infty^{-2}
 \ \lesssim\
 \begin{cases}
 m,&d=1,\\
 \log(em),&d=2,\\
 1,&d\ge3.
 \end{cases}
\end{equation}
Indeed, the path graph on $m$ vertices has normalized eigenvectors
proportional to $\cos(\pi k(j-1/2)/m)$, $0\leq k<m$, $1\leq j\leq m$,
with eigenvalues $4\sin^2(\pi k/(2m))$. By taking tensor products,
we obtain the grid eigenvectors $\phi_k$ with eigenvalues
$\mu_k\asymp\|k\|_\infty^2/m^2$ for
$k\in\{0,\ldots,m-1\}^d\setminus\{0\}$. Since
$|(\nabla\phi_k)_e|\leq Cm^{-d/2}\|k\|_\infty/m$, we obtain
(\ref{eq:tr:row}) by summing $|(\nabla\phi_k)_e|^2/\mu_k^2$
over $k\ne0$. By a union bound over all edges in all blocks, except
on an event of conditional probability at most $n^{-A-3}$ we have
\[
\max_e|F_e|/N_0\leq C\sigma
\begin{cases}
\sqrt{m\log n/N_0},& d=1,\\
\sqrt{\log n/N_0},& d\geq3 .
\end{cases}
\]
Since $N_0\gtrsim\log n$ and each cell has at most $2d$ neighbors,
this proves (\ref{eq:tr:noiseb}) for $d=1$ and $d\geq3$.

For $d=2$, we equip the edge vectors with the norm
$\|z\|_{q,E}=(m^{-2}\sum_e|z_e|^q)^{1/q}$. By (\ref{eq:tr:row}),
$\mathbb E\|TG\|_{q,E}\leq C_q\sqrt{\log(em)}$. We next verify that
$\|T\|_{2\to(q,E)}\leq C_q$. For dyadic $K$, let $P_K$ denote the
orthogonal projection onto the span of the grid eigenvectors with
$K\leq\|k\|_\infty<2K$. Restricting the sum in (\ref{eq:tr:row})
to this range, we obtain $\|TP_K z\|_\infty\leq C\|P_Kz\|_2$.
Since the nonzero singular values of $TP_K$ are $\mu_k^{-1/2}$
on this range, we also have
$m^{-1}\|TP_K z\|_2\leq CK^{-1}\|P_Kz\|_2$. By interpolation,
\[
\|TP_K z\|_{q,E}
\leq\|TP_K z\|_\infty^{1-2/q}
       (m^{-1}\|TP_K z\|_2)^{2/q}
\leq C_qK^{-2/q}\|P_Kz\|_2.
\]
We sum over dyadic $K$ and use $T\mathbf 1=0$ to obtain the
asserted operator norm bound. By (\ref{eq:tr:gausscomp}) with
$t=(A+6)\log n$, Markov's inequality and a union bound, except on
an event of conditional probability at most $n^{-A-3}$ we have
$\|F\|_{q,E}\leq C\sigma\sqrt{N_0\log n}$ on all blocks.
Since $N_C\asymp N_0$, we conclude that on each block
\[
\left\{\frac1N\sum_{C\subset P}N_C
\left(\frac1{N_C}\sum_{e\ni C}|F_e|\right)^q\right\}^{1/q}
\leq\frac{C}{N_0}\|F\|_{q,E}\leq C\sigma.
\]
Combining the three steps, we obtain (\ref{eq:tr:noise}) and
(\ref{eq:tr:noiseb}) with the stated conditional probability.
\end{proof}

\paragraph{A bound depending only on the design}
For a nonnegative vector $v$, we define
\begin{equation}\label{eq:tr:Pi}
 \Pi(v)=a\sum_i v_i+
  \max_{\substack{b_i'\ge0\\
      \sum_{i\in P}(b_i')^q\le Nb^q\ \mathrm{for\ all}\ P}}
        \sum_i b_i'D_i^+v .
\end{equation}
Here we fix $q=2D$ in Lemma~\ref{lem:tr:noise} and use only
the deterministic bounds $a,b$ in that lemma. On the noise event of that lemma, $|\sum_i\xi_i v_i|\le\Pi(v)$
simultaneously for all $v\ge0$. We will use
\begin{equation}\label{eq:tr:E}
 E=L_0H^\beta+a+b/\sqrt\lambda\ \lesssim\ \mathcal R_n(H,r).
\end{equation}
Indeed, when $d=1$, we use $N=N_0m$ and $m\asymp\sqrt\lambda$
to obtain
\[
\frac{\sigma}{\sqrt\lambda}\sqrt{\frac{m\log n}{N_0}}
\asymp\sigma\sqrt{\frac{\log n}{N}}.
\]

\subsubsection{A local clipping inequality}\label{proof:tr:clipping}

Fix $f\in\mathcal C_B$ and write $f_i=f(X_i)$, $f_i^*=f^*(X_i)$,
$s_i=S_i(f)$. We first treat positive deviations. For $k\in[-B,B]$ and a continuous function
$\eta$ with values in $[0,1]$, we define
\[
 \begin{gathered}
 w=(f-k)_+,\qquad v=\eta^2 w,\qquad g=f-v,\\
 t_i=\min(w_i,s_i),\qquad \delta_i=\sup_{x\in B_i}|\eta(x)-\eta_i| .
 \end{gathered}
\]
Here and below a subscript $i$ denotes evaluation at $X_i$.
Since $g$ lies between $f$ and $\min(f,k)$, it belongs to $\mathcal C_B$.
We first show that for some universal positive constants $c,C$,
\begin{align}
 D_i^+v&\le\eta_i^2t_i+2\eta_i\delta_i w_i,\qquad
 D_i^+(\eta w)\le\eta_i t_i+\delta_i w_i,
 \label{eq:tr:dif}\\
 s_i^2-S_i(g)^2&\ge c\eta_i^2t_i^2-
 C\delta_i^2 W_i^2\mathbf{1}_{\{w_i>0\}},\qquad
 W_i=\sup_{x\in B_i}w(x).\label{eq:tr:osc}
\end{align}
If $\delta_i\le\eta_i/4$, we may replace $W_i$ by $w_i$.

\paragraph{Change in the local oscillations}
For $d_{ij}\leq r$, we have $(w_i-w_j)_+\leq t_i$. By writing
\[
\eta_i^2w_i-\eta_j^2w_j
=(\eta_i^2-\eta_j^2)_+w_i+
  \min\{\eta_i^2,\eta_j^2\}(w_i-w_j)-(\eta_j^2-\eta_i^2)_+w_j,
\]
we obtain the first inequality in (\ref{eq:tr:dif}). The second
follows in the same way with $\eta$ in place of $\eta^2$.
To prove
(\ref{eq:tr:osc}), we fix $x\in B_i$, put $u=|f_i-f(x)|$, and compare
$u^2$ with $|g_i-g(x)|^2$. For $w_i=0$ the distance cannot increase.
For $w_i>0$ and $w(x)=0$, the decrease is
$2u\eta_i^2w_i-\eta_i^4w_i^2\ge\eta_i^2w_i^2$.
When both values of $w$ are positive, put $a_1=w_i$, $a_2=w(x)$,
$A_1=\eta_i$, $A_2=\eta(x)$. Then
\[
 g_i-g(x)=(1-A_1^2)(a_1-a_2)+(A_2^2-A_1^2)a_2 .
\]
Since $|A_2^2-A_1^2|\le2A_1\delta_i+\delta_i^2$ and $u\le W_i$,
by expanding the square and applying Young's inequality we obtain
$u^2-|g_i-g(x)|^2\ge cA_1^2u^2-C\delta_i^2 W_i^2$.
When $\delta_i\le A_1/4$, we use the alternative expansion
$(1-A_2^2)(a_1-a_2)+(A_2^2-A_1^2)a_1$ and $A_2\ge3A_1/4$
to obtain the bound with $w_i$ in place of $W_i$. In all cases,
we may choose $c\leq1$ and use
$s_i^2-u^2\geq t_i^2-\min(w_i,u)^2$. We then take the infimum of
$s_i^2-|g_i-g(x)|^2$ over $x\in B_i$ to obtain (\ref{eq:tr:osc}).

\paragraph{Change in the empirical criterion}
Since $g_i=f_i-\eta_i^2w_i$, we have
\[
(f_i-f_i^*)^2-(g_i-f_i^*)^2
\geq \eta_i^2 w_i^2-2(f_i^*-k)\eta_i^2 w_i .
\]
We combine this inequality with (\ref{eq:tr:osc}). In particular,
if the decrease in $Q_0$ satisfies
\begin{equation}\label{eq:tr:testfail}
 n\mathcal D(f,g)-2\Pi(v)\le\Gamma ,
\end{equation}
then, with $\mathcal E(\eta,w)=\sum_i\eta_i^2(w_i^2+\lambda t_i^2)$,
\begin{equation}\label{eq:tr:energy}
 c\mathcal E(\eta,w)
 \le \sum_i(f_i^*-k)\eta_i^2 w_i+2\Pi(v)+\Gamma
   +C\lambda\sum_{i:w_i>0}\delta_i^2 W_i^2.
\end{equation}
When $\delta_i\leq\eta_i/4$, we may again replace $W_i$ by $w_i$
in the corresponding summand. For negative deviations, we apply
the same argument to $-f,-f^*$ and reverse the sign of the perturbed
function.

\subsubsection{Construction of a perturbation for each bad function}
\label{proof:tr:margin}

We work on the design event $\mathcal A$. For $f\in\mathcal F_n$, we write
\[
 U=\|f-f^*\|_\infty,\qquad M=\max_i|f_i-f_i^*|,\qquad
 K_n=\min\{nr^d,\lambda\}.
\]
We show that for $U>C_*\mathcal R_n(H,r)$, with $C_*$ sufficiently large,
there is a continuous competitor $g$ with $g-f$ of one sign on the design,
or zero there, such that
\begin{equation}\label{eq:tr:margin}
 n\mathcal D(f,g)-2\Pi\big((|g_i-f_i|)_{i=1}^n\big)
 \ \ge\ c_* K_n U^2 .
\end{equation}
For each fixed $f$, we choose $g$ using only $f$, $f^*$,
$\mathfrak X_n$ and deterministic constants.

\paragraph{Case 1. $M<U/8$}
We retain $u_i=f_i$ and use $s_i'$ in (\ref{eq:tr:trim}).
Let $g$ be the network in (\ref{eq:tr:realize}) for this pair. Then $g_i=f_i$, so
the multiplier is zero. For a maximizer $x_f$ of the discrepancy,
every center with $x_f\in B_i$ satisfies
\[
 s_i\ge U-M-L_0r^\beta,\qquad
 s_i'\le 2M+L_0(2r)^\beta .
\]
Since $r\leq H$ and $U>C_*\mathcal R_n(H,r)$, we can choose
$C_*$ sufficiently large that $s_i^2-(s_i')^2\geq cU^2$ at each
such center. On $\mathcal A$, at least $cnr^d$ balls contain
$x_f$. By (\ref{eq:D:tr:excess}), we have
$n\mathcal D(f,g)\geq c\lambda nr^dU^2$, which proves
(\ref{eq:tr:margin}) in this case.

\paragraph{Case 2. $M\geq U/8$}
We choose the smallest $i_0$ attaining $M$ and set $x_0=X_{i_0}$.
By changing signs if necessary, we may assume
$f(x_0)=f^*(x_0)+M$. Let $\Gamma=\gamma K_n M^2$ for a sufficiently
small fixed $\gamma>0$. Suppose (\ref{eq:tr:testfail}) holds for each
of the finitely many cutoffs and levels below. We derive a contradiction.

\noindent\textsc{\underline{Step 1. An initial bound.}}
We first choose $k=f^*(x_0)$ and
$\eta(x)=\exp(-\kappa\|x-x_0\|_\infty/H)$ for small fixed $\kappa>0$.
Since $r/H=1/\sqrt\lambda$, we have
$\delta_i\leq\eta_i(e^{\kappa/\sqrt\lambda}-1)
\leq2\kappa\eta_i/\sqrt\lambda\leq\eta_i/4$.
We use the sharper version of (\ref{eq:tr:energy}) and choose
$\kappa$ sufficiently small to absorb $C\lambda\sum_i\delta_i^2w_i^2$
into the left-hand side. For any maximizing vector $(b_i')$ in (\ref{eq:tr:Pi}), we have
\[
 \Pi(v)\le\sum_i\{a\eta_i^2w_i+
             b_i'\eta_i^2t_i+2b_i'\eta_i\delta_i w_i\}.
\]
We apply Young's inequality to the three terms on the right-hand
side and to $(f_i^*-k)\eta_i^2w_i$ in (\ref{eq:tr:energy}). After
absorbing a sufficiently small multiple of $\mathcal E(\eta,w)$
into the left-hand side, we obtain
\begin{equation}\label{eq:tr:initial}
 \sum_i\eta_i^2 w_i^2
 \le C\sum_i\eta_i^2
 \{L_0^2\|X_i-x_0\|_\infty^{2\beta}+a^2+(b_i')^2/\lambda\}
     +C\Gamma
 \le C(NE^2+\Gamma).
\end{equation}
For the last step, $\sum_{i\in P}(b_i')^2\le CNb^2$ by H\"older's
inequality. We group the blocks according to whether their
distance from $x_0$ lies in $[lH,(l+1)H)$, $l\geq0$. Since
$H_0\asymp H$, the number of blocks in the $l$th group is bounded
by $C(l+1)^d$, whereas $\eta_i^2\leq e^{-2\kappa l}$ there.

\medskip
\noindent\textsc{\underline{Step 2. Successive clipping levels.}}
For $j\geq0$, we define
\[
 \begin{aligned}
 R_j&=H(1+2^{-j})/2, & k_j&=f^*(x_0)+M(1/2-2^{-j}/4),\\
 I_j&=\{i:\|X_i-x_0\|_\infty<R_j,\ f_i>k_j\},
 & Y_j'&=|I_j|/N.
 \end{aligned}
\]
Since $k_j$ lies between $f^*(x_0)$ and $f(x_0)$, we have
$k_j\in[-B,B]$ and $i_0\in I_j$. On $I_0$, the quantities in
Step 1 satisfy $w_i>M/4$ and $\eta_i\geq e^{-\kappa}$.
Thus, by (\ref{eq:tr:initial}),
$Y_0'\le C\{(E/M)^2+\gamma K_n/N\}$.
For $0\le j\le J=\lfloor\log_2(H/(8r))\rfloor$, we choose a cutoff $\eta$ equal to
one up to radius $R_{j+1}$, zero from radius $R_j-r$ onwards, and
linear in the intervening $\ell_\infty$ distance from $x_0$.
Since $R_j-R_{j+1}\ge2r$, we have
$\delta_i\le C2^j/\sqrt\lambda$ and $\delta_i=0$ at centers outside
radius $R_j$. We let $w=(f-k_j)_+$ and write $z_i=\eta_i w_i$.
For $i\in I_j$, $f_i^*\le k_j$ and $W_i\le CM$ by (\ref{eq:tr:modulus}),
$U\le8M$ and the choice of $C_*$. Thus, apart from $\Gamma$, we need only consider
$i\in I_j$ on the right-hand side of (\ref{eq:tr:energy}).

We next bound $\Gamma$. If $|I_j|\geq c_0nr^d$ for a sufficiently
small fixed $c_0>0$, then $\Gamma\leq CM^2|I_j|$. Otherwise, some $X_l$ within distance
$r$ of $x_0$ satisfies $f_l\le k_j$ by the count event and $R_j>r$.
Then $t_{i_0}\ge M/2$ and $\eta_{i_0}=1$, so
$\mathcal E(\eta,w)\ge\lambda M^2/4$. Since $K_n\le\lambda$, the
term $\Gamma$ is absorbed into the left side of (\ref{eq:tr:energy})
for sufficiently small $\gamma$.

Let $(b_i')$ attain the maximum in (\ref{eq:tr:Pi}) for
$v=\eta^2w$. For any $\epsilon_0>0$, by (\ref{eq:tr:dif}) and
Young's inequality, we have
\[
\begin{aligned}
\Pi(v)&\leq\sum_{i\in I_j}\{a\eta_i^2w_i+
 b_i'\eta_i^2 t_i+2b_i'\eta_i\delta_i w_i\}\\
&\leq\epsilon_0\mathcal E(\eta,w)
  +C_{\epsilon_0}4^j\sum_{i\in I_j}\{a^2+(b_i')^2/\lambda\}.
\end{aligned}
\]
For the last term we used $\delta_i\leq C2^j/\sqrt\lambda$.
Choosing $\epsilon_0$ sufficiently small and using
(\ref{eq:tr:energy}) and (\ref{eq:tr:dif}), we obtain
\begin{align}
 \sum_i\{z_i^2+\lambda(D_i^+z)^2\}
 &\le C4^j\left\{(M^2+a^2)|I_j|+
                \lambda^{-1}\sum_{i\in I_j}(b_i')^2\right\}\notag\\
 &\le C4^j M^2 N(Y_j')^{1-2/q} .\label{eq:tr:local}
\end{align}
Here $D_i^+z=0$ off $I_j$ and
$\lambda(D_i^+z)^2\le 2\lambda\eta_i^2t_i^2+C4^j w_i^2$ on $I_j$.
To verify the last inequality, we note that the cube of radius
$R_j$ meets at most a constant number of blocks. Thus $Y_j'\leq C$
and, by H\"older's inequality,
$\sum_{i\in I_j}(b_i')^2\leq Cb^2N(Y_j')^{1-2/q}$.
We also use $a+b/\sqrt\lambda\leq E\lesssim M$.

\medskip
\noindent\textsc{\underline{Step 3. Completion of the iteration.}}
For $i\in I_{j+1}$, we have $\eta_i=1$ and
$z_i\geq k_{j+1}-k_j=M2^{-j-3}$. By (\ref{eq:tr:sob}) and
(\ref{eq:tr:local}), we obtain
\[
M^2 2^{-2j-6}(Y_{j+1}')^{1/\chi}
\leq C4^jM^2(Y_j')^{1-2/q}.
\]
Consequently, for some $C_1,C_2>1$, we have
\[
 Y_{j+1}'\le C_1 C_2^j(Y_j')^{1+\tau},\qquad
 1+\tau=\chi(1-2/q)>1 .
\]
By $K_n/N\lesssim(r/H)^d$ and (\ref{eq:tr:E}),
we may choose $C_*$ and then $n$ large enough so that
$Y_0'\le C_1^{-1/\tau} C_2^{-1/\tau^2}/2$. By induction, we obtain
\[
 Y_j'\le C_1^{-1/\tau} C_2^{-1/\tau^2-j/\tau} 2^{-(1+\tau)^j}
 \qquad (0\le j\le J+1).
\]
Since $J+1\gtrsim\log n$, we have $Y_{J+1}'<1/n$, contradicting
$i_0\in I_{J+1}$ and $N\le n$. At least one of the proposed clips
therefore has $n\mathcal D(f,g)-2\Pi(v)>\gamma K_n M^2$.
We choose the first such perturbation in the indicated order.
Since $M\geq U/8$, we obtain (\ref{eq:tr:margin}) with
$c_*\leq\gamma/64$.

\subsubsection{Verification of the basic inequality and choice of the parameters}

\paragraph{Detection strength, bias and cost}
On $\mathcal A$, for each bad function we choose $g$ as in
Section~\ref{proof:tr:margin}. We then apply the construction in
Section~\ref{proof:tr:realization} to $g$ and denote the resulting
network by $T(f)$. We may include a maximizer $x_f$ of $|f-f^*|$
among the prescribed sites, resolving ties in lexicographic order.
On $\mathcal A^c$, we set $T(f)=f$. Given $f$ and the design,
the construction does not use the realized errors. In particular,
we maximize over the deterministic constraints in (\ref{eq:tr:Pi})
when choosing the perturbation. Since the values of $g-f$ at the
design points have the same sign whenever they are nonzero, we can apply
(\ref{eq:tr:noise}) to the vector $(|g_i-f_i|)_{i=1}^n$.
Thus, by (\ref{eq:tr:preservation}) and (\ref{eq:tr:margin}), on
the intersection of $\mathcal A$ and the conditional event in
Lemma~\ref{lem:tr:noise}, we have
\begin{equation}\label{eq:tr:detect}
 D_{T,\lambda}(f,f^*)\ \ge\
 2|\langle\xi,\Delta_T(f)\rangle_n|+c_* K_n U^2/n
 \qquad (U>C_*\mathcal R_n(H,r)).
\end{equation}
The deterministic lower bound $D_{T,\lambda}(f,f^*)\ge c_*K_n U^2/n$
holds on $\mathcal A$ alone. We choose $u_n=C_*\mathcal R_n(H,r)$,
$h_n=f^*$, $\zeta_n=0$, $\alpha=1/2$ and the envelope
$z_{T,\lambda,\alpha}=0$. Since $B_{T,\lambda}(f,f^*)=0$, on
$\mathcal A$ we have
\[
 d_{T,\lambda,1/2}(u_n,f^*;L_\infty)\ge c_*K_n u_n^2/(2n)>0 .
\]
The offset cost $Z_{T,\lambda,1/2}(u_n,f^*;L_\infty)$ is at most zero
with conditional probability at least $1-n^{-A-2}$ on $\mathcal A$,
and is at most zero automatically on $\mathcal A^c$.
Thus we have verified (\ref{regu:evelope}) and
(\ref{eq:separation_condition}) with $\eta_n=\gamma_n=n^{-A-2}$.
By Theorem~\ref{theo:general_loss}, we obtain (\ref{eq:tr:rate})
since $2n^{-A-2}\leq n^{-A}$ for sufficiently large $n$.

\paragraph{Choice of the regularization parameters}
Let $t_n=\log n/n$ and let $H_n$ be as in Theorem~\ref{thm:tr:main}.
Then
\[
 H_n^\beta
 =\sqrt{t_n/H_n^d}\ \vee\ (t_n^{1/d}/H_n).
\]
Indeed, the solutions of $H^\beta=\sqrt{t_n/H^d}$ and
$H^\beta=t_n^{1/d}/H$ are $t_n^{1/(2\beta+d)}$ and
$t_n^{1/\{d(1+\beta)\}}$, respectively. We obtain the displayed
equality by considering the larger solution. In particular,
$t_n^{1/d}\leq H_n^{1+\beta}$,
so $r=c_A t_n^{1/d}$ and $\lambda=(H_n/r)^2$ are admissible in
(\ref{eq:tr:tuning}). More generally, all the choices in
(\ref{eq:tr:tuning}) satisfy $H\asymp H_n$ and
$H/r\gtrsim H_n^{-\beta}$. Fix
\[
 0<\epsilon<\frac{\beta}{\max\{2\beta+d,d(1+\beta)\}}.
\]
Then (\ref{eq:tr:scales}) holds for all sufficiently large $n$, and
\[
 H^\beta\asymp H_n^\beta,\qquad
 \sqrt{t_n/H^d}\lesssim H_n^\beta,\qquad
 r/H\lesssim H_n^\beta .
\]
Since $2\beta+d\geq d(1+\beta)$ if and only if $d\leq2$, we
obtain (\ref{eq:tr:optimized}) by substituting the above bounds
into (\ref{eq:tr:rate}).

For fixed $L_0,\sigma>0$, the choices in (\ref{eq:tr:tuning}) also
minimize the order of the upper bound in (\ref{eq:tr:rate}) subject
to (\ref{eq:tr:scales}). Indeed, if $H\geq H_n$, the first term in
$\mathcal R_n(H,r)$ is at least $L_0H_n^\beta$. If $H\leq H_n$,
we use $r\geq c_At_n^{1/d}$ to bound the larger of the other two
terms from below by a positive constant times $H_n^\beta$. Whether
the rate is sharp for $d\geq3$ remains open.

\newpage
\bibliographystyle{apalike}
\bibliography{mybibfile}

\end{document}